\documentclass[letterpaper,reqno,11pt,oneside,final]{amsart} 
\pdfoutput=1

\usepackage[totalheight=9.6in,width=6.25in]{geometry}

\usepackage{amsmath,amsthm,amsfonts,amssymb}
\usepackage[extension=pdf]{hyperref}
\usepackage{enumitem,comment}
\usepackage[T1]{fontenc}
\usepackage{times}
\usepackage{soul}
\usepackage{cancel}
\usepackage{mathtools}
\mathtoolsset{showmanualtags,showonlyrefs}
\usepackage{mathrsfs}
\usepackage{cases}
\usepackage{needspace}
\usepackage{bm}
\usepackage[scr=boondoxo,scrscaled=1.05]{mathalfa}
\usepackage[dvipsnames]{xcolor}
\usepackage[multiple]{footmisc}
\usepackage{microtype}
\usepackage{xspace}
\usepackage{tikz}
 \usetikzlibrary{matrix,backgrounds,decorations.pathreplacing}
\usepackage{rotating}
\usepackage{graphics,graphicx}
\usepackage{tocvsec2} 
\usepackage{stackengine}
\usepackage{scalerel}
\usepackage{xr}
\usepackage{ifthen}
\usepackage{accents}
  \makeatletter
  \newcommand{\sbullet}{%
    \hbox{\fontfamily{lmr}\fontsize{.6\dimexpr(\f@size pt)}{0}\selectfont\textbullet}}
  
  \makeatother
\usepackage[style=alphabetic,natbib=true,maxnames=99,isbn=false,doi=false,url=false,firstinits=true,hyperref=auto,arxiv=abs,backend=bibtex]{biblatex}
\usepackage[f]{esvect}
\usepackage{stmaryrd}
\usepackage{marginnote}
\usepackage{showlabels}

\AtEveryBibitem{%
  \clearlist{language}}
\DeclareFieldFormat[article,inbook,incollection,inproceedings,patent,thesis,unpublished]{title}{#1\isdot}
\renewbibmacro{in:}{%
  \ifentrytype{article}{}{%
    \printtext{\bibstring{in}\intitlepunct}}} 
\defbibheading{apa}[\refname]{\section*{#1}}
\DeclareFieldFormat{sentencecase}{\MakeSentenceCase{#1}} \renewbibmacro*{title}{%
  \ifthenelse{\iffieldundef{title}\AND\iffieldundef{subtitle}}{}
  {\ifthenelse{\ifentrytype{article}\OR\ifentrytype{inbook}%
      \OR\ifentrytype{incollection}\OR\ifentrytype{inproceedings}%
      \OR\ifentrytype{inreference}} {\printtext[title]{%
        \printfield[sentencecase]{title}%
        \setunit{\subtitlepunct}%
        \printfield[sentencecase]{subtitle}}}%
    {\printtext[title]{%
        \printfield[titlecase]{title}%
        \setunit{\subtitlepunct}%
        \printfield[titlecase]{subtitle}}}%
    \newunit}%
  \printfield{titleaddon}}

\definecolor{darkblue}{rgb}{0.13,0.13,0.39}
\hypersetup{colorlinks=true,urlcolor=darkblue,citecolor=darkblue,linkcolor=darkblue,%
  pdftitle=Periodic TASEP,pdfauthor={K. Matetski}}

\def\dash---{\kern.16667em---\penalty\exhyphenpenalty\hskip.16667em\relax}

\let\oldmarginpar\marginpar
\renewcommand\marginpar[1]{\-\oldmarginpar[\raggedleft\footnotesize #1]%
  {\raggedright{\small\textsf{#1}}}}
\allowdisplaybreaks[2]
\numberwithin{equation}{section}

\makeatletter
\newcommand{\doublewidetilde}[1]{{%
  \mathpalette\double@widetilde{#1}%
}}
\newcommand{\double@widetilde}[2]{%
  \sbox\z@{$\m@th#1\widetilde{#2}$}%
  \ht\z@=.9\ht\z@
  \widetilde{\box\z@}%
}
\makeatother

\DeclareFontFamily{U}{BOONDOX-calo}{\skewchar\font=45 }
\DeclareFontShape{U}{BOONDOX-calo}{m}{n}{
  <-> s*[1.05] BOONDOX-r-calo}{}
\DeclareFontShape{U}{BOONDOX-calo}{b}{n}{
  <-> s*[1.05] BOONDOX-b-calo}{}
\DeclareMathAlphabet{\mcb}{U}{BOONDOX-calo}{m}{n}
\SetMathAlphabet{\mcb}{bold}{U}{BOONDOX-calo}{b}{n}

\newcommand{\nearlab}{\uptext{near}}
\newcommand{\farlab}{\uptext{far}}

\newcommand{\outlab}{\uptext{out}}
\newcommand{\inlab}{\uptext{in}}

\newtheorem{thm}{Theorem}[section] 
\newtheorem{lem}[thm]{Lemma}

\newtheorem{prop}[thm]{Proposition} \newtheorem{cor}[thm]{Corollary}
 
\theoremstyle{definition} \newtheorem{rem}[thm]{Remark} \newtheorem*{rem*}{Remark}

 \newtheorem{ex}[thm]{Example}
 \newcounter{assum}

\newcommand{\Li}{\uptext{Li}}

\newcommand\hit{\uptext{hit}}

\newcommand\nohit{\uptext{No\! hit}}
\newcommand\below{\uptext{below}}

\newcommand{\GT}{\mathbb{GT}}

\newcommand{\x}{\mathsf{x}}

\newcommand{\X}{\mathsf{X}}

\newcommand{\fh}{\mathfrak{h}}

\newcommand{\ff}{\mathfrak{f}}
\newcommand{\ftau}{\bm{\tau}}

\newcommand{\fm}{\mathfrak{m}}
\newcommand{\fd}{\mathfrak{d}}
\newcommand{\fD}{\mathfrak{D}}

\newcommand{\xx}{X}

\renewcommand{\d}{\uptext{d}}

\newcommand{\fq}{\mathfrak{q}}
\newcommand{\fp}{\mathfrak{p}}
\newcommand{\fR}{\mathfrak{R}}
\newcommand{\SM}{\mathcal{S}}
\newcommand{\CO}{\mathcal{O}}
\newcommand{\SN}{\bar{\mathcal{S}}}

\newcommand{\UN}{\mathcal{U}}

\newcommand{\mQ}{\bar{Q}}
\newcommand{\CK}{\mathcal{K}}

\newcommand{\CR}{\mathcal{R}}
\newcommand{\CQ}{\mcb{Q}}

\newcommand{\bgamma}{\bar\gamma}

\makeatletter
\newcommand*\bigcdot{\mathpalette\bigcdot@{.5}}
\newcommand*\bigcdot@[2]{\mathbin{\vcenter{\hbox{\scalebox{#2}{$\m@th#1\bullet$}}}}}
\makeatother

\newcommand{\bM}{\mathcal{M}}
\newcommand{\bfM}{\mathbf{M}}

\newcommand{\I}{{\rm i}}
\newcommand{\pp}{\mathbb{P}}

\newcommand{\ee}{\mathbb{E}}
\newcommand{\rr}{\mathbb{R}}
\newcommand{\nn}{\mathbb{N}}
\newcommand{\zz}{\mathbb{Z}}

\newcommand{\CU}{\mathcal{U}}

\newcommand{\CM}{\mathcal{M}}

\newcommand{\cR}{\mathcal{R}}

\newcommand{\cc}{{\mathbb{C}}}

\newcommand{\p}{\partial}
\newcommand{\uno}[1]{\mathbf{1}_{#1}}
\newcommand{\ep}{\varepsilon}
\newcommand{\eps}{\varepsilon}

\newcommand{\wt}{\widetilde}

\newcommand{\qand}{\quad\text{and}\quad}
\newcommand{\qqand}{\qquad\text{and}\qquad}

\newcommand{\ts}{\hspace{0.1em}}
\newcommand{\tts}{\hspace{0.05em}}
\newcommand{\tsm}{\hspace{-0.1em}}
\newcommand{\ttsm}{\hspace{-0.05em}}

\newcommand{\inv}[1]{\frac{1}{#1}}

\newcommand{\twopii}[1][1]{\ifthenelse{\equal{#1}{1}}{2\pi\I}{(2\pi\I)^{#1}}}
\newcommand{\itwopii}[1][1]{\frac{1}{\twopii[#1]}}

\makeatletter
\newcommand\RedeclareMathOperator{%
  \@ifstar{\def\rmo@s{m}\rmo@redeclare}{\def\rmo@s{o}\rmo@redeclare}%
}
\newcommand\rmo@redeclare[2]{%
  \begingroup \escapechar\m@ne\xdef\@gtempa{{\string#1}}\endgroup
  \expandafter\@ifundefined\@gtempa
     {\@latex@error{\noexpand#1undefined}\@ehc}%
     \relax
  \expandafter\rmo@declmathop\rmo@s{#1}{#2}}
\newcommand\rmo@declmathop[3]{%
  \DeclareRobustCommand{#2}{\qopname\newmcodes@#1{#3}}%
}
\@onlypreamble\RedeclareMathOperator
\makeatother
\newcommand{\uptext}[1]{\text{\upshape{#1}}}
\DeclareMathOperator{\epi}{\uptext{epi}}

\DeclareMathOperator{\hypo}{\uptext{hypo}}

\DeclareMathOperator{\UC}{\uptext{UC}}

\DeclareMathOperator{\Ai}{\uptext{Ai}}

\RedeclareMathOperator{\det}{\mathop{\uptext{det}}}
\RedeclareMathOperator{\ker}{\mathop{\uptext{ker}}}
\RedeclareMathOperator{\exp}{\mathop{\uptext{exp}}}
\RedeclareMathOperator{\log}{\mathop{\uptext{log}}}
\RedeclareMathOperator{\cos}{\mathop{\uptext{cos}}}
\RedeclareMathOperator{\sin}{\mathop{\uptext{sin}}}
\RedeclareMathOperator{\arccos}{\mathop{\uptext{arccos}}}
\RedeclareMathOperator{\arctan}{\mathop{\uptext{arctan}}}
\RedeclareMathOperator{\cot}{\mathop{\uptext{cot}}}
\RedeclareMathOperator*{\lim}{\mathop{\uptext{lim}}}
\RedeclareMathOperator*{\sup}{\mathop{\uptext{sup}}}
\RedeclareMathOperator*{\limsup}{\mathop{\uptext{lim\hspace{1pt}sup}}}
\RedeclareMathOperator*{\liminf}{\mathop{\uptext{lim\hspace{1pt}inf}}}
\RedeclareMathOperator*{\max}{\mathop{\uptext{max}}}
\RedeclareMathOperator*{\inf}{\mathop{\uptext{inf}}}
\RedeclareMathOperator*{\min}{\mathop{\uptext{min}}}
\RedeclareMathOperator*{\arg}{\mathop{\uptext{arg}}}
\DeclareMathOperator*{\dom}{\mathop{\uptext{dom}}}

\newcommand{\per}{\uptext{per}}

\newcommand{\bg}{\mathbf{g}}

\newcommand{\sn}{\mathsf{n}}

\newcommand{\fT}{\mathbf{S}}

\newcommand{\bF}{\mathbf{F}}
\newcommand{\fF}{\mathfrak{F}}

\newcommand{\ft}{\mathbf{t}}
\newcommand{\fs}{\mathbf{s}}
\newcommand{\fr}{\mathfrak{r}}
\newcommand{\fx}{\mathbf{x}}

\newcommand{\fy}{\mathbf{y}}

\newcommand{\fc}{\mathfrak{c}}
\newcommand{\fz}{\mathbf{z}}
\newcommand{\fu}{\mathbf{u}}
\newcommand{\fv}{\mathbf{v}}
\newcommand{\fSigma}{\bm{\Sigma}}
\newcommand{\fa}{\mathfrak{a}}
\newcommand{\fb}{\mathfrak{b}}
\newcommand{\fe}{\mathfrak{e}}
\newcommand{\fB}{\mathbf{B}}
\newcommand{\fP}{\mathbf{P}}
\newcommand{\bR}{\mathbf{R}}
\newcommand{\bT}{\mathbf{T}}

\newcommand{\fA}{\mathbf{A}}
\newcommand{\fI}{\mathbf{I}}

\newcommand{\bK}{\mathbf{K}}

\newcommand{\bL}{\mathbf{L}}

\newcommand{\bD}{\mathbf{D}}

\newcommand{\bigoh}{\mathcal{O}}

\renewcommand{\P}{\chi}
\newcommand{\bP}{\bar{\chi}}
\let\Re\relax
\DeclareMathOperator{\Re}{\mathop{\uptext{Re}}}
\let\Im\relax
\DeclareMathOperator{\Im}{\mathop{\uptext{Im}}}

\newcommand{\shp}{\scalebox{0.5}[0.5]{$+$}}
\newcommand{\shm}{\scalebox{0.5}[0.5]{$-$}}

\def\dash---{\kern.16667em---\penalty\exhyphenpenalty\hskip.16667em\relax}

\numberwithin{equation}{section}

\allowdisplaybreaks[2]

\title[KPZ fluctuations of periodic TASEP]{KPZ fluctuations of periodic TASEP}
\date{\today}

\begin{document}

\maxtocdepth{subsection}

\author{Konstantin Matetski} \address[K.~Matetski]{
  Department of Mathematics\\
  Michigan State University\\
  619 Red Cedar Road\\
  East Lansing, MI 48824\\
  USA} \email{matetski@msu.edu}

\author{Daniel Remenik} \address[D.~Remenik]{
  Departamento de Ingenier\'ia Matem\'atica and Centro de Modelamiento Matem\'atico (IRL-CNRS 2807)\\
  Universidad de Chile\\
  Av. Beauchef 851, Torre Norte, Piso 5\\
  Santiago\\
  Chile} \email{dremenik@dim.uchile.cl}
  
\begin{abstract}
We develop a new solution method for periodic TASEP, based on an extension of the explicit biorthogonalization method introduced in \cite{fixedpt} for TASEP on the line and generalized in \cite{mqr-variants,DiffSpeeds} to several of its variants. It yields formulas for the fixed-time multipoint distributions of the model with general initial data. A key ingredient is the family of Grothendieck polynomials of Motegi and Sakai, for which we derive a Fredholm determinant representation suited to the study of their asymptotics. We then carry out the asymptotic analysis of our formulas in the relaxation regime corresponding to the ring size $L$ and time $t$ scaling as $t\sim L^{3/2}$. This leads to an independent proof of the convergence of the multipoint distributions, together with an explicit formula for the limit, which gives the fixed-time finite-dimensional distributions of the periodic KPZ fixed point. In the one-point case with periodic narrow wedge initial condition, the limiting formula coincides with that of Baik and Liu \cite{Liu}, while in the multipoint case it takes a different form from those obtained recently in \cite{PeriodicKPZ}: it is given by a single contour integral of a product of two Fredholm determinants, with the points entering through an extended kernel as for the KPZ fixed point on the line. Based on our formula, we also provide a direct derivation of the convergence of the periodic KPZ fixed point to the KPZ fixed point on the line as the period tends to infinity.
\end{abstract}

\maketitle 
 \setcounter{tocdepth}{1}
\tableofcontents

\section{Introduction and main results}

\subsection{TASEP and the KPZ fixed point}

The \emph{totally asymmetric simple exclusion process (TASEP)} is one of the fundamental models of non-equilibrium statistical physics. It is a particular case of the simple exclusion process introduced by Spitzer \cite{Spitzer}, in which particles perform nearest-neighbor jumps on a one-dimensional lattice in one direction, subject to the exclusion rule that no two particles can occupy the same site. Despite its simple dynamics, the model exhibits a rich mathematical structure, and has found numerous applications, including the modeling of traffic flow \cite{NagelSchreckenberg,MR1755758} and biological transport \cite{MacDonaldGibbsPipkin,Chou_2011}. 
The dynamics of TASEP can be encoded through a height function, which records the number of particles that have jumped across each site.
This makes TASEP a random interface growth model, and one of the canonical examples in the Kardar--Parisi--Zhang (KPZ) universality class \cite{KPZ}.
Models in this class are characterized by the 1:2:3 scaling of fluctuations, space and time: over a time scale of order $t$, the fluctuations of the associated height function are of order $t^{1/3}$, and its spatial correlations extend over distances of order $t^{2/3}$.
Under this scaling, the height functions associated to KPZ models are expected to converge to a universal limiting space-time fluctuation field, whose law depends on the initial condition, and which is known as the \emph{KPZ fixed point}.

One of the main reasons behind the interest in TASEP is its integrability, which leads to exact formulas for its distributions and allows for a detailed description of this limiting field. The first result in this direction was obtained by Johansson \cite{johanssonShape}, who showed that the one-point distribution of the TASEP height function with step initial condition converges to the Tracy--Widom GUE distribution from random matrix theory.
Subsequent works extended this result to spatial fluctuation processes, establishing convergence to the Airy processes for TASEP and several variants of it \cite{borFerPrahSasam,bp-push,borodFerSas,BFS,bfp}, for certain special choices of initial data.
The starting point for most of these results was a remarkable formula, due to Sch\"utz \cite{Schuetz}, expressing the transition probabilities for TASEP with $N$ particles as the determinant of an $N\times N$ matrix.
Based on this, the joint distribution of particle positions can be expressed as a Fredholm determinant of a kernel which is characterized by a certain biorthogonalization problem \cite{sasamoto,borFerPrahSasam}.

In \cite{fixedpt}, the biorthogonalization problem was solved for general initial conditions by expressing its solution in terms of the probability that a random walk hits a curve associated with the initial particle configuration.
This representation made it possible to compute the scaling limit of TASEP for arbitrary initial data, which gives an explicit description of the KPZ fixed point: it is a Markov process on a suitable space of upper semicontinuous functions, whose transition probabilities are given by Fredholm determinant formulas.
The explicit biorthogonalization method was subsequently extended in \cite{mqr-variants,DiffSpeeds} to a broader class of interacting particle systems.
Convergence to the KPZ fixed point, and to the closely related directed landscape \cite{landscape}, has since been established for several other models in the KPZ universality class \cite{NQR20,ViragHeatLandscape,pngtoda,KPZFixedPointASEP,ACHcolored,DauvergneZhang,WuKPZlandscape}.

\subsection{Periodic TASEP and the periodic KPZ fixed point}

This paper is devoted to the study of TASEP on a ring of $L$ sites with $N$ particles, which we will refer to as \emph{periodic TASEP} (see Sec.~\ref{sec:model-intro}). 
Periodic TASEP has a long history in the physics literature, where it has been extensively studied using the Bethe ansatz; in particular, \cite{Priezzhev2003} derived transition probability formulas for TASEP on a ring, extending the determinantal formulas available for TASEP on the line.
In periodic TASEP, the interplay between the KPZ spatial correlation scale $t^{2/3}$ and the size of the ring gives rise to three distinct fluctuation regimes.

In the \emph{sub-relaxation regime} $t\ll L^{3/2}$, the spatial correlation length is much smaller than the size of the ring, so one expects that the particles effectively do not ``feel'' the finiteness of the ring, and hence that the model behaves locally as TASEP on the line (see Baik and Liu \cite{Zhipeng-sub}, which establishes this for flat and periodic step initial conditions).
On the other hand, in the \emph{super-relaxation regime} $t\gg L^{3/2}$, the scale $t^{2/3}$ far exceeds the size of the ring, so one expects that the system should have mixed already by time $t$, and hence that it has relaxed to equilibrium, with Gaussian fluctuations (see also \cite{DerridaLebowitz}, which studies large deviations of the particle current).

The most interesting case is the \emph{relaxation regime} $t\sim L^{3/2}$, in which the spatial correlation length becomes comparable to the size of the ring.
In this regime, the finite-size effect is expected to survive in the limit, and hence to give rise to a new universal object describing KPZ fluctuations with periodic boundaries, the \emph{periodic KPZ fixed point}.
At this scale, the height fluctuations are of order $L^{1/2}$, and their limiting distributions depend on the rescaled time $t/L^{3/2}$.
These distributions should interpolate between the KPZ fixed point on the line and Gaussian fluctuations. This is most naturally expressed in terms of the size of the ring: considering the limiting field on a ring of macroscopic size $\bL$, one expects to recover the KPZ fixed point on the line as $\mathbf L\to\infty$, and Gaussian fluctuations, after a suitable rescaling, as $\mathbf L\to0$; for the one-point distributions with step and flat initial data, this was shown in \cite{MR4374678}.
The regime $t \sim L^{3/2}$ was first identified by Gwa and Spohn \cite{Gwa1992-xr}, who used the Bethe ansatz to show that the spectral gap for ASEP on a ring scales like $L^{-3/2}$. 

The relaxation regime was studied by Baik, Liu and collaborators in a series of papers starting with \cite{Liu}, which derived Fredholm determinant formulas for the one-point distributions of periodic TASEP with flat and step initial conditions and performed their asymptotic analysis. 
The stationary case was studied by Liu \cite{Zhipeng-stationary}, while the one-point results for periodic step initial condition were subsequently extended to joint distributions at multiple space-time points by Baik and Liu \cite{Zhipeng-multipoint}. In \cite{baikLiuPeriodic}, the authors derived multipoint distribution formulas for arbitrary initial configurations and established their relaxation-scale asymptotics under certain assumptions on the initial data, which they could verify in some cases. 
Versions of many of these results also appeared in the physics literature in works by Prolhac \cite{MR3436617,Prolhac2016-mc,prolhac20a,prolhac20b,prolhac24} (where the formulas have a different form).

In a recent paper \cite{PeriodicKPZ}, Baik, Liao, and Liu were able to compute the scaling limit of the space-time multipoint distributions of periodic TASEP in the relaxation regime for general upper semicontinuous periodic initial profiles, and showed that the limit defines a consistent family of distribution functions, thus constructing the random field corresponding to the periodic KPZ fixed point for general initial data. The convergence of this field to the KPZ fixed point as the ring size goes to infinity was stated there as a conjecture.

More recently, Aggarwal, Corwin, and Schmid \cite{PeriodicLandscape} constructed the closely related periodic directed landscape, and showed that it arises as the scaling limit of periodic exponential last passage percolation. Based on that result, they were also able to show that the field of \cite{PeriodicKPZ} can be expressed in terms of the periodic directed landscape through a variational formula, which implies that this field is a Markov process on the space of periodic upper semicontinuous functions. In addition, they proved convergence of periodic ASEP to the periodic KPZ fixed point for a class of continuous initial data. Finally, they proved the conjecture of \cite{PeriodicKPZ} on the convergence to the KPZ fixed point as the ring size grows to infinity.

\subsection{Biorthogonalization for periodic TASEP}

This project started several years ago, and was carried out independently of \cite{PeriodicKPZ,PeriodicLandscape}. It pursues a route to the scaling limit of periodic TASEP in the relaxation regime which is different from the one of \cite{baikLiuPeriodic,PeriodicKPZ}, based on extending the explicit biorthogonalization method of \cite{fixedpt,mqr-variants, DiffSpeeds} to the periodic setting. The transition probabilities of periodic TASEP are not given by a single determinant as on the line, but they can be put, after some work, into the general biorthogonalization framework of \cite{mqr-variants} by deforming the formula through an auxiliary complex parameter $u$; the framework applies for $u$ close to the origin, and the case $u=1$, which corresponds to periodic TASEP, can then be recovered by analytic continuation. One of the ingredients of the resulting formulas is a family of Grothendieck polynomials introduced by Motegi and Sakai \cite{MR3100873} in their study of vertex models. The key to the asymptotic analysis of these polynomials is a Fredholm determinant representation, which we derive in Appdx.~\ref{app:groth}. The formulas for periodic TASEP of Sec.~\ref{sec:computing-u}, including this Fredholm determinant representation, were announced by one of us in talks in mid-2025.

For periodic step initial condition, our one-point formula coincides with the one of Baik and Liu \cite{Liu} (see Exs.~\ref{ex:step-discrete} and \ref{ex:limit-step}). In the multipoint case, however, our formulas take a different form from those of \cite{baikLiuPeriodic,PeriodicKPZ}: for any number of points, our limiting distribution function is given by a single contour integral of a product of two Fredholm determinants, with the points entering through an extended kernel as for the KPZ fixed point on the line. The formulas of \cite{PeriodicKPZ} cover multiple times, while ours are restricted to a single time; on the other hand, theirs are given in terms of multiple contour integrals (as many as the number of points, even for equal times). Using our formulas, we give an independent proof of the convergence of the multipoint distributions of periodic TASEP at a fixed time in the relaxation regime, and we provide a direct derivation of the convergence of the periodic KPZ fixed point to the KPZ fixed point on the line as the size of the ring tends to infinity.

\subsection{Notation}
\label{sec:notation}

Before stating our results we introduce some notation which will be used throughout the paper.
Several functions in the paper are defined by contour integrals, whose contours in the complex plane are circles with counterclockwise orientation.
We usually denote such contours as $\gamma_{r}$, which is a circle centered at $0$ and with radius $r > 0$, and write $q + \gamma_{r}$ for the circle of the same radius centered at $q \in \cc$. Our choice of the radius $r$ will always be specified.

Whenever we write a contour integral of the form
\[\itwopii\oint_{\Gamma_{a_1,\dotsc,a_n}}\d w\,g(w),\]
where $a_1,\dotsc,a_n$ are given points in $\cc$, the contour $\Gamma_{a_1,\dotsc,a_n}$ denotes a closed, positively oriented curve which encloses $a_1,\dotsc,a_n$ and does not enclose any other singularity of the function $g$.
The same applies to the notation $\Gamma_{\!A}$ with $A=\{a_1,\dotsc,a_n\}$ or $\Gamma_{\vec a}$ with $\vec a\in\cc^n$, and to any combination of these notations.

All kernels $K\!: S\times S \longrightarrow \cc$ which we use are identified with integral operators acting on suitable functions $f\!: S \longrightarrow \cc$ by
\begin{equation}
Kf(x) = \int_S \d y\, K(x,y) f(y),
\end{equation}
provided the integral is absolutely convergent. For the discrete model $S$ is a discrete set and the integral is a sum over $y\in S$; in the scaling limit $S$ is a subset of $\rr$ or a contour in $\cc$, or a union of finitely many copies of these, and $\d y$ is the Lebesgue measure. We usually do not specify the domains of such operators, because all our formulas can be written as absolutely convergent sums and integrals. The composition of two operators is defined as $K_1 K_2(x,y)=\int_S\d z\,K_1(x,z) K_2(z,y)$, provided that the integral is absolutely convergent. The (formal) adjoint of a kernel $K$ is denoted by $K^*(x, y) = K(y,x)$, and, for discrete $S$, its inverse is a kernel $K^{-1}$ satisfying $K K^{-1}(x,y)=K^{-1}K(x,y)=\uno{x=y}$.

Throughout the paper we use the canonical identification $L^2(A) \oplus L^2(B) \cong L^2(A \cup B)$ for two disjoint sets $A, B \subset \cc$ (and similarly for $\ell^2$ spaces). In particular, we use the same notation for the two Fredholm determinants $\det(I - K)_{L^2(A) \oplus L^2(B)} = \det(I - K)_{L^2(A \cup B)}$.

\subsection{The model and results}

\subsubsection{The model}\label{sec:model-intro}

Fix $N, L \in \nn$ with $N < L$.
\emph{TASEP on a ring} consists of $N$ particles evolving on the discrete ring $\zz/L\zz$, with at most one particle per site.
Each particle has an exponential clock with rate $1$, all clocks being independent.
When a clock rings, the corresponding particle makes a unit jump to the right (on $\zz/L\zz$) if the destination is empty, and stays put otherwise; in particular, the dynamics preserves the cyclic order of the particles.

The model can be placed on the integer lattice $\zz$ by representing the positions of the $N$ particles as $\xx_t(N) < \xx_t(N-1) < \cdots < \xx_t(1)$, subject to $\xx_t(1) < \xx_t(N) + L$.
The state space of the model is thus
\begin{equation}
\Omega_N(L) = \bigl\{(x_1, x_{2},\ldots,x_N)\in \zz^N: x_N <x_{N-1} <\cdots <x_1 < x_N + L \bigr\}.
\end{equation}
The dynamics is the same: each particle jumps to the right at rate $1$, provided the new configuration remains in $\Omega_N(L)$, i.e., provided the destination is empty.

We further extend this configuration periodically to particles labeled by all of $\zz$, setting
\begin{equation}\label{eq:periodic-extension}
    \xx_t(i+kN) = \xx_t(i) - kL, \qquad k \in \zz.
\end{equation}
Thus a particle at $x$ has copies at $x + nL$ for all $n \in \zz$, and all copies jump together. 
We call the resulting process \emph{periodic TASEP}. 
It encodes TASEP on a ring of size $L$ together with the total number of windings of the system around the ring.
We will work with periodic TASEP throughout, but occasionally describe it in the language of TASEP on a ring.

\subsubsection{Setup}

We are going to describe the scaling limit of periodic TASEP in terms of its finite-dimensional distributions. In order to give the limiting formulas, we need to define several objects, which depend on a parameter $\ft>0$ that we fix throughout. 
Let 
\begin{equation}\label{eq:UCper}
    \UC_\per=\big\{\fh\!:\rr\longrightarrow\rr\cup\{-\infty\}\!:\fh\uptext{ is upper semicontinuous},\;\fh\not\equiv-\infty,\;\fh(\fx+1)=\fh(\fx)\;\forall\,\fx\in\rr\big\},
\end{equation}
which is the subspace of the space $\UC$\footnote{We recall that $\UC$ functions must satisfy $\fh(\fx)\leq a+b|\fx|$ for some $a,b$ and all $\fx$.} introduced in \cite[Sec.~3]{fixedpt} made out of $1$-periodic functions.
We endow $\UC_\per$ with the topology of Hausdorff convergence of hypographs inherited from $\UC$, which we simply refer to as the $\UC$ topology; see \cite{fixedpt}.
Given $\fh\in\UC_\per$, or in $\UC$, its \emph{effective domain} is the set
\[\dom(\fh)=\{\fx\in\rr\!:\fh(\fx)>-\infty\}.\]

For $s\in\cc$, let $\Li_s(z)$ denote the \emph{polylogarithm}, defined on the unit disk $|z|<1$ as
\begin{equation}
    \Li_s(z) = \sum_{k=1}^\infty \frac{z^k}{k^s},
\end{equation}
and by analytic continuation on $\cc \setminus [1, \infty)$. For $0<|\fz|<1$, we will write
\begin{equation}
    \bg_\fz(y)= \frac{1}{2\pi} \int_0^{\fz}\frac{\d x}{x}\, (\Li_{1/2}(x))^2 + \frac{y}{2\sqrt{\pi}} \Li_{3/2}(\fz) - \frac{\ft}{4 \sqrt{\pi}}\, \Li_{5/2}(\fz).\label{eq:def-gxz}
\end{equation}
For $\Re v < 0$ and $0 \leq |\fz| < 1$, let also\footnote{Up to rescaling of the variable by $\sqrt 2$, this function coincides with the function defined in \cite[Eqn.~6.18]{baikLiuPeriodic}.}
\begin{equation}\label{eq:H-plus}
    H_\fz^+(v) = \frac{\fz}{\pi \I} \int_{- \I \infty}^{\I \infty}\d \eta\, \frac{\eta \log (\eta - v)}{e^{- \eta^2} - \fz}.
\end{equation}
Similarly, for $\Re v > 0$ and $0 \leq |\fz| < 1$ let
\begin{equation}\label{eq:H-minus}
H_\fz^-(v) = - \frac{\fz}{\pi \I} \int_{- \I \infty}^{\I \infty} \d \eta\,\frac{\eta \log (v - \eta)}{e^{- \eta^2} - \fz}.
\end{equation}
Note that for $\Re v > 0$ we have
$H_\fz^-(v) = H_\fz^+(-v)$.
These two functions can also be written in terms of the polylogarithm, see the proof of \cite[Lem.~8.2]{Liu}.

For a fixed vector $\vec a\in\rr^m$ and an index $k\in\{1,\dotsc,m\}$ we let
\begin{equation}\label{eq:defChis-new}
\chi_{\vec a}(k,x)=\uno{x>a_k},\qquad \bP_{\vec a}(k,x)=\uno{x\leq a_k},
\end{equation}
which we also regard as multiplication (or projection) operators acting on the space $L^2(\{1,\dotsc,m\}\times\rr)$.
In the case $m=k=1$ of this definition, we simply write
\begin{equation}\label{eq:defChis}
\chi_{a}(x)=\uno{x>a},\qquad\bP_{a}(x)=\uno{x \leq a},
\end{equation}
which we identify with multiplication (or projection) operators on the space $L^2(\rr)$. 
The notation can be used straightforwardly on $\ell^2(\{1,\dotsc,m\}\times\zz)$ and $\ell^2(\zz)$.

Next, we need to introduce three kernels $\bK^\circ_\fz$, $\bK^{(v^-, v^+)}_\fz$ and $\bK^{(\fh_0, \fa)}_\fz$, all depending on a complex parameter $\fz$ with $0<|\fz|<1$. 
Consider variables $\fx_0<\fx_1<\dotsm<\fx_m$ in $[0,1)$ and $r_0, \ldots, r_m \in \rr$, for which we define 
\begin{equation}\label{eq:bar-x-and-r}
\bar\fx_k=\fx_k-\fx_0\qqand\bar r_k=r_k-r_0.
\end{equation}
The first kernel acts on $L^2(\{\bar\fx_1, \dotsc, \bar\fx_{m}\} \times \rr)$, and is given as follows:
\begin{align}\label{eq:K-plus-z-kernel}
\bK^\circ_{\fz}(\bar\fx_i, u_i; \bar\fx_j, u_j) &= - \uno{\bar\fx_i > \bar\fx_j} e^{(\bar\fx_i - \bar\fx_j) \partial^2} (u_i, u_j) \\
&\qquad - \frac{\fz}{(2 \pi \I)^2} \int_{-a+\I\rr} \d v_1 \int_{a+\I\rr} \d v_2 \, \frac{e^{\bar\fx_i v_1^2 + u_i v_1 -H_\fz^+\ttsm(v_1)}}{e^{(\bar\fx_j-1) v_2^2 + u_j v_2 + H_\fz^-\ttsm(v_2)}}\frac{1}{v_2 - v_1},
\end{align}
where $a>0$ is arbitrary.
Here, $\p$ denotes the derivative operator, so that $e^{x\p^2}$ with $x>0$ denotes the heat kernel $e^{x\p^2}(u,v)=\frac1{\sqrt{4\pi x}}e^{-(u-v)^2/(4x)}$.
Thanks to the decay of the integrand from the Gaussian factors $e^{\bar\fx_i v_1^2}$ and $e^{(1-\bar\fx_j) v_2^2}$ (and since the functions $H^\pm_\fz$ are suitably bounded, see Lem.~\ref{lem:H-bd}), the right-hand side of \eqref{eq:K-plus-z-kernel} does not depend on $a>0$.

The second kernel is defined on a complex contour $\fSigma_{\delta,\psi}$ given as the union of a shifted Airy contour $\fSigma_{\delta,\psi}^+$ and its reflection $\fSigma_{\delta,\psi}^-$ with respect to the origin, depending on two parameters $\delta>0$ and $\psi\in(\frac{\pi}{6},\frac{\pi}{2})$:
\begin{equation}\label{eq:Sigma-contours}
\begin{aligned}
    \fSigma_{\delta,\psi} &= \fSigma^+_{\delta,\psi}\cup\fSigma^-_{\delta,\psi}\qquad\uptext{with}\\
    \fSigma^+_{\delta,\psi} &= \{\delta + r e^{- \psi \I}\!: r \geq 0\} \cup \{\delta + r e^{\psi \I} : r \geq 0\},\\
    \fSigma^-_{\delta,\psi} &= \{-\delta + r e^{-(\pi - \psi) \I}\!: r \geq 0\} \cup \{-\delta + r e^{(\pi - \psi) \I} : r \geq 0\}.
\end{aligned}
\end{equation}
Both parts of the contour are oriented with increasing imaginary part. For a choice of constants $\delta_\inlab, \delta_\outlab > 0$ and angles $\psi_\inlab < \psi^\pm_\outlab$, which will be made precise below, we define
\begin{equation}\label{eq:Sigma-intro}
\fSigma^\pm = \fSigma^\pm_{\delta_\outlab,\psi^\pm_\outlab} - \fSigma^\pm_{\delta_\inlab,\psi_\inlab}.
\end{equation}
For $v^\pm \in \fSigma^\pm$ we set
\begin{multline}\label{eq:limits-of-dual-Grothendieck-polynomials-3-kernel}
        \bK^{(v^-, v^+)}_\fz(\bar\fx_i, u_i; \bar\fx_j, u_j) 
        =(v^+ - v^-)\frac{\fz}{\twopii[2]}\left(\int_{-a^-+\I\rr} \d v\,\frac{e^{\bar\fx_i v^2 + u_i v-H^+_\fz(v)}}{v - v^-}\right) \\
        \times\left(\int_{a^++\I\rr} \d v\,\frac{e^{(1-\bar\fx_j)v^2 - u_j v-H^-_\fz(v)}}{v - v^+}\right)
\end{multline}
with $a^+>\Re v^+$ and $a^->|\Re v^-|$.

Now we define the kernel $\bK^{(\fh_0, \fa)}_\fz$.
It depends on a given function $\fh_0\in\UC_\per$, and some $\fa\in [0, 1)\cap\dom(\fh_0)$ (i.e., $\fa\in [0, 1)$ is such that $\fh_0(\fa) > -\infty$). 
The kernel also depends on two parameters $\fx_0\in[0,1)$ and $r_0\in\rr$, which we omit from the notation for simplicity. 
Write
\begin{equation}\label{eq:tilde-h}
\fh^{(\fa)}_0(\fx) = \fh_0(\fa-\fx)-\fh_0(\fa),
\end{equation}
which is again in $\UC_\per$.
Let $\fB$ be a Brownian motion with variance parameter $2$ and let $\ftau$ denote the hitting time by $\fB$ of the hypograph of $\fh^{(\fa)}_0$ (as a function defined on $[0,1)$):
\begin{equation}\label{eq:bold-tau}
\ftau = \min\{\fy\in[0,1)\!: \fB(\fy) \leq \fh^{(\fa)}_0(\fy)\},
\end{equation}
with the convention $\ftau = \infty$ if the hitting does not occur. For $u\geq0$, and $\Re v^+>0$, let
\begin{equation}
    G_{\fz}(u,v^+;\fh^{(\fa)}_0)=\ee_{\fB(0) =u} \Bigg[\frac{\fz}{\twopii}\int_{a^++\I\rr}\!\d v\,\frac{e^{(1-\ftau)v^2 + \fB(\ftau)v - H_\fz^-(v)}}{v-v^+} \uno{\ftau<1} \Bigg]\label{eq:Gminus-2}
\end{equation}
with $a^+>\Re v^+$.
It is not immediately obvious that the expectation is finite, nor that it does not depend on the choice of $a^+>\Re v^+$; we prove this in Lem.~\ref{lem:Gminus-bd}. Using these functions, we define the kernel, which acts on $L^2(\fSigma^-)\oplus L^2(\rr_{>0})$, as follows: 
\begin{equation}
    \label{eq:bK-lim}
    \bK^{(\fh_0,\fa)}_\fz=
    \begin{bmatrix}
    \bK_{\shm\shp}\bK^0_{\shp \shm} & \bK_{\shm\shp}\fA\\
    \fB^-+\fB^+\uno{\fSigma^+_{\outlab}}\bK^0_{\shp \shm} & \fB^+\uno{\fSigma^+_{\outlab}}\fA-\fz\tts \fP^\hit
\end{bmatrix},
\end{equation}
where $\uno{\fSigma^+_\outlab}$ denotes multiplication by the indicator function of $\fSigma^+_{\delta_\outlab,\psi^+_\outlab}$, and the kernels on the right-hand side are given as follows: for $v^\pm\in\fSigma^\pm$, 
\begin{align}\label{eq:limits-of-determinant-mp}
\bK_{\shm\shp}(v^-, v^+) &= \frac{1}{v^+ - v^-} \frac{e^{\frac{\ft}{3} (v^+)^3 + (\fa-\fx_0)(v^+)^2 -(r_0-\fh_0(\fa))v^+ + 2H^-_\fz(v^+)}}{e^{\frac{\ft}{3} (v^-)^3 + (\fa-\fx_0)(v^-)^2 -(r_0-\fh_0(\fa))v^- - 2H^+_\fz(v^-)}} \frac{\fz}{\fz - e^{- (v^+)^2}} \\
&\hspace{5cm}\times \frac{\det \bigl(\ts\fI - \chi_{\bar r}(\bK^\circ_\fz+\bK^{(v^-, v^+)}_\fz) \chi_{\bar r} \bigr)_{L^2(\{\bar\fx_1, \ldots, \bar\fx_{m}\} \times \rr)}}{\det \bigl(\ts\fI -\chi_{\bar r} \bK^\circ_{\fz} \chi_{\bar r} \bigr)_{L^2(\{\bar\fx_1, \ldots, \bar\fx_{m}\} \times \rr)}},\\
\bK^0_{\shp\shm}(v^+, v^-) &= \frac{1}{v^+-v^-}\frac{\fz}{\fz - e^{- (v^-)^2}}.\label{eq:limits-of-determinant-pm}
\end{align}
If $m = 0$, then the domains of the two Fredholm determinants above are empty, and we postulate their values to be $1$. 
For $u,u'>0$, let
\begin{gather}
\fA(v^+,u) = G_\fz(u,v^+;\fh^{(\fa)}_0), \qquad
\fP^\hit(u,u') = \ee_{\fB(0)=u'}\big[e^{(1-\ftau)\p^2}(\fB(\ftau),u)\uno{\ftau<1}\big], \label{eq:P-hit-kernel}\\
\fB^{\shm}(u,v^-) = e^{-uv^--H^+_\fz(v^-)}\frac{\fz}{\fz-e^{-(v^-)^2}}, \qquad
\fB^{\shp}(u,v^+) = e^{-uv^++H^-_\fz(v^+)}\frac{\fz}{\fz-e^{-(v^+)^2}}.
\end{gather}
Finally, for a fixed value $\rho\in(0,1)$, let
\begin{equation}\label{eq:parameters}
\nu = \frac{1}{2^{3/2}\rho^{1/2}(1-\rho)^{1/2}}, \qquad
\alpha = \frac{\rho^{1/2}}{2^{3/2}(1-\rho)^{1/2}}, \qquad
\beta =\frac{(1-\rho)^{1/2}}{2^{3/2}\rho^{1/2}}, \qquad 
\gamma = \frac{(1-\rho)^{1/2}}{(2\rho)^{1/2}}.
\end{equation}

\subsubsection{Convergence to the periodic KPZ fixed point} 

The following is the main result of this article. It provides a new explicit formula for the limit of the multipoint distributions of periodic TASEP at a fixed time in the relaxation timescale, for general initial data, which gives the fixed-time finite-dimensional distributions of the periodic KPZ fixed point.

\begin{thm}\label{thm:main}
    For periodic TASEP with period $L$ and $N$ particles, with $N=\lfloor\rho L\rfloor$, consider a family of TASEP initial conditions $X^L_0$ satisfying
    \begin{equation}\label{eq:TASEPini-intro}
    -\gamma^{-1}L^{-1/2}\big(X^L_0(N-\lfloor\rho L\fx\rfloor) + L(1-\fx)\big)\xrightarrow[L\to \infty]{}\fh_0(\fx)
    \end{equation}
    in the $\UC$ topology.
    Let $\ft > 0$, $\fx_0<\fx_1<\dotsm<\fx_m$ in $[0,1)$ and $r_0,\dotsc,r_m\in\rr$, let $\bar\fx_k$ and $\bar r_k$ be as in \eqref{eq:bar-x-and-r}, and define 
    \[\fx^L_k=\fx_k-\alpha L^{1/2}\ft.\]
    Then there are $0 < \delta_{\outlab} < \delta_\inlab$ (depending on the radius $\varrho_0$ chosen below) so that for any $\psi^\pm_\outlab\in(\frac{\pi}{4},\frac{\pi}{2})$ satisfying \eqref{eq:psi-bound}, any  $\psi_\inlab\in(\frac{\pi}{6},\frac{\pi}{4})$ satisfying \eqref{eq:psi-small-bound}, and any $\fa \in [0, 1)\cap\dom(\fh_0)$,
    \begin{multline}\label{eq:fxpt-conv-intro}
    \pp_{X^L_0}\Big(\!\tsm-\tsm\gamma^{-1}L^{-1/2} \bigl(X_{\nu L^{3/2}\ft}(N-\lfloor \rho L\fx^L_i\rfloor) - \beta\tts L^{3/2}\ft + L(1-\fx^L_i)\bigr) < r_i,\,i=0,\dotsc,m\Big)\\
    \xrightarrow[L\to\infty]{}\fF^{(\fa)}_\per(\ft;\fx_0,\dotsc,\fx_m;r_0,\dotsc,r_m),
    \end{multline}
    where
    \begin{multline}
    \fF^{(\fa)}_\per(\ft;\fx_0,\dotsc,\fx_m;r_0,\dotsc,r_m) = \frac{1}{2 \pi \I} \oint_{\gamma_{\varrho_0}} \frac{\d\fz}{\fz}\, e^{\bg_\fz(\fh_0(\fa) - r_0)}
     \det \bigl(\fI -\chi_{\bar r} \bK_\fz^\circ \chi_{\bar r} \bigr)_{L^2(\{\bar \fx_1, \ldots, \bar \fx_{m}\} \times \rr)} \\
     \times\det\!\big(\fI-\bK^{(\fh_0,\fa)}_\fz\big)_{L^2(\fSigma^-)\oplus L^2(\rr_{>0})}, \label{eq:main-F-intro} 
    \end{multline}
    for any circle $\gamma_{\varrho_0}$ of small enough\footnote{More precisely, the formula holds for any $\varrho_0\in(0,1)$ such that the first determinant on the right-hand side of \eqref{eq:main-F-intro} does not vanish for $|\fz|=\varrho_0$, which is the case for all small enough $\varrho_0$, see Lem.~\ref{lem:unif-lower-bd-Grothendieck}; in the case $m=0$, any $\varrho_0\in(0,1)$ is admissible.} radius $\varrho_0 \in (0,1)$. 
\end{thm}

In \eqref{eq:fxpt-conv-intro} and throughout the rest of the paper, particle labels outside $\{1,\dotsc,N\}$ are understood through the periodic extension \eqref{eq:periodic-extension}.

\begin{rem}\label{rem:F-per}
\leavevmode
\begin{enumerate}[label=\arabic*.,itemsep=3pt]
\item The left-hand side of \eqref{eq:fxpt-conv-intro} does not depend on the point $\fa$, nor on the radius $\varrho_0$ or the parameters $\delta_\outlab$, $\delta_\inlab$, $\psi^\pm_\outlab$, $\psi_\inlab$ of the contours appearing in \eqref{eq:main-F-intro}. Hence the right-hand side of \eqref{eq:main-F-intro} does not depend on these choices either; in particular, $\fF^{(\fa)}_\per$ does not depend on $\fa$.
\item We have stated the result only for $\fx_0<\fx_1<\dotsm<\fx_m$ in $[0,1)$ for simplicity, but by periodicity it extends easily to all $\fx_0,\dotsc,\fx_m\in\rr$.
To see this, simply note that if $x=x'+k$ with $x'\in[0,1)$ and $k\in\zz$, then $X_t(N-\lfloor\rho Lx\rfloor)+L(1-x)=X_t(N-\lfloor\rho L(x'+\CO(L^{-1}))\rfloor)+L(1-x')$, where the $\CO(L^{-1})$ term does not affect the limit.
Then if $\fx_0,\dotsc,\fx_m\in\rr$ and $r_0,\dotsc,r_m\in\rr$, if we let $\fx_{(0)}<\dotsm<\fx_{(m)}$ in $[0,1)$ denote the entries of the vector $(\fx_0-\lfloor\fx_0\rfloor,\dotsc,\fx_m-\lfloor\fx_m\rfloor)$ reordered in increasing order (assuming that these $m+1$ values are different, the generalization being straightforward), let $r_{(0)},\dotsc,r_{(m)}$ be the $r_i$'s reordered according to the $\fx_i$ reordering, then the left-hand side of \eqref{eq:fxpt-conv-intro} converges to $\fF^{(\fa)}_\per(\ft;\fx_{(0)},\dotsc,\fx_{(m)};r_{(0)},\dotsc,r_{(m)})$.
In other words, the limit extends to a function of $\fx_0,\dotsc,\fx_m\in\rr$ which is periodic, with period $1$, in each $\fx_i$, since the left-hand side of \eqref{eq:fxpt-conv-intro} is so up to an error which vanishes in the limit.
\item The limit \eqref{eq:fxpt-conv-intro} can be stated equivalently in terms of the height function of periodic TASEP, as in \cite{PeriodicKPZ}; we omit the details.
\end{enumerate}
\end{rem}

The limit in \eqref{eq:fxpt-conv-intro} coincides, up to scaling, with the one obtained in \cite{PeriodicKPZ}: comparing the scalings, the probability on the left-hand side of \eqref{eq:fxpt-conv-intro} corresponds to the one appearing in \cite[Thm.~1.3]{PeriodicKPZ} with all times equal, with the parameters $(\alpha_i,\tau_i,\beta_i)$ there given by $(\fx_i,2^{-3/2}\ft,2^{-1/2}r_i)$ and with initial condition $2^{-1/2}\fh_0$. The factors of $2$ come from a different choice of units; ours is the one for which the KPZ fixed point on the line is recovered, without further rescaling, as the ring size tends to infinity (this is also the scaling used in \cite{PeriodicLandscape}). Thanks to this and to the results of \cite{PeriodicLandscape}, the functions $\fF^{(\fa)}_\per$ define the transition probabilities of a Markov process $\fh_\per(\ft,\fx)$ taking values in $\UC_\per$, the \emph{periodic KPZ fixed point}:
\[\fF^{(\fa)}_\per(\ft;\fx_0,\dotsc,\fx_m;r_0,\dotsc,r_m)=\pp_{\fh_0}\big(\fh_\per(\ft,\fx_i)\leq r_i,\,i=0,\dotsc,m\big).\]
We stress that the equality between \eqref{eq:main-F-intro} and the formula of \cite{PeriodicKPZ} is obtained here only through the common prelimit. As discussed above, the two formulas take quite different forms; it would be interesting to verify directly that they coincide.

Our formulas for periodic TASEP involve the Grothendieck polynomials $\overline G_\lambda$ introduced by Motegi and Sakai \cite{MR3100873}, evaluated at the Bethe roots. These polynomials are defined as a ratio of two $N\times N$ determinants \eqref{eq:Grothendieck-dual}, which are not suitable for asymptotic analysis as $N\to\infty$ for general $\lambda$.
A key step in our analysis is to derive a Fredholm determinant formula for $\overline G_\lambda(u)$, whose kernel can be analyzed by steepest descent (see Prop.~\ref{prop:formula-for-Grothendieck} in Appdx.~\ref{app:groth}). In that formula, the partition $\lambda$ encodes a configuration of the particle system and enters the determinant only through a projection (and in the scaling limit this determinant gives rise to the first determinant in \eqref{eq:main-F-intro}). The formula is in the spirit of the known relation between Grothendieck-type polynomials and the multipoint distributions of discrete-time versions of TASEP \cite{IwaoMotegiScrimshaw}, for which Fredholm determinant formulas are available \cite{Arai,mqr-variants,DiffSpeeds}.

\subsubsection{Convergence to the KPZ fixed point in the large ring limit}

The periodic KPZ fixed point $\fh_\per$ can also be defined on a ring of size $\bL>0$, by scaling periodic TASEP on a ring of $L$ sites as in \eqref{eq:fxpt-conv-intro}, but with $L/\bL$ in place of $L$ in the scaling of time, space and heights.
But given our scaling choices in \eqref{eq:fxpt-conv-intro}, this is equivalent to replacing the variables $(\ft,\fx_i,r_i)$ in that formula by $(\bL^{-3/2}\ft,\bL^{-1}\fx_i,\bL^{-1/2}r_i)$ and the initial condition $\fh_0$ by $\bL^{-1/2}\fh_0(\bL\,\cdot)$, which says that the $\bL$-periodic KPZ fixed point can be obtained from the $1$-periodic KPZ fixed point $\fh_\per$ simply by the scaling relation
\begin{equation}
    \fh_\per^{\bL}(\ft,\fx;\fh_0)=\bL^{1/2}\fh_\per\big(\bL^{-3/2}\ft,\bL^{-1}\fx;\bL^{-1/2}\fh_0(\bL\,\cdot)\big)\label{eq:L-per-fxpt}
\end{equation}
(where we have included the initial data explicitly on both sides). 
In particular, the finite-dimensional distributions of the $\bL$-periodic KPZ fixed point are given, for $\fh_0\in\UC_{\per,\bL}\coloneqq\{\fh\!:\rr\longrightarrow\rr\cup\{-\infty\}\!:\fh(\bL^{-1}\cdot)\in\UC_\per\}$ (the space of $\bL$-periodic functions in $\UC$), by 
\begin{multline}\label{eq:L-per-fd}
    \mathfrak{F}_\per^\bL(\ft;\fx_0,\dotsc,\fx_m;r_0,\dotsc,r_m|\fh_0) \\
    = \mathfrak{F}_\per\big(\bL^{-3/2}\ft;\bL^{-1} \fx_0,\dotsc,\bL^{-1} \fx_m;\bL^{-1/2} r_0,\dotsc,\bL^{-1/2} r_m|\bL^{-1/2}\fh_0(\bL\,\cdot)\big)
\end{multline}
for $0\leq\fx_0<\dotsm<\fx_m<\bL$ and $r_0,\dotsc,r_m\in\rr$.

As we discussed, the convergence of the $\bL$-periodic KPZ fixed point as $\bL \to \infty$ to the KPZ fixed point on $\rr$ was conjectured in \cite{PeriodicKPZ} and proved in \cite[Prop.~4.12]{PeriodicLandscape} using its variational representation in terms of the periodic directed landscape. Using our formula for $\mathfrak{F}_\per$, we can give a different derivation at a fixed time, which shows directly how the KPZ fixed point formula of \cite{fixedpt} arises from \eqref{eq:main-F-intro}, see Sec.~\ref{sec:full-fxpt-lim}.

\begin{thm}\label{thm:L-to-infinity}
Consider a family of initial conditions $\fh_0^\bL\in\UC_{\per,\bL}$ such that
\begin{equation}\label{eq:h0L-ini-conv}
    \fh_0^\bL (x + \bL/2) \xrightarrow[\bL\to\infty]{}\fh_0(x), \qquad x \in [-\bL/2, \bL/2],
\end{equation}
in $\UC$, where $\fh_0\in\UC(\rr)$.
Then
\begin{equation}\label{eq:L-per-to-full}
    \fh_\per^\bL(\ft,\fx + \bL/2;\fh_0^\bL)\xrightarrow[\bL\to\infty]{}\fh(\ft,\fx;\fh_0)
\end{equation}
for fixed $\ft>0$, and in the sense of convergence of finite-dimensional distributions with respect to $\fx \in \rr$, where $\fh(\ft,\fx;\fh_0)$ is the KPZ fixed point on the full line, with initial condition $\fh_0$.
\end{thm}

\addtocontents{toc}{\protect\setcounter{tocdepth}{1}}

\subsection*{Outline of the paper}

We present the transition distributions of the model and write them in terms of a Fredholm determinant in Sec.~\ref{sec:model-as-Fredholm}, by means of the deformation through the complex parameter $u$ described above. This leads to a formula which involves a contour integral in $u$ around $1$. The integral is computed in Sec.~\ref{sec:computing-u}, through a series of algebraic manipulations. The resulting formula is a Fredholm determinant acting on the set of Bethe roots, with a kernel expressed in terms of Grothendieck polynomials. The Fredholm determinant representation for these polynomials is derived in Appdx.~\ref{app:groth}.

\noindent Sec.~\ref{sec:relaxation} is devoted to the proof of Thm.~\ref{thm:main}, with the necessary steep descent analysis deferred to Appdx.~\ref{sec:steep-descent}. Finally, the convergence to the KPZ fixed point in the large ring limit, stated in Thm.~\ref{thm:L-to-infinity}, is established in Sec.~\ref{sec:full-fxpt-lim}, and relies on a reformulation of the KPZ fixed point formula derived in Appdx.~\ref{sec:KPZ-fp}.

\subsection*{Statement of AI use} 

The main ideas and arguments in this work were developed before generative AI tools came into widespread use.
AI tools were used during the final stages of writing to assist with literature search, improve the exposition of parts of the introduction, and simplify some of the computations in Appdx.~\ref{sec:bethe-geometry}. In particular, Claude Fable 5.2 (Anthropic) suggested the use of the level-curve cap employed in the definition of the contour $\mathcal S^\pm_\inlab(\psi,\Lambda,d)$ in Sec.~\ref{sec:bethe-scaling}.

\subsection*{Acknowledgments}

The authors are grateful to Zhipeng Liu for discussions about this work and his work with J. Baik and Y. Liao.
KM was partially supported by NSF research grant DMS-2450704.
DR was supported by Fondecyt Grant 1241974 and by Centro de Modelamiento Matem\'{a}tico Basal Funds FB210005 from ANID-Chile.

\addtocontents{toc}{\protect\setcounter{tocdepth}{1}}

\section{Biorthogonalization and Fredholm determinant formula}
\label{sec:model-as-Fredholm}

We begin in Sec.~\ref{sec:model} by recalling the transition probabilities of periodic TASEP and deriving a formula for its distribution function. The goal of the rest of the section is to express this formula in terms of a Fredholm determinant. To this end we first write it in a form to which the general result of \cite{mqr-variants} can be applied. The cited result allows one to express marginal distributions of certain measures (written as products of determinants) as Fredholm determinants. Such formulas have proved to be useful when computing the KPZ scaling limit of TASEP on the line in \cite{fixedpt}; we will see, however, that the current situation is much more complicated than for TASEP, and will require us to rewrite the determinant in a different form before taking the scaling limit. In order to put \eqref{eq:CDF} in the setting of \cite{mqr-variants}, we introduce in Sec.~\ref{sec:rewriting} an auxiliary parameter $u$, such that \eqref{eq:CDF} corresponds to $u=1$. We show in Sec.~\ref{sec:biorthogonalization} that, for $z$ and $u$ sufficiently close to the origin, \cite{mqr-variants} can be applied to write the formula in terms of a Fredholm determinant whose kernel depends on both $z$ and $u$. The explicit formula for the kernel is obtained after performing the biorthogonalization procedure developed in \cite{fixedpt,mqr-variants}. This procedure is carried out in Sec.~\ref{sec:explicit-biorthogonalization}. In order to recover the case of interest, $u=1$, we will need to show that the Fredholm determinant, together with its prefactor, extends analytically in $u$. This will require a series of algebraic manipulations, which are carried out in Secs.~\ref{sec:explicit-biorthogonalization} and \ref{sec:continuation}. The resulting formula is stated in Sec.~\ref{sec:main-TASEP}, before its derivation.

\subsection{The distribution function of periodic TASEP}
\label{sec:model}

The transition probabilities of periodic TASEP, described in the introduction, were computed in \cite{Liu}. To state the result, we define the polynomial 
\begin{equation}\label{eq:q}
  \fq_{z}(w) = w^{L-N} (w-1)^N -z^L
\end{equation}
of degree $L$, and we denote the set of its roots by $\fR_{z} = \{w \in \cc : \fq_{z}(w)=0\}$. Then the equation $\fq_{z}(w)=0$ is called \emph{Bethe equation} and the elements of $\fR_{z}$ are called \emph{Bethe roots} (see e.g. \cite{PovolotskyPriezzhev}).
We also write
\begin{equation}\label{eq:pv0}
\fp_{0}(w) = \frac{\fq_{0}'(w)}{\fq_{0}(w)}.
\end{equation}
The following result can be found in \cite[Prop.~5.1]{Liu}, with a reverse order of particles. 

\begin{prop}\label{prop:TASEP_transition}
The transition probabilities of periodic TASEP are given by
\begin{equation}\label{eq:transitions}
\pp \bigl(X_t = \vec x \,|\, X_0 = \vec y\bigr) = \frac{1}{2 \pi \I} \oint_{\gamma_\fr} \frac{\d z}{z} \det\!\left[\sum_{w \in \fR_{z}}\frac{f_{k,\ell}(y_{k}, x_\ell, t, w)}{\fp_{0}(w)}\right]_{1 \leq k, \ell \leq N}
\end{equation}
for $\vec x,\vec y \in \Omega_N(L)$, where the contour $\gamma_\fr$ uses any radius $\fr > 0$, and where
\begin{equation}\label{eq:f_def}
f_{k, \ell}(y, x, t, w) = \frac{(w-1)^{\ell-k}}{w^{x - y + \ell - k + 1}} e^{t (w - 1)}.
\end{equation}
\end{prop}

In the limit $L \to \infty$, periodic TASEP turns into TASEP on $\zz$. As explained in \cite[Rem.~5.2]{Liu}, formula \eqref{eq:transitions} equals the transition formula for TASEP on $\zz$, derived in \cite{Schuetz}, when $L$ is large enough. 

Next we compute the cumulative distribution function 
\[\pp (X_t \geq \vec a | X_0 = \vec y) = \pp (X_t(i) \geq a_i, 1 \leq i \leq N | X_0 = \vec y).
\]

\begin{prop}\label{prop:CDF}
In the setting of Prop.~\ref{prop:TASEP_transition}, for any $\vec a \in \Omega_N(L)$
\begin{equation}\label{eq:CDF}
\pp \bigl(X_t \geq \vec a \,|\, X_0 = \vec y\bigr) = \frac{1}{2 \pi \I} \oint_{\gamma_\fr} \frac{\d z}{z}\, \det\!\bigg[\sum_{w \in \fR_{z}}\frac{f_{k,\ell}(y_{k}, a_\ell, t, w)}{\fp_{0}(w)} \frac{w}{w - 1}\bigg]_{1 \leq k, \ell \leq N}.
\end{equation}
\end{prop}

\begin{proof}
Using \eqref{eq:transitions} we write 
\begin{align}
\pp \bigl(X_t \geq \vec a \,|\, X_0 = \vec y\bigr) &= \sum_{\substack{\vec x \in \Omega_N(L) \\ \vec x \geq \vec a}} \pp \bigl(X_t = \vec x \,|\, X_0 = \vec y\bigr) \\
&= \frac{1}{2 \pi \I} \oint_{\gamma_\fr} \frac{\d z}{z} \sum_{\substack{\vec x \in \Omega_N(L) \\ \vec x \geq \vec a}} \det\!\bigg[\sum_{w \in \fR_{z}}\frac{f_{k,\ell}(y_{k}, x_\ell, t, w)}{\fp_{0}(w)}\bigg]_{1 \leq k, \ell \leq N},
\end{align}
where we can swap the sum and the integral because the sum converges uniformly in $z$ by Hadamard's inequality. Applying the Cauchy--Binet identity, the preceding expression equals
\[\frac{1}{2 \pi \I} \oint_{\gamma_\fr} \frac{\d z}{z} \frac{1}{N!} \sum_{w_1, \dotsc, w_N \in \fR_{z}} \sum_{\substack{\vec x \in \Omega_N(L) \\ \vec x \geq \vec a}} \det\!\left[\frac{(w_k - 1)^\ell}{w_k^{x_\ell + \ell} }\right]_{1 \leq k, \ell \leq N}\prod_{k=1}^N \frac{1}{\fp_{0}(w_k)} \frac{w_k^{y_k + k - 1} e^{t (w_k - 1)}}{(w_k-1)^k}.\]
Repeating the computations from \cite[Lem.~6.1]{Liu}, we get
\begin{equation}\label{eq:CDF_aux}
\sum_{\substack{\vec x \in \Omega_N(L) \\ \vec x \geq \vec a}} \det\!\left[ \frac{(w_k - 1)^\ell}{w_k^{x_\ell+\ell}} \right]_{1 \leq k, \ell \leq N} = \det\!\left[ \frac{(w_k - 1)^\ell}{w_k^{a_\ell+\ell}} \frac{w_k}{w_k - 1} \right]_{1 \leq k, \ell \leq N},
\end{equation}
and the expression can be written, applying the Cauchy--Binet identity one more time, as  \eqref{eq:CDF}.
\end{proof}

\subsection{Fredholm determinant formula}
\label{sec:main-TASEP}

Before stating the main result, we need to make several definitions. For this, we fix an initial state $X_0 \in \Omega_N(L)$ of periodic TASEP, and some of the kernels defined below will depend on $X_0$. Furthermore, we will write probabilities and expectations without mentioning the initial state $X_0$. In this section, we are using the notations for contour integrals and kernels as described in Sec.~\ref{sec:notation}.

Throughout this section, we fix the density of TASEP particles to be $\rho = \frac{N}{L} \in (0,1)$.
For $z, u \in \cc$ such that $u \neq 0$ we will use the polynomial \eqref{eq:q} with the value $1$ being replaced by $u$; we denote this polynomial by
\begin{equation}\label{eq:q-u}
\fq_{u, z}(w) = w^{L-N} (w - u)^N -z^L.
\end{equation} 
We denote respectively by $\fR_{u, z}$ the set of roots of $\fq_{u, z}$.

\begin{lem}\label{lem:q-u_roots}
Fix $u\in\cc\setminus \{0\}$. For any $z \in \cc \setminus \{0\}$, the set $\fR_{u, z}$ has the following properties:
\begin{enumerate}[label=\uptext{(\roman*)}]
\item\label{it:1} For $|z| \neq |u| (1-\rho)^{1-\rho} \rho^\rho$, all points in $\fR_{u, z}$ are distinct, and in particular $\fq'_{u, z}(w) \neq 0$ for $w \in \fR_{u, z}$.
\item\label{it:2} $0 \notin \fR_{u, z}$, and if $|z| \neq |1-u|^\rho$ then $1 \notin \fR_{u, z}$.
\item\label{it:q2} Every $w \in \fR_{u, z}$ satisfies $|z| - \frac{N}{L} |u| \leq |w| < |z| + |u|$.
\end{enumerate}
\end{lem}

\begin{proof}
\ref{it:2} is straightforward.
For \ref{it:1} we have $\fq'_{u, z}(w) = L w^{L - N - 1} (w - u)^{N-1} (w - u (1 - \rho))$, which vanishes at $w = 0$ (if $L \geq N + 2$), $w = u$ (if $N \geq 2$) and $w = u (1 - \rho)$. One can see that $\fq_{u, z}(0) = \fq_{u, z}(u) = -z^L \neq 0$ and $\fq_{u, z}(u (1 - \rho)) = u^L (1 - \rho)^{L-N} (-\rho)^N - z^L \neq 0$ if $|z| \notin\{0,|u| (1-\rho)^{1-\rho} \rho^\rho\}$. Hence, all roots of $\fq_{u, z}$ have multiplicity $1$, i.e., all points in $\fR_{u, z}$ are distinct.

Now consider \ref{it:q2}. If $w \in \fR_{u, z}$, then $|w|^{L-N} |w-u|^N = |z|^{L}$, so $|z|^{L} \leq |w|^{L-N} (|w| + |u|)^{N}$ and hence $|z| \leq |w|^{1-N/L} (|w| + |u|)^{N/L}$. Applying Young's inequality we get $|z| \leq (1-\frac{N}{L}) |w| + \frac{N}{L} (|w| + |u|) = |w| + \frac{N}{L}|u|$, which yields the lower bound. The upper bound, on the other hand, is trivial if $|w| \leq |u|$. For $|w| > |u|$ we use $|w|^{L-N} |w-u|^N = |z|^{L}$ as before, which gives $|z|^{L} \geq |w|^{L-N} (|w|-|u|)^N \geq (|w|-|u|)^L$, which yields $|w| \leq |z| + |u|$ as required. 
\end{proof}

For $\theta \in (0,1)$ and $n \in \zz$, we define the kernel 
\begin{equation}\label{eq:Q}
Q^n(x_1,x_2) = \frac{\hat\alpha^n}{2\pi\I}\oint_{\Gamma_0}\d w\,\frac{\theta^{x_1-x_2} (1-w)^{-n}}{w^{x_1-x_2-n+1}},
\end{equation}
$x_1, x_2 \in \zz$, where $\hat\alpha = (1 - \theta) / \theta$ is a normalization constant (such that $\sum_{x_2 \in \zz} Q^n(x_1,x_2) = 1$ for $n \geq 1$).
The contour in this integral encloses only the singularity at $0$ and not the one at $1$ (see the notation for contours introduced in Sec.~\ref{sec:notation}). 
We can compute $Q^0(x_1,x_2) = \uno{x_1 = x_2}$, 
\begin{equation}\label{eq:Q1}
Q(x_1,x_2) = \hat\alpha \theta^{x_1-x_2} \uno{x_1 - x_2 \geq 1},
\end{equation}
and $Q^n Q^m = Q^{n+m}$ for all $n, m \in \zz$, which means that $Q$ is the transition kernel of a random walk with geometric jumps to the left with parameter $\theta$. 

We observe from \eqref{eq:Q} that for each fixed $x_1$ and $n\ge 1$, $\theta^{x_2}Q^n(x_1,x_2)$ extends in $x_2$ to a polynomial $\theta^{x_2} \mQ^{(n)}(x_1,x_2)$ of degree $n-1$ with 
\begin{equation}\label{eq:QExt}
\mQ^{(n)}(x_1, x_2) = \frac{\hat\alpha^n}{2\pi \I} \oint_{\Gamma_0} \d v\,\frac{(1+v)^{x_1 - x_2 -1}}{\theta^{x_2-x_1} v^n}= \hat\alpha^n \frac{(x_1 - x_2 - 1)_{n-1}}{\theta^{x_2 - x_1} (n-1)!}, 
\end{equation}
where $(x)_k = x (x-1) \cdots (x-k+1)$ for $k > 0$ and $(x)_0=1$ is the \emph{Pochhammer symbol}. 
Note that
\begin{equation}
\mQ^{(n)}(x_1,x_2)=Q^n(x_1,x_2)\qquad\text{for}\quad\,x_1-x_2\geq1.\label{eq:QQext}
\end{equation}
From \eqref{eq:Q} and \eqref{eq:QExt}, we have $Q^{-1}\mQ^{(n)}=\mQ^{(n)}Q^{-1}=\mQ^{(n-1)}$ for $n>1$, and $Q^{-1}\mQ^{(1)}=\mQ^{(1)}Q^{-1}=0$. Another way to write this kernel is 
\begin{equation}\label{eq:Q-bar-new}
\mQ^{(n)}(x_1,x_2) = -\frac{\hat\alpha^n}{2\pi\I}\oint_{\Gamma_1}\d w\,\frac{\theta^{x_1-x_2} (1-w)^{-n}}{w^{x_1-x_2-n+1}} = \frac{\hat\alpha^n}{2\pi\I}\oint_{\Gamma_0}\d w\,\frac{\theta^{x_1-x_2} w^{-n}}{(1-w)^{x_1-x_2-n+1}}.
\end{equation}
Note that $\mQ^{(n)}=0$ for $n\leq0$.

For integer $\fm \geq 1$ and $n \in \zz$ we define
\begin{equation}\label{eq:R-m}
\CR^{(\fm)}_t(x_1,x_2)=\frac1{2\pi\I}\oint_{\Gamma_{0, \fR_{u,z}}}\d w\,\frac{\theta^{x_1-x_2}}{w^{x_1-x_2+1}} \frac{\fq_{u, 0}(w)^{\fm}}{\fq_{u, z}(w)} e^{t (w - 1)},
\end{equation}
where the contour includes $0$ and all roots of the polynomial $\fq_{u, z}$.
Here $\fm$ is an auxiliary parameter, whose role will be explained in Sec.~\ref{sec:rewriting}.
The inverse of $\CR^{(\fm)}_t$ is
\begin{equation}\label{eq:R-m-inverse}
(\CR^{(\fm)}_t)^{-1}(x_1,x_2)=\frac1{2\pi\I}\oint_{\Gamma_{0, u}}\d w\,\frac{\theta^{x_1-x_2}}{w^{x_1-x_2+1}}\frac{\fq_{u, z}(w)}{\fq_{u, 0}(w)^{\fm}} e^{- t (w - 1)},
\end{equation}
where the contour includes the singularities at $0$ and $u$. Using these kernels and the kernel $Q^n$ introduced in \eqref{eq:Q}, we define
\begin{align}
\SM^{(\fm)}_{-n}(x_1,x_2) &= (\CR^{(\fm)}_t Q^{-n})^*(x_1,x_2) \\ 
&=\frac{\hat\alpha^{-n}}{2\pi\I}\oint_{\Gamma_{0, \fR_{u,z}}}\d w\,\frac{\theta^{x_2-x_1} (1-w)^n}{w^{x_2-x_1+n+1}} \frac{\fq_{u, 0}(w)^{\fm}}{\fq_{u, z}(w)} e^{t (w - 1)},\label{def:sm-m}\\
\SN^{(\fm)}_{n} (x_1,x_2) &= \mQ^{(n)}(\CR^{(\fm)}_t)^{-1}(x_1,x_2)\\
&= \frac{\hat\alpha^{n}}{2\pi\I}\oint_{\Gamma_{0}}\d v\,\frac{(1-v)^{x_2-x_1+n-1}}{\theta^{x_2-x_1}v^n} \frac{\fq_{u, z}(1-v)}{\fq_{u, 0}(1-v)^{\fm}} e^{t v}.
\label{def:sn-m}
\end{align}
For $k, \ell \in \zz$, and given some $a\in\zz$, we also define
\begin{multline}\label{eq:kernel-Umn}
\UN^{(\fm,a)}_{k, \ell}(x_1,x_2)=\sum_{w \in \fR_{u, z}}
\frac{\hat\alpha^{\ell-k}}{2\pi\I}\oint_{\Gamma_0}\d v\,\frac{\theta^{x_1-x_2}(1-w)^{N-\ell}(1-v)^{a-x_1+N-k+1}}{w^{a-x_2+N-\ell+1}v^{N-k+1}}\\
\times\frac{\fq_{u, 0}(w)^{\fm}\fq_{u, z}(1-v)}{\fq_{u, 0}'(w)\fq_{u, 0}(1-v)^{\fm}}\frac{e^{t(w+v-1)}}{1-v-w}.
\end{multline}
All these kernels, and several other kernels and functions introduced below, depend on $t$, $u$, and $z$, but we omit this from the notation in order not to overload it; the values of these variables will always be clear from the context. 

Now consider a random walk $B$ with transition kernel $Q$ and let 
\begin{equation}\label{eq:tau}
\tau= \min\{m=0,\dotsc,N-1 : B_m> X_0(m+1)\}
\end{equation}
be the hitting time of the strict epigraph of the ``curve'' $(X_0(m+1))_{k=0,\dotsc,N-1}$. 
Then for $1 \leq k,n \leq N$ we define
\begin{equation}\label{eq:defSNepi}
 \SN^{(\fm),\epi(X_0)}_{k,n}(x_1,x_2) = \uno{k\leq n}\ee_{B_{k}=x_1}\Bigl[\SN^{(\fm)}_{n-\tau}(B_{\tau},x_2)\uno{\tau<n}\Bigr]
\end{equation}
and
\begin{equation}\label{eq:defUnepi}
\UN^{(\fm,a),\epi(X_0)}_{k,\ell}(x_1,x_2)=\ee_{B_{k-1}=x_1}\!\left[\UN^{(\fm,a)}_{\tau+1, \ell}(B_\tau,x_2)\uno{\tau<N}\right].
\end{equation}
In these expectations $\tau$ is of course only observed between the corresponding starting and ending times of the walk.

Finally, given integers $n$ and $n'$ we write
\begin{equation}\label{eq:Pnohitcirc2}
P^{>\vec a_{(n,n']}}_{n,n'}=Q\P_{a_{n+1}}Q\dotsm Q\P_{a_{n'}}\tts\uno{n\leq n'},
\end{equation}
where we interpret the product as the identity if $n=n'$ and where we use the projections \eqref{eq:defChis}.
This is just the transition kernel of $Q$ from time $n$ to time $n'$, killed if it goes below $a_i$ at any time $n<i\leq n'$.

The following result gives another formula for the cumulative distribution function \eqref{eq:CDF} of TASEP in terms of a determinant, which will allow us later to perform an asymptotic analysis.

\begin{thm}\label{thm:TASEP-main}
Fix an initial configuration $X_0 \in \Omega_N(L)$, and consider some other $\vec a \in \Omega_N(L)$. 
Then the cumulative distribution function of TASEP can be written as
\begin{equation}\label{eq:TASEP-main}
  \pp \bigl(X_t > \vec a\bigr)
  = \frac{1}{(2 \pi \I)^2} \oint_{\gamma_\delta} \frac{\d z}{z^{(\fm-1)NL+1}} \oint_{1 + \gamma_{\delta'}} \frac{\d u}{u-1} \, \frac{\fq_{u,0}(1)^{\fm N}}{\fq_{u,z}(1)^N}\det(I-\CK_t^{(\fm,u, z)})_{\ell^2(\{1,\dotsc,N\})},
\end{equation}
for any integer $\fm \geq 1$ satisfying $a_1 + 1 < X_0(N) + N + \fm (L-N)$, where the contours have radii $\delta$ and $\delta'$ satisfying $0<(\delta')^{\rho}<\delta<\min\{1-\theta,\frac{\theta}2,\frac13\}$, and where
\begin{multline}\label{eq:CKformula}
\CK^{(\fm, u, z)}_{t}(k,\ell)=\UN^{(\fm,a_N)}_{k,\ell}(X_0(k),X_0(\ell))-\UN^{(\fm,a_N),\epi(X_0)}_{k,\ell}(X_0(k),X_0(\ell))\\
+\hat\alpha^{-1}\sum_{n=1}^{N-1}\big(\SN^{(\fm)}_{n-k+1} - \SN^{(\fm),\epi(X_0)}_{k-1,n}\big)\bP_{a_n}P^{>\vec a_{(n,N]}}_{n,N}(\SM^{(\fm)}_{-N+\ell})^*(X_0(k),X_0(\ell)).
\end{multline}
where all the kernels are defined via the values of $u$ and $z$ in the contour integrals.
\end{thm}

Secs. \ref{sec:rewriting}--\ref{sec:continuation} are devoted to proving Thm.~\ref{thm:TASEP-main}.

We remark that for fixed $z\in\gamma_\delta$, the function $u\longmapsto\det\bigl(I - \CK^{(\fm, u, z)}_{t}\bigr)_{\ell^2(\{1,\dotsc,N\})}$ has a singularity at $u=1$ (and is analytic away from that point), which is why the integral in \eqref{eq:TASEP-main} does not in general evaluate to $0$.
The kernel $\CK^{(\fm, u, z)}_{t}$ depends of course on $X_0$ and $\vec a$, but for simplicity we omit this from the notation.

A somewhat surprising observation is that formula \eqref{eq:TASEP-main} holds for any integer $\fm\geq 1$, despite the seemingly crucial role played by the choice of $\fm$ in \eqref{eq:CDF-one-integral}, provided the contour in \eqref{def:sm-m} is taken around the roots $\fR_{u,z}$ only. The proof, however, relies on lengthy computations, and we omit it here since this result will not be used.

\subsection{Determinantal measure for the multipoint distributions}
\label{sec:rewriting}

The following formula for the TASEP multipoint distributions is obtained from \eqref{eq:CDF} after a suitable analytic extension:

\begin{lem}\label{lem:main-derivation1}
For any choice of radii $\fr>0$ and $\bar{r}>1$ one has
\begin{equation}\label{eq:main-derivation1}
\pp \bigl(X_t \geq \vec a \bigr) = \frac{1}{2 \pi \I} \oint_{\gamma_\fr} \frac{\d z}{z}\, \det\!\left[ \sum_{n \in \zz} \frac{1}{2 \pi \I} \oint_{\gamma_{\bar{r}}} \d w\, f_{k, \ell}(X_0(k), a_\ell, t, w) \frac{w}{w - 1} \left(\frac{z^L}{\fq_{0}(w)}\right)^n\right]_{k,\ell=1}^N.
\end{equation}
\end{lem}

\begin{proof}
Let $G(z)$ denote the determinant appearing on the right-hand side of \eqref{eq:CDF}.
Suppose that $z\neq0$ and $|z|\neq(1-\rho)^{1-\rho} \rho^\rho$.
By Lem.~\ref{lem:q-u_roots}, for such $z$ all the roots of $\fq_{z}(w)$ are simple, so if we choose $0<r_z<R_z$ to be such that all roots of $\fq_{z}(w)$ have modulus in $(r_z,R_z)$, then a simple residue computation shows that $G(z)$ equals
\begin{equation}
\det\!\bigg[\frac{1}{2 \pi \I} \int_{\gamma_{R_z}} \d w\,f_{k,\ell}(y_k,a_\ell, t, w)\frac{w}{w-1} \frac{\fq_{0}(w)}{\fq_{z}(w)}
-\frac{1}{2 \pi \I} \int_{\gamma_{r_z}} \d w\,f_{k,\ell}(y_k,a_\ell, t, w)\frac{w}{w-1} \frac{\fq_{0}(w)}{\fq_{z}(w)}\bigg]_{k,\ell=1}^N\label{eq:Grewr}
\end{equation}
(note that there is no pole at $w=1$ in the integrands thanks to the factors $\fq_{0}(w)$).
Now we will argue that the right-hand side of \eqref{eq:Grewr} is actually analytic for all $z\neq0$.
In particular, this includes $z$ such that $|z|=(1-\rho)^{1-\rho} \rho^\rho$, which then provides an analytic continuation of the formula across the circle.
To prove the desired analyticity, it is enough to show that for any choices of $0<\rho_1<\rho_2$, the right-hand side of \eqref{eq:Grewr} is analytic for $\rho_1<|z|<\rho_2$.
But this is easy, because we may choose $0<r<R$ so that $r<|w|<R$ for all $w\in\fR_{z}$ and all $\rho_1<|z|<\rho_2$, and use these fixed values of $r$ and $R$ in \eqref{eq:Grewr}.
The integrands in both integrals are now clearly analytic in $z$ for $\rho_1<|z|<\rho_2$, and the desired analyticity of the integrals follows.

We know then that \eqref{eq:CDF} holds for all $\fr>0$, with $G(z)$ given as in \eqref{eq:Grewr}.
Thus, to prove the lemma it is enough to show that, for fixed $z\neq0$, $G(z)$ equals the determinant appearing on the right-hand side of \eqref{eq:main-derivation1}.
For fixed $z\neq0$, $G(z)$ is given by the right-hand side of \eqref{eq:Grewr}, with $R>r>0$ so that the roots of $\fq_{z}$ have modulus between $r$ and $R$.

We can actually choose $r$ to be smaller if needed so that $|z|^L>|\fq_{0}(w)|$ for $|w|=r$ and $R$ to be larger if needed so that $|z|^L<|\fq_{0}(w)|$ for $|w|=R$. Writing the factors $\frac{\fq_{0}(w)}{\fq_{z}(w)}$ as geometric series in the powers of $z^L$, we obtain the desired identity \eqref{eq:main-derivation1} with $\bar r=R$.
But now the integrand inside the determinant on the right-hand side of this identity is clearly analytic for $|w|>1$ (recall $\fq_{0}(w)=w^{L-N}(1-w)^N$), so $\bar r$ can take any value larger than $1$.
This finishes the proof.
\end{proof}

\subsubsection{Sch\"utz-type determinant}

In order to continue, we would like to compute the sum in $n$ appearing inside the determinant in \eqref{eq:main-derivation1} explicitly, to obtain a formula given in terms of a Sch\"utz-type determinant (see \eqref{eq:G1} and the discussion in the paragraph that follows it).
To this end, we introduce an auxiliary parameter $\fm\geq1$, which we choose to be such that the sum in question can be truncated to be computed over $n>-\fm$.
This can be done by choosing $\fm$ so that $a_1 + 1 < X_0(N) + N + \fm (L-N)$: indeed, since $X_0$ and $\vec a$ are in $\Omega_N(L)$, this implies that $a_\ell - X_0(k) + \ell - k < \fm (L-N)$ for all $1 \leq k, \ell \leq N$, whence $\frac{1}{2 \pi \I} \oint_{\gamma_{\bar{r}}} \d w\, f_{k, \ell}(X_0(k), a_\ell, t, w) \frac{w}{w - 1} (\frac{z^L}{\fq_{1, 0}(w)})^n = 0$ for all $n \leq - \fm$ because the integrand is analytic inside the contour (thanks to the simple fact that the multiplier $\fq_{1, 0}(w)$ cancels the possible singularities of $f_{k, \ell}(X_0(k), a_\ell, t, w) \frac{w}{w - 1}$ at $w = 1$).
Performing now the summation over $n > -\fm$ which remains inside the determinant in \eqref{eq:main-derivation1} after this cancellation, and shifting the entries of $\vec a$ up by $1$ for later convenience, we get
\begin{equation}\label{eq:CDF-one-integral}
\pp \bigl(X_t > \vec a \bigr) =  \frac{1}{2 \pi \I} \oint_{\gamma_\delta} \frac{\d z}{z^{(\fm-1) N L + 1}}\,\bM_t^{(\fm,1,z)}(\vec a),
\end{equation}
where $\bM_t^{(\fm,1,z)}(\vec a)$ is defined as the $u=1$ case of the more general definition
\begin{equation}\label{eq:def-M0}
 \bM_t^{(\fm,u,z)}(\vec a)=\det\!\left[ \frac{1}{2 \pi \I} \oint_{\gamma_{\bar{r}}} \d w\, f_{k, \ell}(X_0(k), a_\ell+1, t, w) \frac{w}{w - 1} \frac{\fq_{u, 0}(w)^{\fm}}{\fq_{u, z}(w)}\right]_{1 \leq k, \ell \leq N};
\end{equation}
in the case $u=1$ appearing in \eqref{eq:CDF-one-integral}, $\bar r>1$ is such that $|w|^{L-N}|w-1|^N>|z|^L$ for $w\in\gamma_{\bar r}$.
In the case of general $u\in\cc$, whose role will become clear below, $\bar r>1$ is such that $\gamma_{\bar r}$ contains all the roots of $\fq_{u,z}$.
In \eqref{eq:CDF-one-integral} the $z$ contour has any positive radius, but from this point we will only be interested in small $\delta$ (which explains the change in notation); we will state precise conditions on $\delta$ shortly.

For most of the rest of this section we will work with the right-hand side of \eqref{eq:CDF-one-integral}, with any fixed choice of $\fm$ satisfying $a_1 + 1 < X_0(N) + N + \fm (L-N)$.
In Prop.~\ref{prop:formula8-part2} we will be able to remove the dependence on $\fm$.

\subsubsection{Marginal of the determinantal measure}

We want to think of $\bM_t^{(\fm,u,z)}(\vec a)$ as the marginal over $\vec x>\vec a$ of another determinantal measure in the $x_i$'s. To do this, we note that
\[\frac{1}{2 \pi \I} \oint_{\gamma_{\bar r}} \d w\, f_{k, \ell}(X_0(k), a_\ell+1, t, w) \frac{w}{w - 1} \frac{\fq_{u, 0}(w)^{\fm}}{\fq_{u, z}(w)}  = \sum_{x_\ell > a_\ell} \frac{1}{2 \pi \I} \oint_{\gamma_{\bar r}} \d w\, f_{k, \ell}(X_0(k), x_\ell, t, w) \frac{\fq_{u, 0}(w)^{\fm}}{\fq_{u, z}(w)}\]
if we choose $\bar r>1$ to have convergence of the sum.
Then the preceding identity and multilinearity of the determinant allow us to rewrite the right-hand side of \eqref{eq:def-M0} as
\[\sum_{\vec x>\vec a}\det\!\left[ \frac{1}{2 \pi \I} \oint_{\gamma_{\bar{r}}} \d w\, f_{k, \ell}(X_0(k), x_\ell, t, w)\frac{\fq_{u, 0}(w)^{\fm}}{\fq_{u, z}(w)}\right]_{1 \leq k, \ell \leq N}\]
if we choose $\bar r>1$ to also be large enough so that $\gamma_{\bar r}$ contains all the roots of $\fq_{u, z}$.
If we define now the \emph{Weyl chamber} $\Omega_N = \bigl\{(x_1, x_{2},\dotsc,x_N)\in \zz^N\!: x_N < x_{N-1} <\cdots < x_1 \bigr\}$, then, as usual (see e.g. \cite[Sec.~3]{borFerPrahSasam}), the above sum can be restricted to $\Omega_N$, using the antisymmetry of the determinant together with the identity $f_{k,\ell+1}(y,x,t,w)=f_{k,\ell}(y,x,t,w)-f_{k,\ell}(y,x+1,t,w)$.
We deduce that
\begin{equation}\label{eq:M1-marginal}
\bM_t^{(\fm,u,z)}(\vec a)=\sum_{\vec x\in\Omega_N,\,\vec x>\vec a}G_t^{(\fm,u,z)}(\vec x),
\end{equation}
with
\begin{equation}\label{eq:G1}
G_t^{(\fm,u,z)}(\vec x)=\det\!\left[ \frac{1}{2 \pi \I} \oint_{\gamma_{\bar{r}}} \d w\, f_{k, \ell}(X_0(k), x_\ell, t, w)\frac{\fq_{u, 0}(w)^{\fm}}{\fq_{u, z}(w)}\right]_{1 \leq k, \ell \leq N}.
\end{equation}

The determinant defining $G_t^{(\fm,u,z)}(\vec x)$ has the usual Sch\"utz-type form for the transition probabilities of variants of TASEP on $\zz$.
More precisely, the entries of the matrix inside the determinant have the form $F_{k,\ell}(X_0(k),a_\ell)$ with $F_{k,\ell}$ given as in \cite[Eqn.~4.8]{mqr-variants} with all $v_i$'s set to $1$, $t=1$ and $\varphi(w)=\frac{\fq_{u, 0}(w)^{\fm}}{\fq_{u, z}(w)}e^{t(w-1)}$.
We want to apply the usual biorthogonalization procedure to rewrite the marginal $\bM_t^{(\fm,u,z)}(\vec x)$ of this measure as a Fredholm determinant of a semi-explicit kernel.
A general version of this method, which was first introduced in \cite{sasamoto,borFerPrahSasam} in the context of TASEP on the line, appears in \cite[Sec.~4]{mqr-variants} (see the references there for a series of other papers using the same idea for related models).

However, we cannot apply the results of \cite{mqr-variants} directly to the determinant in \eqref{eq:CDF-one-integral} because Assum. 4.1 in that paper fails to be satisfied for $u=1$.
In fact, that assumption requires the function $\varphi(w)$ to be analytic and non-zero in an annulus containing $1$, which is not the case here because of the factor $\frac{\fq_{1, 0}(w)^{\fm}}{\fq_{1, z}(w)}$: $\fq_{1, 0}(w)^{\fm}$ vanishes at $w = 1$, while for fixed $z$ the denominator $\fq_{1, z}(w)$ is non-zero for $|w|=\bar r$ with our choice of $\bar r$, but it will necessarily vanish at some point if the contour is shrunk to a circle of radius less than $1$.

\subsubsection{Deformation of the measure}

In order to resolve this issue, we will work with $\bM_t^{(\fm,u,z)}(\vec x)$ and $G_t^{(\fm,u,z)}(\vec x)$ for a fixed parameter $u\in\cc$, $u\neq1$.
The advantage of this is that if we take $0 < |z|, |u| < \frac{1}{2}$, then Lem.~\ref{lem:q-u_roots}\ref{it:q2} yields $|w| < 1$ for every $w \in \fR_{u, z}$.
In this case the factor $\frac{\fq_{u, 0}(w)^{\fm}}{\fq_{u, z}(w)}$ in \eqref{eq:G1} no longer vanishes at $w=1$ and the assumptions of \cite[Sec.~4]{mqr-variants} hold, which will allow us to write $\bM_t^{(\fm,u,z)}(\vec x)$ as a Fredholm determinant.

Before doing so, we will show that the TASEP multipoint distributions can be recovered from $\bM_t^{(\fm,u,z)}(\vec x)$.
The key is the first part of the following analyticity result for $\bM_t^{(\fm,u,z)}(\vec x)$:

\begin{lem}\label{lem:M}
Fix $\delta>0$. Then, for fixed $z\in\gamma_\delta$, the mapping $u\longmapsto\bM_t^{(\fm, u, z)}(\vec a)$ is entire.
\end{lem}

\begin{proof}
By Lem.~\ref{lem:q-u_roots}\ref{it:q2}, if $w\in\cR_{u,z}$ then $|w|<|u|+|z|$, so if we restrict to $|u|<R$ may take any $\bar r>R+\delta$ in \eqref{eq:def-M0} (with $\bar r>1$) to ensure that all the roots of $\fq_{u,z}$ are contained in $\gamma_{\bar r}$.
In particular, with that choice of radii and for fixed $w\in\gamma_{\bar r}$ and $z\in\gamma_{\delta}$, the integrand appearing inside the determinant is analytic in $|u|<R$.
The integrand is clearly also jointly continuous in $(w,u)$ for $w\in\gamma_{\bar r}$ and $|u|<R$ and for fixed $z\in\gamma_\delta$, and this implies that the integral inside the above determinant, and thus also the determinant itself, is analytic in $u$ inside the disk of radius $R$.
But $R$ is arbitrary, so the determinant is analytic in all $u\in\cc$.
\end{proof}

The following result now follows from \eqref{eq:CDF-one-integral} and the last lemma together with Cauchy's integral formula (in \eqref{eq:CDF-two-integrals} the $u$ contour could have any radius, but we state it only in the way we will use it):

\begin{prop}\label{prop:CDF-two-integrals}
We have 
\begin{equation}\label{eq:CDF-two-integrals}
\pp \bigl(X_t > \vec a \bigr) = \frac{1}{(2 \pi \I)^2} \oint_{\gamma_\delta} \frac{\d z}{z^{(\fm-1) N L + 1}} \oint_{1 + \gamma_{\delta'}} \frac{\d u}{u-1} \, \bM_t^{(\fm, u, z)}(\vec a)
\end{equation}
for any $\delta,\delta'>0$.
\end{prop}

\subsection{Biorthogonalization}
\label{sec:biorthogonalization}

Now we turn to the task of writing the function inside the integral in \eqref{eq:CDF-two-integrals} in terms of a Fredholm determinant. 
We are going to do it first only for small $|z|$ and $|u|$, and leave the extension to $u$ near $1$ (as required in Prop.~\ref{prop:CDF-two-integrals}) to Sec.~\ref{sec:continuation}.

Recall that in Sec.~\ref{sec:main-TASEP} we fixed a parameter $\theta\in(0,1)$ and let $\hat\alpha=(1-\theta)/\theta$.
At this stage, and in everything that follows, we assume that the parameter $\delta$ in the above formulas satisfies
\begin{equation}\label{eq:delta0}
\delta\in(0,\delta_0)\qquad\uptext{with}\quad\delta_0<\min\big\{1-\theta,\tfrac{\theta}{2},\tfrac{1}{3}\big\}.
\end{equation}
Given $z, u \in \cc$ such that $0< |z|, |u| < \delta_0$, we introduce the functions 
\begin{equation}\label{eq:Psi}
\Psi^{n}_{k}(x) = \frac{\hat\alpha^{-k}}{2\pi\I}\oint_{\gamma_{r}}\d w\,\frac{\theta^{x - X_0(n-k)} (1-w)^{k}}{w^{x - X_0(n-k) + k + 1}} \frac{\fq_{u, 0}(w)^\fm}{\fq_{u, z}(w)} e^{t (w - 1)}
\end{equation}
for $1\leq n\leq N$ and $n-N\leq k\leq n-1$, where the contour has radius 
\begin{equation}\label{eq:rinterval}
r\in(2\delta_0,\theta);\end{equation}
 these functions depend of course on the values $t$, $\fm$, $z$ and $u$, and the initial TASEP state $X_0$, but we omit this from the notation.
We note that \eqref{eq:Psi} can be written as
\begin{equation}\label{eq:PsiRQ}
\Psi^n_k(x)=\CR^{(\fm)}_tQ^{-k}(X_0(n-k),x)=\SM^{(\fm)}_{-k}(x,X_0(n-k)).
\end{equation}
The $\Psi^n_k$'s have the form of the functions introduced in \cite[Eqn.~5.15]{mqr-variants}, defined via the functions $a(w) \equiv 1$ and $\psi(w) = \frac{\fq_{u, 0}(w)^\fm}{\fq_{u, z}(w)} e^{t (w - 1)}$ in the notation of that paper, and one can readily see that they satisfy Assums.~5.1 and 5.2 in \cite{mqr-variants}.
In fact, using the notation of \cite[Sec.~5.1]{mqr-variants} we have $\kappa = 0$ and $q_i = 0$ for $i \leq 0$, which makes Assum.~5.1 in \cite{mqr-variants} trivial with any value $\theta \in (0,1)$.
On the other hand, Lem.~\ref{lem:q-u_roots}\ref{it:q2} guarantees that all roots of $\fq_{u,0}$ and $\fq_{u,z}$ have modulus smaller than $|u|+|z|<2\delta_0$, so $\psi(w)$ and $1/\psi(w)$ are analytic on $\{w \in \cc : |w| \geq r\}$ and Assum.~5.2 in \cite{mqr-variants} is satisfied for any choice of $r\in(2\delta_0,\theta)$ (and with $\bar r=\infty$ there; we note that the condition $r<\theta$ is required in \cite{mqr-variants}).
In what follows we will always assume that $r$ satisfies \eqref{eq:rinterval}.
Note that this choice is such that the contour $\gamma_r$ includes the poles of the integrand at $0$ and at all $w \in \fR_{u, z}$, but not the possible pole at $1$.

Since the assumptions of Sec.~5 of \cite{mqr-variants} are satisfied, we can apply Cor.~5.9 there to deduce that the family $(\Psi^n_k(x))_{k=0,\dots,n-1}$ can be biorthogonalized.
This means that there exist unique functions $\Phi^n_{k}\!: \zz \longrightarrow \cc$, for $1 \leq n \leq N$ and $0 \leq k \leq n-1$, such that the biorthogonalization relation $\sum_{x \in \zz} \Psi^{n}_{k}(x) \Phi^{n}_{\ell}(x) = \uno{k =\ell}$ holds for $0 \leq k, \ell \leq n-1$ and $\{\Phi^{n}_{k}\}_{0 \leq k \leq n-1}$ is a basis of the (complex) linear span of $\bigl\{x \in \zz \longmapsto \theta^{-x} x^{k} : 0 \leq k \leq n-1 \bigr\}$.
It is worth noting that, while in all applications of this framework appearing in \cite{mqr-variants} and earlier papers the functions $\Psi^n_k$ are real-valued, the general setting of \cite{mqr-variants} allows for these functions to take complex values, as in the present case\footnote{In fact, the spaces $\mathbb{W}_n$ and $\mathbb{W}_n^\circ$ employed in Sec.~5 of that paper are complex vector spaces, even if it was not explicitly stated there. }.

Having introduced these functions, for $1 \leq n, n' \leq N$ and $x, x' \in \zz$ we define the kernel 
\begin{equation}\label{eq:kernel}
K^{(\fm, u, z)}_{t}(n, x; n', x') = -Q^{n'-n}(x,x') \uno{n < n'} + \sum_{k = 1}^{n'} \Psi^{n}_{n - k}(x) \Phi^{n'}_{n' - k}(x')
\end{equation}
(which depend on $t$, $\fm$, $u$, $z$ and $X_0$ through the functions $\Psi^{n}_{n - k}$ and $\Phi^{n'}_{n' - k}$).

\begin{prop}\label{prop:M-Fredholm}
Let $0 < |z|, |u| < \delta_0$ and let $\fm \geq 1$ be any integer as in \eqref{eq:CDF-one-integral}. Then
\begin{equation}\label{eq:M-Fredholm}
\bM_t^{(\fm, u, z)}(\vec a) = \frac{\fq_{u, 0}(1)^{\fm N}}{\fq_{u, z}(1)^N}\det \bigl(I - \bar \chi_{\vec a} K^{(\fm, u, z)}_{t} \bar \chi_{\vec a}\bigr)_{\ell^2(\{1,\dotsc,N\}\times\zz)}.
\end{equation}
\end{prop}

\begin{proof}
Let $\varphi(w) = \frac{\fq_{u, 0}(w)^{\fm}}{\fq_{u, z}(w)} e^{t(w-1)}$. 
This function is analytic away from $\fR_{u,z}$, and thus, in particular, in the annulus with inner radius $2\delta$ and any outer radius $R>1$, thanks to Lem.~\ref{lem:q-u_roots}\ref{it:q2}. For the same reason, we also have $\varphi(w)\neq0$ inside that annulus (because $\varphi$ vanishes only at the roots of $\fq_{u,0}$), and \cite[Assum.~4.1]{mqr-variants} is satisfied by $\varphi(w)$.
With this notation, our function $G_t^{(\fm,u,z)}$ coincides with the one introduced in \cite[Eqn.~4.15]{mqr-variants}, setting $t-s=1$ there, except that that formula has an additional factor of $\varphi(1)^{-N}$ in front, which in our case equals $\fq_{u, z}(1)^{N}/\fq_{u, 0}(1)^{\fm N}$.
Multiplying and dividing our $G_t^{(\fm,u,z)}$ by that factor, pulling out the dividing factor in front of the sum defining $\bM_t^{(\fm,u,z)}(\vec x)$ in \eqref{eq:M1-marginal} and applying \cite[Thm.~4.3]{mqr-variants} yields \eqref{eq:M-Fredholm}.
\end{proof}

\subsection{Explicit biorthogonalization}
\label{sec:explicit-biorthogonalization}

Prop.~\ref{prop:M-Fredholm} yields a Fredholm determinant formula for the function $\bM_t^{(\fm, u, z)}(\vec a)$ appearing in \eqref{eq:CDF-two-integrals}.
However, the kernel appearing in that formula is not explicit and, on the other hand, the formula holds only for small $u$, while in \eqref{eq:CDF-two-integrals} we need $u$ close to $1$.
In this subsection we will address the first of the two points, finding an explicit representation for $\bM_t^{(\fm, u, z)}(\vec a)$ for small $|u|$ as a Fredholm determinant of a kernel in a different (finite-dimensional) space.
Then in the next subsection we will prove that the resulting Fredholm determinant is actually analytic in $u\neq1$, yielding the desired analytic extension.

Throughout this subsection we make the standing assumption $0 < |z|, |u| < \delta_0$.
Our computations will be only partly based on the explicit biorthogonalization framework developed in \cite{mqr-variants}.
The kernel $K^{(\fm, u, z)}_{t}$ actually satisfies all the assumptions of Sec.~5 of \cite{mqr-variants} with these choices of $z$ and $u$, so the main result of that paper applies to our setting and immediately yields an explicit formula for our kernel.
But, unfortunately, the resulting formula is not useful for the analytic extension we need to perform: extending it to $u$ near $1$ requires enlarging the $w$ contour in \eqref{def:sm-m} to a circle of radius larger than $1$, which leads to factors which blow up as the first variable of the kernel goes to $-\infty$ (so that the extended kernel in principle fails to be trace class).
For this reason we will need to derive a formula which is different from the main formula derived in that paper.

\subsubsection{Reformulation of the Fredholm determinant}\label{sec:det-reform}

In order to get around this issue, we will work with a different determinant formula for $\bM_t^{(\fm, u, z)}(\vec a)$.
The key is to notice is that the kernel $K^{(\fm,u,z)}_t$ in \eqref{eq:kernel} is a finite rank perturbation of the kernel $-\CQ$ defined through
\begin{equation}\label{eq:CQ}
\CQ(n,x;n',x') = \uno{n < n'} Q^{n'-n}(x, x').
\end{equation}
More precisely, if we introduce two kernels $\Psi\!:\ell^2(\{1,\dotsc,N\})\longrightarrow\ell^2(\{1,\dotsc,N\}\times\zz)$ and $\Phi\!:\ell^2(\{1,\dotsc,N\}\times\zz)\longrightarrow\ell^2(\{1,\dotsc,N\})$, given by
\[\Psi((n,x),k)=\Psi^n_{n-k}(x)\qqand\Phi(k,(n,x))=\Phi^n_{n-k}(x)\]
with the convention $\Phi^n_\ell=0$ for $\ell<0$, then
\[K^{(\fm, u, z)}_{t}=-\CQ+\Psi\Phi,\]
and $\Psi\Phi$ is clearly of rank $n$.
Since $\CQ$ is strictly upper-triangular, $I+\bar \chi_{\vec a}\CQ\bar \chi_{\vec a}$ is invertible and $\det \bigl(I + \bar \chi_{\vec a} \CQ \bar \chi_{\vec a}\bigr)_{\ell^2(\{1,\dotsc,N\}\times\zz)}=1$, and then the matrix determinant lemma implies that
\begin{equation}\label{eq:detIKCK}
\det\bigl(I - \bar \chi_{\vec a} K^{(\fm, u, z)}_{t} \bar \chi_{\vec a}\bigr)_{\ell^2(\{1,\dotsc,N\}\times\zz)}=\det\bigl(I-\CK^{(\fm, u, z)}_{t}\bigr)_{\ell^2(\{1,\dotsc,N\})}
\end{equation}
for $0<|z|,|u|<\delta_0$, with
\begin{equation}\label{eq:defCK}
\CK^{(\fm, u, z)}_{t}=\Phi\bar \chi_{\vec a}(I+\bP_{\vec a}\CQ\bP_{\vec a})^{-1}\bar \chi_{\vec a}\Psi.
\end{equation}
The crucial point is that the determinant on the right-hand side is now just a finite-dimensional determinant, so to analytically extend it in $u$ it suffices to show that the kernel $\CK^{(\fm, u, z)}_{t}$ can be extended.

\subsubsection{Computation of the inverse kernel}

Our goal now is to obtain a useful expression for $\CK^{(\fm, u, z)}_{t}$.
We begin by computing the last product on the right-hand side of \eqref{eq:defCK}.
The first step is to notice that the inverse of $I + \bP_{\vec a}\CQ\bP_{\vec a}$ can be written explicitly as
\begin{equation}\label{eq:Q-is-invertible}
\bigl(I + \bP_{\vec a}\CQ\bP_{\vec a}\bigr)^{-1}(n,\cdot;n',\cdot)=I(n,\cdot;n',\cdot)-\uno{n<n'}\bP_{a_n}P^{>\vec a_{(n,n')}}_{n,n'}\bP_{a_{n'}}
\end{equation}
where $P^{>\vec a_{(n,n')}}_{n,n'}$ is defined similarly to \eqref{eq:Pnohitcirc2} as $Q\P_{a_{n+1}}Q\dotsm Q\P_{a_{n'-1}}Q$.
This formula can be deduced from the fact that $\bP_{\vec a}\CQ\bP_{\vec a}$ is strictly upper-triangular (so $\bigl(I + \bP_{\vec a}\CQ\bP_{\vec a}\bigr)^{-1}(n,\cdot;n',\cdot)=I(n,\cdot;n',\cdot) +\sum_{k=0}^{n'-n}(-1)^k( \bP_{\vec a}\CQ\bP_{\vec a})^k)(n,\cdot;n',\cdot)$) and the inclusion-exclusion principle (or it can be checked directly).

Using \eqref{eq:Q-is-invertible} we can now show that
\begin{equation}
(I+\bP_{\vec a}\CQ\bP_{\vec a})^{-1}\bar \chi_{\vec a}\Psi((n,x),\ell)=
\bP_{a_n}P^{>\vec a_{(n,N]}}_{n,N}\Psi^N_{N-\ell}(x).\label{eq:invQPsi}
\end{equation}
The case $n=N$ is straightforward from \eqref{eq:Q-is-invertible}, so it is enough to prove the identity for $n<N$.
Writing 
$\bP_{a_n}P^{>\vec a_{(n,n')}}\!\bP_{a_{n'}}=\bP_{a_n}Q\P_{a_{n+1}}Q\dotsm Q\P_{a_{n'-1}}Q(I-\chi_{a_{n'}})$
and observing from \eqref{eq:PsiRQ} that $Q\Psi^{n}_\ell=\Psi^{n-1}_{\ell-1}$, we have, in view of \eqref{eq:Q-is-invertible}, that
\begin{multline}
(I+\bP_{\vec a}\CQ\bP_{\vec a})^{-1}\bar \chi_{\vec a}\Psi((n,x),\ell)
\\
=\uno{x\leq a_n}\Psi^n_{n-\ell}(x)-\uno{x\leq a_n}\sum_{n'=n+1}^NQ\P_{a_{n+1}}Q\dotsm Q\P_{a_{n'-1}}(\Psi^{n'-1}_{n'-\ell-1}(x)-Q\chi_{a_{n'}}\Psi^{n'}_{n'-\ell}(x)).
\end{multline}
The sum on the right-hand side is telescopic and evaluates to $\Psi^{n}_{n-\ell}(x)-Q\P_{a_{n+1}}Q\dotsm Q\P_{a_{N}}\Psi^{N}_{N-\ell}(x)$, which yields the result.

\subsubsection{Formulas for the functions $\Phi^n_k$}

Next we need to derive a formula for the functions $\Phi^n_k$.
From \cite[Thm.~4.9]{DiffSpeeds} we can write 
\begin{equation}\label{eq:Phi-and-h}
\Phi^n_k(x)=((\CR^{(\fm)}_{t})^{-1})^* h^n_k(0,x),
\end{equation}
where $h^n_k(\ell, x)$, $0\leq\ell\leq k$, $x\in\zz$, is the unique solution of the boundary value problem introduced in (4.17) of that paper.
For arguments $x \leq X_0(n - \ell)$, this function can be given a probabilistic interpretation: from \cite[Eqn.~4.39, Lem.~4.13]{DiffSpeeds}\footnote{Noting that the kernels $A_k$ in that paper are all the identity in our equal speeds setting, and similarly that the walk $B^+$ in that paper is the same as our $B$ for the same reason.}, one has
\begin{equation}\label{eq:h-formula}
h^n_k(\ell,x) = \sum_{\eta > X_0(n-k)} \pp_{B_{n-k-1}=\eta} \bigl(B_m \leq X_0(m+1) ~\text{for}~ n - k \leq m < n-\ell, B_{n - \ell} = x\bigr).
\end{equation}
For $x > X_0(n - \ell)$, on the other hand, the function $h^n_k(\ell,x)$ is defined through a polynomial continuation of the probability on the right-hand side. 
An explicit formula for this function can be found in \cite{DiffSpeeds}, but here we need to write it in a different form.
As in that paper, it is based on the analytic extension of $Q^n$, $n \geq 1$, which is given in \eqref{eq:QExt}.

\begin{lem}\label{lem:Phi-formula}
The polynomial extension of \eqref{eq:h-formula} to $x > X_0(n - \ell)$ can be written as 
\begin{multline}\label{eq:h-explicit}
h^n_k(\ell, x) 
= \hat\alpha^{-1} \bar Q^{(k - \ell + 1)} (X_0(n-k), x) \\ 
 - \uno{\ell < k}\tts \hat\alpha^{-1} \ee_{B_{n-k-1} = X_0(n-k)} \bigl[\bar Q^{(n - \ell - \tau)} (B_{\tau}, x) \uno{\tau < n - \ell}\bigr],
\end{multline}
where the stopping time $\tau$ is defined in \eqref{eq:tau}. 
Consequently, for $|u| < \frac{1}{2}$ and for any $x \in \zz$, the function \eqref{eq:Phi-and-h} can be written as
\begin{equation}\label{eq:Phi-formula-2}
\Phi^n_{n-k}(x) = \hat\alpha^{-1}\big(\SN^{(\fm)}_{n-k+1} - \SN^{(\fm),\epi(X_0)}_{ k-1,n}\big)(X_0(n-k),x).
\end{equation}
\end{lem}

\begin{proof}
For $\ell = k$ and $x \leq X_0(n - k)$, the right-hand side of \eqref{eq:h-formula} simplifies to
\begin{align}
\sum_{\eta > X_0(n-k)} Q(\eta, x) = \sum_{\eta > X_0(n-k)} \hat\alpha \theta^{\eta - x} = \theta^{X_0(n-k) - x}.
\end{align}
This equals $\hat\alpha^{-1}\bar Q^{(1)}(X_0(n-k), x)$, which yields \eqref{eq:h-explicit} in this case.

Now for $\ell < k$ and $x \leq X_0(n - \ell)$ we can write the right-hand side of \eqref{eq:h-formula} as
\begin{equation}
\sum_{\eta > X_0(n-k)} \sum_{z \leq X_0(n-k + 1)} Q(\eta, z) \pp_{B_{n-k}=z} \bigl(B_m \leq X_0(m+1) ~\text{for}~ n - k < m < n-\ell, B_{n - \ell} = x\bigr),
\end{equation}
where in the case $k = \ell + 1$ the last probability equals $Q(z, x)$. 
In this sum we have $\eta \geq X_0(n-k) + 1 \geq X_0(n-k+1) + 2 \geq z + 2$ and hence $Q(\eta, z) = \hat\alpha\theta^{\eta-z}$, as follows from \eqref{eq:Q1}.
Since $\sum_{\eta > X_0(n-k)}\hat\alpha\theta^{\eta-z}=\theta^{X_0(n-k)-z}=\hat\alpha^{-1}Q(X_0(n-k), z)$, the preceding expression equals
\begin{align}
&\hat\alpha^{-1}\!\!\!\! \sum_{z \leq X_0(n-k + 1)} \!\! Q(X_0(n-k), z) \pp_{B_{n-k}=z} \bigl(B_m \leq X_0(m+1) ~\text{for}~ n - k < m < n-\ell, B_{n - \ell} = x\bigr) \\
&\qquad\quad= \hat\alpha^{-1} \pp_{B_{n-k - 1}=X_0(n-k)} \bigl(B_m \leq X_0(m+1) ~\text{for}~ n - k \leq m < n-\ell, B_{n - \ell} = x\bigr).\\
&\qquad\quad=\hat\alpha^{-1} Q^{k - \ell+1}(X_0(n-k), x) - \hat\alpha^{-1} \pp_{B_{n-k - 1}=X_0(n-k)} \bigl(\tau < n-\ell, B_{n - \ell} = x\bigr) \\
&\qquad\quad = \hat\alpha^{-1} Q^{k - \ell+1}(X_0(n-k), x) - \hat\alpha^{-1} \ee_{B_{n-k - 1}=X_0(n-k)} \bigl[ Q^{n - \ell - \tau}(B_\tau, x) \uno{\tau < n-\ell}\bigr].
\end{align}
The analytic continuation of this expression is obtained by replacing each kernel $Q^m$ by $\bar Q^{(m)}$, and we get formula \eqref{eq:h-explicit}. 
That this really yields an analytic extension is clear for the first term. The expectation in the second term can be written as a finite sum over the values of $\tau$ and $B_\tau$, which yields a linear combination of the functions $Q^m$, whose analytic extension is again clear. 

Formula \eqref{eq:Phi-formula-2} readily follows from \eqref{eq:Phi-and-h}, \eqref{eq:h-explicit} and the definition \eqref{def:sn-m} of $\SN^{(\fm)}_n$.
\end{proof}

\subsubsection{Formula for the kernel}

Using the last result together with \eqref{eq:invQPsi} in \eqref{eq:defCK} finally leads to:

\begin{prop}\label{prop:CKformula-pre}
For all $0 < |z|, |u| < \delta_0$ we have
\begin{equation}\label{eq:CKformula-pre}
\CK^{(\fm, u, z)}_{t}(k,\ell)=\hat\alpha^{-1}\sum_{n=1}^{N}\big(\SN^{(\fm)}_{n-k+1} - \SN^{(\fm),\epi(X_0)}_{k-1,n}\big)\bP_{a_n}P^{>\vec a_{(n,N]}}_{n,N}(\SM^{(\fm)}_{-N+\ell})^*(X_0(k),X_0(\ell)).
\end{equation}
\end{prop}

\subsection{Analytic continuation}\label{sec:continuation}

We finally turn to the desired analytic extension. 
Our first task is to show that the right-hand side of \eqref{eq:detIKCK} is suitably analytic in $u$, for which, as we explained, it is enough to show analyticity of the kernel $\CK^{(\fm, u, z)}_{t}$.

The first step is to rewrite the kernel slightly in a form which will be suitable for the extension.

\begin{prop}\label{prop:CKformula}
For $0 < |z|, |u| < \delta_0$, the kernel $\CK^{(\fm, u, z)}_{t}$ defined in \eqref{eq:defCK} is given by the right-hand side of \eqref{eq:CKformula}.
\end{prop}

\begin{proof}
Comparing \eqref{eq:CKformula-pre} and \eqref{eq:CKformula}, all we need to show is that 
\begin{align}
\hat\alpha^{-1}\SN^{(\fm)}_{N-k+1}\bP_{a_N}(\SM^{(\fm)}_{-N+\ell})^*(X_0(k),X_0(\ell))&=\UN^{(\fm,a_N)}_{k,\ell}(X_0(k),X_0(\ell)),\label{eq:CKeq1}\\
\hat\alpha^{-1}\SN^{(\fm),\epi(X_0)}_{k-1,N}\bP_{a_N}(\SM^{(\fm)}_{-N+\ell})^*(X_0(k),X_0(\ell))&=\UN_{k,\ell}^{(\fm,a_N),\epi(X_0)}(X_0(k),X_0(\ell))\label{eq:CKeq2}
\end{align}
(the difference of the two kernels on the left-hand sides is just the term with $n=N$ in \eqref{eq:CKformula-pre}, using also our convention that $P^{>\vec a_{(n,N]}}_{n,N}=I$).
The kernel on the left-hand side of \eqref{eq:CKeq1} can be computed explicitly from \eqref{def:sm-m} and \eqref{def:sn-m} (using $|u|<\delta_0$), and equals 
\begin{equation}\label{eq:CK-pre-inter}
\begin{multlined}
\frac{\hat\alpha^{\ell-k}}{(2\pi\I)^2}\oint_{\gamma_r}\d w\oint_{\gamma_\delta}\d v\,\frac{\theta^{X_0(k)-X_0(\ell)}(1-w)^{N-\ell}(1-v)^{a_N-X_0(k)+N-k+1}}{w^{a_N-X_0(\ell)+N-\ell+1}v^{N-k+1}}\\
\times\frac{\fq_{u, 0}(w)^{\fm}\fq_{u, z}(1-v)}{\fq_{u, z}(w)\fq_{u, 0}(1-v)^{\fm}}\frac{e^{t(w+v-1)}}{1-v-w},
\end{multlined}
\end{equation}
where we used our assumptions on the radii $r$ and $\delta$, which imply that $|w|<|1-v|$ (because $r<\theta<1-\delta_0<1-\delta$).
As in previous proofs, our choice of $\fm$ implies that there is no singularity at $w=0$, so only the poles at $w\in\fR_{u, z}$ are inside the $w$ contour.
Computing the residues shows directly that this term equals $\UN^{(\fm,a_N)}_{k,\ell}(X_0(k),X_0(\ell))$.

Now consider \eqref{eq:CKeq2}.
The left-hand side can be written as
\begin{equation}
\sum_{m=k-1}^{N-1}\sum_{y\in\zz}\pp_{B_{k-1}=X_0(k)}(\tau=m,\,B_\tau=y)\,\hat\alpha^{-1}\SN^{(\fm)}_{N-m}\bP_{a_N}\tts(\SM^{(\fm)}_{-N+\ell})^*(y,X_0(\ell)).
\end{equation}
The factor $\hat\alpha^{-1}\SN^{(\fm)}_{N-m}\bP_{a_N}\tts(\SM^{(\fm)}_{-N+\ell})^*(y,X_0(\ell))$ inside the sum is just \eqref{eq:CKeq1} with $k=m+1$ and $X_0(k)=y$, and in the same way it equals $\UN^{(\fm,a_N)}_{m+1,\ell}(y,X_0(\ell))$, from which the identity follows by definition of $\UN^{(\fm,a_N),\epi(X_0)}_{k,\ell}(X_0(k),X_0(\ell))$.
\end{proof}

\begin{prop}\label{prop:CKanalytic}
For fixed $0<|z|<\delta_0$, the function $u\longmapsto\CK^{(\fm, u, z)}_{t}(k,\ell)$ as defined by the right-hand side of \eqref{eq:CKformula} is analytic for $u\neq1$.
In particular, for any $0<|z|<\delta_0$ the function
\[u\longmapsto\det \bigl(I - \CK^{(\fm, u, z)}_{t}\bigr)_{\ell^2(\{1,\dotsc,N\})}\]
is analytic for $u\neq1$.
\end{prop}

\begin{proof}
For fixed $k$ and $\ell$ and for fixed $0<|z|<\delta_0$ we need to show that each of the summands on the right-hand side of \eqref{eq:CKformula} is analytic in $u\neq1$.
Consider first the $n$-th term in the sum on the second line of \eqref{eq:CKformula}.
We claim that in this case the composition of kernels appearing there does not involve any infinite sums, which means that it is enough to check that each factor is analytic.
The reason is that, since the walk $B$ takes strictly negative steps, if $B_n=\eta\leq a_{n+1}+1$ then $B_{n+1}\leq a_{n+1}$, which means that $P^{>\vec a_{(n,N]}}_{n,N}(\eta,\xi)=0$, so 
\begin{equation}
\bP_{a_n}P^{>\vec a_{(n,N]}}_{n,N}=\bP_{a_n}\P_{a_{n+1}}P^{>\vec a_{(n,N]}}_{n,N}
=\bP_{a_n}\P_{a_{n+1}}P^{>\vec a_{(n,N]}}_{n,N}\bP_{a_{n}-N+n}\P_{a_N},\label{eq:finite-proj}
\end{equation}
the second identity coming from the fact that, by the definition of $P^{>\vec a_{(n,N]}}_{n,N}$ and again since the walk takes strictly negative steps, $P^{>\vec a_{(n,N]}}_{n,N}(\eta,\xi)\neq0$ implies that $\xi>a_N$ and $\xi\leq\eta-N+n$.
This means that the $n$-th term in the sum on the second line of \eqref{eq:CKformula} equals
\begin{equation}
\sum_{\eta=a_{n+1}+1}^{a_N}\sum_{\xi=a_N+1}^{a_n-N+n}(\SN^{(\fm)}_{n-k+1} - \SN^{(\fm),\epi(X_0)}_{k-1,n}\big)(X_0(k),\eta)P^{>\vec a_{(n,N]}}_{n,N}(\eta,\xi)(\SM^{(\fm)}_{-N+\ell})^*(\xi,X_0(\ell))\label{eq:CKeq3}
\end{equation}
which, as claimed, involves no infinite sums.
In view of this, it is enough to show in the case $n<N$ that both 
\[(\SN^{(\fm)}_{n-k+1} - \SN^{(\fm),\epi(X_0)}_{k-1,n}\big)(X_0(k),\eta)\qqand \SM^{(\fm)}_{-N+\ell}(X_0(\ell),\xi)\]
are analytic in $u\neq1$ and for fixed choices of $\eta$ and $\xi$.

Consider first the second expression, which is given by the contour integral in \eqref{def:sm-m} over $\gamma_r$.
Note that $\gamma_r$ includes all the singularities of the integrand, namely the possible one at the origin and the ones in $\CR_{u,z}$.
Now for any fixed radius $R>0$, the roots of $\fq_{u, z}(w)$ are contained inside a disk of large enough radius $\bar R>0$ for all $|u|<R$ and all $|z|<\delta_0$.
The $w$ contour in the above integral can be expanded to $\gamma_{\bar R+1}$, and now the expression is clearly analytic in $|u|<R$.
Since $R$ is arbitrary, we deduce that this part of the kernel is an entire function of $u$.

Now consider $\SN^{(\fm)}_{n-k+1}(X_0(k),\eta)$, which is given by the contour integral in \eqref{def:sn-m} over $\gamma_\delta$.
It is enough to show that for any $\ep>0$ the above expression is analytic for $|u-1|>\ep$.
Given that choice of $\ep$, we may shrink the $v$ contour (if necessary) to a circle of radius $\tilde\delta\in(0,\ep)$.
The integrand has singularities in $u$ when $\fq_{u,0}(1-v)=0$, i.e. when $u=1-v$ (the other root of $\fq_{u,0}(1-v)$ is $v=1$, which is independent of $u$) and, since $|v|=\tilde\delta$, this means that there are singularities if $u$ lies on a circle of radius $\tilde\delta$ centered at $1$.
But $\tilde\delta<\ep$, so no such singularities are present, and thus the integrand is analytic for $|u-1|>\ep$.
It is easy to see then that the whole integral satisfies the same, as desired.
Finally, $\SN^{(\fm),\epi(X_0)}_{k-1,n}(X_0(k),\eta)$ may be written as
\[\sum_{m=k-1}^n\sum_{y\in\zz}\pp_{B_{k-1}=X_0(k)}(\tau=m,\,B_\tau=y)\SN^{(\fm)}_{n-m}(y,\eta),\]
and this is also analytic for $u\neq1$ because each summand is so and, as above, the sum in $y$ has a finite range ($X_0(\ell)<y<X_0(k)$).

We turn now to the remaining two terms on the right-hand side of \eqref{eq:CKformula}.
Note that in the preceding argument the cutoff provided by the factor $P^{>\vec a_{(n,N]}}_{n,N}$ was crucial, as without it there are no longer only finite sums involved.
This is why we need to treat the case $n=N$ (for which this factor becomes the identity) separately, which is in turn why we need the expression for the kernel given in Prop.~\ref{prop:CKformula}.

Consider first $\CU^{(\fm,a_N)}_{k,\ell}(X_0(k),X_0(\ell))$.
From the previous proof, it is given by the double integral in \eqref{eq:CK-pre-inter}.
We want to prove that this expression is actually analytic for all $u\neq1$, and it is enough to show that for any small $\ep>0$ and any large $R>0$, it is analytic in the region $\{u\in\cc\!:|u-1|>\ep,\,|u|<R\}$.
Recall that in that expression, the $w$ and $v$ contours satisfy $|w|<|1-v|$.
Proceeding as above, we shrink the $v$ contour (if necessary) to a circle of radius $\tilde\delta\in(0,\ep)$, and then we enlarge the $w$ contour to $\gamma_{\bar R+1}$, with $\bar R$ as above.
As we do so, we pick up a residue from the pole at $w=1-v$, which equals $\frac{\hat\alpha^{\ell-k+1}}{2\pi\I}\oint_{\gamma_\delta}\d v\,\frac{\theta^{X_0(\ell)-X_0(k)}(1-v)^{X_0(\ell)-X_0(k)+\ell-k}}{v^{\ell-k+1}}$, and is thus independent of $u$.
What remains is the same double integral in \eqref{eq:CK-pre-inter} but with the new integration contours, and the same arguments as above show that it is analytic in $u$ in this region.

Finally we consider $\CU^{(\fm,a_N),\epi(X_0)}_{k,\ell}(X_0(k),X_0(\ell))$, which can be expressed as
\[\sum_{m=k-1}^{N-1}\sum_{y\in\zz}\pp_{B_{k-1}=X_0(k)}(\tau=m,\,B_\tau=y)\,\CU^{(a_N)}_{m+1,\ell}(y,X_0(\ell)).\]
Once again the sum in $y$ is finite, so the desired analyticity follows from the analyticity of each summand, which we have just proved (after replacing $k$ by $m+1$ and $y$ by $X_0(k)$).
\end{proof}

We can now prove the main result in this section, Thm.~\ref{thm:TASEP-main}.

\begin{proof}[Proof of Thm.~\ref{thm:TASEP-main}]
From Prop.~\ref{prop:M-Fredholm} we have $\bM^{(\fm,u,z)}_t(\vec a)=\frac{\fq_{u,0}(1)^{\fm N}}{\fq_{u,z}(1)}\det \bigl(I - \bar \chi_{\vec a} K^{(\fm, u, z)}_{t} \bar \chi_{\vec a}\bigr)_{\ell^2(\{1,\dotsc,N\}\times\zz)}$ for $0<|z|,|u|<\delta_0$, and then from \eqref{eq:detIKCK} and Prop.~\ref{prop:CKformula} we get
\[\bM^{(\fm,u,z)}_t(\vec a)=\frac{\fq_{u,0}(1)^{\fm N}}{\fq_{u,z}(1)^N}\det(I-\CK_t^{(\fm,u, z)})_{\ell^2(\{1,\dotsc,N\})}\]
for such $z$ and $u$.
Now, for any fixed choice of $z\in\gamma_\delta$, the left-hand side is an entire function of $u$ 
by Lem.~\ref{lem:M}, while the right-hand side is analytic for $u$ in the domain $\{u\in\cc\!:u\neq1,\,\fq_{u,z}(1)\neq0\}$.
As a consequence, the above identity holds for all such $u$, and in particular it holds for $0<|u-1|<\delta^{1/\rho}$ (in fact, if $\fq_{u,z}(1)=0$ then $|u-1|=|z|^{L/N}=\delta^{1/\rho}$).
\eqref{eq:TASEP-main} then follows from the above identity and Prop.~\ref{prop:CDF-two-integrals}.
\end{proof}

\section{Fredholm determinant formulas on the Bethe roots}
\label{sec:computing-u}

Our next goal is to compute the integral with respect to $u$ in the formula given in Thm.~\ref{thm:TASEP-main}. 

Note that the factor $\fq_{u,0}(1)^{\fm N}$ in the integrand in \eqref{eq:TASEP-main} yields a zero of order $\fm N^2$ at $u=1$.
The reason why this does not mean that the $u$ integral vanishes is that the Fredholm determinant in the integrand has a singularity at $u=1$.
This can be seen, for instance, in the factor $\fq_{u,0}(1-v)^{-\fm}$ which appears in the integral defining $\CU^{(\fm,a)}_{k,\ell}$ in \eqref{eq:kernel-Umn}, observing that that integral is computing residues at $v=0$;
note that this yields a pole of order $\fm N$ at $u=1$. We have a similar issue at the level of the $z$ integral, which has what looks like a singularity at $z=0$ of order $(\fm-1)NL$. 
This issue makes any attempt of computing asymptotics (which involve $N\to\infty$) with this formula extremely difficult.
So our first goal, which we achieve in Section~\ref{sec:u-integral}, will be to rewrite the formula in a way so that the singularity of the Fredholm determinant and the zero of the prefactor cancel.
We will achieve this by explicitly pulling out the pole of order $\fm N^2$ at $u=1$ in the Fredholm determinant.

The rest of this section will take the formula obtained in Thm.~\ref{thm:TASEP-main} and rewrite it, through a series of manipulations, in a form which will be more convenient for asymptotics.

\subsection{Kernel decomposition}

We will now reformulate the kernel $\CK^{(\fm, u, z)}_{t}$ in two steps.

\subsubsection{First decomposition}

Our first goal is to decompose the kernel $\CK^{(\fm, u, z)}_{t}(k,\ell)$ as a sum of the form $\sum_{w\in\fR_{u, z}}K_1(k,w)K_2(w,\ell)$.
In view of \eqref{eq:kernel-Umn}, we may write 
\[\UN^{(\fm, a_N)}_{k, \ell}(X_0(k),X_0(\ell)) = \sum_{w \in \fR_{u, z}} \check A(X_0(k),k;w) C(w,\ell)\]
with
\begin{align}\label{eq:A1}
\check A(x,k;w) &= \frac{\hat\alpha^{-k}}{2\pi\I}\oint_{\Gamma_0}\d v\,\frac{\theta^{x}(1-v)^{a_N-x+N-k+1}}{w^{a_N}v^{N-k+1}} \frac{\fq_{u, z}(1-v)}{\fq_{u, 0}(1-v)^\fm}\frac{e^{t v}}{1-v-w}, \\
C(w,\ell) &= \hat\alpha^{\ell} \frac{\theta^{-X_0(\ell)} (1-w)^{N-\ell}}{w^{-X_0(\ell)+N-\ell+1}} \frac{\fq_{u, 0}(w)^\fm}{\fq_{u, 0}'(w)} e^{t(w-1)}. \label{eq:C}
\end{align}
Here, we recall, the only singularity of the integral in \eqref{eq:A1} is the one at $v=0$.
If we now let
\begin{equation} \label{eq:A}
A(k, w) = \check A(X_0(k),k;w) - \ee_{B_{k-1}=X_0(k)}\!\left[\check A(B_\tau,\tau+1;w)\uno{\tau<N}\right]
\end{equation}
then the same decomposition yields
\begin{equation}\label{eq:AC}
  \UN^{(\fm, a_N)}_{k, \ell}(X_0(k),X_0(\ell))-\UN^{(\fm, a_N),\epi(X_0)}_{k, \ell}(X_0(k),X_0(\ell))=AC(k,\ell).
\end{equation}
Note that $A$ is indexed by $\{1,\dotsc,N\}\times\fR_{u, z}$ and $C$ by $\fR_{u, z}\times\{1,\dotsc,N\}$.
This gives us the desired decomposition for the first part of the kernel $\CK^{(\fm, u, z)}_{t}(k,\ell)$ in \eqref{eq:CKformula}.

To address the second part we first note that, by the definition \eqref{eq:Pnohitcirc2} of $P^{>\vec a_{(n,N]}}_{n,N}$, and since the walk with the transition kernel $Q$ makes strictly negative steps, if $x\leq a_n$ then $P^{>\vec a_{(n,N]}}_{n,N}(x,y)=0$ unless $y\leq a_n-N+n$.
This means that, when computing 
\[\textstyle\bP_{a_n} P^{>\vec a_{(n,N]}}_{n,N}(\SM^{(\fm)}_{\ell-N})^*(x,X_0(\ell)) = \sum_{y \in \zz} \bP_{a_n} P^{>\vec a_{(n,N]}}_{n,N}(x,y)(\SM^{(\fm)}_{\ell-N})^*(y,X_0(\ell)),\]
the sum is restricted to $y\leq a_n-N+n$.
Now from \eqref{def:sm-m} we have 
\[(\SM^{(\fm)}_{\ell-N})^*(y,X_0(\ell)) = \frac{\hat\alpha^{\ell-N}}{2\pi\I}\oint_{\Gamma_{0, \fR_{u, z}}}\d w\,\frac{\theta^{y-X_0(\ell)} (1-w)^{N-\ell}}{w^{y-X_0(\ell)+N-\ell+1}} \frac{\fq_{u, 0}(w)^{\fm}}{\fq_{u, z}(w)} e^{t (w - 1)},\]
and for $y\leq a_n-N+n$ there is no singularity at $w = 0$ if $\fm$ is large enough, so the preceding expression equals 
\begin{align}
&\sum_{w \in \fR_{u, z}} \hat\alpha^{\ell-N} \frac{\theta^{y-X_0(\ell)} (1-w)^{N-\ell}}{w^{y-X_0(\ell)+N-\ell+1}} \frac{\fq_{u, 0}(w)^{\fm}}{\fq'_{u, 0}(w)} e^{t (w - 1)} = \hat\alpha^{-N}\sum_{w \in \fR_{u, z}} R(y,w) C(w,\ell)
\end{align}
with 
\[R(y,w) = \frac{\theta^{y}}{w^{y}}.\]
This gives
\[\bP_{a_n} P^{>\vec a_{(n,N]}}_{n,N}(\SM^{(\fm)}_{\ell-N})^*(x,X_0(\ell))=\hat\alpha^{-N}\sum_{w \in \fR_{u, z}}\bP_{a_n}P^{>\vec a_{(n,N]}}_{n,N}R(x,w)C(w,\ell),\]
so if we let
\begin{equation}
  B(k, w) = \hat\alpha^{-N-1}\sum_{n=1}^{N-1}\big(\SN^{(\fm)}_{n-k+1} - \SN^{(\fm),\epi(X_0)}_{k-1,n}\big)\bP_{a_n}P^{>\vec a_{(n,N]}}_{n,N} R(X_0(k),w), \label{eq:B}
\end{equation}
we get that the second part of the kernel in \eqref{eq:CKformula} equals $BC(k,\ell)$.
This together with \eqref{eq:AC} achieves the desired decomposition for $\CK^{(\fm, u, z)}_{t}$:
\begin{equation}\label{eq:formula2-part3}
\CK_t^{(\fm,u, z)} = (A + B) C.
\end{equation}

\subsubsection{Second decomposition}

It will be convenient to decompose the right-hand side of \eqref{eq:formula2-part3} in a slightly different way.
Recall that we can take the integration contour in \eqref{eq:A1} to be $\gamma_\delta$ with the radius $\delta$ small enough so that $|v|<|1-w|$ for all $w\in\fR_{u,z}$.
Then for such $w$ we may expand the factor $\frac{1}{1 - v - w}$ in the integrand in that formula as $\sum_{p \geq 1} \frac{v^{p-1}}{(1 - w)^{p}}$ to get
\[\check A(x,k;w) = \frac{\hat\alpha^{-k}}{2\pi\I}\sum_{p\geq1}\oint_{\gamma_\delta}\d v\,\frac{\theta^{x}(1-v)^{a_N-x+N-k+1}}{v^{N-k-p+2}} \frac{\fq_{u, z}(1-v)}{\fq_{u, 0}(1-v)^\fm}\frac{e^{t v}}{w^{a_N}(1-w)^p}.\]
Now we note that the $v$ integral vanishes for $p>N$ (in fact, for $p>N-k+1$, since for those choices the integrand is analytic at $v=0$), so we can restrict the sum to $1\leq p\leq N$.
Thus if we define the matrix
\begin{multline}\label{eq:U-def-part3}
U^{(n)}_{k, p} = \frac{\hat\alpha^{-k}}{2\pi\I} \oint_{\gamma_\delta}\d v\,\frac{\theta^{X_0(k)}(1-v)^{a_n-X_0(k)+n-k+1}}{v^{n-k - p+2}} \frac{\fq_{u, z}(1-v)}{\fq_{u, 0}(1-v)^\fm} e^{t v} \\
 - \ee_{B_{k-1}=X_0(k)}\!\left[\frac{\hat\alpha^{-\tau-1}}{2\pi\I} \oint_{\gamma_\delta}\d v\,\frac{\theta^{B_\tau}(1-v)^{a_n-B_\tau+n-\tau}}{ v^{n-\tau - p + 1}} \frac{\fq_{u, z}(1-v)}{\fq_{u, 0}(1-v)^\fm} e^{t v} \uno{\tau<n}\right]
\end{multline}
for $1\leq k,p,n\leq N$, and we let
\begin{equation}
  W^{(N)}(p,w)=(1-w)^{-p}w^{-a_N}
\end{equation}
for $1\leq p\leq N$ and $w\in\fR_{u,z}$, we get from \eqref{eq:A} that
\begin{equation}\label{eq:A-as-UN}
  A(k,w)=U^{(N)}W^{(N)}(k,w).
\end{equation}

We want to derive a similar decomposition for $B$. 
We begin by using \eqref{eq:Pnohitcirc2} to write it as
\[ B(k, w) = \hat\alpha^{-N-1}\sum_{n=1}^{N-1}\big(\SN^{(\fm)}_{n-k+1} - \SN^{(\fm),\epi(X_0)}_{k-1,n}\big)\bP_{a_n}Q\P_{a_{n+1}}P^{>\vec a_{(n+1,N]}}_{n+1,N} R(X_0(k),w).\]
Now \eqref{eq:Q} and \eqref{def:sn-m} yield
\begin{align}
&\SN^{(\fm)}_{n-k+1}\bP_{a_n} Q (X_0(k),x) \\
&\qquad = \sum_{x' \leq a_n} \frac{\hat\alpha^{n-k+1}}{2\pi\I}\oint_{\gamma_\delta}\d v\,\frac{(1-v)^{x'-X_0(k)+n-k}}{\theta^{x'-X_0(k)}v^{n-k+1}} \frac{\fq_{u, z}(1-v)}{\fq_{u, 0}(1-v)^{\fm}} e^{t v} \frac{\hat\alpha}{2\pi\I}\oint_{\gamma_{\varrho}}\d \tilde v\,\frac{\theta^{x'-x} (1-\tilde v)^{-1}}{\tilde v^{x'-x}} \\
&\qquad = \frac{\hat\alpha^{n-k+2}}{(2\pi\I)^2}\oint_{\gamma_\delta}\d v\oint_{\gamma_{\varrho}}\d \tilde v\,\frac{(1-v)^{a_n - X_0(k)+n-k+ 1}}{\theta^{x-X_0(k)}v^{n-k+1}} \frac{\fq_{u, z}(1-v)}{\fq_{u, 0}(1-v)^{\fm}} \frac{(1-\tilde v)^{-1}}{\tilde v^{a_n-x}} \frac{e^{t v}}{1 - \tilde v - v},
\end{align}
and using $\frac{1}{1 - \tilde v - v} = \sum_{p \geq 1} \frac{v^{p-1}}{(1 - \tilde v)^{p}}$, which we may write as long as $\delta$ and $\varrho$ are small enough, and restricting the resulting sum over $p\geq1$ to $1\leq p \leq N$ as before, this expression becomes
\begin{align}
\sum_{p = 1}^{N} \frac{\hat\alpha^{n-k+2}}{(2\pi\I)^2}\oint_{\gamma_\delta}\d v\oint_{\gamma_{\varrho}}\d \tilde v\,\frac{(1-v)^{a_n - X_0(k)+n-k+ 1}}{\theta^{x-X_0(k)}v^{n-k - p+2}} \frac{\fq_{u, z}(1-v)}{\fq_{u, 0}(1-v)^{\fm}} \frac{(1-\tilde v)^{-p-1}}{\tilde v^{a_n-x}} e^{t v}.
\end{align}
By \eqref{eq:defSNepi}, $\SN^{(\fm),\epi(X_0)}_{k-1,n}\bP_{a_n} Q (X_0(k), x)$ is given by the expectation $\ee_{B_{k-1}=X_0(k)}[\,\cdot\,\uno{\tau<n}]$ of the same expression with $k-1$ and $X_0(k)$ replaced by $\tau$ and $B_\tau$.
If we now let, for $1\leq n<N$, $1\leq p\leq N$ and $w\in\cc$,
\begin{equation}\label{eq:def-Wn}
W^{(n)}(p,w) = \hat\alpha^{-N+n+1}\sum_{x>a_{n+1}} \frac{1}{2\pi\I} \oint_{\gamma_{\varrho}}\d \tilde v \frac{(1-\tilde v)^{-p-1}}{\tilde v^{a_n-x}} \sum_{y > a_N} P^{>\vec a_{(n+1,N]}}_{n+1,N}(x, y) \frac{\theta^{y-x}}{w^{y}}, 
\end{equation}
this yields
\begin{equation}\label{eq:B-as-Un}
  B=\sum_{n=1}^{N-1}U^{(n)}W^{(n)}.
\end{equation}
Putting this together with \eqref{eq:A-as-UN} we get, for $1\leq k\leq N$ and $w\in\fR_{u,z}$,
\begin{equation}
  \label{eq:ApB-as-Uns}
  (A+B)(k,w)=\sum_{n=1}^NU^{(n)}W^{(n)}(k,w).
\end{equation}

Now let
\begin{equation}
  \label{eq:Vn-def}
  V^{(n)}_{p,\ell}=\sum_{w\in\fR_{u,z}}W^{(n)}(p,w)C(w,\ell).
\end{equation}
These matrices are given explicitly as follows:
\begin{equation}\label{eq:VN}
  V^{(N)}_{p,\ell}
  =\hat\alpha^{\ell}\theta^{-X_0(\ell)} \sum_{w\in\fR_{u,z}}\frac{(1-w)^{N-\ell-p}}{w^{a_N-X_0(\ell)+N-\ell+1}}\frac{\fq_{u, 0}(w)^\fm}{\fq_{u, 0}'(w)} e^{t(w-1)}
\end{equation}
and, for $n<N$,
\begin{multline}\label{eq:Vn}
  V^{(n)}_{p,\ell}=\sum_{x >a_{n+1}} \frac{\hat\alpha^{\ell - N + n + 1}}{\twopii} \oint_{\gamma_{\varrho}}\d\tilde v\, \frac{(1-\tilde v)^{-p-1}}{\theta^{x} \tilde v^{a_n-x}} \\
\times \sum_{y > a_N} P^{>\vec a_{(n+1,N]}}_{n+1,N}(x, y)\sum_{w\in\fR_{u,z}} \frac{\theta^{y-X_0(\ell)} (1-w)^{N-\ell}}{w^{y-X_0(\ell)+N-\ell+1}} \frac{\fq_{u, 0}(w)^\fm}{\fq'_{u, 0}(w)} e^{t(w-1)}.
\end{multline}
Using this and \eqref{eq:ApB-as-Uns} in \eqref{eq:formula2-part3} gives:

\begin{lem}\label{lem:tilde-ABC-expansion}
  \begin{equation}\label{eq:tilde-ABC-expansion}
    \CK_t^{(\fm,u, z)}=\sum_{n=1}^NU^{(n)}V^{(n)}.    
  \end{equation}
\end{lem}

\subsection{Evaluation of the $u$-integral}
\label{sec:u-integral}

Recall that our goal is to pull out the singularity in $u$ out of the Fredholm determinant in \eqref{eq:TASEP-main}.
As we will see, this singularity is contained in the matrix $U^{(N)}$.
To see this, 
let $\hat U^{(N)}$ be the matrix $U^{(N)}$ with columns in reverse order.
By \eqref{eq:U-def-part3}, $U^{(N)}_{k, p} = 0$ for $p > N-k + 1$, so $\hat U^{(N)}$ is upper triangular.
Moreover, its diagonal entries are easy to compute: when $p=N-k+1$ and $n=N$, the pole at $v=0$ in the first integral in \eqref{eq:U-def-part3} is simple, while the integrand is analytic in the second one (because $\tau\geq k$ inside the expectation), so
\[\hat U^{(N)}_{k,k}=U^{(N)}_{k, N-k + 1} 
= \hat\alpha^{-k} \theta^{X_0(k)} \frac{\fq_{u, z}(1)}{\fq_{u, 0}(1)^\fm}.\]
Hence,
\begin{equation}\label{eq:det-U}
  (-1)^{\inv2N(N-1)}\det(U^{(N)})=\det (\hat U^{(N)})= \prod_{k = 1}^N U^{(N)}_{k, k} = \left( \prod_{k = 1}^N \hat\alpha^{-k} \theta^{X_0(k)} \right) \frac{\fq_{u, z}(1)^N}{\fq_{u, 0}(1)^{\fm N}}.
\end{equation}
In particular, $U^{(N)}$ is invertible so in view of Lem.~\ref{lem:tilde-ABC-expansion} we have
\begin{align}\label{eq:formula3-part2-new}
&\det(I-\CK_t^{(\fm,u, z)}) = \det\bigl(U^{(N)}\bigr) \det\!\Big((U^{(N)})^{-1}-\textstyle\sum_{n=1}^{N}(U^{(N)})^{-1}U^{(n)}V^{(n)}\Big)\\
&\;\; = (-1)^{\inv2N(N-1)} \left( \textstyle\prod_{k = 1}^N \hat\alpha^{-k} \theta^{X_0(k)} \right)\frac{\fq_{u, z}(1)^N}{\fq_{u, 0}(1)^{\fm N}}\det\!\Big((U^{(N)})^{-1}-\textstyle\sum_{n=1}^{N}(U^{(N)})^{-1}U^{(n)}V^{(n)}\Big).
\end{align}
Note that the determinants are computed on $\ell^2(\{1,\dotsc,N\})$; we will often omit this space from the subscript, and simply think of these as determinants of $N\times N$ matrices.

The above decomposition pulls out a factor $\frac{\fq_{u, z}(1)^{N}}{\fq_{u, 0}(1)^{\fm N}}$, which, remarkably, cancels exactly the prefactor appearing on the right-hand side of \eqref{eq:TASEP-main}.
Of course, the factor which we have pulled out will only be useful if the remaining determinant in \eqref{eq:formula3-part2-new} does not end up contributing something like the inverse of that factor.
The first step towards this is to prove the following result:

\begin{lem}\label{lem:UN-inv-vanishing}
All entries of the matrix $(U^{(N)})^{-1}$ are analytic and vanish at $u=1$ if $\fm\geq1$.
\end{lem}

\begin{proof}
Recall that $U^{(N)}_{k,p}=0$ if $k>N-p+1$.
For $k\leq N-p+1$ we expand $\frac{1}{\fq_{u,0}(1-v)^\fm}$ as $\frac{1}{(1-v)^{\fm(L-N)}(1-u)^{\fm N}}\sum_{j\geq0}b_j\big(\frac{v}{1-u}\big)^j$ for some real constants $b_j$, so that
\[\frac{1}{2\pi\I} \oint_{\gamma_\delta}\d v\,\frac{(1-v)^{a}}{v^{\ell+1}}\frac{\fq_{u, z}(1-v)}{\fq_{u, 0}(1-v)^\fm} e^{t v}=(1-u)^{-\fm N}\sum_{j=0}^{\ell}b_j'(1-u)^{-j}\]
for another family of constants $b_j'$.
Here we used the fact that $(1-v)^a\fq_{u,z}(1-v)e^{tv}$ is analytic in $v$, so the sum in $j$ can be truncated at $j\leq\ell$ (because, for $j>\ell$, the factor $\big(\frac{v}{1-u}\big)^j$ makes the integrand analytic at $v=0$).
Using \eqref{eq:U-def-part3}, this yields
\begin{equation}\label{eq:UN-decomp-u}
  \textstyle U^{(N)}_{k,p}=(1-u)^{-\fm N}\sum_{j=0}^{N-k-p+1}b_j''(1-u)^{-j}
\end{equation}
for yet another family of constants $b_j''$.

Now we have
\[(U^{(N)})^{-1}=\frac{1}{\det(U^{(N)})}\uptext{Cof}(U^{(N)})^{\sf T},\]
where $\uptext{Cof}(U^{(N)})$ is the cofactor matrix of $U^{(N)}$.
$\uptext{Cof}(U^{(N)})_{p,k}$ is the determinant of the minor of $U^{(N)}$ obtained by removing row $p$ and column $k$, so since $U^{(N)}_{j,\ell}=0$ if $j>N-\ell+1$ one gets directly that $\uptext{Cof}(U^{(N)})_{p,k}=0$ if $p>N-k+1$.
Similarly, for $p\leq N-k+1$ one has that $\uptext{Cof}(U^{(N)})_{p,k}$ can be written as a linear combination over permutations $(\sigma_\ell)_{\ell\neq k}$ of the set $\{1,\dotsc,N\}\setminus\{p\}$ of terms of the form $\prod_{q\neq p}U^{(N)}_{q,\sigma_q}$, and \eqref{eq:UN-decomp-u} shows that such a product has pole at $u=1$ of order at most
\[\fm N(N-1) + \textstyle\sum_{\ell\neq k}(N - \ell - \sigma_\ell+1)
=\fm N(N-1) - N + k + p - 1.\]
From \eqref{eq:det-U}, $1/\det(U^{(N)})$ has a zero at $u=1$ of order $\fm N^2$, so we conclude that, for $p\leq N-k+1$, $\uptext{Cof}(U^{(N)})_{p,k}/\det(U^{(N)})$ has a zero at $u=1$ of order at most
\[\fm N^2-\fm N(N-1) + N - k - p+1=(\fm+1)N-k-p+1.\]
So all entries of $(U^{(N)})^{-1}$ have a zero of order at least $(\fm-1)N+1$ at $u=1$.
\end{proof}

We turn now to studying the terms $(U^{(N)})^{-1}U^{(n)}V^{(n)}$ which appear inside the determinant on the right-hand side of \eqref{eq:formula3-part2-new}.
There is nothing to do in the case $n=N$, so we restrict the computation to the case $n<N$.

We begin by writing \eqref{eq:U-def-part3} as 
\[U^{(n)}_{k, p} = \sum_{m = 1}^N E_{k, m} F^{(n)}_{m, p}\]
with
\begin{align}
E_{k, m} &= \frac{\hat\alpha^{-k}}{2\pi\I}\oint_{\gamma_\delta}\!\d v\ts\frac{(1-v)^{1 - X_0(k) - k}}{\theta^{-X_0(k)}v^{m-k + 1}} e^{t v}  - \ee_{B_{k-1}=X_0(k)}\Bigl[ \frac{\hat\alpha^{-\tau-1}}{2\pi\I}\oint_{\gamma_\delta}\!\d v\ts\frac{(1-v)^{- B_{\tau} - \tau}}{\theta^{-B_{\tau}}v^{m - \tau}} e^{t v} \uno{\tau<N}\Bigr], \\
F^{(n)}_{m, p} &= \frac{1}{2\pi\I}\oint_{\gamma_\delta}\d v\,\frac{(1-v)^{a_n + n}}{v^{n - m - p + 2}} \frac{\fq_{u, z}(1-v)}{\fq_{u, 0}(1-v)^{\fm}}.
\end{align}

To see this, observe first that $F^{(n)}_{m,p}=0$ for $m>N$, so the sum can be extended to $m\geq1$.
After doing that, the above sum can be computed by calculating a geometric sum, which turns each of the two terms into a double integral with a factor $\frac{1}{v-\tilde v}$, where $\tilde v$ denotes the integration variable in $F^{(n)}$.
Here we need to choose the radius $\delta'$ of the $\tilde v$ contour to satisfy $\delta'<\delta$ so that the geometric sum is convergent.
The only singularity of each of the $v$ integrals is the pole at $v=\tilde v$, and computing the simple residue yields the formula \eqref{eq:U-def-part3} for $U^{(n)}_{k,p}$.

The above computation implies that
\begin{align}\label{eq:UandUinverse}
(U^{(N)})^{-1} U^{(n)} = (E F^{(N)})^{-1} E F^{(n)} = (F^{(N)})^{-1} F^{(n)}.
\end{align}
The second equality is justified provided that $F^{(N)}$ is invertible, but this is true, and in fact the inverse is explicit:
\begin{equation}
(F^{(N)})^{-1}_{p, m} = \frac{1}{2\pi\I}\oint_{\gamma_\delta}\d w\,\frac{(1-w)^{-a_N - N}}{w^{-N + m + p}} \frac{\fq_{u, 0}(1-w)^{\fm}}{\fq_{u, z}(1-w)}.
\end{equation}

This can be seen as a consequence of the following more general calculation using the given expression for $(F^{(N)})^{-1}_{p, m}$ and the formula for $F^{(n)}$ (which, in the case $n=N$, clearly yields $\uno{p=q}$), and which follows once again from computing geometric sums after extending the finite sum in the product to an infinite one:
\begin{align}
((F^{(N)})^{-1} F^{(n)})_{p, q}
& = \frac{1}{(2\pi\I)^2} \oint_{\gamma_\delta}\!\d v \oint_{\Gamma_{v}}\!\d w\,\frac{(1-w)^{-a_N - N}(1-v)^{a_n + n}}{w^{-N + p}v^{n - q + 1}(w-v)} \frac{\fq_{u, 0}(1-w)^{\fm}\fq_{u, z}(1-v)}{\fq_{u, z}(1-w)\fq_{u, 0}(1-v)^{\fm}}  \\
& = \frac{1}{2\pi\I} \oint_{\gamma_\delta}\d w\,\frac{(1-w)^{a_n + n -a_N - N}}{w^{n-N + p - q + 1}}.\label{eq:FandFinverse}
\end{align}
From this, \eqref{eq:Vn} and \eqref{eq:UandUinverse},  we have, for $n<N$,
\begin{multline}\label{eq:tilde-V-n-0}
\tilde V^{(n)}_{p, \ell}\coloneqq\bigl((U^{(N)})^{-1} U^{(n)} V^{(n)}\bigr)_{p, \ell}
= \sum_{q = 1}^N \sum_{x >a_{n+1}}\frac{\hat\alpha^{\ell - N + n + 1}}{\twopii[2]} \oint_{\gamma_\delta}\d v\oint_{\gamma_{\varrho}}\d \tilde v\,\frac{(1-v)^{a_n + n -a_N - N}}{v^{n-N + p - q + 1}} \\
\times \frac{(1-\tilde v)^{-q-1}}{\theta^{x}\tilde v^{a_n-x}} \sum_{y>a_N} P^{>\vec a_{(n+1,N]}}_{n+1,N}(x, y)\sum_{w\in\fR_{u,z}}\frac{\theta^{y-X_0(\ell)} (1-w)^{N-\ell}}{w^{y-X_0(\ell)+N-\ell+1}} \frac{\fq_{u, 0}(w)^\fm}{\fq'_{u, 0}(w)} e^{t(w-1)}.
\end{multline}
As in previous computations, the $\tilde v$ integral vanishes for $q>N$, so we may extend the sum to $q\geq1$.
The factors involving $q$ inside the integral now yield a series of the form $\sum_{q\geq1}\frac{v^{q-1}}{(1-\tilde v)^{q}}=\sum_{x'\leq a_n}\frac{\tilde v^{a_n-x'}}{(1-v)^{a_n-x'+1}}$ (which are convergent if $\delta$ and $\varrho$ are small enough).
Then
\begin{align}
  \tilde V^{(n)}_{p,\ell}&=\sum_{x' \leq a_n} \sum_{x >a_{n+1}}\frac{\hat\alpha^{\ell - N + n + 1}}{\twopii[3]} \oint_{\gamma_\delta}\d v\,\frac{(1-v)^{x'- a_N + n - N - 1}}{v^{n-N + p}}\oint_{\gamma_{\varrho}}\d \tilde v\, \frac{\tilde v^{x-x'}}{\theta^{x}(1-\tilde v)}\\
&\hspace{1.5cm} \times  \sum_{y>a_N} P^{>\vec a_{(n+1,N]}}_{n+1,N}(x, y)\sum_{w\in\fR_{u,z}}\frac{\theta^{y-X_0(\ell)} (1-w)^{N-\ell}}{w^{y-X_0(\ell)+N-\ell+1}} \frac{\fq_{u, 0}(w)^\fm}{\fq'_{u, 0}(w)} e^{t(w-1)}\\
&=\frac{\hat\alpha^{\ell-p}}{\theta^{a_N+p}}\sum_{x' \leq a_n} \sum_{x >a_{n+1}}\mQ^{(n-N+p)}(a_N+p,x')Q(x',x)\sum_{y>a_N} P^{>\vec a_{(n+1,N]}}_{n+1,N}(x, y)\\
&\hspace{3cm} \times  \sum_{w\in\fR_{u,z}}\frac{\theta^{y-X_0(\ell)} (1-w)^{N-\ell}}{w^{y-X_0(\ell)+N-\ell+1}} \frac{\fq_{u, 0}(w)^\fm}{\fq'_{u, 0}(w)} e^{t(w-1)},
\end{align}
where the last equality follows from the integral formulas \eqref{eq:Q} and \eqref{eq:Q-bar-new} for $Q$ and $\mQ^{(n-N + p)}$.
Using \eqref{eq:Pnohitcirc2}, the double sum on the third line above equals $\mQ^{(n-N + p)} \bar \chi_{a_n} P^{>\vec a_{(n,N]}}_{n,N}(a_N+p, y)$.
If we now let
\begin{equation}\label{eq:tau-st}
  \tau^* = \min\{m \geq 0 : B^*_m \leq a_{N - m}\},
\end{equation}
then $\bP_{a_{n}}P^{>\vec a_{(n,N]}}_{n,N}(x,y)=\pp_{B^*_{0} = y} (\tau^* = N - n, B^*_{\tau^*} = x)$, so
\begin{equation}\label{eq:mQP-hit-star}
  \mQ^{(n-N + p)} \bar \chi_{a_n} Q \P_{a_{n+1}} P^{>\vec a_{(n+1,N]}}_{n+1,N}(z, y)=\ee_{B^*_{0} = y} \bigl[ \bigl(\mQ^{(p - \tau^*)}\bigr)^* (B^*_{\tau^*}, z) \uno{\tau^* = N - n} \bigr].
\end{equation}
Using this in the last formula for $\tilde V^{(n)}$, recalling that $\tilde V^{(n)}$ stands for $(U^{(N)})^{-1}U^{(n)}V^{(n)}$ and summing over $n$, the above computations lead to:

\begin{lem}\label{lem:barV-bar}
  Let
  \begin{equation}\label{eq:tilde-V-p}
    \tilde V^{(<N)}=\sum_{n=1}^{N-1}(U^{(N)})^{-1}U^{(n)}V^{(n)}.
  \end{equation}
  Then
  \begin{multline}\label{eq:barV-bar}
    \tilde V^{(<N)}_{p,\ell}
    =\sum_{y > a_N} \ee_{B^*_{0} = y} \bigl[ \bigl(\mQ^{(p - \tau^*)}\bigr)^* (B^*_{\tau^*}, a_N + p) \uno{\tau^* < N} \bigr] \\
    \times \hat\alpha^{\ell - p}\sum_{w\in\fR_{u,z}}\frac{\theta^{y-X_0(\ell) - a_N - p} (1-w)^{N-\ell}}{w^{y-X_0(\ell)+N-\ell+1}} \frac{\fq_{u, 0}(w)^\fm}{\fq'_{u, 0}(w)} e^{t(w-1)}.
  \end{multline}
\end{lem}

We can finally evaluate the $u$ integral in our formula for the TASEP finite dimensional distributions.
Indeed, using \eqref{eq:formula3-part2-new} and \eqref{eq:tilde-V-p} in \eqref{eq:TASEP-main} leads to 
\begin{multline}
\pp \bigl(X_t > \vec a \bigr) = \frac{(-1)^{N(N-1)/2}}{(2 \pi \I)^2} \oint_{\gamma_\delta} \frac{\d z}{z^{(\fm-1)NL+1}} \oint_{1 + \gamma_{\delta'}} \frac{\d u}{u-1}  \left( \prod_{k = 1}^N \hat\alpha^{-k} \theta^{X_0(k)} \right) \\
\times \det\!\left((U^{(N)})^{-1}-V^{(N)} - \tilde V^{(<N)}\right).
\end{multline}
Lem.~\ref{lem:UN-inv-vanishing} shows that the entries of $(U^{(N)})^{-1} $ are analytic and vanish at $u=1$, and we will see next that $V^{(N)}$ and $\tilde V^{(<N)}$ are also analytic at $u=1$.
Hence the $u$ integral can be computed as a simple residue at $u=1$, giving (for large enough $\fm$)
\begin{equation}\label{eq:formula8-part1}
\pp \bigl(X_t > \vec a \bigr) = \frac{(-1)^{N(N+1)/2}}{\twopii} \oint_{\gamma_\delta} \frac{\d z}{z^{(\fm-1)NL+1}} \left( \prod_{k = 1}^N \hat\alpha^{-k} \theta^{X_0(k)} \right)\det\!\left(V^{(N)} + \tilde V^{(<N)}\right)\!\Big|_{u=1}.
\end{equation}

To see that $V^{(N)}$ is analytic at $u=1$ we rewrite \eqref{eq:VN}, for large enough $\fm$, as
\begin{equation}
  V^{(N)}_{p,\ell}
  =\frac{\hat\alpha^{\ell}\theta^{-X_0(\ell)}}{\twopii}\left[\oint_{\gamma_R}\d w-\oint_{1+\gamma_{\delta'}}\d w\right]\frac{(1-w)^{N-\ell-p}}{w^{a_N-X_0(\ell)+N-\ell+1}}\frac{\fq_{u, 0}(w)^\fm}{\fq_{u, 0}(w)} e^{t(w-1)},
\end{equation}
where the radius $R$ is large enough so that the contour $\gamma_{R}$ contains all the poles in $\fR_{u,z}$, as well as $1$ (recall that for small $z$, $\fR_{u,z}$ contains roots near $u$, which in turn is close to $1$), and the radius $\delta'>0$ is small enough so that $1+\gamma_{\delta'}$ contains only the pole at $w=1$ (present only when $\ell+p>N$).
To see this, note that when $\fm$ is large the integrand does not have singularities at $w=0$ or $w=u$, and hence the difference of the two integrals recovers precisely the (simple) residues at the Bethe roots, giving \eqref{eq:VN}.
The right-hand side of this expression is clearly analytic at $u=1$, as desired.
For $\tilde V^{(<N)}$ we proceed in the same way, writing the sum over Bethe roots in \eqref{eq:barV-bar} as a difference of the same two contour integrals, provided that we check that the integrand does not have a singularity at $w=0$ for large $\fm$.
To see this, note that the walk $(B^*_m)_{m\geq0}$ takes strictly positive steps, and since $B^*_{\tau^*}\leq a_{N-\tau}$, the expectation in the first line of \eqref{eq:barV-bar} vanishes unless $y\leq a_{N-k}+k$ for some $0\leq k<N$.
This means that the variable $y$ in the above sum is effectively bounded above, so factor $\fq_{u,0}(w)^\fm$ removes the pole at $w=0$ if $\fm$ is large.
The resulting expression is again clearly analytic at $u=1$.
This finishes proving that $V^{(N)}$ and $\tilde V^{(<N)}$ are analytic at $u=1$, so \eqref{eq:formula8-part1} holds.

In \eqref{eq:formula8-part1} we are still left with what looks like a problematic factor of $\inv{z^{(\fm-1)NL+1}}$ in the $z$ integral.
But at this stage it is easy to simplify the expression into one which makes it apparent that the singularity at $z=0$ is actually a simple pole.
To this end, it is convenient  to define matrices $\bar V^{(N)}$ and $\bar V^{(<N)}$ as follows:
\begin{align}\label{eq:barVN}
\bar V^{(N)}_{p, \ell} &= \hat\alpha^{-\ell} \theta^{X_0(\ell)} z^{-(\fm-1) L} (V^{(N)}\big|_{u = 1})_{N-p+1, \ell}
= \sum_{w \in \fR_{z}} \frac{(1-w)^{p-\ell-1}}{w^{a_N-X_0(\ell)+N-\ell+1}} \frac{\fq_{0}(w)}{\fq'_{0}(w)} e^{t(w-1)},\qquad\\
\bar V^{(<N)}_{p, \ell} &= \hat\alpha^{-\ell} \theta^{X_0(\ell)} z^{-(\fm-1) L} (\tilde V^{(<N)}\big|_{u = 1})_{N-p+1, \ell}\\
&= \frac{\hat\alpha^{p - N-1}}{\theta^{a_N + N -p + 1}} \sum_{y > a_N} \ee_{B^*_{0} = y} \bigl[ \bigl(\mQ^{(N-p+1 - \tau^*)}\bigr)^* (B^*_{\tau^*}, a_N + N-p + 1) \uno{\tau^* < N} \bigr] \label{eq:barVn}\\
&\hspace{7.5cm} \times \sum_{w \in \fR_{z}} \frac{\theta^{y} (1-w)^{N-\ell}}{w^{y-X_0(\ell)+N-\ell+1}} \frac{\fq_{0}(w)}{\fq'_{0}(w)} e^{t(w-1)}, 
\end{align}
where the explicit formulas come from the expressions in \eqref{eq:VN} and Lem.~\ref{lem:barV-bar} for $V^{(N)}$ and $\tilde V^{(<N)}$ after using, crucially, the identity $\fq_{0}(w)^{\fm-1} = z^{(\fm - 1) L}$ for $w\in\fR_{z}$.
Let also
\begin{equation}\label{eq:barV}
\bar V = \bar V^{(N)}+\bar V^{(<N)}.
\end{equation}
Using these definitions in \eqref{eq:formula8-part1} leads directly (after accounting for the reversal in the row order in the definition of $\bar V$) to:

\begin{prop}\label{prop:formula8-part2}
\begin{equation}\label{eq:formula8-part2}
\pp \bigl(X_t > \vec a \bigr) = \frac{(-1)^{N}}{\twopii} \oint_{\gamma_\delta} \frac{\d z}{z} \det\!\left(\bar V\right).
\end{equation}
\end{prop}

Note that the right-hand side of \eqref{eq:formula8-part2} does not depend on $\fm$ anymore. Note also that the integrand is analytic in $0<|z|<1$ so, in particular, at this stage $\delta$ can take any value in $(0,1)$.

Our next goal is to write the determinant in \eqref{eq:formula8-part2} as a Fredholm determinant.

\subsection{Decomposition of the Bethe roots}\label{sec:splitting}

The definition \eqref{eq:q-u} of the Bethe polynomial $\fq_{z}$ suggests that we can decompose the set of Bethe roots as $\fR_{z} = \fR^-_{z} \cup \fR^+_{z}$, where:
\begin{itemize}
  \item The two sets $\fR^-_{z}$ and $\fR^+_{z}$ do not intersect.
  \item $\fR^-_{z}$ contains $L-N$ elements, which converge to $0$ as $z\to0$.
  \item $\fR^+_{z}$ contains $N$ elements, which converge to $1$ as $z\to0$.
\end{itemize}
Indeed, assuming that $0<|z|<\fr$, with $\fr=(1-\rho)^{1-\rho}\rho^\rho$ as in \eqref{eq:fr}, Lem.~\ref{lem:q-u_roots} ensures that the roots are distinct, and Prop.~\ref{prop:bethe-geometry}\ref{it:bethe-geometry-1} implies that they split as $\fR^\pm_z=\{w\in\fR_z\!:\pm(\Re w-1+\rho)>0\}$ which, by continuity in $z$, have the stated number of elements.

Using this decomposition of the Bethe roots, we may split the Bethe polynomial as
\begin{equation}\label{eq:bethe-split}
  \fq_{z}(v)=\fq^+_z(v)\fq^-_z(v)\qquad\uptext{with}\quad\fq^\pm_z(v)=\prod_{w\in\fR^\pm_z}(v-w).
\end{equation}
We may also split the kernel $\bar V$ as
\begin{equation}
  \bar V=\bar V^++\bar V^-\label{eq:bar-V-Vp-Vm}
\end{equation}
with $\bar V^+$ and $\bar V^-$ coming from \eqref{eq:barV} and the expressions \eqref{eq:barVN} and \eqref{eq:barVn} with the sums over Bethe roots restricted to either $\fR^+_{z}$ or $\fR^-_{z}$.

Now we decompose $\bar V^\pm$ as follows:
\begin{equation}\label{eq:bar-V-as-Vs}
\bar V^\pm_{p, \ell} = \sum_{w \in \fR^\pm_{z}} \bar G(p, w) \bar H(w, \ell)
\end{equation}
with
\begin{align}\label{eq:bar-V1}
\bar G(p, w) &= \frac{\fq_{0}(w)}{\fq'_{0}(w)}e^{t(w-1)}\Biggl[\frac{(1-w)^{p - N-1}}{w^{a_N}} \\
&\hspace{0.75cm} + \frac{\hat\alpha^{p - N-1}}{\theta^{a_N + N -p + 1}} \sum_{y > a_N} \ee_{B^*_{0} = y} \Bigl[ \bigl(\mQ^{(N-p+1 - \tau^*)}\bigr)^* (B^*_{\tau^*}, a_N + N-p+1) \uno{\tau^* < N} \Bigr]\frac{\theta^{y}}{w^{y}} \Biggr], \\
\bar H(w, \ell) &= \frac{(1-w)^{N-\ell}}{w^{-X_0(\ell)+N-\ell+1}}. \label{eq:barV-2}
\end{align}
If we enumerate the elements $w^+ \in \fR^+_{z}$ as $\{w_1^+,\dotsc,w_N^+\}$ and write $\bar G^+_{p,i} = \bar G(p, w^+_i)$ and 
\begin{equation}\label{eq:Hp}
  \bar H^+_{i,p} = \bar H(w^+_i,p)
\end{equation}
for $1 \leq p,i \leq N$, 
then \eqref{eq:bar-V-as-Vs} gives
\begin{equation}
  \label{eq:bar-V-as-GDG}
  \bar V^+=\bar G^+\bar H^+.
\end{equation}
On the other hand, using \eqref{eq:Q-bar-new} we can write 
\begin{equation}\label{eq:bar-G-P-S}
  \bar G^+=(P-S)D
\end{equation}
with
\begin{align}
   P_{p,i} &= \frac{(1-w^+_i)^{p - N-1}}{(w^+_i)^{a_N}},\label{eq:def-P}\\
   S_{p,i} &= \sum_{y > a_N} \ee_{B^*_{0} = y} \biggl[ \frac{\hat\alpha^{- \tau^*}}{2\pi\I}\oint_{1+\gamma_{\varrho}}\d v\,\frac{(1-v)^{-N+p-1 + \tau^*}}{\theta^{B^*_{\tau^*}} v^{a_N -B^*_{\tau^*} + \tau^*+1}} \uno{\tau^* < N} \biggr] \frac{\theta^{y}}{(w^+_i)^{y}},\\
   D_{p,i}&=\frac{\fq_{0}(w^+_i)}{\fq'_{0}(w^+_i)}e^{t(w^+_i-1)}\uno{p=i}.\label{eq:def-D}
\end{align}

Now let $L_i^{+}$ be the Lagrange interpolation polynomial satisfying $L_i^{+}(1-w^+_i) = 1$ and $L_i^{+}(1-w^+_j) = 0$ for $j \neq i$; explicitly,
\begin{equation}\label{eq:L-P-formula}
L_i^{+}(x) = \prod_{j \neq i} \frac{1 - x - w^+_j}{w^+_i - w^+_j} = \frac{\fq^+_{z}(1-x)}{(1 - x - w^+_i) (\fq^+_{z})'(w^+_i)}.
\end{equation}

\begin{lem}\label{lem:lagrange}
  The matrix $P$ is invertible, and its inverse satisfies
  \begin{equation}\label{eq:L-P}
    \sum_{p = 1}^{N} P^{-1}_{i, p} x^{p-1}=(w_i^+)^{a_N}(1-w_i^+)^NL_i^{+}(x).
  \end{equation}
  Moreover, 
  \begin{equation}
    \det(P)=\prod_{i=1}^N (w^+_i)^{-a_N} (1-w^+_i)^{- N}\prod_{1 \leq i < j \leq N} (w^+_i-w^+_j).\label{eq:detP}
  \end{equation}
\end{lem}

\begin{proof}
  Write $P_{i, p} = (w^+_p)^{-a_N} (1-w^+_p)^{- N}W_{i, p}$ with $W_{i, p} = (1-w^+_p)^{i -1}$.
  $W$ is a Vandermonde matrix, so $\det(W)=\prod_{1 \leq i < j \leq N} (w^+_i-w^+_j)$.
  This yields the desired formula for $\det(P)$.
  Moreover, $\det(W)\neq0$, so $W$ is invertible and its inverse, being an inverse Vandermonde matrix, satisfies $L_i^{+}(x) = \sum_{p = 1}^{N} W^{-1}_{i,p} x^{p-1}$.
  Since $P^{-1}_{i, p}=(w_i^+)^{a_N}(1-w_i^+)^NW^{-1}_{i, p}$, the formula for $P^{-1}$ follows.
\end{proof}

Using \eqref{eq:L-P} and the definition of $S$ we get
\begin{equation}
(P^{-1} S)_{i, j} = \frac{(1-w^+_i)^{N}}{(w^+_i)^{-a_N}}\!\sum_{y > a_N}\! \ee_{B^*_{0} = y} \biggl[ \frac{\hat\alpha^{- \tau^*}}{2\pi\I}\oint_{1+\gamma_\varrho}\!\!\!\!\d v\,\frac{(1-v)^{-N + \tau^*}}{\theta^{B^*_{\tau^*}} v^{a_N -B^*_{\tau^*} + \tau^*+1}} L_i^{+}(1-v) \uno{\tau^* < N} \biggr]\frac{\theta^{y}}{(w^+_j)^{y}}.\label{eq:P-inverse-S}
\end{equation}
And \eqref{eq:bar-V-Vp-Vm} together with \eqref{eq:bar-V-as-GDG} and \eqref{eq:detP} yields
\[\det(\bar V)=\det\!\big((P-S)D\bar H^++\bar V^-\big)
    =\det(PD)\det\!\big(\bar H^+-D^{-1}P^{-1}SD\bar H^++D^{-1}P^{-1}\bar V^-\big).\]
In the next subsection we study the matrix $\bar H^+$ through the so-called Grothendieck polynomials, which will lead to expressions for its determinant and its inverse.
From now on we restrict to those $z$ for which
\begin{equation}\label{eq:bar-G-2-p-is-inv}
  \bar H^+\;\;\uptext{is invertible}
\end{equation}
(which holds for all small enough $|z|$ by Cor.~\ref{cor:Hplus-inv}).
Thanks to this, we may write the last identity as
\begin{equation}\label{eq:det-barV-part2}
\begin{aligned}
  \det(\bar V)&=\det(P)\det(D)\det(\bar H^+)\det\!\big(I-D^{-1}P^{-1}SD+D^{-1}P^{-1}\bar V^-(\bar H^+)^{-1}\big)\\
  &=\det(P)\det(D)\det(\bar H^+)\det\!\big(I-P^{-1}S+P^{-1}\bar V^-(\bar H^+)^{-1}D^{-1}\big),
\end{aligned}
\end{equation}
where in the second equality we used the cyclic property of the determinant.
This leads finally to:

\begin{prop}\label{prop:multipoint-formula}
We have 
\begin{multline}
\pp \bigl(X_t > \vec a \bigr) = \frac{(-1)^{N}}{2 \pi \I} \oint_{\gamma_\delta} \frac{\d z}{z}\prod_{1 \leq i < j \leq N} (w^+_i-w^+_j) \prod_{w^+ \in \fR^+_{z}} \frac{(w^+)^{-a_N}}{(1-w^+)^{N}} \frac{\fq_{0}(w^+)}{\fq'_{0}(w^+)} e^{t(w^+-1)} \\
\times \det (\bar H^+) \det (I - K)_{\ell^2(\fR_z)}, \label{eq:multipoint-formula}
\end{multline}
where $\delta\in(0,\fr)$ is such that \eqref{eq:bar-G-2-p-is-inv} holds for all $|z|=\delta$, where $\bar H$ is defined in \eqref{eq:Hp}, and the kernel $K$ is defined as follows: 
\begin{multline}\label{eq:Kpp}
K(w^+, \tilde w^+) = -(w^+)^{a_N}(1-w^+)^{N}\!\!\sum_{y > a_N}\! \ee_{B^*_{0} = y} \biggl[ \frac{\hat\alpha^{- \tau^*}}{2\pi\I}\oint_{1+\gamma_\varrho}\!\!\!\!\d v\,\frac{(1-v)^{-N + \tau^*}}{\theta^{B^*_{\tau^*}} v^{a_N -B^*_{\tau^*} + \tau^*+1}} \\
\times\frac{\fq^+_{z}(v)}{(w^+\tsm -\tsm v) (\fq^+_{z})'(w^+)} \uno{\tau^* < N} \biggr] \frac{\theta^{y}}{(\tilde w^+)^{y}}
\end{multline}
for $w^+, \tilde w^+ \in \fR_z^+$,
\begin{align}\label{eq:Kpm}
  &K(w^+,\tilde w^-)=(w^+)^{a_N}(1-w^+)^{N}\Bigg(\frac{(1-\tilde w^-)^{-N}}{(\tilde w^-)^{a_N}}\frac{\fq^+_z(\tilde w^-)}{(w^+-\tilde w^-)(\fq^+_z)'(w^+)} \\
    &\qquad- \sum_{y > a_N} \ee_{B^*_{0} = y} \biggl[\frac{\hat\alpha^{- \tau^*}\theta^{-B^*_{\tau^*}}}{\twopii}\oint_{\Gamma_{1}}\d v\,\frac{(1-v)^{\tau^*-N}}{v^{a_N -B^*_{\tau^*} + \tau^*+1}} \frac{\fq^+_z(v)}{(w^+-v)(\fq^+_z)'(w^+)}\uno{\tau^* < N} \biggr]\frac{\theta^{y}}{(\tilde w^-)^{y}}\Bigg)
\end{align}
for $w^+ \in \fR_z^+$ and $\tilde w^- \in \fR_z^-$,
\begin{equation}\label{eq:Kmp-pre}
  K(w^-,\tilde w^+)=\sum_{\ell=1}^N\frac{(1-w^-)^{N-\ell}}{(w^-)^{-X_0(\ell)+N-\ell+1}}(\bar H^{+})^{-1}(\ell,\tilde w^+)\frac{\fq_{0}'(\tilde w^+)}{\fq'_{0}(w^-)}e^{t(w^--\tilde w^+)}
\end{equation}
for $w^- \in \fR_z^-$ and $\tilde w^+ \in \fR_z^+$, with $(\bar H^{+})^{-1}(\ell,\tilde w^+)$ standing for $(\bar H^{+})^{-1}_{\ell,j}$ with $j$ so that $\tilde w^+=w^+_j$, and
\[
K(w^-, \tilde w^-) = 0
\]
for $w^-, \tilde w^- \in \fR_z^-$.
\end{prop}

\begin{proof}
  Using \eqref{eq:det-barV-part2} in the formula from Prop.~\ref{prop:formula8-part2}, the product on the first line of \eqref{eq:multipoint-formula} comes from the factor $\det(P)\det(D)$ thanks to \eqref{eq:detP} and the definition of $D$.
  So all we need to prove is that
  \begin{equation}\label{eq:det-bar-V-part65}
    \det\!\big(I-P^{-1}S+P^{-1}\bar V^-(\bar H^+)^{-1}D^{-1}\big)=\det (I - K)_{\ell^2(\fR_z)}.
  \end{equation}

  To prove \eqref{eq:det-bar-V-part65} we note that we can think of $P^{-1}S$ and $P^{-1}\bar V^-(\bar H^+)^{-1}D^{-1}$ as kernels acting on $\ell^{2}(\fR^+_z)$, under the identifications
  \begin{align}
    P^{-1}S(w^+_i,w^+_j)\quad&\longleftrightarrow\quad(P^{-1}S)_{i,j}\quad\uptext{as given in \eqref{eq:P-inverse-S}},\\
    P^{-1}
    \bar V^-(\bar H^+)^{-1}D^{-1}(w^+_i,w^+_j)\quad&\longleftrightarrow\quad(P^{-1}\bar V^-(\bar H^+)^{-1}D^{-1})_{i,j}\\
    &\hspace{1in}\uptext{as given in \eqref{eq:bar-V-as-Vs}, \eqref{eq:Hp}, \eqref{eq:def-P}, and \eqref{eq:def-D}}.
  \end{align}
  Now \eqref{eq:bar-V-as-Vs} and \eqref{eq:Q-bar-new} together with Lemma \ref{lem:lagrange} yield
  \begin{align}
    (P^{-1}\bar{V}^-)_{i,\ell}&=\sum_{w^- \in \fR^-_{z}}(w_i^+)^{a_N}(1-w_i^+)^{N}\frac{(1-w^-)^{N-\ell}}{(w^-)^{-X_0(\ell)+N-\ell+1}}\frac{\fq_{0}(w^-)}{\fq'_{0}(w^-)} e^{t(w^--1)}\\
    &\quad\times\Bigg(\frac{(1-w^-)^{-N}}{(w^-)^{a_N}} L_i^+(1-w^-) \\
    &\qquad - \sum_{y > a_N} \ee_{B^*_{0} = y} \biggl[ \frac{\hat\alpha^{- \tau^*}\theta^{-B^*_{\tau^*}}}{\twopii}\oint_{\Gamma_{1}}\d w\,\frac{(1-w)^{\tau^*-N}}{w^{a_N -B^*_{\tau^*} + \tau^*+1}} L_i^+(1-w)\uno{\tau^* < N} \biggr]\frac{\theta^{y}}{(w^-)^{y}}\Bigg)
  \end{align}
  Recalling that $L_i^+(1-w)=\frac{\fq^+_z(w)}{(w-w_i^+)(\fq^+_0)'(w_i^+)}$, we may express the term $P^{-1}\bar V^-(\bar H^+)^{-1}D^{-1}$ as
  \[P^{-1}\bar V^-(\bar H^+)^{-1}D^{-1}(w^+_i,w^+_j)=\sum_{w^-\in\fR^-_z}K_{\shp \shm}(w^+_i,w^-)K_{\shm\shp}(w^-,w^+_j)\]
  where $K_{\shp\shm}$ and $K_{\shm\shp}$ are given by the right-hand sides of \eqref{eq:Kpm} and \eqref{eq:Kmp-pre} (after noticing that, since $\fq_0(w^-)=\fq_0(w_j^+)=z^L$, the ratio $\frac{\fq_{0}(w^-)}{\fq'_{0}(w^-)}\frac{\fq_{0}'(w_j^+)}{\fq_{0}(w_j^+)}$ appearing in $K_{\shm\shp}$ simplifies to $\frac{\fq_{0}'(w_j^+)}{\fq'_{0}(w^-)}$).
  Thus if we additionally denote $P^{-1}S$ by $K_{\shp\shp}$, which by \eqref{eq:P-inverse-S} and \eqref{eq:L-P-formula} is given by the right-hand side of \eqref{eq:Kpp}, then the left-hand side of \eqref{eq:det-bar-V-part65} can be written as
  \[\det(I-K_{\shp\shp}+K_{\shp \shm}K_{\shm\shp})=\det (I - K)_{\ell^2(\fR_z)}\]
  by Schur's formula, finishing the proof.
\end{proof}

Now, we are going to write the determinant and inverse of the matrix $\bar H^+$, appearing in \eqref{eq:multipoint-formula} and \eqref{eq:Kmp-pre}, in a different form.

\subsection{Expression in terms of Grothendieck polynomials}

Given $\lambda=(\lambda_1,\dotsc,\lambda_N)$ with $\lambda_1 \geq \lambda_2 \geq \dotsm \geq \lambda_N \geq 0$ and an arbitrary set of variables $u= (u_1, \ldots, u_N)\in\cc^N$, we introduce the Grothendieck\footnote{The Grothendieck polynomials were introduced in \cite{LascouxSchutzenberger} as polynomial representatives of the Schubert classes in the $K$-theory of the flag variety; in the Grassmannian case they are symmetric polynomials indexed by partitions, which deform the Schur polynomials. Motegi and Sakai \cite{MR3100873} showed that the Bethe wavefunctions of TASEP are given by these polynomials, together with a second family $\overline G_\lambda(u;\beta)$, which they call dual Grothendieck polynomials. This ``dual'' family, with $\beta=-1$, is the one that appears in \eqref{eq:Grothendieck-dual}. However, since the family $G_\lambda$ plays no role in this paper, we refer to $\overline G_\lambda$ simply as Grothendieck polynomials. They should not be confused with the dual stable Grothendieck polynomials $g_\lambda$ of \cite{LamPylyavskyy}, which are also often called dual Grothendieck polynomials.} polynomial \cite{MR3100873}
\begin{equation}\label{eq:Grothendieck-dual}
\overline{G}_\lambda(u) = \frac{\det\bigl[ u_j^{\lambda_i + N - i} (1 - u_j^{-1})^{1-i} \bigr]_{1 \leq i, j \leq N}}{\prod_{1 \leq i < j \leq N} (u_i - u_j)}
\end{equation}
(extended by continuity to equal $u_i$'s).
The following property of $\overline{G}_\lambda(u)$ will be important in what follows:

\begin{prop}\label{prop:groth-pos}
  Given $\lambda_1 \geq \lambda_2 \geq \dotsm \geq \lambda_N \geq 0$, there is an $\eta>0$ so that if $|u_i-1|<\eta$ for each $i=1,\dotsc,N$, then
  \[\overline{G}_\lambda(u)\neq0.\]
\end{prop}

\begin{proof}
  Let
  \[F_\lambda(u)=\bigg(\prod_{i=1}^N(1-u_i)^{N-1}\bigg)\overline{G}_\lambda(u^{-1})=\frac{\det\bigl[ u_j^{i-\lambda_i-1} (1 - u_j)^{N-i} \bigr]_{1 \leq i, j \leq N}}{\prod_{1 \leq i < j \leq N} (u_j - u_i)},\]
where $\overline{G}_\lambda(u^{-1})$ stands for $\overline{G}_\lambda(u_1^{-1},\dotsc,u_N^{-1})$. 
  This function is continuous near $u=(1,\dotsc,1)$, and \cite[Eqn.~6.11]{MR3100873} tells us that
  \[F_\lambda(1,\dotsc,1)=1\]
  for any $\lambda_1 \geq \lambda_2 \geq \dotsm \geq \lambda_N \geq 0$.
  The result clearly follows from these facts.
\end{proof}

In all that follows we write, for $\ell\in\{1,\dotsc,N\}$,
\begin{equation}\label{eq:lambdas}
  \lambda_\ell = X_0(\ell) - X_0(N) + \ell - N.
\end{equation}
Note that $\lambda_1 \geq \lambda_2 \geq \cdots \geq \lambda_N = 0$.
Let also
\begin{equation}\label{eq:fell}
  \ff_\ell(w) = w^{\lambda_\ell + N - 1} (w-1)^{1-\ell} = w^{\lambda_\ell + N - \ell} (1-w^{-1})^{1-\ell}.
\end{equation}
Then the kernel $\bar H$ from \eqref{eq:barV-2} can be expressed as
\begin{equation}\label{eq:S-decomposition}
\bar H(w,\ell) = (-1)^{\ell - 1} \frac{(1 - w)^{N-1}}{w^{N-X_0(N)}} \ff_\ell(w),
\end{equation}
and thus the matrix $\bar H^+$ defined in \eqref{eq:Hp} satisfies

\begin{align}
\det (\bar H^+) &= \left( \prod_{i=1}^N (-1)^{i - 1} \frac{(1 - w^+_i)^{N-1}}{(w^+_i)^{N-X_0(N)}} \right) \det(\ff_\ell(w^+_i))_{1 \leq i, \ell \leq N} \\
&= \left( \prod_{i=1}^N (-1)^{i - 1} \frac{(1 - w^+_i)^{N-1}}{(w^+_i)^{N-X_0(N)}} \right) \left(\prod_{1 \leq i < j \leq N} (w^+_i - w^+_j)\right) \overline{G}_\lambda(\fR^+_{z}),\label{eq:detbarH}
\end{align}
identifying $\fR^+_{z}$ with $(w_1^+,\dotsc,w_N^+)$.
As a consequence of this and Prop.~\ref{prop:groth-pos}, and since the positive Bethe roots in $\fR^+$ tend to $1$ as $z\to0$, we get:

\begin{cor}\label{cor:Hplus-inv}
  Given $\lambda_1 \geq \lambda_2 \geq \cdots \geq \lambda_N$, $\overline{G}_\lambda(\fR^+_{z})\neq0$ for all $|z|<\delta$ and small enough $\delta$.
  Consequently, $\det(\bar H^+)\neq0$ for such $z$.
\end{cor}

In what follows, for our given choice of $\lambda_i$'s in \eqref{eq:lambdas}, we assume that $\delta\in(0,\fr)$ is such that
\begin{equation}\label{eq:delta-assum}
\overline{G}_\lambda(\fR^+_{z})\neq0\qquad\text{for all } |z|=\delta.
\end{equation}
Cor.~\ref{cor:Hplus-inv} ensures that this holds for all small enough $\delta$. 

We first rewrite $K(w^-,\tilde w^+)$ for $w^-\in\fR^-_{z}$ and $\tilde w^+\in\fR^+_{z}$.
The kernel is given by the right-hand side of \eqref{eq:Kmp-pre}, which involves computing the sum
\begin{equation}\label{eq:sum-H-plus}
  \sum_{\ell=1}^N\frac{(1-w^-)^{N-\ell}}{(w^-)^{-X_0(\ell)+N-\ell+1}}(\bar H^{+})^{-1}_{\ell,j},
\end{equation}
after identifying $\tilde w^+$ with the labeled Bethe root $w^+_j$.
Now define an $N\times N$ matrix $F$ given by $F_{j,\ell}=\ff_\ell(w_j^+)$ so that, in view of \eqref{eq:S-decomposition},
$\bar H_{j,\ell}=(-1)^{\ell-1}\frac{(1-w_j^+)^{N-1}}{(w_j^+)^{N-X_0(N)}}F_{j,\ell}$,
and note, as in \eqref{eq:detbarH}, that $\det(F)=\overline{G}_\lambda(\fR^+_{z})\prod_{1 \leq i < j \leq N} (w^+_i - w^+_j)$.
In particular, $F$ is invertible for $|z|=\delta$ with $\delta$ as in \eqref{eq:delta-assum} (which, thanks to Prop.~\ref{prop:groth-pos}, holds for small $\delta$).
Then, in view of \eqref{eq:S-decomposition}, the sum in \eqref{eq:sum-H-plus} equals
\begin{align}
  \sum_{\ell=1}^N\frac{(-1)^{\ell-1}(1-w^-)^{N-\ell}}{(w^-)^{-X_0(\ell)+N-\ell+1}}F^{-1}_{\ell,j}\frac{(w_j^+)^{N-X_0(N)}}{(1-w_j^+)^N}&=\sum_{\ell=1}^N\frac{(1-w^-)^{N-1}}{(w^-)^{-X_0(N)+N}}\ff_\ell(w^-)F^{-1}_{\ell,j}\frac{(w_j^+)^{N-X_0(N)}}{(1-w_j^+)^{N-1}}\\
  &=\mathfrak{l}_j(w^-)\frac{(1-w^-)^{N-1}}{(w^-)^{-X_0(N)+N}}\frac{(w_j^+)^{N-X_0(N)}}{(1-w_j^+)^{N-1}},
\end{align}
where in the first equality we used \eqref{eq:fell}, and where
$\mathfrak{l}_j(w)=\sum_{\ell=1}^N\ff_\ell(w)F^{-1}_{\ell,j}$.
We can think of $(\mathfrak{l}_1,\dotsc,\mathfrak{l}_N)$ as the solution of the linear system $\sum_{j = 1}^{N} \mathfrak{l}_{j}(w) F_{j, \ell} = \ff_\ell(w)$, so Cramer's rule yields the formula (here both determinants are computed over $i,\ell=1,\dotsc,N$)
\begin{equation}
\mathfrak{l}_{j}(w) = \frac{\det(\ff_\ell(w^+_i)) \big|_{w^+_j \to w}}{\det(\ff_\ell(w^+_i))},
\end{equation}
where $\det(\ff_\ell(w^+_i)) \big|_{w^+_j \to w}$ means that we replace $w^+_j$ with $w$ (i.e., we replace the $j$-th row of the matrix $F$ with the row $(\ff_i(w))_{i=1,\dots,N}$). 
In view of the formula for $\det(F)$, this yields (for $|z|=\delta$ with $\delta$ as in \eqref{eq:delta-assum})
\begin{equation}
\mathfrak{l}_{j}(w) = \frac{\overline{G}_\lambda(\fR^+_{z} \cup \{w\} \setminus \{w^+_j\})}{\overline{G}_\lambda(\fR^+_{z})} \prod_{\substack{1 \leq i \leq N \\ i \neq j}} \frac{w - w^+_i}{w^+_j - w^+_i}.
\end{equation}
Replacing this and our expression for \eqref{eq:sum-H-plus} in \eqref{eq:Kmp-pre}, and using $\fq'_{0}(\tilde w^+) = \fq^-_{z}(\tilde w^+) (\fq^+_{z})'(\tilde w^+)$, $\fq'_{0}(w^-) = (\fq^-_{z})'(w^-) \fq^+_{z}(w^-)$, and $\prod_{w^+ \in \fR^+_{z} \setminus \{\tilde w^+\}} \frac{w^- - w^+}{\tilde w^+ - w^+} = \frac{\fq^+_{z}(w^-)}{(w^- - \tilde w^+) (\fq^+_{z})'(\tilde w^+)}$, we get
\begin{equation}\label{eq:Kpm-pre}
K(w^-, \tilde w^+) 
= \frac{\overline{G}_\lambda(\fR^+_{z} \cup \{w^-\} \setminus \{\tilde w^+\})}{\overline{G}_\lambda(\fR^+_{z})} \frac{(w^--1)^{N-1}(\tilde w^+)^{-X_0(N)+N}}{(w^-)^{-X_0(N)+N} (\tilde w^+-1)^{N-1}} \frac{\fq^-_{z}(\tilde w^+)}{(\fq^-_{z})'(w^-)} \frac{e^{t(w^- - \tilde w^+)}}{(w^- - \tilde w^+)}.
\end{equation}
Finally we have
\begin{align}
  \frac{\fq^-_{z}(w^+)}{(\fq^-_{z})'(w^-)}
  &=\frac{\fq'_{z}(w^+)}{(\fq^+_{z})'(w^+)}\frac{\fq^+_{z}(w^-)}{\fq_{z}'(w^-)}
  =\frac{\fq^+_{z}(w^-)}{(\fq^+_{z})'(w^+)}\frac{(w^+)^{L-N-1}(w^+-1)^{N-1}(L(w^+-1)+N)}{(w^-)^{L-N-1}(w^--1)^{N-1}(L(w^--1)+N)}\\
  &=\frac{\fq^+_{z}(w^-)}{(\fq^+_{z})'(w^+)}\frac{w^-(w^--1)(w^+-1+\rho)}{w^+(w^+-1)(w^--1+\rho)},\label{eq:qzs-identity}
\end{align}
where in the last equality we used the identity $w^{L-N} = z^L / (w - 1)^N$ for $w\in\fR_z$.
We use this in \eqref{eq:Kpm-pre}.
It remains to rewrite the prefactor in \eqref{eq:multipoint-formula}.
From $\fq_{z}(w) = \fq^+_{z}(w) \fq^-_{z}(w)$ we get, for $w^+ \in \fR^{+}_{z}$, that $\fq_0'(w^+)=\fq_{z}'(w^+) = (\fq^+_{z})'(w^+)\fq_{z}^-(w^+)$.
Using this together with \eqref{eq:detbarH}, $\prod_{w^+\in\fR^+_z}(\fq^+_{z})'(w^+) = \prod_{j \neq i} (w^+_i - w^+_j)=(-1)^{N(N-1)/2}\prod_{1 \leq i < j \leq N} (w^+_i - w^+_j)^2$ and $\fq_{0}(w^+) = (-1)^N(w^+)^{L - N} (1-w^+)^N$, we finally obtain:

\begin{thm}\label{thm:multipoint-formula}
Write $\lambda_\ell = X_0(\ell) - X_0(N) + \ell - N$ for $\ell = 1, \ldots, N$. Then
\begin{equation}\label{eq:multipoint-formula-Grothendieck}
\pp \bigl(X_t > \vec a \bigr) = \frac{1}{2 \pi \I} \oint_{\gamma_\delta} \frac{\d z}{z} \left( \prod_{w^+ \in \fR_z^+} \frac{(1 - w^+)^{N-1}}{(w^+)^{a_N - X_0(N) + 2 N -L}} \frac{e^{t(w^+-1)}}{\fq_{z}^{-}(w^+)} \right) \overline{G}_\lambda(\fR^+_{z}) \det (I - K)_{\ell^2(\fR_z)},
\end{equation}
where $\overline{G}_\lambda$ are the Grothendieck polynomials \eqref{eq:Grothendieck-dual}, $\delta$ is as in \eqref{eq:delta-assum}, and where the kernel $K$ is defined as follows: $K(w^+,\tilde w^+)$ is given by \eqref{eq:Kpp} for $w^+,\tilde w^+ \in \fR_z^+$, $K(w^+,\tilde w^-)$ is given by \eqref{eq:Kpm} for $w^+ \in \fR_z^+$ and $\tilde w^-\in\fR_z^-$, $K(w^-,\tilde w^-)=0$ for $w^-,\tilde w^- \in \fR_z^-$, and
\begin{multline}\label{eq:Kmp}
K(w^-, \tilde w^+) = \frac{\overline{G}_\lambda(\fR^+_{z} \cup \{w^-\} \setminus \{\tilde w^+\})}{(w^- - \tilde w^+)\tts\overline{G}_\lambda(\fR^+_{z})} \frac{(w^- - 1)^{N} e^{t(w^- - 1)}}{(w^-)^{N-X_0(N)-1}} \frac{\fq^+_{z}(w^-)}{(w^- - 1 + \rho)} \\
\times \frac{(\tilde w^+)^{N-X_0(N)-1}}{(\tilde w^+ - 1)^{N}e^{t(\tilde w^+ - 1)}} \frac{(\tilde w^+ - 1 + \rho)}{(\fq^+_{z})'(\tilde w^+)}
\end{multline}
for $w^- \in \fR_z^-$ and $\tilde w^+\in\fR_z^+$.
\end{thm}

The factor $\overline{G}_\lambda(\fR^+_{z})$ and the ratio of Grothendieck polynomials in \eqref{eq:Kmp} coincide, up to explicit factors, with the energy function and the characteristic function of \cite[Defn.~3.7]{baikLiuPeriodic}, which encode the initial condition in that paper; a Fredholm determinant formula for the energy function was obtained in \cite{PeriodicKPZ}.

The Grothendieck polynomials have a nice cyclic property when evaluated at Bethe roots, which will be crucial in the next section.

\begin{lem}\label{lem:rotation-general}
For a fixed $X_0 \in \Omega_N(L)$ and shift parameter $s \in \{-N, \ldots, N\}$, let $X^{(s)}_0 \in \Omega_N(L)$ be the configuration obtained by cyclically shifting the labels by $s$, defined for $j \in \{1, \ldots, N\}$ by
\[
X^{(s)}_0(j) = \begin{cases} 
X_0(j+s+N) + L & \text{if } j+s \leq 0, \\
X_0(j+s) & \text{if } 1 \leq j+s \leq N, \\
X_0(j+s-N) - L & \text{if } j+s > N.
\end{cases}
\]
Let $\lambda$ and $\lambda^{(s)}$ be the respective partitions defined by $\lambda_\ell = X_0(\ell) - X_0(N) + \ell - N$ and $\lambda^{(s)}_\ell = X^{(s)}_0(\ell) - X^{(s)}_0(N) + \ell - N$ for $\ell = 1, \ldots, N$. Then for any collection of Bethe roots $w_1, \ldots, w_N \in \fR_z$, we have 
\[
\overline{G}_{\lambda^{(s)}}(w_1, \ldots, w_N) = (-z^L)^{s(N-1)} \left( \prod_{i=1}^N w_i^{X_0(N) - X^{(s)}_0(N) - sL} \left(\frac{w_i}{w_i-1}\right)^{s(N-1)} \right) \overline{G}_{\lambda}(w_1, \ldots, w_N).
\]
\end{lem}

\begin{proof}
We first prove the case $s=1$.
From the definition of the shift, we have $\lambda^{(1)}_\ell = \lambda_{\ell+1} + X_0(N) - X_0(1) + L - 1$ for $1 \leq \ell \leq N-1$ and $\lambda^{(1)}_N = \lambda_1 + X_0(N) - X_0(1) + N - 1$. Let $A$ and $A^{(1)}$ be the matrices in the top determinants in \eqref{eq:Grothendieck-dual} for $\overline{G}_{\lambda}(w_1, \ldots, w_N)$ and $\overline{G}_{\lambda^{(1)}}(w_1, \ldots, w_N)$. Then we have 
\begin{align*}
A^{(1)}_{i, j} &= w_j^{\lambda^{(1)}_i + N - i} (1 - w_j^{-1})^{1-i} = A_{i+1, j} w_j^{X_0(N) - X_0(1) + L} (1 - w_j^{-1}) \\
&= z^L A_{i+1, j} w_j^{X_0(N) - X_0(1)} (1 - w_j^{-1})^{1-N}
\end{align*}
for $1 \leq i \leq N-1$, and 
\[
A^{(1)}_{N, j} = A_{1, j} w_j^{X_0(N) - X_0(1)} (1 - w_j^{-1})^{1-N},
\]
where we used $w_j^{L} = z^L w_j^{N}(w_j-1)^{-N}$, since $w_j$ is a Bethe root. 
Factoring diagonal terms out of the columns and cyclically shifting the rows upwards yields the identity for $s=1$ (since $X_0(1)=X_0^{(1)}(N)+L$). 

The backward shift follows by applying the $s=1$ identity to the shifted state $X^{(-1)}_0$.
This expresses $\overline{G}_{\lambda}$ in terms of $\overline{G}_{\lambda^{(-1)}}$, and dividing by the multiplier inverts the relation and flips the sign of all exponents, matching the required formula.

The identity for an arbitrary shift $s \in \{-N, \dots, N\}$ follows by iterating these single-step shifts $|s|$ times. The intermediate terms in the exponent of $w_i$ form a telescoping sum (e.g., for $s>0$, $\sum_{k=1}^s (X_0(k-1) - X_0(k) - L)$ evaluated on the quasi-periodic extension) which collapses exactly to $X_0(N) - X^{(s)}_0(N) - sL$, completing the proof.
\end{proof}

\subsection{Final formulas}

We state now our final formula for the multipoint distribution for TASEP on the ring, in which the Grothendieck polynomials appearing in \eqref{eq:multipoint-formula-Grothendieck} are written as Fredholm determinants using the result from Appdx.~\ref{app:groth}. This is the form of the formula which we will use when studying the scaling limits.

Given the initial condition $X_0$, split it into $1 \leq N_* \leq N$ clusters of consecutive decreasing positions with each cluster $i\in\{1,\dotsc,N^*\}$ starting with particle $b^*_i$ (i.e., these integers are so that for each $1 \leq i \leq N_*$, the values $X_0(b^*_i), X_0(b^*_i + 1), \dotsc, X_0(b^*_{i+1}-1)$ are consecutive decreasing integers, with $b^*_{N_* + 1} = N + 1$, and $X_0(b^*_{i})-X_0(b^*_i-1)>1$).
Given any non-empty $W \subset \fR_z$, introduce the kernel
\begin{multline}\label{eq:kernel-over-set}
K_{W}(b_1, x_1; b_2, x_2) = - \uno{b_1 > b_2} \frac{1}{2 \pi \I} \oint_{\Gamma_{0}} \d u\,\frac{(1 - u)^{b_2- b_1}}{u^{x_1 - x_2 + 1}} \\
-\frac{1}{(2 \pi \I)^2} \oint_{\Gamma_{W}} \d v \oint_{\Gamma_{1}} \d u\,\frac{v^{x_1 + b_1 - 2} (v-1)^{N- b_1 + 1}}{u^{1 - x_2} (1 - u)^{N- b_2 + 1}} \frac{1}{1 - v u} \prod_{w\in W} \frac{1 - w u}{v - w},
\end{multline}
and write
\begin{equation}\label{eq:Grothendieck-det}
\fD_W^{(X_0)} = \det \bigl(I - \chi_{\bar X_0} K_W \chi_{\bar X_0} \bigr)_{\ell^2(\{b_1^*,\dotsc,b^*_{N^*}\}\times\zz_{\leq0})},
\end{equation}
where $\bar X_0(k)=X_0(k)-X_0(1)$.

\begin{thm}\label{cor:multipoint-formula-Grothendieck-final-full}
Given $X_0, \vec a\in \Omega_N(L)$,
\begin{equation}\label{eq:multipoint-formula-Grothendieck-final-full}
\pp \bigl(X_t > \vec a \bigr)
= \frac{1}{2 \pi \I} \oint_{\gamma_\delta} \frac{\d z}{z} \, \fD^{(X_0)}_{\fR_z^+}\det (I - K)_{\ell^2(\fR_z)}\prod_{w^+ \in \fR_z^+} \frac{e^{t(w^+-1)}}{(w^+)^{a_{N} - X_0(1) + 2N -L} \fq_{z}^{-}(w^+)} 
\end{equation}
with $\delta$ as in \eqref{eq:delta-assum}, and where the kernel $K$ is given as follows: 
\begin{multline}\label{eq:Kpp-few}
K(w^+, \tilde w^+) = - \sum_{y > a_N}\! \ee_{B^*_{0} = y} \biggl[ \frac{\hat\alpha^{- \tau^*} \theta^{-B^*_{\tau^*}}}{2\pi\I}\oint_{\Gamma_1}\d v\,\frac{(1-v)^{\tau^*- N}}{v^{a_N -B^*_{\tau^*} + \tau^*+1}} \frac{\fq^+_{z}(v)}{w^+\tsm -\tsm v} \uno{\tau^* < N} \biggr]\\
\times \frac{\theta^{y}}{(\tilde w^+)^{y - a_N}} \frac{(1-\tilde w^+)^{N}}{(\fq^+_z)'(\tilde w^+)}
\end{multline}
for $w^+, \tilde w^+ \in \fR_z^+$,
\begin{align}\label{eq:Kpm-few}
  &K(w^+,\tilde w^-)= \frac{1}{w^+-\tilde w^-} \\
    &\qquad - \sum_{y > a_N} \ee_{B^*_{0} = y} \biggl[ \frac{\hat\alpha^{- \tau^*}\theta^{-B^*_{\tau^*}}}{\twopii}\oint_{\Gamma_{1}}\d v\,\frac{(1-v)^{\tau^*-N}}{v^{a_N -B^*_{\tau^*} + \tau^*+1}} \frac{\fq^+_z(v)}{w^+-v}\uno{\tau^* < N} \biggr]\frac{\theta^{y}}{(\tilde w^-)^{y - a_N}} \frac{(1- \tilde w^-)^{N}}{\fq^+_z(\tilde w^-)}
\end{align}
for $w^+ \in \fR_z^+$ and $\tilde w^- \in \fR_z^-$,
\begin{multline}\label{eq:Kmp-few-full}
K(w^-, \tilde w^+) = \frac{\fD^{(X_0)}_{\fR^+_{z} \cup \{w^-\} \setminus \{\tilde w^+\}}}{\fD^{(X_0)}_{\fR_z^+}}\frac{1}{w^- - \tilde w^+} \frac{(1 - w^-)^{1 - N} e^{t(w^- - 1)}}{(w^-)^{a_{N} - X_0(1) + N - 1}} \frac{\fq^+_{z}(w^-)^2}{w^- - 1 + \rho} \\
\times \frac{(\tilde w^+)^{a_{N} - X_0(1) + N - 1}}{(1 - \tilde w^+)^{1 - N}e^{t(\tilde w^+ - 1)}} \frac{\tilde w^+ - 1 + \rho}{(\fq^+_{z})'(\tilde w^+)^2}
\end{multline}
for $w^- \in \fR_z^-$ and $\tilde w^+\in\fR_z^+$, and $K(w^-,\tilde w^-)=0$ for $w^-,\tilde w^- \in \fR_z^-$.
The stopping time $\tau^*$ appearing in these formulas is the one defined in \eqref{eq:tau-st}.
\end{thm}

\begin{proof}
Conjugating the kernel appearing in \eqref{eq:multipoint-formula-Grothendieck} by the operator of multiplication by the function $l\!:\fR_{z} \longrightarrow \cc$ given by $l(w^+) = \frac{(\fq^+_z)'(w^+)}{(w^+)^{a_{N}}(1-w^+)^{N}}$ and $l(w^-) = \frac{\fq^+_z(w^-)}{(w^-)^{a_{N}}(1- w^-)^{N}}$, the blocks \eqref{eq:Kpp} and \eqref{eq:Kpm} turn into \eqref{eq:Kpp-few} and \eqref{eq:Kpm-few}, while \eqref{eq:Kmp} turns into
\[\frac{\overline{G}_{\lambda}(\fR^+_{z} \cup \{w^-\} \setminus \{\tilde w^+\})}{(w^- - \tilde w^+)\tts\overline{G}_{\lambda}(\fR^+_{z})} \frac{e^{t(w^- - 1)}}{(w^-)^{a_N + N-X_0(N)-1}} \frac{\fq^+_{z}(w^-)^2}{w^- - 1 + \rho}\,
\frac{(\tilde w^+)^{a_N + N-X_0(N)-1}}{e^{t(\tilde w^+ - 1)}} \frac{\tilde w^+ - 1 + \rho}{(\fq^+_{z})'(\tilde w^+)^2}.\]
On the other hand, Prop.~\ref{prop:formula-for-Grothendieck} with $\lambda_\ell=X_0(\ell)-X_0(N)+\ell-N$ (which means $\mu_\ell=X_0(\ell)-X_0(1)$) gives $\overline{G}_\lambda(W)=\fD^{(X_0)}_{W}\prod_{w\in W}w^{X_0(1)-X_0(N)}(w-1)^{1-N}$ for any $W\subset\fR_z$ with $N$ elements.
Using this for $W=\fR^+_z$ and $W=\fR^+_{z} \cup \{w^-\} \setminus \{\tilde w^+\}$ in \eqref{eq:multipoint-formula-Grothendieck} and in the last expression yields the result.
\end{proof}

\begin{rem}\label{rem:first-index}
\leavevmode
\begin{enumerate}[label=\arabic*.]
    \item As explained in footnote \ref{ft:index}, the index $b_1^*$ can be removed from $\ell^2(\{b_1^*,\dotsc,b^*_{N^*}\}\times\zz_{\leq0})$ in \eqref{eq:Grothendieck-det}.
    \item By \eqref{eq:formula-for-Grothendieck}, $\fD^{(X_0)}_{W}$ and $\overline{G}_\lambda(W)$ differ by a factor which does not vanish for $W\subset\cc\setminus\{0,1\}$, so the choice of $\delta$ as in \eqref{eq:delta-assum} ensures that the factor $\fD^{(X_0)}_{\fR^+_z}$ appearing in the denominator in \eqref{eq:Kmp-few-full} is non-zero for all $|z|=\delta$.
\end{enumerate}
\end{rem}

\begin{rem}[Marginal distributions]\label{rem:marginals}
The formula extends to the marginal distribution of any given subset of the particles.
Let $1 \leq n_1 < \cdots < n_m \leq N$ and let $a_1,\dotsc,a_m\in\zz$ be such that $a_i-a_{i+1}\geq n_{i+1}-n_i$ for $i=1,\dotsc,m-1$ and $a_1-a_m\leq L-N+n_m-n_1$.
Then
\begin{multline}\label{eq:multipoint-formula-Grothendieck-final}
\pp \bigl(X_t(n_i) > a_{i},\, i = 1, \ldots, m \bigr)
= \frac{1}{2 \pi \I} \oint_{\gamma_\delta} \frac{\d z}{z} \, \fD^{(X_0)}_{\fR_z^+}\det (I - K)_{\ell^2(\fR_z)}\\
\times\prod_{w^+ \in \fR_z^+} \frac{e^{t(w^+-1)}}{(w^+)^{a_{m} - X_0(1) + n_m + N -L} \fq_{z}^{-}(w^+)}\prod_{w^- \in \fR_z^-} (1 - w^-)^{N-n_m},
\end{multline}
where the kernel $K$ is the one given in Thm.~\ref{cor:multipoint-formula-Grothendieck-final-full} with $a_N$ replaced by $a_m$, with the right-hand side of \eqref{eq:Kmp-few-full} multiplied by $\big(\frac{(1-w^-)\tts\tilde w^+}{(1-\tilde w^+)\tts w^-}\big)^{n_m-N}$, and with the stopping time
\begin{equation}\label{eq:stopping-time-few}
\tau^* = \min\{k = n_m - n_{m-i+1}: i = 1, \ldots, m,\; B^*_k \leq a_{m-i+1}\}.
\end{equation}
For $n_m=N$ this follows from Thm.~\ref{cor:multipoint-formula-Grothendieck-final-full} applied to a suitable $\vec b\in\Omega_N(L)$, and the general case then follows from the periodicity of the model and Lem.~\ref{lem:rotation-general}.
This formula will not be used in the scaling limits studied below, so we omit the details.

\noindent In the one-point case $m=1$ (writing $n=n_1$ and $a=a_1$) the formula is slightly simpler.
In fact, the hitting time $\tau^*$ cannot take values smaller than $N$ in \eqref{eq:Kpp-few} and \eqref{eq:Kpm-few}, because they involve $B_0^*>a$.
Then the $\fR^+_z\times\fR^+_z$ block of the kernel vanishes, while for the $\fR^+_z\times\fR^-_z$ block we get $K(w^+,\tilde w^-)= \frac{1}{w^+ - \tilde w^-}$, and using Schur's formula we get
\begin{multline}\label{eq:one-point-formula-Grothendieck-final}
\pp \bigl(X_t(n) > a \bigr) = \frac{1}{2 \pi \I} \oint_{\gamma_\delta} \frac{\d z}{z}\,\bigg( \prod_{w^+ \in \fR_z^+} \frac{1}{(w^+)^{a - X_0(1) + N + n - L}} \frac{e^{t(w^+-1)}}{\fq_{z}^{-}(w^+)} \bigg)\\
\times \bigg( \prod_{w^- \in \fR_z^-}(1-w^-)^{N-n}\bigg)\fD^{(X_0)}_{\fR^+_{z}} \det (I - K^{\uptext{1-pt}})_{\ell^2(\fR^-_z)}
\end{multline}
with
\begin{multline}\label{eq:kernel-Grothendieck-one-point-final}
K^{\uptext{1-pt}}(w^-, \tilde w^-) = \sum_{w^+ \in \fR^+_z} \frac{\fD^{(X_0)}_{\fR^+_{z} \cup \{w^-\} \setminus \{w^+\}}}{\fD^{(X_0)}_{\fR^+_{z}}}\frac{e^{t(w^- - w^+)}}{(w^- - w^+)(w^+-\tilde w^-)} \\
 \times \frac{(w^+)^{a-X_0(1)+n-1}(w^+ - 1)^{2N - n - 1}}{{(w^-)^{a-X_0(1)+n-1}}(w^- - 1)^{2N - n - 1}} \frac{(w^+ - 1 + \rho)}{(w^- - 1 + \rho)}\frac{\fq^+_z(\tilde w^-)^2}{(\fq^+_{z})'(w^+)^2}.
\end{multline}
\end{rem}

\begin{ex}[Step initial condition]\label{ex:step-discrete}
  Consider the case of step initial condition, $X_0(i) = -i$ for $i = 1, \dotsc, N$, extended periodically to $\zz$. 
  In this case $X_0$ consists of a single cluster, so in view of Rem.~\ref{rem:first-index} we have $\fD^{(X_0)}_W=1$ for every $W$, and the one-point formula \eqref{eq:one-point-formula-Grothendieck-final} becomes
  \begin{multline}
  \pp \bigl(X_t(n) > a \bigr) = \frac{1}{2 \pi \I} \oint_{\gamma_\delta} \frac{\d z}{z}\,\bigg( \prod_{w^+ \in \fR_z^+} \frac{e^{t(w^+-1)}}{(w^+)^{a + n + N - L + 1}\fq_{z}^{-}(w^+)} \bigg)\\
  \times \bigg( \prod_{w^- \in \fR_z^-}(1-w^-)^{N-n}\bigg)\det (I - K)_{\ell^2(\fR^-_z)}
  \end{multline}
  with
  \begin{equation}
  K(w^-, \tilde w^-) = \sum_{w^+ \in \fR^+_z} \frac{e^{t(w^- - w^+)}}{(w^- - w^+)(w^+-\tilde w^-)} 
  \frac{(w^+)^{a+n}(w^+ - 1)^{2N - n - 1}}{{(w^-)^{a+n}}(w^- - 1)^{2N - n - 1}} \frac{(w^+ - 1 + \rho)}{(w^- - 1 + \rho)}\frac{\fq^+_z(\tilde w^-)^2}{(\fq^+_{z})'(w^+)^2}.
  \end{equation}

  \noindent
  This expression matches the one given in \cite[Thm.~7.2]{Liu}.
  To see this, we first note that in that paper the authors label the particles in the reverse order, place the rightmost particle at $0$ (instead of $-1$ as we have done) and compute the distribution function on the interval $[a, \infty)$, which in our case corresponds to computing $\pp \bigl(X_t(N+1-n) > a-2 \bigr)$.
  Replacing $n$ and $a$ by $N+1-n$ and $a-2$ in the above formula, the exponents $a+n+N-L+1$ and $N-n$ in the prefactor become $a+2N-n-L$ and $n-1$, while the exponents $a+n$ and $2N-n-1$ in the kernel become $a+N-n-1$ and $N+n-2$.
  Writing $\fq_{z}^{-}(w^+)=\prod_{w^-\in\fR^-_z}(w^+-w^-)$ in the prefactor and conjugating the kernel by $\frac{\fq^+_z(w^-)^2}{\fq^+_{z}(\tilde w^-)^2}$, which replaces the factor $\fq^+_z(\tilde w^-)^2$ by $\fq^+_z(w^-)^2$, we get the formula of \cite{Liu} (see Eqns.~7.37--7.41 there).
\end{ex}

\section{Scaling limit in the relaxation timescale}
\label{sec:relaxation}

In this section we prove Thm.~\ref{thm:main}.
Our starting point is the formula \eqref{eq:multipoint-formula-Grothendieck-final-full} for the multipoint distribution of periodic TASEP at a fixed time. We begin in Sec.~\ref{sec:setup} by setting up the scaling. We then study the limit of the Bethe roots and of the functions built out of them, and use this to compute the limits of the Grothendieck polynomials and of the Fredholm determinant appearing in that formula. The proof is completed in Sec.~\ref{sec:main-convergence-proof}. For the Bethe roots we rely for the most part on the asymptotics obtained by Baik and Liu \cite{Zhipeng-multipoint,baikLiuPeriodic}. For the Grothendieck polynomials we use the Fredholm determinant representation from Appdx.~\ref{app:groth}. As for TASEP on the line \cite{fixedpt}, the initial condition enters the limiting formula through the hitting time of a Brownian motion, which arises as the limit of the hitting time of a random walk.

In \cite{PeriodicKPZ} the starting point is instead the space-time multipoint formula of \cite{Zhipeng-multipoint,baikLiuPeriodic}, in which the initial condition enters through two functions, the energy function and the characteristic function, for which the authors find representations in terms of hitting times of a geometric random walk, inspired by \cite{fixedpt}. Both arguments thus use random walk hitting times to handle general initial data, but the prelimit formulas, the way in which the limit is computed, and the resulting limiting formulas are different.

\subsection{Setup}
\label{sec:setup}

Throughout this section, we are going to consider $L$ (the size of the ring) and $N$ (the number of particles) to be such that 
\begin{equation}\label{eq:theta-is-fixed}
N = \rho L\quad\text{for some } \rho\in(0,1).
\end{equation}
In other words, we assume for simplicity that $\rho L$ is an integer; the extension to the general case $N=\lfloor\rho L\rfloor$ is explained in Rem.~\ref{rem:density}.

In our scaling limit we will need to take $L\to \infty$, but for notational convenience we prefer to work with a scaling parameter $\ep>0$, which we will take to $0$, and which we link to the size of the ring $L$ simply as
\begin{equation}
    L = \ep^{-1}.\label{eq:ring-size-scale-relax}
\end{equation}
One should think of this choice as setting the size of the macroscopic ring to $1$.
The parameter $\ep^{-1}$ should then be thought of as representing the spatial scale of the model.
In the KPZ 1:2:3 scaling, this means that time should scale like $\ep^{-3/2}$ while fluctuations should scale like $\ep^{-1/2}$.

Fix $\fx_0<\fx_1<\dotsm<\fx_m\in[0,1)$ and $r_0,\dotsc,r_m\in\rr$.
Our goal is to prove Thm.~\ref{thm:main}, which means that we need to study the limit as $\eps\to 0$ of
\begin{multline}\label{eq:fxpt-conv}
\pp_{X^\ep_0}\Big(\!\tsm-\tsm\gamma^{-1}\ep^{1/2} \bigl(X_{\nu\ep^{-3/2}\ft}(N-\lfloor\rho\ep^{-1}(\fx_i-\alpha\ep^{-1/2}\ft)\rfloor) - \beta\tts\ep^{-3/2}\ft\\
 + \ep^{-1}(1-\fx_i+\alpha\ep^{-1/2}\ft)\bigr) < r_i,\,i=0,\dotsc,m\Big)
\end{multline}
with suitably chosen parameters $\alpha$, $\beta$, $\gamma$, and $\nu$, 
provided that the sequence of initial conditions $X_0^\ep$ converges, 
\begin{equation}\label{eq:TASEPini}
-\gamma^{-1}\ep^{1/2}\big(X^\ep_0(N-\lfloor\rho\ep^{-1}\fx\rfloor) + \ep^{-1} (1-\fx) \big) \xrightarrow[\ep\to0]{}\fh_0(\fx-1)
\end{equation}
in the $\UC$ topology, where the macroscopic initial condition $\fh_0$ is assumed to be in $\UC_\per$.
We have written the scaling in such a way that the indices $N-\lfloor\rho\ep^{-1}\fx\rfloor$ in \eqref{eq:TASEPini} are in $\{1,\dotsc,N\}$ for $0\leq\fx<1$ (the indices $N-\lfloor\rho\ep^{-1}(\fx_i-\alpha\ep^{-1/2}\ft)\rfloor$ in \eqref{eq:fxpt-conv} are not, and are understood through the periodic extension \eqref{eq:periodic-extension}).
Note that the scaling implies that we are placing the first particle $X^\eps_0(1)$ near the origin.
Note also that, ignoring integer parts, \eqref{eq:TASEPini} can be reexpressed as
\begin{equation}\label{eq:TASEPini-reexpr}
    -\gamma^{-1}\ep^{1/2}\big(X^\ep_0(\rho\ep^{-1}\fx) + \ep^{-1}\fx \big) \xrightarrow[\ep\to0]{}\fh_0(-\fx),
\end{equation}
which matches the form of the assumption made in \cite[Sec.~3]{fixedpt} (which uses $\rho= \frac{1}{2}$).

\begin{rem}\label{rem:density}
We explain now how the assumption \eqref{eq:theta-is-fixed} can be removed.
Suppose that $N=\lfloor\rho L\rfloor$ and let $\rho_L=N/L$, so that $0\leq\rho-\rho_L<\ep$.
Let $T=\nu\ep^{-3/2}\ft$ and $y_i=\fx_i-\rho\ep T$.
Since $\alpha=\rho\nu$ and $\beta=(1-\rho)\nu$, the quantity inside the inner parenthesis in \eqref{eq:fxpt-conv} equals $X_T(N-\lfloor\rho\ep^{-1}y_i\rfloor)-(1-\rho)T+\ep^{-1}(1-y_i)$.
Letting $\tilde y_i=\tfrac{\rho}{\rho_L}y_i$, so that $\rho\ep^{-1}y_i=N\tilde y_i$, this can be written as
\[X_T(N-\lfloor N\tilde y_i\rfloor)-(1-\rho_L)T+\ep^{-1}(1-\tilde y_i)+\tfrac{\rho-\rho_L}{\rho_L}\big(\ep^{-1}\fx_i-(\rho-\rho_L)T\big).\]
The last term is bounded uniformly in $\ep$, while $\tilde y_i=\tilde\fx_i-\rho_L\ep T$ with $\tilde\fx_i=\fx_i+\CO(\ep^{1/2})$, and $T=\nu_L\ep^{-3/2}\tilde\ft$ with $\tilde\ft=\ft+\CO(\ep)$, where $\nu_L$ is defined as in \eqref{eq:parameters} with $\rho_L$ in place of $\rho$.
Hence \eqref{eq:fxpt-conv} coincides with the same expression with $\rho$, $\fx_i$, $\ft$ and $r_i$ replaced by $\rho_L$, $\tilde\fx_i$, $\tilde\ft$ and $\tilde r_i=r_i+\CO(\ep^{1/2})$ (the error term accounts for the bounded term above and for the dependence of $\gamma$ on $\rho$), for which \eqref{eq:theta-is-fixed} holds; \eqref{eq:TASEPini} also holds with $\rho_L$ in place of $\rho$.
All the identities below also hold with these replacements, and all the estimates below are uniform in $\rho$ in compact subsets of $(0,1)$ and in $\fx_i$, $\ft$ and $r_i$ in compact sets.
Using this, it is not hard to see that the arguments of this section go through in the same way after these replacements, leading to the desired limit without the assumption \eqref{eq:theta-is-fixed}.
\end{rem}

We will omit integer parts from the notation in most of what follows.
We will also omit the superscript $\eps$ in $X_0^\ep$. 

Given the form of the formulas which we have derived, it turns out to be convenient to flip the role of the initial and final conditions in \eqref{eq:fxpt-conv}.
This is seen clearly by examining the formula in Thm.~\ref{cor:multipoint-formula-Grothendieck-final-full}, in which the terminal condition appears in the hitting probabilities and can be an arbitrary curve, while the initial condition appears in the domains of Fredholm determinants, which are naturally expressed in terms of blocks of neighboring particles. To this end, we recall the skew time reversibility property of TASEP with $N$ particles (see \cite{fixedpt}):
\[\pp_{X_0}\big(X_t(i)>b_i,\,i=1,\dotsc,N\big)=\pp_{(-b_N,\dotsc,-b_1)}\big(X_t(i)>-X_0(N+1-i),\,i=1,\dotsc,N\big)\]
for any initial condition $X_0\in\Omega_N$ and any choice of terminal condition $b\in\Omega_N$.
This follows from the standard self-duality property for TASEP on the line, and it holds in exactly the same way for periodic TASEP if $X_0$ and $b$ are in $\Omega_N(L)$.

To extend the periodic TASEP self-duality property to finite-dimensional distributions, it is best to work at the level of the quasi-periodic extension of the model \eqref{eq:periodic-extension}.
Fix indices $\ell_0<\ell_1<\dotsm<\ell_{m}<\ell_0+N$ and target positions $b_0,\dotsc,b_{m}$, and extend them both quasi-periodically through
\[ \ell_{j+m+1} = \ell_j + N, \qquad b_{j+m+1} = b_j - L \]
for each $j\in\zz$.
Assume that $b_{i-1} - b_i \geq \ell_i - \ell_{i-1}$ for each $i\in\zz$ for these extended sequences and let
\begin{equation}\label{eq:b-hat}
\hat{b}_j = b_k + \ell_k - j \quad \text{for } j \in \{\ell_{k-1}+1,\dotsc,\ell_k\}, \quad k \in \mathbb{Z}.
\end{equation}
Then for any $s\in\zz$, letting
\[\bar b^{(s)}_j=\hat b_{N+1-s-j}\]
for each $j\in\zz$, we have
\begin{equation}\label{eq:rotated-flip}
\pp_{X_0}\big(X_t(\ell_i)>b_i,\,i=0,\dotsc,m\big) = \pp_{-\bar b^{(s)}}\big(X_t(j)>-X_0(N+1-s-j),\,j\in\zz\big),
\end{equation}
where we have used the periodicity of the model to cyclically shift the initial and terminal conditions on the right-hand side by $s$.

We will apply this now to \eqref{eq:fxpt-conv}.
Fix a point $\fa\in[0,1)\cap\dom(\fh_0)$ (i.e., $\fh_0(\fa)>-\infty$).
Write
\begin{equation}\label{eq:k-star}
\alpha\eps^{-1/2}\ft=k_\star+\vartheta_\eps\qquad\uptext{with}\quad k_\star=\lfloor\alpha\eps^{-1/2}\ft+\fa-\fx_0\rfloor,
\end{equation}
and let
\begin{equation}\label{eq:fx-ep}
\fx^\ep_i=\fx_i-\vartheta_\eps,
\end{equation}
so that $\fx^\ep_0-\fa\in(-1,0]$.
By \eqref{eq:periodic-extension}, \eqref{eq:fxpt-conv} does not change if each $\fx_i-\alpha\ep^{-1/2}\ft$ is replaced by $\fx_i-\alpha\ep^{-1/2}\ft+k_\star=\fx^\ep_i$, that is, \eqref{eq:fxpt-conv} equals
\begin{equation}\label{eq:fxpt-conv-ep}
\pp_{X^\ep_0}\Big(\!\tsm-\tsm\gamma^{-1}\ep^{1/2} \bigl(X_{\nu\ep^{-3/2}\ft}(N-\lfloor\rho\ep^{-1}\fx^\ep_i\rfloor) - \beta\tts\ep^{-3/2}\ft + \ep^{-1}(1-\fx^\ep_i)\bigr) < r_i,\,i=0,\dotsc,m\Big).
\end{equation}
Then using \eqref{eq:rotated-flip} with $s=\lfloor\rho\eps^{-1}\fa\rfloor$, \eqref{eq:fxpt-conv} equals
\begin{equation}\label{eq:fxpt-conv-flipped-pre}
\pp_{\tilde Y_0}\big(X_{\nu\ep^{-3/2}\ft}(i) > \tilde a_i,\,i\in\zz\big)
\end{equation}
with $\tilde Y_0$ and $\tilde a_i$ chosen as follows: $\tilde a_i=-X^\ep_0(N-\lfloor\rho\eps^{-1}\fa\rfloor-i+1)$, while, setting $\fx^\ep_{j+m+1}=\fx^\ep_j+1$ and $r_{j+m+1}=r_{j}$ for each $j\in\zz$ and 
\[n_k=\lfloor\rho\eps^{-1}\fx^\ep_{m-k}\rfloor-\lfloor\rho\eps^{-1}\fa\rfloor\]
(which, we note, are decreasing), we have (now ignoring integer parts for clarity),
\begin{equation}\label{eq:initial-Y-pre}
\tilde Y_0(j) = - \beta\eps^{-3/2}\ft + \eps^{-1} - (1-\rho)\eps^{-1}\fx^\ep_{m-k}-\rho\eps^{-1}\fa + \gamma\eps^{-1/2}r_{m-k} - j + 1
\end{equation}
for $j \in \{n_k + 1, \dotsc, n_{k-1}\}$,  $k \in \zz$.
At this stage we may express \eqref{eq:fxpt-conv-flipped-pre} back in terms of only particles indexed by $\{1,\dotsc,N\}$.
To this end, set
\begin{equation}\label{eq:sfn}
    \sn=\lfloor\rho\eps^{-1}\fx^\ep_0\rfloor-\lfloor\rho\eps^{-1}\fa\rfloor
  \in\{-N,\dotsc,0\}
\end{equation}
and note that, since $n_{-1}=n_m+N=\sn+N$, the blocks corresponding to $k\in\{0,\dotsc,m\}$ in \eqref{eq:initial-Y-pre} cover exactly the window $\{\sn+1,\dotsc,\sn+N\}$, while $j'=j-N\uno{j>\sn+N}$ maps $\{1,\dotsc,N\}$ bijectively onto it.
As $\tilde Y_0(i+N)=\tilde Y_0(i)-L$ for every $i\in\zz$, we get, for
$j=1,\dotsc,N$
\begin{equation}\label{eq:initial-Y}
Y_0(j) = - \beta\eps^{-3/2}\ft + \eps^{-1} - (1-\rho)\eps^{-1}\fx^\ep_{m-k}
  -\rho\eps^{-1}\fa + \gamma\eps^{-1/2}r_{m-k} 
- (L-N)\uno{j>\sn+N} - j + 1
\end{equation}
for the unique $k \in \{0,\dotsc,m\}$ such that $j'\in\{n_k+1,\dotsc,n_{k-1}\}$, as well as
\begin{equation}\label{eq:initial-a}
\xi_j = 
-X_0^\ep(N+1-\lfloor\rho\eps^{-1}\fa\rfloor-j)
\end{equation}
(under our periodic extension).
Then \eqref{eq:fxpt-conv} equals
\begin{equation}\label{eq:fxpt-conv-flipped}
\pp_{Y_0}\big(X_{\nu\ep^{-3/2}\ft}(i) > \xi_i,\,i=1,\dotsc,N\big).
\end{equation}
Note that, in terms of the $\xi_i$'s, \eqref{eq:TASEPini} gives\footnote{\label{ft:a-technical}There is a minor technical issue here: the $\UC$ convergence in \eqref{eq:TASEPini} ensures only that, for a given $\fa_\ep\to\fa$ as $\ep\to$, $\limsup_{\ep\to0}\tsm\big(\tsm-\ttsm\gamma^{-1}\ep^{1/2}(X^\ep_0(N-\lfloor\rho\ep^{-1}\fa\rfloor)+\ep^{-1}(1-\fa))\big)\leq\fh_0(\fa)$. But it also yields the existence of \emph{some} $\fa_\ep\to\fa$ as $\ep\to$ so that the actual limit holds. So the issue is fixed by replacing the approximation through $\fa_\ep=\rho^{-1}\eps\lfloor\rho\eps^{-1}\fa\rfloor$ by a suitable one where the convergence holds. To avoid extra notational complications which are inconsequential, we ignore this issue in what follows.}
\begin{equation}\label{eq:barTASEPini}
\gamma^{-1}\ep^{1/2}\big(\xi_{\lfloor\rho\ep^{-1}\fx\rfloor+1}-\xi_1+\ep^{-1}\fx\big)\xrightarrow[\ep\to0]{}\fh^{(\fa)}_0(1-\fx)
\end{equation}
with $\fh^{(\fa)}_0(\fx)=\fh_0(\fa-\fx)-\fh_0(\fa)$ as in \eqref{eq:tilde-h}, where we have used $\fh_0(\fa-1)=\fh_0(\fa)$.
Note that we have also used here the fact that $\fa\in\dom(\fh_0)$ (to avoid subtracting $-\infty$).
The convergence \eqref{eq:barTASEPini} is the reason why we need to rotate our formulas around such an $\fa$.

We claim that the following form of \eqref{eq:barTASEPini} also holds:
\begin{equation}
    \gamma^{-1}\eps^{1/2}(\xi_{N-\lfloor\rho\eps^{-1}\fx\rfloor} - \xi_N - \eps^{-1}\fx)\xrightarrow[\ep\to0]{}\fh^{(\fa)}_0(\fx)\label{eq:xiNkXiN}
\end{equation}
in $\UC$.
To get this from \eqref{eq:barTASEPini} it is enough to show that
\begin{equation}
    \gamma^{-1}\eps^{1/2}(\xi_N-\xi_1+\eps^{-1})\xrightarrow[\ep\to0]{}0,\label{eq:xiNxi1}
\end{equation}
which will be useful in its own right.
To prove it, we use \eqref{eq:initial-a} and \eqref{eq:periodic-extension} to write that $\xi_N-\xi_1=X_0(N-\lfloor\rho\eps^{-1}\fa\rfloor)-X_0(N+1-\lfloor\rho\eps^{-1}\fa\rfloor)-L$.
Then
\[\gamma^{-1}\eps^{1/2}(\xi_N-\xi_1+\eps^{-1})=\gamma^{-1}\eps^{1/2}\big(X_0(N-\lfloor\rho\eps^{-1}\fa\rfloor)-X_0(N+1-\lfloor\rho\eps^{-1}\fa\rfloor)\big).\]
The difference on the right-hand side is bounded below by $1$, so $\liminf_{\ep\to0}\gamma^{-1}\eps^{1/2}(\xi_N-\xi_1+\eps^{-1})\geq0$.
On the other hand, 
    $\limsup_{\ep\to0}\gamma^{-1}\eps^{1/2}\big(X_0(N-\lfloor\rho\eps^{-1}\fa\rfloor)-X_0(N+1-\lfloor\rho\eps^{-1}\fa\rfloor)\big)\leq0$
by \eqref{eq:TASEPini} and the definition of $\UC$ convergence (note here that we are using again the condition that $\fa-1\in\dom(\fh_0)$; otherwise the difference between these consecutive particles could be of higher order).
Then $\limsup_{\ep\to0}\gamma^{-1}\eps^{1/2}(\xi_N-\xi_1+\eps^{-1})\leq0$ and \eqref{eq:xiNkXiN} follows.

The conclusion from all of this is that, in order to compute the limit of \eqref{eq:fxpt-conv}, we may compute the limit of the formula from Thm.~\ref{cor:multipoint-formula-Grothendieck-final-full} with the given choice of initial data $Y_0$ and with the target locations $\xi_i$, and with
\begin{equation}\label{eq:scaled-t}
t = \nu\ep^{-3/2}\ft.
\end{equation}
The parameters in the scaling limit are chosen as in \eqref{eq:parameters}.

\subsection{Scaling limits of the Bethe roots}\label{sec:bethe-scaling}

We begin by deriving asymptotic results for the roots of the Bethe polynomial
\begin{equation}\label{eq:q-1}
\fq_{z}(w) = w^{L-N} (w - 1)^N -z^L.
\end{equation} 
From \eqref{eq:q-u} it follows that all Bethe roots are located on the polynomial lemniscate
\begin{equation}\label{eq:Sigma}
\Sigma_{z} = \{w \in \cc : |w|^{1-\rho} |w - 1|^\rho = |z|\}.
\end{equation}
In the special case $\rho = \frac{1}{2}$, this curve is a Cassini oval.

Let
  \begin{equation}\label{eq:fr}
    \fr = (1-\rho)^{1-\rho} \rho^{\rho},
  \end{equation}
which satisfies $\fr \in [\frac{1}{2}, 1)$. 
Throughout this section, we are going to use the following scaling for $z$:
\begin{equation}\label{eq:z-rescaling}
 z^L = (-1)^N \fr^L \fz,
\end{equation}
with $0 < |\fz| < 1$ and the constant $\fr$ defined in \eqref{eq:fr}. We will often use the scaling
\begin{equation}
    w = 1-\rho + \bgamma \ep^{1/2} v \qquad \text{with}\quad \bgamma=\sqrt{2\rho(1-\rho)}.\label{eq:bgamma}
\end{equation}

The following result collects the geometric properties of the Bethe roots which will be needed in the rest of the section.
In part \ref{it:bethe-geometry-3} of the statement we will use two particular curves $\mathcal S^\pm_\inlab(\psi,\Lambda,d)$, which will later be used to specify integration contours in the proof of Prop.~\ref{prop:limits-of-kernel}.
The first one is defined for $\psi\in(0,\frac{\pi}{4})$, $\Lambda>0$ and $d\geq0$, and is given as follows: $\mathcal S^+_\inlab(\psi,\Lambda,d)$ is the positively oriented closed curve formed by the two rays going from $d$ to $d+\Lambda e^{\pm\I\psi}$ and the part of the (closed) level curve of the function $u\longmapsto|1-\rho+\bgamma u|^{1-\rho}\tts|\rho-\bgamma u|^{\rho}$ which joins these two points and crosses the real axis to the right of $\frac{\rho}{\bgamma}$.
The second one is defined in terms of the same parameters, in an analogous way: $\mathcal S^-_\inlab(\psi,\Lambda,d)$ is the positively oriented closed curve formed by the two rays going from $-d$ to $-d-\Lambda e^{\pm\I\psi}$ and the part of the level curve of the same function which joins these two points crossing the real axis to the left of $-\frac{1-\rho}{\bgamma}$.

\begin{prop}\label{prop:bethe-geometry}
\leavevmode
\begin{enumerate}[label=\uptext{(\roman*)}]
\item\label{it:bethe-geometry-1} For $0< |z| < \fr$ we have 
  \[\Sigma_z=\Sigma_z^-\cup\Sigma_z^+,\]
  where $\Sigma_{z}^-$ and $\Sigma_{z}^+$ are disjoint simple, closed curves given by
  \begin{align}\label{eq:contour-Sigma-minus}
   \Sigma_{z}^- &= \{w \in \cc : |w|^{1-\rho} |w - 1|^\rho = |z|,\, \Re(w) < 1- \rho\}, \\
   \Sigma_{z}^+ &= \{w \in \cc : |w|^{1-\rho} |w - 1|^\rho = |z|,\, \Re(w) > 1- \rho\}. \label{eq:contour-Sigma-plus}
  \end{align}
  For $|z| = \fr$ these two curves include also the point $1-\rho$, which is their only intersection point. Moreover, $\Sigma_z^-$ contains $0$, $\Sigma_z^+$ contains $1$, and the curves shrink to those points as $z\to 0$.

\item\label{it:bethe-geometry-2}
  Let $\varrho_0 \in (0,1)$ and \eqref{eq:z-rescaling} hold with $|\fz| = \varrho_0$.
  Let 
  \[\psi^-_\rho=\tfrac{\pi}{4}\quad\uptext{if $\rho\geq\tfrac12$}\qqand \psi^-_\rho=\arctan\!\big(\tfrac{1}{2\sqrt{\rho(1-\rho)}}\big)\in(\tfrac{\pi}{4},\tfrac{\pi}{2})\quad\uptext{if $\rho<\tfrac12$},\] 
  and let $\psi^+_\rho=\psi^-_{1-\rho}$.
  Then for any $\psi^+ \in (\psi^+_\rho, \frac{\pi}{2})$ and any $\psi^- \in (\psi^-_\rho, \frac{\pi}{2})$ there is a choice of $\delta_0 \in (0, \frac{1}{2} \sqrt{- \log \varrho_0})$ such that, for all $\eps$ small enough, the set $\frac{\fR_z^+ - 1 + \rho}{\bgamma \eps^{1/2}}$ lies strictly to the right of the curve
\[
\{\delta_0 + r e^{\psi^+\I} : r \geq 0\} \cup \{\delta_0 + r e^{-\psi^+\I} : r \geq 0\}
\]
and the set $\frac{\fR_z^- - 1 + \rho}{\bgamma \eps^{1/2}}$ lies strictly to the left of the curve 
\[
\{- \delta_0 + r e^{(\pi - \psi^-) \I} : r \geq 0\} \cup \{- \delta_0 + r e^{-(\pi - \psi^-) \I} : r \geq 0\}.
\]
\item\label{it:bethe-geometry-3}
With $\varrho_0$ and $|\fz|$ as in \ref{it:bethe-geometry-2}, for any $\psi \in (0, \frac{\pi}{4})$ and $\delta > \sqrt{-\log \varrho_0}$ there is a $\Lambda_0>0$ such that, for any $\Lambda\in(0,\Lambda_0]$ and all $\eps$ small enough, the curves $\eps^{-1/2}\,\mathcal S^\pm_\inlab(\psi,\Lambda,\eps^{1/2}\delta)$ are well defined, lie strictly inside the contours $\frac{\Sigma_z^\pm - 1 + \rho}{\bgamma \eps^{1/2}}$, and enclose the points $\frac{\rho}{\bgamma\eps^{1/2}}$ and $-\frac{1-\rho}{\bgamma\eps^{1/2}}$ (corresponding to $w=1$ and $w=0$), respectively.
\end{enumerate}
\end{prop}

The proof of this result is given in Appdx.~\ref{sec:bethe-geometry}.

It will be useful to record the following auxiliary result, which expresses a sum over positive or negative Bethe roots as an integral.
 
 \begin{lem}\label{lem:sum-over-roots}
 \leavevmode
 \begin{enumerate}[label=\uptext{(\alph*)}]
  \item\label{it:sum-roots-a} Let $\Gamma_{\fR_z^+, 1}$ be a contour contained in $\{w \in \cc : \Re w > 1- \rho\}$ and enclosing $1$ and all points in $\fR_z^+$, but not $0$, and let $g$ be an analytic function on an open set containing $\Gamma_{\fR_z^+, 1}$.
  Then
  \begin{equation}\label{eq:sum-over-roots-plus}
  \qquad\sum_{w \in \fR_z^+} g(w) = \frac{L z^L}{2 \pi \I} \oint_{\Gamma_{\fR_z^+, 1}}\d w\,\frac{(w - 1 + \rho) g(w)}{w(w-1)\fq_{z}(w)} - \frac{L z^L}{2 \pi \I} \oint_{\Gamma_{1}} \d w\, \frac{(w - 1 + \rho) g(w)}{w(w-1)\fq_{z}(w)},
  \end{equation}
  where $\Gamma_{1}$ contains only the singularity at $1$. If $g$ is analytic at $1$, the formula simplifies to 
  \begin{equation}\label{eq:sum-over-roots-plus-0}
  \sum_{w \in \fR_z^+} g(w) = N g(1) + \frac{L z^L}{2 \pi \I} \oint_{\Gamma_{\fR_z^+, 1}} \frac{(w - 1 + \rho) g(w)}{w(w-1)\fq_{z}(w)} \d w.
  \end{equation}
  \item\label{it:sum-roots-b} The formulas \eqref{eq:sum-over-roots-plus} and \eqref{eq:sum-over-roots-plus-0} also hold with $\fR_z^+$, the point $1$ and $N$ replaced by $\fR_z^-$, the point $0$ and $L-N$ (and with the same integrands), for any contour $\Gamma_{\fR_z^-, 0}$ contained in $\{w \in \cc : \Re w < 1- \rho\}$ and enclosing $0$ and all points in $\fR_z^-$, but not $1$, and any function $g$ which is analytic on an open set containing $\Gamma_{\fR_z^-, 0}$ (and at $0$, in the case of the second formula).
\end{enumerate}
\end{lem}
 
\begin{proof}
 We only prove (a); (b) can be proved similarly.
 By the residue theorem, we have 
  \begin{equation}\label{lem:sum-over-roots-plus-proof}
  \sum_{w \in \fR_z^+} g(w) = \frac{1}{2 \pi \I} \oint_{\Gamma_{\fR_z^+, 1}}\d w\, g(w) \frac{\fq'_{z}(w)}{\fq_{z}(w)} - \frac{1}{2 \pi \I} \oint_{\Gamma_{1}}\d w\,g(w) \frac{\fq'_{z}(w)}{\fq_{z}(w)} ,
  \end{equation}
  where the contour $\Gamma_{\fR_z^+, 1}$ is as in the statement of this lemma. Using \eqref{eq:q-1} we compute
  \begin{align}\label{eq:q-prime}
  \fq'_{z}(w) = \left( \tfrac{L-N}{w} + \tfrac{N}{w-1}\right) \fq_{0}(w) = L \tfrac{w - 1 + \rho}{w(w-1)} (\fq_{z}(w) + z^L)
  \end{align}
  which yields 
  $\frac{\fq'_{z}(w)}{\fq_{z}(w)} = L \frac{w - 1 + \rho}{w(w-1)} + L z^L \frac{w - 1 + \rho}{w(w-1) \fq_{z}(w)}$.
  Hence \eqref{lem:sum-over-roots-plus-proof} equals \eqref{eq:sum-over-roots-plus}. If $g$ is analytic at $1$, then we evaluate the last integral in \eqref{eq:sum-over-roots-plus} by computing the residue at the simple pole and get $\rho L z^L g(1) / \fq_{z}(1) = -N g(1)$.
 \end{proof}

\begin{lem}\label{lem:q-limit}
Let $z$ be chosen as in \eqref{eq:z-rescaling} and $w$ as in \eqref{eq:bgamma}.
Then for any fixed $A\in(0,\gamma\wedge\frac1{2\gamma})$, with $\gamma$ as in \eqref{eq:parameters}, we have
\[
\frac{1}{z^L} \fq_{0}(w) = \frac{1}{z^L} \fq_{z}(w) + 1 = \frac{1}{\fz} \exp\!\left(- \eps L v^2 + \bigoh(\eps^{3/2} L |v|^3)\right),
\]
uniformly in $\eps$ and $v$ satisfying $|\ep^{1/2} v| \leq A$.
Moreover, for any $\psi^\pm\in(\psi^\pm_\rho,\frac{\pi}{2})$, with $\psi^\pm_\rho$ as in Prop.~\ref{prop:bethe-geometry}\ref{it:bethe-geometry-2}, there is a $c>0$, depending only on $\rho$ and $\psi^\pm$, such that

\begin{equation}\label{eq:Bethe-poly-bad-bound}
\Big|\frac{1}{z^L} \fq_{0}(w)\Big| \geq |\fz|^{-1}\tts e^{cL (\eps|v|^2\wedge1)}
\end{equation}
for all $\ep>0$ and all $v\in\cc$ satisfying either $\pm\Re v\geq0$ and $|\tsm\Re v|\leq\cot(\psi^\pm)\ts|\tsm\Im v|$ (for one of the two signs) or $\bgamma\tts\ep^{1/2}|v|\geq2$.
\end{lem}

The proof of this lemma is also given in Appdx.~\ref{sec:bethe-geometry}.
As may be expected from Lem.~\ref{lem:q-limit}, for $0 < |\fz| < 1$ the limits of the sets $\fR_z^{\pm}$ under the rescaling \eqref{eq:bgamma} are the two discrete sets given by 
\begin{equation}\label{eq:bold-sigma}
\bR_\fz^- = \{v \in \cc : e^{-v^2}=\fz,\, \Re v < 0\}, \qquad \bR_\fz^+ = \{v \in \cc : e^{-v^2}=\fz,\, \Re v > 0\}
\end{equation}
(see \cite[Lem.~8.1]{Liu} for the precise statement, which will not be needed in what follows).
It will be important for our analysis that the points $v \in \bR_\fz^- \cup \bR_\fz^+$ satisfy
\begin{equation}\label{eq:limit-Bethe-real}
    |\tsm\Re v|^2 \geq -\log |\fz|.
\end{equation}
Moreover, writing $\bR_\fz^\pm=\{v^\pm_k\}_{k\in\zz}$ with $(v^\pm_k)^2=-\log\fz-2\pi k\I$, we have $\lim_{k \to \pm \infty} \tfrac{1}{\sqrt{\pi |k|}} v_k^+ = 1 \mp \I$, so the solutions $v^+_{\pm k}$ are asymptotic to the two rays departing the origin at angles $\mp \frac{\pi}{4}$ as $k\to\infty$, and similarly $v^-_{\pm k}$ are asymptotic to the two rays departing the origin at angles $\pm \frac{3\pi}{4}$.
This is the reason why the angles $\psi^\pm_\rho$ in Prop.~\ref{prop:bethe-geometry}\ref{it:bethe-geometry-2} cannot be smaller than $\frac{\pi}{4}$.
We note that in the works of Baik and Liu the exponential in \eqref{eq:bold-sigma} and in Lem.~\ref{lem:q-limit} is $e^{-v^2/2}$, because of their different scaling choice (see the discussion after Thm.~\ref{thm:main}).
In what follows, we will state several of their results, which are translated to ours directly by replacing the analog of their variable $v$ with $\sqrt2v$.

The following two lemmas study the limits of the polynomials $\fq_{z}^{\pm}$. To state them, we use the functions $H_\fz^\pm$ defined in \eqref{eq:H-plus} and \eqref{eq:H-minus}. We have $H_\fz^+(v) = h(\sqrt 2 v, \fz)$, where $h$ is the function defined in \cite[Eqn.~6.18]{baikLiuPeriodic}. 
As follows from \cite[Lem.~6.8(b)]{baikLiuPeriodic}, $H^+_\fz(v)$  can be continuously extended to $\Re v \leq 0$. 
Similarly, $H_\fz^-$ is extended to $\Re v \geq 0$ and satisfies $H_\fz^-(v) = H_\fz^+(-v)$ for $\Re v \geq 0$, where the identity for $\Re v = 0$ follows from \cite[Lem.~6.8(e)]{baikLiuPeriodic}.
We will need the following estimates on $H_\fz^\pm$:

\begin{lem}\label{lem:H-bd}
For fixed $\varrho_0 \in (0,1)$ and $c>0$ there is a constant $C > 0$ such that $|H_\fz^+(v)| \leq C |\fz| |v|^{-1}$ uniformly over $\{v\in\cc\!:\Re(v)< - c\}$ and $|\fz| \leq \varrho_0$. The same bound holds for the function $H_\fz^-$ but with the domain replaced by $\{w\in\cc\!:\Re(w)> c\}$.
\end{lem}

\begin{proof}
The bound follows from the formula proved in \cite[Lem.~6.8(d)]{baikLiuPeriodic}, which in our variables reads
\begin{equation}
H_\fz^+(v) = \frac{1}{2\pi \I} \int_{- \I \infty}^{\I \infty} \d \eta\,\frac{\log (1 - \fz e^{\eta^2})}{\eta - v}.
\end{equation}
Changing the integration variable $\eta = \I x$ and estimating $|\tsm\log(1 - \fz e^{-x^2})| \leq C |\fz| e^{-x^2}$ uniformly over $x \in \rr$ and $|\fz| \leq \varrho_0$, we get 
\begin{equation}
|H_\fz^+(v)| \leq \frac{C |\fz|}{2\pi} \int_{- \infty}^{\infty} \d x\,\frac{e^{-x^2}}{|x +  \I v|} \leq \frac{C |\fz|}{2\pi|v|} \int_{- \infty}^{\infty} \d x\, \big(1+\tfrac{|x|}{c}\big)e^{-x^2},
\end{equation}
where we used $|x+\I v|\geq|\tsm\Re v|\geq c$ to get $|v|\leq|x+\I v|+|x|\leq(1+\frac{|x|}{c})|x+\I v|$. This is bounded by a constant multiple of $|\fz| |v|^{-1}$.
The same analysis yields the bounds for $H_\fz^-$.
\end{proof}

Recall the decomposition 
\[\fq_z(w)=\fq^+_z(w)\fq^-_z(w)\]
given in \eqref{eq:bethe-split}. 
We will use the following bounds:

\begin{lem}\label{lem:polynom-limit-1}
Let $\varrho_0 \in (0,1)$ and $\kappa \in (0,\frac{1}{2})$ be fixed and let \eqref{eq:z-rescaling} hold with $|\fz| = \varrho_0$.
\begin{enumerate}[label=\uptext{(\alph*)}]
    \item Under the scaling \eqref{eq:bgamma}, and uniformly over $|v| \leq \eps^{-\kappa/4}$ satisfying $\Re v \leq 0$, we have
    \begin{equation}\label{eq:polynom-limit-1-1}
    \frac{\fq_{z}^{+}(w)}{(w-1)^N} = e^{H_\fz^+(v)} \bigl(1 + \CO(\eps^{1/2-\kappa} |\log \eps|) \bigr).
    \end{equation}
    \item Under the scaling \eqref{eq:bgamma}, and uniformly over $|v| \leq \eps^{-\kappa/4}$ satisfying $\Re v \geq 0$, we have
    \begin{equation}\label{eq:polynom-limit-1-2}
    \frac{\fq_{z}^{-}(w)}{w^{L-N}} = e^{H_\fz^-(v)} \bigl(1 + \CO(\eps^{1/2-\kappa}|\log \eps|) \bigr).
    \end{equation}
    \item There is a constant $C>0$ such that, for all small enough $\ep$,
    \begin{equation}\label{eq:polynom-limit-1-4}
    e^{-C\eps^{\kappa}}\leq\left|\frac{\fq_{z}^{+}(w)}{(w-1)^N}\right|\leq e^{C\eps^{\kappa}}\qqand
    e^{-C\eps^{\kappa}}\leq\left|\frac{\fq_{z}^{-}(w)}{w^{L-N}}\right|\leq e^{C\eps^{\kappa}}
    \end{equation}
    for all $w$ with $|w-1+\rho|\geq\eps^{1/2-\kappa}$ satisfying $\Re(w)<1-\rho$ in the case of $\fq_{z}^{+}$ and $\Re(w)>1-\rho$ in the case of $\fq_{z}^{-}$.
    \end{enumerate}
    All of these estimates hold uniformly in $\fz$ with $|\fz|=\varrho_0$.
\end{lem}

\begin{proof}
The bounds \eqref{eq:polynom-limit-1-1} and \eqref{eq:polynom-limit-1-2} follow from \cite[Lem.~8.2(ii)]{baikLiuPeriodic}, where analogous bounds were proved for the square roots of the expressions. The bound \eqref{eq:polynom-limit-1-4} is part (iii) of the same lemma.
The uniformity in $\fz$ is not stated explicitly in \cite{baikLiuPeriodic}, but it follows from the proofs (see the remark at the beginning of Sec.~9 there).
\end{proof}

The next lemma will be used to compute the limit of the product inside the integral in \eqref{eq:multipoint-formula-Grothendieck-final-full}.

\begin{lem}[{\cite[Lem.~8.2(c)]{Liu}}]\label{lem:polynom-limit-3}
Assuming \eqref{eq:z-rescaling}, we have
\[
\lim_{N \to \infty} \biggl(\prod_{w^- \in \fR_z^-} (1 - w^-)^N\biggr) \biggl(\prod_{w^+ \in \fR_z^+} \frac{(w^+)^{L-N}}{\fq_{z}^{-}(w^+)}\biggr) = \exp \biggl(\frac{1}{2\pi} \int_0^{\fz}\frac{\d x}{x}\, (\Li_{1/2}(x))^2  \biggr)
\]
uniformly in $|\fz| = \varrho_0$ for any fixed $\varrho_0 \in (0,1)$. 
\end{lem}

\subsection{Scaling limits of the Grothendieck polynomials}

We will now compute the scaling limits of Grothendieck polynomials using their Fredholm determinant representation from Appdx.~\ref{app:groth}, under the assumption that the initial condition is given by $Y_0$ as prescribed in \eqref{eq:initial-Y}. We will use the values $\bar Y_0(j)=Y_0(j)-Y_0(1)$.

\begin{lem}\label{lem:limits-of-dual-Grothendieck-polynomials}
  Assume that \eqref{eq:z-rescaling} holds and that the initial data satisfies \eqref{eq:initial-Y}.
  Write
  \begin{equation}\label{eq:Y-hat-1}
      \hat Y_0(1) = - \beta\eps^{-3/2}\ft + \eps^{-1}(1-\fx^\ep_0) + \gamma\eps^{-1/2}r_{0}.
  \end{equation}
  Let
  \begin{equation}\label{eq:hatDY0}
    \widehat{\fD}^{(Y_0)}_{\fR_z^+} = (-1)^{\sn(N-1)}z^{-\sn L} \left(\prod_{w^+\in\fR^+_z}\frac{(w^+)^{Y_0(1)-\hat Y_0(1) - \sn}}{(w^+-1)^{-\sn}}\right) \fD^{(Y_0)}_{\fR_z^+},
  \end{equation}
  where the determinant $\fD^{(Y_0)}_{\fR_z^+}$ corresponds to the one given in \eqref{eq:Grothendieck-det} with $\bar Y_0$ in place of $\bar X_0$, and where $\sn$ is given in \eqref{eq:sfn}.
  Then
  \begin{equation}\label{eq:limits-of-dual-Grothendieck-polynomials-2}
  \lim_{\ep\to0} \widehat{\fD}^{(Y_0)}_{\fR_z^+} = \det \bigl(\fI -\chi_{\bar r} \bK^\circ_{\fz} \chi_{\bar r} \bigr)_{L^2(\{\bar\fx_1, \ldots, \bar\fx_{m}\} \times \rr)}
  \end{equation}
  uniformly in $|\fz|=\varrho_0$ for any fixed $\varrho_0 \in (0,1)$, where $\bar\fx_k$, $\bar r_k$ and the kernel $\bK^\circ_\fz$ are as in \eqref{eq:bar-x-and-r} and \eqref{eq:K-plus-z-kernel}.
\end{lem}

\begin{proof}
Recall that
\begin{equation}
    \fD^{(Y_0)}_{\fR^+_z} = \det \bigl(I - \chi_{\bar Y_0} K_{\fR^+_z} \chi_{\bar Y_0} \bigr)_{\ell^2(\{b^*_1,\dotsc,b^*_{m+1}\}\times\zz_{\leq0})}\label{eq:81983}
\end{equation}
with $\bar Y_0(j)=Y_0(j)-Y_0(1)$ computed in terms of the choice of $Y_0$ prescribed in \eqref{eq:initial-Y}.
Recall that this choice of $Y_0$ involves a label shift by $\fa$.
Although such a rotation is necessary in order to have \eqref{eq:barTASEPini} (which will be crucial later on), it introduces a difficulty in this scaling limit which, as we will see, necessitates a label shift by $\fx_0$.

In order to accommodate this, we apply Lem.~\ref{lem:rotation-general} to express the Grothendieck polynomial associated to $\fD^{(Y_0)}_{\fR^+_z}$ for our initial configuration $Y_0$ in terms of the polynomial for the shifted configuration $\hat{Y}_0$ given by
\begin{equation}\label{eq:hat-initial-Y}
\hat Y_0(j) = - \beta\eps^{-3/2}\ft + \eps^{-1} - (1-\rho)\eps^{-1}\fx^\ep_{m-k}-\rho\eps^{-1}\fx^\ep_0 + \gamma\eps^{-1/2}r_{m-k} - j + 1
\end{equation}
for $j\in\{\hat n_k+1,\dotsc,\hat n_{k-1}\}$, with $\hat n_k = \lfloor\rho\eps^{-1}\fx^\ep_{m-k}\rfloor - \lfloor\rho\eps^{-1}\fx^\ep_0\rfloor$ (note that, setting $j=1$, this matches the definition of $\hat Y_0(1)$ in the statement of the lemma).
This last configuration is obtained from $Y_0$ by a forward cyclic shift by $\sn = \lfloor\rho\eps^{-1}\fx^\ep_0\rfloor - \lfloor\rho\eps^{-1}\fa\rfloor$ positions. 
Equivalently, $Y_0$ is the backward cyclic shift of $\hat{Y}_0$ by $\sn$ or, in the notation of Lem.~\ref{lem:rotation-general}, $Y_0=\hat Y_0^{(-\sn)}$, so
\begin{equation}\label{eq:G-rotated}
\overline{G}_{\lambda}(\fR^+_z) = (-z^L)^{-\sn(N-1)} \left( \prod_{w^+\in\fR^+_z} (w^+)^{\hat{Y}_0(N) - Y_0(N) + \sn L} \left(\frac{w^+-1}{w^+}\right)^{\sn(N-1)} \right) \overline{G}_{\hat{\lambda}}(\fR^+_z),
\end{equation}
where $\lambda$ and $\hat\lambda$ denote the partitions associated to $Y_0$ and $\hat Y_0$.
Now, from Prop.~\ref{prop:formula-for-Grothendieck} we have
\[\det \bigl(I - \chi_{\bar Y_0} K_{\fR^+_z} \chi_{\bar Y_0} \bigr)_{\ell^2(\{b^*_1,\dotsc,b^*_{m+1}\}\times\zz_{\leq0})} = \left( \prod_{w^+\in\fR^+_z} (w^+)^{Y_0(N)-Y_0(1)+N-1} \Big(\frac{w^+}{w^+-1}\Big)^{1-N} \right) \overline{G}_\lambda(\fR^+_z).\]
with $\lambda_\ell=Y_0(\ell)-Y_0(N)+\ell-N$.
From these two identities, and the second one with $\hat Y_0$ in place of $Y_0$, we get
$\fD^{(Y_0)}_{\fR^+_z} = (-z^L)^{-\sn(N-1)} \left(\prod_{w^+\in\fR^+_z} (w^+)^{\hat{Y}_0(1) - Y_0(1) + \sn L } \Big(\frac{w^+-1}{w^+}\Big)^{\sn(N-1)} \right)\fD^{(\hat Y_0)}_{\fR^+_z}$, which gives
\begin{multline}
     \left(\prod_{w^+\in\fR^+_z}(w^+)^{Y_0(1)-\hat Y_0(1)}\right)\fD^{(Y_0)}_{\fR_z^+}
     = \left((-z^L)^{1-N}\prod_{w^+\in\fR^+_z}\frac{w^+\tts\fq_0(w^+)}{w^+-1}\right)^{\sn} \fD^{(\hat Y_0)}_{\fR^+_z}\\
     = \left((-1)^{N-1}z^{L}\prod_{w^+\in\fR^+_z}\frac{w^+}{w^+-1}\right)^{\sn} \fD^{(\hat Y_0)}_{\fR^+_z}, \qquad \label{eq:shifted-groth-det} 
 \end{multline}
where we used $\fq_0(w^+)=z^L$. Then $\widehat{\fD}^{(Y_0)}_{\fR_z^+}=\fD^{(\hat Y_0)}_{\fR^+_z}$
and so what we need to show is that
  $\lim_{\ep\to0}\fD^{(\hat Y_0)}_{\fR^+_z} = \det \bigl(\fI -\chi_{\bar r} \bK^\circ_{\fz} \chi_{\bar r} \bigr)_{L^2(\{\bar\fx_1, \ldots, \bar\fx_{m}\} \times \rr)}$.

The Fredholm determinant $\fD^{(\hat Y_0)}_{\fR^+_z}$ is given as in \eqref{eq:81983} but with respect to $\hat Y_0$.
From \eqref{eq:hat-initial-Y} we have 
\[\bar{\hat{Y}}_0(j) = \hat{Y}_0(j)-\hat{Y}_0(1) = -(1-\rho)\eps^{-1}(\fx_{m-k}-\fx_0) + \gamma\eps^{-1/2}(r_{m-k}-r_0) - j + 1\]
for $j\in\{\hat n_k+1,\dotsc,\hat n_{k-1}\}$, $k=0,\dotsc,m$.
On the other hand, by their definition, the $\hat b^*_k$'s are given as $\hat b^*_k=\hat n_{m-k+1}+1$ for $k=1,\dotsc,m+1$.
In view of Rem.~\ref{rem:first-index} we may remove the index $\hat b^*_1$ from the $\ell^2$ space, so letting $Y_k=\bar{\hat{Y}}_0(\hat b^*_{k+1})$ and $b_k=\hat b^*_{k+1}$ for $k=1,\dotsc,m$, i.e., (using $N=\rho\eps^{-1}$, $L=\eps^{-1}$ and recalling that we omit integer parts from the notation)
\[Y_k = -\eps^{-1}(\fx_k-\fx_0) + \gamma\eps^{-1/2}\bar r_k = -\eps^{-1}\bar\fx_k + \gamma\eps^{-1/2}\bar r_k\]
and
\[b_k = \rho\tts\ep^{-1}(\fx_{k}-\fx_0)+1=\rho\tts\ep^{-1}\bar\fx_{k}+1,\]
our goal is to compute the limit of
\begin{equation}\label{eq:72098}
    \det \bigl(I - \chi_{Y} K_{\fR^+_z} \chi_{Y} \bigr)_{\ell^2(\{b_1,\dotsc,b_{m}\}\times\zz_{\leq0})}.
\end{equation}
Note the compatibility between our choices of $Y_k$ and $b_k$ above, which will be crucial in the asymptotics that follow.
This is the reason why we need to cyclically shift the initial data.

Using \eqref{eq:kernel-over-set}, changing variables $w\longmapsto1/w$ in the first integral and $u\longmapsto1/u$ in the second integral there, and conjugating the result by $(-1)^{b_j-b_i}$, which does not change the value of the Fredholm determinant, we get 
\begin{multline}\label{eq:kernel-over-set-change-of-contour-00-pre}
K_{\fR_z^+}(b_i, x_i; b_j, x_j) = - \uno{b_i > b_j} \frac{1}{2 \pi \I} \oint_{\Gamma_{0,1}} \d w\,\frac{(1 - w)^{b_j- b_i}}{w^{x_j - x_i + b_j - b_i + 1}} \\
 \qquad +\frac{1}{(2 \pi \I)^2} \oint_{\Gamma_{\fR_z^+}} \d v\oint_{\Gamma_{1}} \d u \,\frac{v^{x_i + b_i - 2} (1-v)^{N- b_i + 1}}{u^{x_j + b_j - 1} (1-u)^{N- b_j + 1}}\frac1{u-v} \frac{\fq_z^+(u)}{\fq_z^+(v)}.
\end{multline}
Recall that the contour $\Gamma_{\fR_z^+}$ includes only $\fR_z^+$ (and no other poles). 
In particular, the two integrals can be swapped without changing the contours. 
Having done that, we replace the $v$ contour $\Gamma_{\fR_z^+}$ by a simple curve which encloses all the Bethe roots in $\fR_z^+$.
Since these roots are close to $1$ and $u$ lives in a small contour around $1$, the new contour has to include the pole at $v=u$, and thus we need to subtract the associated the residue from the result.
This residue computes to $\frac{1}{2 \pi \I} \oint_{\Gamma_{1}} \d u \,\frac{(1-u)^{b_j- b_i}}{u^{x_j - x_i + b_j - b_i + 1}}$, and we observe that this  integral vanishes when $b_i \leq b_j$.
Using this above, and then flipping the $v$ contour, which we may do by Cauchy's theorem because the integrand has a vanishing residue at $v = \infty$ (since $x_i\leq0$), we get
\begin{multline}\label{eq:kernel-over-set-change-of-contour-0}
K_{\fR_z^+}(b_i, x_i; b_j, x_j) = - \uno{b_i > b_j} \frac{1}{2 \pi \I} \oint_{\Gamma_{0}} \d w\,\frac{(1-w)^{b_j- b_i}}{w^{x_j - x_i + b_j- b_i + 1}}\\
- \frac{1}{(2 \pi \I)^2} \oint_{\Gamma_{1}} \d u  \oint_{\Gamma_{0}} \d v \,\frac{v^{x_i + b_i - 2} (1-v)^{N- b_i + 1}}{u^{x_j + b_j - 1} (1-u)^{N- b_j+1}} \frac{1}{u - v} \frac{\fq_{z}^{+}(u)}{\fq_{z}^{+}(v)}.
\end{multline}
Writing $\frac{1}{u - v}=\sum_{x > 0} \frac{(1 - u)^{x-1}}{(1 - v)^{x}}$, we get
\begin{equation}\label{eq:kernel-over-set-change-of-contour}
K_{\fR_z^+}(b_i, x_i; b_j, x_j) = - \uno{b_i > b_j} K^{(0)}(b_i, x_i; b_j, x_j)
- K^{(1)}_{\fR_z^+}\P_{0} K^{(2)}_{\fR_z^+}(b_i, x_i; b_j, x_j)
\end{equation}
with
\begin{align}
K^{(0)}(b_i, x_i; b_j, x_j) &= \frac{1}{2 \pi \I} \oint_{\Gamma_{0}} \d w\,\frac{(1 - w)^{b_j- b_i}}{w^{x_j - x_i + b_j- b_i + 1}}, \label{eq:K0-def}\\
K^{(1)}_{\fR_z^+}(b_i, x_i; x) &= \frac{1}{2 \pi \I} \oint_{\Gamma_{0}} \d w\,\frac{w^{x_i + b_i - 2}}{(1 - w)^{x+b_i - 1}} \frac{(w-1)^{N}}{\fq_{z}^{+}(w)}, \label{eq:K1-def} \\
K^{(2)}_{\fR_z^+}(x; b_j, x_j) &= \frac{1}{2 \pi \I} \oint_{\Gamma_{1}} \d w \,\frac{(1 - w)^{x+b_j - 2}}{w^{x_j + b_j - 1}} \frac{\fq_z^+(w)}{(w-1)^N},\label{eq:K2-def-pre} \\
&= \frac{1}{2 \pi \I} \oint_{\Gamma_{1}} \d w \,\frac{(1 - w)^{x+b_j - 2}}{w^{x_j + b_j - 1}} \frac{w^{L-N}}{\fq_{z}^{-}(w)} \left(\frac{\fq_{z}(w)}{\fq_{0}(w)} - 1\right), \label{eq:K2-def} 
\end{align}
where in the last equality we used  $\frac{\fq_{z}^{+}(w)}{(w-1)^{N}} = \frac{w^{L-N}}{\fq_{z}^{-}(w)} \frac{\fq_{z}(w)}{\fq_{0}(w)}$ and then subtracted $1$ from $\frac{\fq_{z}(w)}{\fq_{0}(w)}$, which we may do because for $x,b_j>0$ we have $\frac{1}{2 \pi \I} \oint_{\Gamma_{1}} \d w \,\frac{(1 - w)^{b_j + x - 2}}{w^{x_j + b_j - 1}}\frac{w^{L-N}}{\fq_{z}^{-}(w)}=0$.

We scale the kernel variables as (note that the $b_i$ scaling is the one we derived above)
\[b_i=\rho\ep^{-1}\bar\fx_{i}+1\qqand x_i=-\ep^{-1}\bar \fx_i+\gamma\ep^{-1/2} u_i.\]
Then the projection $\P_Y$ becomes $\P_{\bar r}$.
On the other hand, the determinant \eqref{eq:72098} restricts $x_i$ to $\zz_{\leq0}$, which means $u_i\leq\gamma^{-1}\eps^{-1/2}\bar\fx_i$ so, since the $\bar\fx_i$'s are strictly positive, this restriction disappears in the limit.
In particular, in our estimates it is enough to restrict the $u_i$ variables to $[\bar r_i,\infty)$.

We claim first that
\begin{multline}\label{eq:kernel-limit-1-0}
\lim_{\eps \to 0} \gamma \ep^{-1/2} (\tfrac{1-\rho}{\rho})^{b_j-b_i}(1-\rho)^{x_j - x_i} \tfrac{(1+u_i^2)^{2i}}{(1+u_j^2)^{2j}}\uno{b_i > b_j}K^{(0)}(b_i, x_i; b_j, x_j)\\
= \uno{\bar\fx_i > \bar\fx_j} \tfrac{(1+u_i^2)^{2i}}{(1+u_j^2)^{2j}}e^{(\bar\fx_i - \bar\fx_j) \partial^2} (u_i, u_j),
\end{multline}
in trace norm.
The proof of this is relatively standard; the argument is explained in \cite[Rem. B.5]{fixedpt}, and we omit the details.
We do mention that this is where the conjugation by $\tfrac{(1+u_i^2)^{2i}}{(1+u_j^2)^{2j}}$ is important: in fact, the limiting heat kernel is not trace class (and actually not even Hilbert--Schmidt, as it is easy to check), so such a conjugation is plainly necessary (and what saves us is the fact that this term appears only above the diagonal).

The conjugation by $\tfrac{(1+u_i^2)^{2i}}{(1+u_j^2)^{2j}}$ plays no real role in the analysis of the rest of the kernel, so in order not to overload notation, we will omit it from the rest of the argument (which is easily seen to survive with no essential difference if one reintroduces the factor).
For fixed $i$ and $j$, write
\begin{align}
    K_1(x_i,x)&=K^{(1)}_{\fR_z^+}(b_i, x_i; x)\rho^x\uno{u_i>r_i}\uno{x>0},\\
    K_2(x,x_j)&=\rho^{-x}K^{(2)}_{\fR_z^+}(x;b_j,x_j)\uno{x>0}\uno{u_j>\bar r_j},
\end{align}
so that $K^{(1)}_{\fR_z^+}K^{(2)}_{\fR_z^+}(b_i, x_i; b_j, x_j)=K_1K_2(x_i,x_j)$.
Here, for simplicity, we have expressed the restriction on $x_i$ in terms of the $u_i$ variables.
We also scale the $x$ variable as
\[x=\tfrac12\gamma^{-1}\ep^{-1/2}u.\]
In terms of these kernels and scaled variables, 
we want to study the limit of the kernel 
\begin{equation}
    \wt K(u_i,u_j)=\gamma \ep^{-1/2} (1-\rho)^{x_j - x_i} (\tfrac{1-\rho}{\rho})^{b_j-b_i}K_1K_2(x_i,x_j)
\end{equation}
as $\ep\to0$, in trace norm (in $L^2(\rr)$).
To this end, it is enough to study the Hilbert--Schmidt limits of the kernels
\begin{equation}
    \wt K_1(u_i,u)=\gamma \ep^{-1/2} (1-\rho)^{-x_i-b_i+1} \rho^{b_i-1}K_1(x_i,x)\label{eq:wtK1}
\end{equation}
and
\begin{equation}\label{eq:wtK2}
\wt K_2(u,u_j)=\tfrac12\gamma^{-1}\ep^{-1/2} (1-\rho)^{x_j+b_j-1} \rho^{-b_j+1}K_2(x,x_j).
\end{equation}

The analysis will be based on the method of steep descent.
As usual, each contour is split into a local piece around the critical point, where a Taylor expansion of the exponent gives the limit, and an outer piece, whose contribution vanishes thanks to the decay of the real part of the exponent. 

\vspace{3pt}\noindent\underline{\it Limit of $\wt K_1$.} 
Define
\begin{equation}\label{eq:function-G-j}
G_{i}(w) = (x_i+b_i-2) \log w - (x+b_i-1)\log (1 - w).
\end{equation}
Changing the integration variable to $w = 1 - \rho + \bgamma \eps^{1/2} v$ in \eqref{eq:K1-def}, we write
\begin{align}\label{eq:K1-rescaled}
\wt K_1(u_i,u) = \frac{1}{2 \pi \I} \oint_{\gamma_\eps^{(1)}} \d v\,e^{G_{i}(w)-G_i(1-\rho)} \frac{(w-1)^{N}}{\fq_{z}^{+}(w)},
\end{align}
where we used the choice of $\gamma$ and we still use $w$ inside the integral for brevity, and where $\gamma_\eps^{(1)}$ is the respectively transformed contour.
Using the scaled variables, we can write 
\begin{equation}\label{eq:G-expansion}
G_{i}(w) = \ep^{-1} \bar\fx_i f_2(\eps^{1/2} v) + \ep^{-1/2} f_1(\eps^{1/2} v) + f_0(\eps^{1/2} v),
\end{equation}
where 
\begin{align}
f_2(v) &= -(1 -\rho) \log (1 - \rho + \bgamma v) - \rho\log (\rho - \bgamma v), \\
f_1(v) &=  u_i \gamma \log (1 - \rho + \bgamma v) - \tfrac12\gamma^{-1}u \log (\rho - \bgamma v) , \\
f_0(v) &= - \log (1 - \rho + \bgamma v).
\end{align}
We have $(f_2)'(0) = \bgamma [(1 -\rho^{-1}) \frac{1}{1-\rho} + \frac{1}{\rho}] = 0$, so $f_2(v)$ has a critical point at the origin. 
Moreover, we have the expansions 
\begin{equation}
\begin{gathered}
f_0(v)-f_0(0)=\bigoh(|v|), \qquad f_1(v) - f_1(0) = (u + u_i) v + \CO(|v|^2(|u|+|u_i|)),\\
f_2(v) - f_2(0) = v^2 + \CO(|v|^3),
\end{gathered}\label{eq:fs-expansion}
\end{equation}
which are valid uniformly over $v$ in a compact set (and where we used the choices of $\gamma$ in \eqref{eq:parameters}).
So, near the origin, and assuming that \eqref{eq:polynom-limit-1-1} is valid, the integrand can be approximated by $e^{\bar\fx_iv^2+(u+u_i)v - H^+_{\fz}(v)}$.
Based on this, we will show that
\begin{equation}\label{eq:tildeK1-lim}
    \lim_{\ep\to0}\tilde K_1(u_i,u)=\bK^\circ_1(u_i,u)\coloneqq\frac{1}{\twopii}\int_{-a+\I\rr}\d v\,e^{\bar\fx_i v^2+(u+u_i)v -H^+_{\fz}(v)},
\end{equation}
in Hilbert--Schmidt norm, where $a>0$ is an arbitrary parameter, which is introduced for technical convenience.

\noindent\emph{Contour choice and decomposition}.\enspace
Let the contour $\gamma_\eps^{(1)}$ be given as a circle centered at $-\gamma\eps^{-1/2}$ with radius $r_\ep=\gamma\eps^{-1/2}-a$, for a fixed choice of $a>0$.
Note that, as required, the contour contains the pole at $v=-\frac{1-\rho}{\bgamma} \eps^{-1/2}=-\gamma\eps^{-1/2}$.
Note also that the contour crosses the real line at $-a$.

As required to apply the steep descent method to the integral in \eqref{eq:K1-rescaled}, we will show that $\Re f_2(\eps^{1/2} v)$ is strictly decaying as the variable moves along $\gamma_\eps^{(1)}$ away from $-a$. 
We need to show that, for $\phi\in(0,\pi)$,
\[\tfrac{\d}{\d\phi}\Re(f_2(v(\phi)))<0\quad\uptext{with}\quad v(\phi) = \gamma((1-\tilde a_\ep)e^{\I\phi}-1),\]
where $\tilde a_\ep=\eps^{1/2}a/\gamma$.
Let $w(\phi)=1-\rho+\bgamma v(\phi)$, which lies in a circle centered at the origin and with radius $1-\rho-\bgamma\ep^{1/2}a$.
We have 
\[\Re f_2(v(\phi)) = -(1 -\rho) \log |w(\phi)|-\rho\log |1-w(\phi)|.\]
In particular (since $|w(\phi)|$ is constant), $\tfrac{\d}{\d\phi}\Re(f_2(v(\phi)))=-\tfrac{\rho}{|1-w(\phi)|}\tfrac{\d}{\d\phi}|1-w(\phi)|$ and thus we need to show that $\tfrac{\d}{\d\phi}|1-w(\phi)|>0$.
And indeed, we have
\[\tfrac{\d}{\d\phi}|1-w(\phi)|=\tfrac{(1-\tilde a_\ep)(1-\rho)}{|1-w(\phi)|}\sin\phi>0\]
for $\phi\in(0,\pi)$ (and small $\ep$).

In order to estimate $\|\wt K_1-\bK^\circ_1\|_2$, we split the microscopic contour $\gamma^{(1)}_\ep$ as
\[\gamma_\uptext{in}=\{v\in\gamma^{(1)}_\ep\!:|\ttsm\arg(v+\gamma\ep^{-1/2})|<\ep^{1/2-\eta}\},
\qquad\gamma_\farlab=\gamma^{(1)}_\ep\setminus\gamma_\uptext{in}\]
for some $\eta\in(0, \frac{1}{2})$, and we similarly split the macroscopic contour
\[\ell_\uptext{in}=-a+\I[-\gamma\ep^{-\eta},\gamma\ep^{-\eta}],
\qquad\ell_\farlab=(-a+\I\rr)\setminus\ell_\uptext{in}.\]
Then we may estimate the desired Hilbert--Schmidt norm as
\begin{equation}
    \label{eq:HS-K1diff}
    \|\wt K_1-\bK^\circ_1\|_2\leq\|(\wt K_1-\bK^\circ_1)_\uptext{in}\|_2+\|(\wt K_1)_\farlab\|_2+\|(\bK^\circ_1)_\farlab\|_2,
\end{equation}
where the in and out subscripts mean that the contour integrals defining each kernel are restricted to the corresponding part of the contours.

\noindent\emph{Difference on the inner contours}.\enspace 
Parametrize $\gamma_\uptext{in}$ through $u(y)=\gamma\ep^{-1/2}((1-\tilde a_\ep)e^{\I \ep^{1/2}y}-1)$ with $y\in[-\ep^{-\eta},\ep^{-\eta}]$.
Since $\eta<1/4$, we have $u(y)=-a+\I\gamma y+\bigoh(\ep^{1/2-2\eta})$ for $y\in[-\ep^{-\eta},\ep^{-\eta}]$.
The error term here is uniform over the region, as will be all error terms we write next.
Note also that $|\ep^{1/2}u(y)|\leq c\ep^{1/2-\eta}$ along the contour, for some $c>0$.
Then using \eqref{eq:K1-rescaled}, \eqref{eq:G-expansion}, \eqref{eq:fs-expansion}, and Lem.~\ref{lem:polynom-limit-1}(a), we have
\begin{align}
    (\wt K_1)_\uptext{in}(u_i,u)&=\frac{\gamma}{2 \pi}(1-a_\ep)(1+\bigoh(\ep^{1/2-5\eta}|\ttsm\log \ep|))\\
    &\hskip0.5in\times\int_{-\ep^{-\eta}}^{\ep^{-\eta}} \d y\,e^{\bar\fx_i(-a+\I\gamma y)^2+(u+u_i)(-a+\I\gamma y)+\bigoh(\ep^{1/2-3\eta})}e^{-H^+_\fz(-a+\I\gamma y)}\\
    &=\frac{1}{2\pi\I}\int_{\ell_\uptext{in}}\d v\,e^{\bar\fx_iv^2+(u+u_i)v}e^{-H^+_\fz(v)}(1+\bigoh(\ep^{1/2-5\eta}|\ttsm\log \ep|))
\end{align}
as long as $\eta\in(0,1/10)$ (which ensures that the lemma can be applied with $\kappa=5\eta$, and where we used $N=\rho\ep^{-1}$).
Then we can write
\[\|(\wt K_1-\bK^\circ_1)_\uptext{in}\|_2^2\leq\bigoh(\ep^{1-10\eta}|\ttsm\log \ep|^2)\int_{\bar r_i}^\infty\d u_i\int_0^\infty\d u\left|\int_{\ell_\uptext{in}}\d v\,e^{\bar\fx_iv^2+(u+u_i)v}e^{-H^+_\fz(v)}\right|^2.\]
Using Lem.~\ref{lem:H-bd}, the inner integral is clearly convergent, and since $v\in\ell_\uptext{in}$ it can be estimated by a constant times $e^{-a(u+u_i)}$.
Since $a>0$, the integrals in $u_i$ and $u$ are finite, and we get
\begin{equation}
    \|(\wt K_1-\bK^\circ_1)_\uptext{in}\|_2\xrightarrow[\ep\to0]{}0.
\end{equation}

\noindent\emph{Bound on the outer microscopic contour}.\enspace
Next we estimate $\|(\wt K_1)_\farlab\|_2$.
By symmetry of the contour and the integrand, it is enough to restrict the estimates to the upper half of $\gamma_\farlab$.
We use the decay of $\Re f_2(v)$ on the contour to estimate
\[|e^{G_i(w)-G_i(1-\rho)}|\leq e^{\ep^{-1}\bar\fx_i \Re(f_2(b_\ep)-f_2(0))}\Big|\frac{1-\rho}{w}\Big|^{-\gamma\ep^{-1/2}u_i+1}\Big|\frac{1-w}{\rho}\Big|^{-\frac1{2\gamma}\ep^{-1/2}u}\]
with $b_\ep=\gamma((1-\tilde a_\ep)e^{\I\ep^{1/2-\eta}}-1)$.
Recall that for $v\in\gamma_\farlab$, the corresponding variable $w$ lives in a circle centered at the origin with radius $1-\rho-\bgamma\ep^{1/2}a$.
Then $|1-\rho|/|w|$ and $|1-w|/|\rho|$ are both larger than $1+\ep^{1/2}a$ along the contour, so $\int_{\bar r_i}^\infty\d u_i\int_0^\infty\d u\,\Big|\frac{1-\rho}{w}\Big|^{-\gamma\ep^{-1/2}u_i+1}\Big|\frac{1-w}{\rho}\Big|^{-\frac1{2\gamma}\ep^{-1/2}u}\leq c_1$ for some $c_1>0$.
Using this and the above bound together with Lem.~\ref{lem:polynom-limit-1}(c) (which applies with any $\kappa<\eta$, since $|w-1+\rho|\geq c\tts\ep^{1/2-\eta}$ for some $c>0$ on this part of the contour) in \eqref{eq:K1-rescaled} to estimate the Hilbert--Schmidt norm as above, we get (with a possibly different $c_1$)
\[\|(\wt K_1)_\farlab\|_2\leq c_1\ep^{-1/2}\tts e^{\ep^{-1}\bar\fx_i\Re(f_2(b_\ep)-f_2(0))}.\]
By \eqref{eq:fs-expansion} we have $\Re(f_2(b_\ep)-f_2(0))=b_\ep^2+\bigoh(|b_\ep|^3)=-\ep^{1-2\eta}+\bigoh(\ep)$.
Thus, and using Lem.~\ref{lem:H-bd} again,
\[\|(\wt K_1)_\farlab\|_2\leq c_1\ep^{-1/2}\tts e^{-c_3\ep^{-2\eta}}\xrightarrow[\ep\to0]{}0.\]

\noindent\emph{Bound on the outer macroscopic contour}.\enspace
We have
\begin{align}
    \|(\wt K_1)_\farlab\|_2^2&\leq\int_{\bar r_i}^\infty\d u_i\int_0^\infty\d u\left|\frac{1}{\twopii}\int_{\ell_\farlab}\d v\,e^{\bar\fx_iv^2+(u+u_i)v}e^{-H^+_\fz(v)}\right|^2\\
    &\leq c\int_{|y|>\gamma\ep^{-\eta}}\d y\,e^{2\bar\fx_i\tsm\Re((-a+\I y)^2)}e^{-2\Re H^+_\fz(-a+\I y)}
\end{align}
for some $c>0$, where we have used that $\Re(v)=-a<0$ for $v\in\ell_\farlab$ as above to bound the $u_i$ and $u$ integrals.
The integral over all of $y\in\rr$ is convergent, so as $\ep\to0$ the above integral vanishes, giving
\[\|(\bK_1)_\farlab\|_2\xrightarrow[\ep\to0]{}0.\]
This finishes proving \eqref{eq:tildeK1-lim}.

\vspace{3pt}\noindent\underline{\it Limit of $\wt K_2$.} Using the function \eqref{eq:function-G-j} and the change of variables $w = 1 - \rho + \bgamma \eps^{1/2} v$, we write \eqref{eq:K2-def} as 
\begin{equation}\label{eq:K2-rescaled}
\wt K_2(u, u_j) =  \frac{1}{2 \pi \I} \oint_{\gamma_\eps^{(2)}} \d v \, e^{-G_{j}(w) +G_j(1-\rho)} e^{- \log w - \log (1-w) + \log (1-\rho) + \log\rho} \tfrac{w^{L-N}}{\fq_{z}^{-}(w)}\left(\tfrac{\fq_{z}(w)}{\fq_{0}(w)} - 1\right),
\end{equation}
where again we kept the $w$ notation in the integrand.
We have $e^{- \log w - \log (1-w) + \log (1-\rho) + \log\rho} = e^{\bigoh(\ep^{1/2}|v|)}$, and can be treated similarly to the $f_0$ terms in the previous argument, so we ignore it in what follows.
As in the previous case, for $v$ near the origin we have $e^{-G_{j}(w) +G_j(1-\rho)}\sim e^{-\bar\fx_j v^2-v(u+u_j)}$, while Lem.~\ref{lem:polynom-limit-1}(b) now gives $\tfrac{w^{L-N}}{\fq_{z}^{-}(w)}\sim e^{-H^-_\fz(v)}$.
For the remaining factor we use Lem.~\ref{lem:q-limit}, which gives $\tfrac{\fq_{z}(w)}{\fq_{0}(w)} - 1\sim-\fz e^{v^2}$.
Based on this (and accounting for the orientation of $\gamma^{(2)}_\ep$), we postulate that 
\begin{equation}\label{eq:tildeK2-lim}
    \lim_{\ep\to0}\tilde K_2(u,u_j)=\bK^\circ_2(u,u_j)\coloneqq\frac{\fz}{\twopii}\int_{a+\I\rr}\d v\,e^{(1-\bar\fx_j)v^2-(u+u_j)v - H^-_{\fz}(v)}.
\end{equation}
As before, we will prove this limit in Hilbert--Schmidt norm.

Note that the integral on the right-hand side of \eqref{eq:tildeK2-lim} converges thanks to the condition $\bar\fx_j<1$ and additional factor $e^{v^2}$ which we obtained from the microscopic factor $\tfrac{\fq_{z}(w)}{\fq_{0}(w)} - 1$.
This suggests that this factor should be considered in the choice of contour for the steep descent analysis.
Indeed, we have 
\[\tfrac{\fq_{z}(w)}{\fq_{0}(w)} - 1 = (-1)^{N+1}z^L\tts e^{-N\log(1-w)-(L-N)\log(w)}=-\fz\tts\fr^L e^{-\rho\ep^{-1}\log(1-w)-(1-\rho)\ep^{-1}\log(w)},\]
and so this factor yields an additional term of order $\ep^{-1}$ in the exponent.
The new exponent to be analyzed is $\ep^{-1}\bar\fx_j\tilde f_2(\ep^{1/2}v)$ with
\[\tilde f_2(v)=-f_2(v)-\bar\fx_j^{-1}\big(\rho\log(\rho-\bgamma v)+(1-\rho)\log(1-\rho+\bgamma v)\big)
=(\bar\fx_j^{-1}-1)f_2(v).\]
Thanks to this symmetry between the $\wt K_1$ and $\wt K_2$ factors, the argument for this second kernel is very similar to the first one, so we only sketch it.

We take the contour $\gamma_\eps^{(2)}$ to be given as a circle centered at $\frac12\gamma^{-1}\eps^{-1/2}$ with radius $r_\ep=\frac12\gamma^{-1}\eps^{-1/2}-a$.
As required, the contour contains the pole at $v=\frac{1}{\sqrt 2(1-\rho)^{1/2}} \eps^{-1/2}=\frac12\gamma^{-1}\eps^{-1/2}$.
Now the contour crosses the real line at $a$, while original variable $w$ lives in a circle centered at $1$ with radius $\rho-a_\ep$ with $a_\ep=\bgamma\ep^{1/2}a$.
The necessary decay of $\Re(\tilde f_2(v))$ as $v$ departs away from $a$ along the contour is proved in the same way as for $\wt K_1$ (note that $\log|1-w|$ is constant for $w$ along the contour, so only $\log|w|$ needs to be analyzed).
Next, one splits the microscopic and macroscopic contours as for $\wt K_1$.
The difference on the inner contours is estimated in exactly the same way as before, using Lem.~\ref{lem:polynom-limit-1}(b) and \eqref{lem:q-limit}, and after noting that the contours now cross the real axis at $a$ (instead of $-a$), which ensures the boundedness of the Hilbert--Schmidt integrals in $u$ and $u_j$ (which now involve a factor of $e^{(u+u_j)v}$).
The outer integrals are also estimated similarly, using Lem.~\ref{lem:polynom-limit-1}(c) and the fact that $\frac{\fq_{z}(w)}{\fq_{0}(w)} - 1$ remains bounded as $|w|\to\infty$ (in fact, it tends to $0$).

\vspace{3pt}
\noindent\underline{\it Conclusion}.\enspace
The above arguments clearly give, in addition to \eqref{eq:tildeK1-lim} and \eqref{eq:tildeK2-lim}, that $\wt K_1$, $\wt K_2$, $\bK^\circ_1$ and $\bK^\circ_2$ have finite Hilbert--Schmidt norms, with the first two being bounded uniformly in $\ep>0$.
Putting these facts together, we deduce that
\begin{align}
    \wt K_1\wt K_2(u_i,u_j) &\xrightarrow[\ep\to0]{}\frac{\fz}{\twopii[2]}
    \int_{-a+\I\rr}\d v_1\int_{a+\I\rr}\d v_2\int_0^{\infty}\d u\,\frac{e^{\bar\fx_i v_1^2 + (u_i+u)v_1 - H_\fz^+\ttsm(v_1)}}{e^{(\bar\fx_j-1) v_2^2 + (u_j+u)v_2 + H_\fz^-\ttsm(v_2)}}\\
    &\qquad =\frac{\fz}{\twopii[2]}\int_{-a+\I\rr}\d v_1\int_{a+\I\rr}\d v_2\frac{e^{\bar\fx_i v_1^2 + u_i v_1 - H_\fz^+\ttsm(v_1)}}{e^{(\bar\fx_j-1) v_2^2 + u_j v_2 + H_\fz^-\ttsm(v_2)}}\frac{1}{v_2 - v_1}.
\end{align}
Putting this together with \eqref{eq:kernel-over-set-change-of-contour} and \eqref{eq:kernel-limit-1-0} we get $\lim_{\ep\to0}\fD^{(\hat Y_0)}_{\fR^+_z} = \det \bigl(\fI -\chi_{\bar r} \bK^\circ_{\fz} \chi_{\bar r} \bigr)_{L^2(\{\bar\fx_1, \ldots, \bar\fx_{m}\} \times \rr)}$, finishing the proof.
\end{proof}

\begin{lem}\label{lem:unif-lower-bd-Grothendieck}
    Let $\bK^\circ_{\fz}$ be the kernel defined in \eqref{eq:K-plus-z-kernel}.
    Then there are constants $\varrho_*\in(0,1)$ and $c\in(0,\frac12)$ such that
    \begin{equation}
        \label{eq:unif-lower-bd-Grothendieck-limit}
        \left|\det \bigl(\fI - \P_{\bar r} \bK^\circ_{\fz} \P_{\bar r} \bigr)_{L^2(\{\bar\fx_1, \ldots, \bar\fx_m\} \times \rr)}-1\right|<c
    \end{equation}
    for all $\fz$ with $0<|\fz|\leq\varrho_*$.
    In particular, for every fixed $0<\varrho_0\leq\varrho_*$, and in the context of Lem.~\ref{lem:limits-of-dual-Grothendieck-polynomials}, we have
    \begin{equation}
        \label{eq:unif-lower-bd-Grothendieck}
        \left|\widehat{\fD}^{(Y_0)}_{\fR_z^+}-1\right|<2c
    \end{equation}
    for all $z$ with $|\fz|=\varrho_0$ and all small enough $\ep>0$.
    More generally, if $\varrho_0\in(0,1)$ is such that the determinant in \eqref{eq:unif-lower-bd-Grothendieck-limit} does not vanish for $|\fz|=\varrho_0$, then $\widehat{\fD}^{(Y_0)}_{\fR_z^+}$ is bounded away from $0$, uniformly in $z$ with $|\fz|=\varrho_0$ and in small enough $\ep>0$.
\end{lem}

\begin{proof}
    The bound \eqref{eq:unif-lower-bd-Grothendieck} follows from \eqref{eq:unif-lower-bd-Grothendieck-limit} and Lem.~\ref{lem:limits-of-dual-Grothendieck-polynomials}, so we only need to prove the first estimate.
    But this is simple.
    As we argued in the proof of Lem.~\ref{lem:limits-of-dual-Grothendieck-polynomials}, the first term in \eqref{eq:K-plus-z-kernel}, which we denote by $\bK^\circ_0$, is trace class after a suitable conjugation, and the second one is trace class as well under the same conjugation.
    Moreover, it is relatively easy to see, again based on the estimates of the last proof and using Lem.~\ref{lem:H-bd}, that this second term goes to $0$ in trace norm as $\fz\to0$.
    Then, by continuity of the Fredholm determinant with respect to the trace norm, we have
    \[\det \bigl(\fI - \chi_r \bK^\circ_{\fz} \chi_r \bigr)_{L^2(\{\bar\fx_1, \ldots, \bar\fx_{m}\} \times \rr)}
    \xrightarrow[\fz\to0]{}\det \bigl(\fI - \chi_r \bK^\circ_{0} \chi_r \bigr)_{L^2(\{\bar\fx_1, \ldots, \bar\fx_{m}\} \times \rr)}=1,\]
    the equality following from the fact that $\bK^\circ_{0}$ is strictly upper triangular.
    The bound \eqref{eq:unif-lower-bd-Grothendieck-limit} follows from this, again by continuity of the Fredholm determinant with respect to the trace norm.
    The last statement of the lemma follows in the same way from Lem.~\ref{lem:limits-of-dual-Grothendieck-polynomials}, since the determinant in \eqref{eq:unif-lower-bd-Grothendieck-limit} is continuous in $\fz$.
\end{proof}

Next we address the Fredholm determinant $\fD^{(Y_0)}_{\fR^+_{z} \cup \{w^-\} \setminus \{w^+\}}$ from \eqref{eq:Grothendieck-det}.
Recall that in that formula, $w^-$ and $w^+$ denote fixed Bethe roots in $\fR_{z}^+$ and $\fR_{z}^-$.
In our scaling limit, it will be convenient to extend the formula to more general $w^-$ and $w^+$.

Analogously to \eqref{eq:shifted-groth-det} we have 
\begin{equation}\label{eq:from-Y-to-hat-Y}
     (-1)^{\sn(N-1)}z^{-\sn L} \left(\prod_{w \in \fR^+_{z} \cup \{w^-\} \setminus \{w^+\}}\frac{w^{Y_0(1)-\hat Y_0(1) - \sn}}{(w-1)^{-\sn}}\right) \fD^{(Y_0)}_{\fR^+_{z} \cup \{w^-\} \setminus \{w^+\}} = \widehat{\fD}^{(Y_0)}_{\fR^+_{z} \cup \{w^-\} \setminus \{w^+\}},
\end{equation}
where $\widehat{\fD}^{(Y_0)}_{\fR^+_{z} \cup \{w^-\} \setminus \{w^+\}}$ is defined as in \eqref{eq:hatDY0} with $\fR^+_z$ replaced by $\fR^+_{z} \cup \{w^-\} \setminus \{w^+\}$ for some given $w^\pm \in \fR_z^\pm$.
We need to study a scaling limit of the right-hand side. 

\begin{lem}\label{lem:limits-of-dual-Grothendieck-polynomials-2}
    Under the hypotheses of Lem.~\ref{lem:limits-of-dual-Grothendieck-polynomials}, consider the determinant $\widehat{\fD}^{(Y_0)}_{\fR^+_{z} \cup \{w^-\} \setminus \{w^+\}}$ defined as in \eqref{eq:hatDY0} with $\fR^+_z$ replaced by $\fR^+_{z} \cup \{w^-\} \setminus \{w^+\}$ for some $w^\pm \in \fR_z^\pm$.
    \begin{enumerate}[label=\uptext{(\roman*)}]
        \item There is an analytic extension of $\widehat{\fD}^{(Y_0)}_{\fR^+_{z} \cup \{w^-\} \setminus \{w^+\}}$ to all $w^- \in \{w \in \cc : \Re w < 1-\rho\}$ and all $w^+ \in \{w \in \cc : \Re w > 1-\rho\}$. We denote this extension by $\widehat{\fD}^{(Y_0)}_{\fR^+_{z}}(w^-, w^+)$. 
        \item For rescaled variables $w^\pm=1-\rho+\bgamma\eps^{1/2}v^\pm$ with fixed $v^\pm$ such that $\Re v^-<0<\Re v^+$, one has
        \begin{equation}\label{eq:limits-of-dual-Grothendieck-polynomials-3}
        \lim_{\eps \to 0} \widehat{\fD}^{(Y_0)}_{\fR^+_{z}}(w^-, w^+)
        = \det \bigl(\fI - \chi_{\bar r}(\bK^\circ_\fz+\bK^{(v^-, v^+)}_\fz) \chi_{\bar r} \bigr)_{L^2(\{\bar\fx_1, \ldots, \bar\fx_{m}\} \times \rr)}
        \end{equation}
        with the kernels $\bK^\circ_\fz$ and $\bK^{(v^-, v^+)}_\fz$ given in \eqref{eq:K-plus-z-kernel} and \eqref{eq:limits-of-dual-Grothendieck-polynomials-3-kernel}.
        The limit is uniform over $|\fz|=\varrho_0$ for any fixed $0 < \varrho_0 < 1$.
    \end{enumerate}
\end{lem}

\begin{proof}
The derivation of \eqref{eq:kernel-over-set-change-of-contour-0} only uses that $\fR^+_z$ has $N$ elements, all different from $0$ and $1$, so the formula also holds for the set $\fR^+_{z} \cup \{w^-\} \setminus \{w^+\}$, with $\fq^+_z(u)$ replaced by $\prod_{w \in \fR^+_{z} \cup \{w^-\} \setminus \{w^+\}} (u - w) = \fq_{z}^{+}(u) \frac{u - w^-}{u - w^+}$.
Then using $\frac{(u - w^-)(v - w^+)}{(u - w^+)(v - w^-)} - 1=\frac{(u-v)(w^--w^+)}{(u - w^+)(v - w^-)}$, we have, with the contours as in \eqref{eq:kernel-over-set-change-of-contour-0} and $\Gamma_0$ not enclosing $w^-$,
\begin{multline}
K_{\fR^+_{z} \cup \{w^-\} \setminus \{w^+\}}(b_i, x_i; b_j, x_j) - K_{\fR^+_{z}}(b_i, x_i; b_j, x_j) \\
=-\frac{1}{(2 \pi \I)^2} \oint_{\Gamma_{1}} \d u \oint_{\Gamma_{0}} \d v\,\frac{v^{x_i + b_i - 2} (1-v)^{N- b_i + 1}}{u^{x_j + b_j - 1} (1-u)^{N- b_j + 1}} \frac{\fq_{z}^{+}(u)}{\fq_{z}^{+}(v)} \frac{w^- - w^+}{(v - w^-)(u - w^+)}.
\end{multline}
So
\begin{equation}\label{eq:kernel-K-plus-minus-prelimit}
K_{\fR^+_{z} \cup \{w^-\} \setminus \{w^+\}}(b_i, x_i; b_j, x_j) = K_{\fR^+_{z}}(b_i, x_i; b_j, x_j) +  (w^+ - w^-) K^{(1)}(b_i, x_i) K^{(2)}(b_j, x_j)
\end{equation}
with 
\begin{align}
K^{(1)}(b_i, x_i) &= \frac{1}{2 \pi \I} \oint_{\Gamma_{0}}\! \d w \,\frac{w^{x_i + b_i - 2}}{(1- w)^{b_i - 1}} \frac{1}{w - w^-} \frac{(w-1)^{N}}{\fq_{z}^{+}(w)},\label{eq:kernel-K-plus-minus-1} \\
K^{(2)}(b_j, x_j) &= \frac{1}{2 \pi \I} \oint_{\Gamma_{1}}\! \d w \,\frac{(1-w)^{b_j-1}}{w^{x_j + b_j - 1}} \frac{1}{w - w^+} \frac{\fq_{z}^{+}(w)}{(w-1)^N}.\label{eq:kernel-K-plus-minus-2}
\end{align}
Using this kernel in the determinant yields the desired analytic extension as claimed in (i).

Now we scale the kernel variables as in the proof of the previous lemma, i.e., $b_i=\rho\ep^{-1}\bar\fx_i$+1 and $x_i=-\ep^{-1}\bar\fx_i+\gamma\ep^{-1/2} u_i$.
That lemma gives us the limit of $K_{\fR^+_{z}}$ after conjugation, so all we need is to compute the scaling limits of the two preceding kernels. 

The kernel $K^{(1)}(b_i,x_i)$ differs from the kernel defined in \eqref{eq:K1-def}, evaluated at $x=0$, only in that the integrand has the additional factor $\frac{1}{w - w^-}$.
Recall our choice of contour $\gamma^{(1)}_\ep$ for \eqref{eq:K1-rescaled}, which is a circle centered at $-\gamma\ep^{-1/2}$ with radius $\gamma\ep^{-1/2}-a$ for some $a>0$ (which is arbitrary).
This means that $w$ is a circle of radius $1-\rho-\eps^{1/2}\bgamma a$ centered at the origin.
From the above expansion for $w^-$, this implies that if we choose $a>|\Re v^-|$ (recall $\Re v^-<0$) then $w^-$ is outside the $w$  contour for small enough $\ep>0$, as desired.
Since we also have $\frac{1}{w - w^-}=\frac{\ep^{-1/2}}{\bgamma(v-v^-)}$, which is bounded by a constant times $\ep^{-1/2}$ if $v\in-a+\I\rr$ with $a=|\Re v^-|+1$, 
then, proceeding in the same way as in the previous proof, we get
\begin{equation}\label{eq:K1-limit}
\gamma (1-\rho)^{-x_i-b_i+1}\rho^{b_i-1}K^{(1)}(b_i, x_i) \xrightarrow[\eps \to 0]{} \frac{\bgamma^{-1}}{2 \pi \I} \int_{-a+\I\rr} \d v\,e^{\bar\fx_i v^2 + u_i v-H^+_\fz(v)} \frac{1}{v - v^-}
\end{equation}
in $L^2(\rr_{>\bar r_i})$, with $a\geq|\Re v^-|+1$ (note that, compared to \eqref{eq:wtK1} and the derivation of \eqref{eq:tildeK1-lim}, there is no explicit $\ep^{-1/2}$ prefactor on the left-hand side, because we get it from the factor $\frac{1}{w - w^-}$).

For the kernel $K^{(2)}$ we proceed as before, rewriting the integrand as we did in \eqref{eq:K2-def} and comparing now with \eqref{eq:wtK2} and the derivation of \eqref{eq:tildeK2-lim}.
The choice of contour $\gamma^{(2)}_\ep$ in the previous proof is so that $w$ lives in a circle centered at $1$ with radius $\rho-\bgamma\eps^{1/2}a$.
We need to ensure that $w^+$ lies outside this contour, so from the above expansion, and since $\Re v^+>0$, we need to take $a>\Re v^+$.
Computing as before, we now get
\begin{equation}\label{eq:K2-limit}
(1-\rho)^{x_j+b_j-1}\rho^{-b_j+1}K^{(2)}(b_j, x_j) \xrightarrow[\eps \to 0]{} \frac{\fz}{2 \pi \I} \int_{a+\I \rr} \d v\,e^{(1-\bar\fx_j)v^2 - u_j v-H^-_\fz(v)} \frac{1}{v - v^+}
\end{equation}
in $L^2(\rr_{>\bar r_j})$.
Then using $w^- - w^+=\ep^{1/2}\bgamma(v^--v^+)$, the last term in \eqref{eq:kernel-K-plus-minus-prelimit}, scaled and conjugated as in the previous proof, converges in trace norm to the kernel $\bK^{(v^-, v^+)}_\fz$ given in \eqref{eq:limits-of-dual-Grothendieck-polynomials-3-kernel}, with $a^-\geq|\Re v^-|+1$ and $a^+\geq\Re v^++1$.
Thanks to the Gaussian factors $e^{\bar\fx_i v^2}$ and $e^{(1-\bar\fx_j)v^2}$ (note $\bar\fx_i$ and $1-\bar\fx_j$ are strictly positive), the contours $\pm a^\pm+\I\rr$ can be shifted to contours with any choice of $a^->|\Re v^-|$ and $a^+>\Re v^+$.
This gives the limit \eqref{eq:limits-of-dual-Grothendieck-polynomials-3}.
\end{proof}

\subsection{Scaling limit of the main Fredholm determinant}

The results from the previous section give us scaling limits for the factors $\fD^{(Y_0)}_{\fR_z^+}$ and (an extension of) $\fD^{(Y_0)}_{\fR_z^+\cup\{w_1^-\}\setminus\{w_2^+\}}$ appearing in \eqref{eq:multipoint-formula-Grothendieck-final-full}.
The main thing left to do is to derive the limit of the Fredholm determinant in that formula.
The limit will be expressed in terms of the contours $\fSigma^\pm_{\delta,\psi}$ and $\fSigma^\pm$ introduced in \eqref{eq:Sigma-contours} and \eqref{eq:Sigma-intro}.

\subsubsection{Brownian hitting functional}

The function $G_\fz$ defined in \eqref{eq:Gminus-2} will arise as the scaling limit of the random walk hitting functionals in the TASEP formulas.
It is not immediately obvious that the expectation there is finite. The following lemma shows that it is, and that it moreover has Gaussian decay as $u\to\infty$ with explicit control on its growth as $\Re v^+\to\infty$.
We state it for $G_\fz(u,v^+;\fh_0)$ with a general $\fh_0\in\UC_\per$, defined by \eqref{eq:bold-tau} and \eqref{eq:Gminus-2} with $\fh_0$ in place of $\fh^{(\fa)}_0$.

\begin{rem}\label{rem:fubini}
    The order in which the expectation and the integral in $v$ are computed in \eqref{eq:Gminus-2} is important, and the two cannot be exchanged in general: on the event $\{\ftau<1\}$ the integrand is absolutely integrable over $a^++\I\rr$, thanks to the Gaussian factor $e^{(1-\ftau)v^2}$, but the integral of its absolute value grows like $\log\frac{1}{1-\ftau}$ as $\ftau\to1$, and for general $\fh_0\in\UC_\per$ this may fail to be integrable with respect to the law of $\ftau$.
    The proof of the next lemma will rely on first rewriting the integral in $v$ in a form which takes advantage of the oscillations of the integrand, and only then computing the expectation.
\end{rem}

\begin{lem}\label{lem:Gminus-bd}
    Assume that $|\fz|=\varrho_0$ for some fixed $\varrho_0\in(0,1)$.
    Let $\bar h=\sup_{x\in[0,1]}\fh_0(x)\vee0$ (which is finite because $\fh_0\in\UC_\per$).
    Fix $\psi\in(\frac{\pi}{6},\frac{\pi}{2})$ and $\delta>0$.
    Then there is a constant $C>0$ such that 
    \[|G_{\fz}(u,v^+;\fh_0)|\leq C\tts e^{\Re (v^+)^2\vee0 + \bar h\Re v^+-u^2/9}\]
    for all $u\geq0$ and $v^+\in\fSigma^+_{\delta,\psi}$.
    Moreover, the right-hand side of \eqref{eq:Gminus-2} does not depend on the choice of $a^+>\Re v^+$.
\end{lem}

\begin{proof}
We split off the singularity at $v=v^+$ in the integrand by writing
\[\frac{e^{-H_\fz^-(v)}}{v-v^+}=\frac{e^{-H_\fz^-(v^+)}}{v-v^+}+R_{v^+}\tsm(v)\qquad\uptext{with}\quad R_{v^+}\tsm(v)=\frac{e^{-H_\fz^-(v)}-e^{-H_\fz^-(v^+)}}{v-v^+}.\]
Note that $R_{v^+}\tsm(v)$ is analytic in the right half-plane.
We want to write each term on the right-hand side as a Laplace transform.
For the first term, we can simply write
\[\frac1{v-v^+}=\int_0^\infty\d\xi\,e^{-(v-v^+)\xi},\]
which is valid for $\Re v=a^+>\Re v^+$.
For the second one, we let $M=\sup_{v:\tts\Re(v)>\delta/2}|e^{-H_\fz^-(v)}|$ and use Cauchy's estimate 
for $v$ with $\Re v>\delta$ to write $|(e^{-H_\fz^-})'(v)|\leq M/(\Re v-\delta/2)\leq 2M/\delta$.
Integrating $(e^{-H_\fz^-})'$ along the segment between $v$ and $v^+$ and using the estimate, we get $|R_{v^+}\tsm(v)|\leq 2M/\delta$ for such $v$.
We also have the trivial bound $|R_{v^+}\tsm(v)|\leq 2M/|v-v^+|\leq 2M/|\Im v-\Im v^+|$ for $\Re v>\delta$.
Now fix some $\sigma>\delta$ and focus on the integral over $v\in \sigma+\I\rr$.
Splitting the domain according to $|\tsm\Im v-\Im v^+|\leq\delta$ and $|\tsm\Im v-\Im v^+|>\delta$, we have
\[\int_{\sigma+\I\rr}\d v\,|R_{v^+}\tsm(v)|^2\leq\frac{(2M)^2}{\delta^2}2\delta
+\int_{\{|y-\Im v^+|\geq\delta\}}\!\d y\,\frac{4M^2}{(y-\Im v^+)^2}\leq\frac{16M^2}{\delta},\]
where in the first region we used the Cauchy estimate, and in the second one we used the trivial bound. This implies that
\[C\coloneqq\sup_{\sigma>\delta}\int_{\sigma+\I\rr}\d v\,|R_{v^+}\tsm(v)|^2<\infty,\]
with $C$ depending on $\delta$, but being bounded uniformly in $v^+\in\fSigma^+_{\delta,\psi}$.
The finiteness of the above supremum implies, by the Paley-Wiener theorem for the half-plane, see e.g., \cite[Thm.~19.2]{rudin}, that there is a (complex-valued) $f_{v^+}\in L^2(\rr_{\geq0})$ which satisfies 
\begin{equation}\label{eq:lapl}
    R_{v^+}\tsm(v)=\int_0^\infty\d\xi\,e^{-(v-\delta)\xi}\tts f_{v^+}\tsm(\xi)
\end{equation}
for $\Re v>\delta$, and such that $\|f_{v^+}\tsm\|_2=C'\leq\sqrt{C/2\pi}$ which, we note, is bounded uniformly in $v^+\in\fSigma^+_{\delta,\psi}$.

Thanks to the above splitting and representations, we have
\begin{multline}
\itwopii\int_{a^++\I\rr}\!\d v\,\frac{e^{(1-\ftau)v^2 + \fB(\ftau)v - H_\fz^-(v)}}{v-v^+}
=\frac{e^{-H^-_\fz(v^+)}}{\twopii}\int_{a^++\I\rr}\d v\int_0^\infty\d\xi\,e^{(1-\ftau)v^2 + \fB(\ftau)v-(v-v^+)\xi}\\
+\itwopii\int_{a^++\I\rr}\d v\int_0^\infty\d\xi\,e^{(1-\ftau)v^2 + \fB(\ftau)v-(v-\delta)\xi}\tts f_{v^+}\tsm(\xi).
\end{multline}
For $\ftau<1$, the Gaussian factor ensures that both integrals on the right-hand side are absolutely convergent (for the second one, this uses the fact that $a^+>\Re v^+\geq\delta$), so using Fubini and $\itwopii\int_{a^++\I\rr}\d v\ts e^{sv^2+(b-\xi)v}=e^{s\p^2}(b,\xi)$, the above becomes, on the event $\{\ftau<1\}$,
\begin{multline}
e^{-H^-_\fz(v^+)}\int_0^\infty\d\xi\,e^{(1-\ftau)\p^2}(\fB(\ftau),\xi)e^{v^+\xi}+\int_0^\infty\d\xi\,e^{(1-\ftau)\p^2}(\fB(\ftau),\xi)e^{\delta \xi}\tts f_{v^+}\tsm(\xi)\\
=e^{-H^-_\fz(v^+)} \ee\big[e^{v^+\fB(1)}\uno{\fB(1)\geq0}\big|\mathcal{F}_{\ftau}\big]+\ee\big[e^{\delta\fB(1)}f_{v^+}\tsm(\fB(1))\uno{\fB(1)\geq0}\big|\mathcal{F}_{\ftau}\big],
\end{multline}
where we used the strong Markov property.
Multiplying the last identity by $\fz\tts\uno{\ftau<1}$ and taking expectation on both sides, we deduce that
\begin{multline}
    G_{\fz}(u,v^+;\fh_0)
    =\fz\tts e^{-H^-_\fz(v^+)} \ee_{\fB(0)=u}\!\big[e^{v^+\fB(1)}\uno{\fB(1)\geq0}\uno{\ftau<1}\big] \\
 +\fz\ts\ee_{\fB(0)=u}\!\big[e^{\delta\fB(1)}f_{v^+}\tsm(\fB(1))\uno{\fB(1)\geq0}\uno{\ftau<1}\big].\label{eq:9873}
\end{multline}
This shows, in particular, that the right-hand side of \eqref{eq:Gminus-2} does not depend on $a^+$.

In order to obtain the desired estimate, we may now bound each term on the right-hand side above separately. For the first one we use the fact that (since $\fB$ has variance parameter $2$) $(e^{v^+\fB(t)-t(v^+)^2})_{t\geq0}$ is a martingale, so Doob's optional stopping theorem gives $\ee[e^{v^+\fB(1)}|\mathcal{F}_{\ftau\wedge1}]=e^{v^+\fB(\ftau\wedge1)+(1-\ftau\wedge1)(v^+)^2}$, and multiplying by $\uno{\ftau<1}$ and taking expectations we get
\begin{equation}
\ee_{\fB(0)=u}\!\big[e^{v^+\fB(1)}\uno{\fB(1)\geq0}\uno{\ftau<1}\big]=\ee_{\fB(0)=u}\!\big[e^{(1-\ftau)(v^+)^2+v^+\fB(\ftau)}\uno{\ftau<1}\big]-\ee_{\fB(0)=u}\!\big[e^{v^+\fB(1)}\uno{\fB(1)<0}\uno{\ftau<1}\big].
\end{equation}
The modulus of the first expectation on the right-hand side is bounded by $e^{\Re (v^+)^2\vee0 + \bar h\Re v^+}\pp_{\fB(0) =u}(\ftau<1)$. 
And since $\Re v^+>0$ for $v^+\in\fSigma^+_{\delta,\psi}$, the modulus of the second expectation is bounded simply by $\pp_{\fB(0) =u}(\ftau<1)$. 
Hence, using also that $\bar h\geq0$ by definition, the first term on the right-hand side of \eqref{eq:9873} is bounded in modulus by a constant times
\[|\fz|\tts e^{\Re (v^+)^2\vee0 + \bar h\Re v^+}\pp_{\fB(0) =u}(\ftau<1).\]
For the second term, we use Cauchy-Schwarz to bound the square of its modulus by
\begin{equation}
|\fz|^2\ee_{\fB(0) =u}\big[e^{2\delta\fB(1)}|f_{v^+}\tsm(\fB(1))|^2\uno{\fB(1)>0}\big]\pp_{\fB(0) =u}(\ftau<1).
\end{equation}
A computation shows that $\ee_{\fB(0) =u}\big[|f_{v^+}\tsm(\fB(1))|^2e^{2\delta\fB(1)}\uno{\fB(1)>0}\big]\leq\frac{e^{2\delta u+4\delta^2}}{2\sqrt\pi}\|f_{v^+}\tsm\|^2_2$, so the term can be estimated by
\[c\tts e^{\delta u+2\delta^2}\sqrt{\pp_{\fB(0) =u}(\ftau<1)}\]
for some $c>0$ which does not depend on $v^+$.

Putting the two bounds together yields
\[|G_\fz(u,v^+;\fh_0)|\leq c\tts\big(e^{\Re (v^+)^2\vee0 + \bar h\Re v^+}+e^{\delta u+2\delta^2}\big)\sqrt{\tts\pp_{\fB(0) =u}(\ftau<1)}\]
for some $c>0$.
The probability can be bounded by $1$ when $0<u\leq\bar h$ and by $\pp_{\fB(0)=u}(\min_{s\in[0,1]}\fB(s)\leq\bar h)\leq e^{-(u-\bar h)^2/4}$ for $u>\bar h$.
Thus
\[|G_\fz(u,v^+;\fh_0)|\leq c'\tts\big(e^{\Re (v^+)^2\vee0 + \bar h\Re v^+}+e^{\delta u+2\delta^2}\big) e^{-u^2/(17/2)}\]
for some $c'>0$. 
This yields the result.
We note for later use that the above argument only uses $\Re v^+\geq\delta$ so, in particular, the identity \eqref{eq:9873} remains valid, with the same proof, if $\delta$ is replaced there (and in \eqref{eq:lapl}) by any $\sigma\in(0,\delta]$ ($\|f_{v^+}\tsm\|_2$ would then be bounded by a constant depending on $\sigma$, uniformly in $v^+$ with $\Re v^+\geq\delta$).
\end{proof}

\subsubsection{Domain mapping}

Recall that our goal in this subsection is to compute $\lim_{\ep\to0}\det (I - K)_{\ell^2(\fR_z)}$, where $K$ is the kernel specified in Thm.~\ref{cor:multipoint-formula-Grothendieck-final-full} with the initial data $Y_0$ and the terminal conditions $\xi$ fixed in \eqref{eq:initial-Y} and \eqref{eq:initial-a}.
Our aim in this part is to map the domain of the Fredholm determinant from $\ell^2(\fR_z)$ to $L^2$ of a suitable contour.
It will be convenient first to rewrite the kernel the $\fR_z^-\times\fR_z^+$ block of the kernel $K$ slightly.
Let $k_\star\in\zz$ be as in \eqref{eq:k-star} and $g_0\in\rr$ be an auxiliary constant to be chosen below
and use $\fq_0(w^+)^{k_\star-1} = z^{(k_\star-1) L} = \fq_0(w^-)^{k_\star-1}$ for $w^\pm \in \fR_z^\pm$ to write \eqref{eq:Kmp-few-full} as
\begin{equation}
K(w^-, w^+) = \frac{1}{w^- - w^+} \frac{\widehat{\fD}^{(Y_0)}_{\fR^+_{z} \cup \{w^-\} \setminus \{w^+\}}}{\widehat{\fD}^{(Y_0)}_{\fR_z^+}} \frac{\hat\ff^{-}(w^-)}{\hat\ff^{+}(w^+)},
\end{equation}
where 
\begin{align}
\hat\ff^{-}(w^-) &= \frac{(1 - w^-)^{-\sn + k_\star N - 2N +1} e^{t(w^- - 1+\rho)-g_0}}{(w^-)^{-\sn -k_\star(L-N) +\xi_N - \hat Y_0(1) + L - 1}} \frac{\fq^+_{z}(w^-)^2}{w^- - 1 + \rho}, \qquad\label{eq:ff-minus} \\
\hat\ff^{+}(w^+) &= L^2 \frac{(1 - w^+)^{-\sn + k_\star N - 1} e^{t(w^+ - 1+\rho)-g_0}}{(w^+)^{-\sn -(k_\star+2)(L-N) + \xi_N - \hat Y_0(1) + L + 1}} \frac{w^+ - 1 + \rho}{\fq^-_{z}(w^+)^2}.\label{eq:ff-plus}
\end{align} 
Here we have used the identities \eqref{eq:shifted-groth-det} and \eqref{eq:from-Y-to-hat-Y} and, in the second line, the identity
\begin{equation}\label{eq:q-derivative}
(\fq^+_{z})'(w^+) = \tfrac{\fq_{z}'(w^+)}{\fq^-_{z}(w^+)} = L \tfrac{(w^+)^{L-N-1} (w^+-1)^{N-1}}{\fq^-_{z}(w^+)} (w^+ - 1 + \rho)
\end{equation}
for $w^+\in\fR^+_z$.

\begin{rem}\label{rem:k-star}
In $\hat\ff^{\pm}$, and in the rest of the argument, $\sn$, $\hat Y_0(1)$ and $k_\star$ appear only through the combinations $\sn+k_\star(L-N)+\hat Y_0(1)$ and $-\sn+k_\star N$.
By \eqref{eq:k-star}, \eqref{eq:fx-ep}, \eqref{eq:sfn} and \eqref{eq:Y-hat-1}, and ignoring integer parts, these do not change if we make the replacements
\[k_\star\longmapsto\alpha\eps^{-1/2}\ft,\quad \sn\longmapsto\rho\eps^{-1}\fx_0-\rho\eps^{-1}\fa,\quad \hat Y_0(1)\longmapsto- \beta\eps^{-3/2}\ft + \eps^{-1}(1-\fx_0) + \gamma\eps^{-1/2}r_{0}.\]
We will use these values when computing asymptotics.
\end{rem}

The blocks $\fR_z^+\times\fR_z^+$ and $\fR_z^+\times\fR_z^-$ will remain for now as given in \eqref{eq:Kpp-few} and \eqref{eq:Kpm-few} (with $a_m$ replaced by $\xi_N$, and with the hitting time $\tau^*$ defined with respect to the curve defined by the $\xi_i$'s).

Now we turn to changing the domain of the Fredholm determinant.
Each of the determinants in its series expansion $\det (I - K)_{\ell^2(\fR_z)} = 1 + \sum_{n \geq 1} \frac{(-1)^n}{n!} \sum_{w_1, \ldots, w_n \in \fR_z} \det [K(w_i, w_j)]_{1 \leq i,j \leq n}$ can be viewed as a multivariate function of the variables $w_1, \ldots, w_n$, and we may apply Lem.~\ref{lem:sum-over-roots} successively to each of these variables to turn the sums over $\fR_z$ into contour integrals.
Define, accordingly (and using Lem.~\ref{lem:limits-of-dual-Grothendieck-polynomials-2}(i) to extend analytically the $\gamma^-\times\gamma^+$ block of $K$), 
\[
\tilde K(w_1, w_2) = K(w_1, w_2) \frac{L z^L(w_2 - 1 + \rho)}{w_2(w_2-1)\fq_{z}(w_2)},
\]
and let $\gamma^\pm$ be contours with positive orientations and so that $\gamma^+$ encircles all the points in $\fR^+_z$ but not $1$ and $\gamma^-$ encircles all the points in $\fR^-_z$ but not $0$.
The resulting series, with the sums over $\fR_z$ replaced by the integrals of $\det [\tilde K(w_i, w_j)]_{1 \leq i,j \leq n}$ over $(\gamma^- \cup \gamma^+)^n$ (with respect to $\itwopii\d w_i$), is again the expansion of a Fredholm determinant, which yields
\begin{equation}\label{eq:K-gamma-p-m}
    \det (I - K)_{\ell^2(\fR_z)} = \det (I - \tilde K)_{L^2(\gamma^+ \cup \gamma^-)}
\end{equation}
(where the space $L^2(\gamma^+ \cup \gamma^-)$ on the right-hand side implicitly carries the weight $\itwopii$).
We will decompose the contours $\gamma^\pm$ as $\gamma^\pm_{\outlab} - \gamma^\pm_{\inlab}$, with $\gamma^\pm_{\outlab}$ given as a closed simple curve which contains $\fR_z^\pm$, $\gamma^-_{\inlab}$ given as a contour containing only the pole at $0$, and $\gamma^+_{\inlab}$ given as a contour containing only the pole at $1$ (all with positive orientations).
The contour choices will be specified later on when we perform the asymptotics.

\subsubsection{Reformulation of the Fredholm determinant}\label{sec:fred-reform}

A key difficulty in performing the asymptotics of the kernel $\tilde K$  on the right-hand side of \eqref{eq:K-gamma-p-m} lies in its $(+,+)$ block over the $\gamma^+_\inlab$ contour, which turns out to be hard to control (see the comment after \eqref{eq:fBplus-in-bd}).
In order to overcome this issue, we need to further rewrite the Fredholm determinant.

Let
\[g(\tau,b,w) = \tau \log (1-w) + (-\xi_N + b - \tau - 1)\log w.\]
Then, using the identity \eqref{eq:q-derivative} in the $(+,+)$ block, we may write the $(+,+)$ and $(+,-)$ blocks of the kernel $\tilde K$ as
\begin{align}
\tilde K(w^+,\tilde w^+) &= -A\P_{\xi_N} B^+(w^+,\tilde w^+),\\
\tilde K(w^+,w^-) &= \tilde K^0_{\shp \shm}(w^+,w^-) - A\P_{\xi_N} B^-(w^+,w^-),
\end{align}
with
\begin{align}
A(w, y) &= \ee_{B^*_{0} = y} \biggl[\frac{1}{\twopii}\oint_{\Gamma_{1}}\!\d v\,\frac{e^{g(\tau^*,B^*_{\tau^*},v)-g(\tau^*,B^*_{\tau^*},1-\rho)}}{w-v}\frac{\fq^+_z(v)}{(v-1)^N}\tts \uno{\tau^* < N} \biggr],\qquad\quad\mbox{}\label{eq:Akjs}\\
B^+(y,w) & = \frac{(1-\rho)^{y - \xi_N - 1}}{w^{y - \xi_N}}\frac{\fq^-_z(w)}{w^{L - N}}\frac{z^L}{\fq_z(w)}, \label{eq:B-plus} \\
B^-(y,w) & = \frac{Lz^L(1-\rho)^{y - \xi_N - 1}}{w^{y - \xi_N + 1}} \frac{(w - 1)^{N-1}(w-1+\rho)}{\fq^+_z(w)\fq_z(w)}, \label{eq:B-minus} \\
\tilde K^0_{\shp \shm}(w^+,w^-) & = \frac{Lz^L(w^--1+\rho)}{w^-(w^--1)\fq_z(w^-)}\frac{1}{w^+-w^-}.
\end{align}
The kernel $\tilde K$ can then be expressed in block form, split according to $\gamma^+\cup\gamma^-$, as
\begin{equation}\label{eq:limits-of-determinant-proof-2}
\tilde K=\begin{bmatrix}
    -A\P_{\xi_N} B^+ & \tilde K^0_{\shp \shm}-A\P_{\xi_N} B^-\\
    \tilde K_{\shm\shp} & 0
\end{bmatrix},
\end{equation}
where $\tilde K_{\shm\shp}$ denotes the $(-,+)$ block of $\tilde K$.
Note that the convolutions over $\ell^2(\zz_{>\xi_N})$ are actually finite sums, since $B^*_0=y$ implies that $y+\tau^*\leq B^*_{\tau^*}\leq \xi_{N-\tau^*}\leq \xi_1$ so, in particular, the summand vanishes if $y>\xi_1$.
This justifies the use of algebraic properties of determinants to come in the rest of this subsection (since they effectively amount to operations on finite matrices).

The solution to the difficulty involving the $(+,+)$ block will be to use the cyclic property of the determinant to move the variable $w^+$ inside the entries of the kernel, so that $A\P_{\xi_N} B^+$ gets replaced by $\P_{\xi_N} B^+A\P_{\xi_N}$.
The advantage is that the part of the convolution of $B^+$ and $A$ which runs over $\gamma^+_\inlab$ can be computed explicitly, and its scaling limit can be computed transparently.

Define the kernel
\[P^\hit_{N,L}(y,y')=\pp_{B^*_0=y'}\bigl(\tau^*<N,\,B^*_N=y+L\bigr).\]
In what follows we use $\uno{\gamma^+_{\inlab}}$ and $\uno{\gamma^+_{\outlab}}$ to denote multiplication by $w \longmapsto \uno{w\in\gamma^+_{\inlab}}$ and by $w \longmapsto \uno{w\in\gamma^+_{\outlab}}$ on $L^2(\gamma^+)$.

\begin{lem}\label{lem:plusplus-rewr}
For $y,y'>\xi_N$ and $w^-\in\gamma^-$,
\[B^+\uno{\gamma^+_{\inlab}}\tilde K^0_{\shp\shm}(y,w^-)=0\qqand
B^+\uno{\gamma^+_{\inlab}}A(y,y')=-\fz\tts P^\hit_{N,L}(y,y').\]
\end{lem}

\begin{proof}
For the first equality, we only need to show that $\itwopii\oint_{\gamma^+_{\inlab}}\d w\,\frac{B^+(y,w)}{w-w^-}=0$, but this is straightforward, because the integrand is analytic inside $\gamma^+_{\inlab}$ (here we use that $w^-\in\gamma^-$, which lies outside the interior of $\gamma^+_\inlab$).
For the second one, we take the contour $\Gamma_1$ in \eqref{eq:Akjs} to lie inside $\gamma^+_{\inlab}$ (as we must).
Then we have
\begin{align}
    B^+\uno{\gamma^+_{\inlab}}A(y,y')
    &=\frac{1}{\twopii[2]}\oint_{\gamma^+_{\inlab}}\!\d w\,\ee_{B^*_0=y'}\left[\oint_{\Gamma_1}\!\d v\,e^{g(\tau^*,B^*_{\tau^*},v)-g(\tau^*,B^*_{\tau^*},1-\rho)}\frac{\fq^+_z(v)}{(v-1)^N}\frac{B^+(y,w)}{w-v}\uno{\tau^* < N}\right]\\
    &=\ee_{B^*_0=y'}\!\left[\itwopii[2]\oint_{\Gamma_1}\!\d v\,e^{g(\tau^*,B^*_{\tau^*},v)-g(\tau^*,B^*_{\tau^*},1-\rho)}\frac{\fq^+_z(v)}{(v-1)^N}\oint_{\gamma^+_{\inlab}}\!\!\!\d w\,\frac{B^+(y,w)}{w-v}\uno{\tau^* < N}\right]\\
    &=\ee_{B^*_0=y'}\!\left[\itwopii\oint_{\Gamma_1}\d v\,e^{g(\tau^*,B^*_{\tau^*},v)-g(\tau^*,B^*_{\tau^*},1-\rho)}\frac{\fq^+_z(v)}{(v-1)^N}B^+(y,w)\uno{\tau^* < N}\right],
\end{align}
where in the second equality we used Fubini (using also that the expectation in that expression is a finite sum) and where in the third line we used Cauchy's formula (and again the fact that $B^+(y,\cdot)$ is analytic inside $\gamma^+_{\inlab}$).
The dependence on $v$ in the integrand is captured in the factor (note that the factors involving $\fq_z^+(v)$ cancel in this formula)
\[e^{g(\tau^*,B^*_{\tau^*},v)}(v-1)^{-N}v^{-y+\xi_N-L+N}=(-1)^{N}v^{B^*_{\tau^*} - \tau^* - y - L + N - 1}(1-v)^{\tau^*-N},\]
which decays like $|v|^{-y+B^*_{\tau^*}-L-1}$ at infinity.
Since $B^*_{\tau^*}\leq\xi_{N-\tau^*}\leq\xi_1<\xi_N+L$ and $y>\xi_N$, we have $y-B^*_{\tau^*}+L\geq2$, so there is no pole at infinity, and we may compute the above $v$ integral as minus the residue at $0$, giving
\begin{align*}
  B^+\uno{\gamma^+_{\inlab}}A(y,y')&=-\ee_{B^*_0=y'}\!\left[\frac{(-1)^Nz^L(1-\rho)^{y-B^*_{\tau^*}+\tau^*}}{\rho^{\tau^*}}\itwopii\oint_{\Gamma_0}\d v\,\frac{v^{B^*_{\tau^*} - \tau^* - y - L + N - 1}}{(1-v)^{N-\tau^*}}\uno{\tau^* < N}\right]\\
  &=-\fz\ts\ee_{B^*_0=y'}[Q^{N-\tau^*}(y+L,B^*_{\tau^*})\uno{\tau^*<N}]
  =-\fz\ts\pp_{B^*_0=y'}\big(\tau^*<N,\,B^*_N=y+L\big),
\end{align*}
where in the second equality we used \eqref{eq:Q} with $\theta=1-\rho$ and $\hat\alpha=\rho/(1-\rho)$ together with \eqref{eq:z-rescaling} (recall that $\rho=N/L$), and in the third one the Markov property.
\end{proof}

Recall that $\gamma^+=\gamma^+_\outlab-\gamma^+_\inlab$, so a product of two kernels $L$ and $M$ over $\gamma^+$ can be written as $LM=L\uno{\gamma^+_\outlab}M-L\uno{\gamma^+_\inlab}M$.
Thus, in terms of products over $\gamma^+$, the lemma says that
\begin{equation}\label{eq:BA-split}
B^+A=B^+\uno{\gamma^+_{\outlab}}A+\fz\tts P^\hit_{N,L},\qquad
B^+\tilde K^0_{\shp \shm}=B^+\uno{\gamma^+_{\outlab}}\tilde K^0_{\shp \shm}
\end{equation}
as kernels on $\zz_{>\xi_N}\times\zz_{>\xi_N}$ and $\zz_{>\xi_N}\times\gamma^-$.

\begin{lem}\label{lem:main-TASEP-det-reform} We have 
\begin{equation}\label{eq:det-rewr-123}
\det(I-\tilde K)_{L^2(\gamma^+\cup\gamma^-)}
=\det\!\left(I-M\right)_{L^2(\gamma^-)\oplus\ell^2(\zz_{>\xi_N})},
\end{equation}
where the kernel $M$ is given in block form by
\[M=\begin{bmatrix}
    \tilde K_{\shm\shp}\tilde K^0_{\shp \shm} & -\tilde K_{\shm\shp}A\\
    B^-+B^+\uno{\gamma^+_{\outlab}}\tilde K^0_{\shp \shm} & -B^+\uno{\gamma^+_{\outlab}}A-\fz\tts P^\hit_{N,L}
\end{bmatrix}.\]
\end{lem}

\begin{proof}
Since the $(-,-)$ block of $\tilde K$ vanishes, \eqref{eq:limits-of-determinant-proof-2} gives
\[\det(I-\tilde K)_{L^2(\gamma^+\cup\gamma^-)}
=\det\!\big(I+A\P_{\xi_N} B^+-(\tilde K^0_{\shp \shm}-A\P_{\xi_N} B^-)\tilde K_{\shm\shp}\big)_{L^2(\gamma^+)}
=\det(I-UV)_{L^2(\gamma^+)}\]
with
\[U=\begin{bmatrix}\tilde K^0_{\shp \shm} & -A\P_{\xi_N}\end{bmatrix},\qquad\qquad
V=\begin{bmatrix}\tilde K_{\shm\shp}\\ \P_{\xi_N}(B^++B^-\tilde K_{\shm\shp})\end{bmatrix}.\]
By the cyclic property of the determinant,
\[\det(I-UV) = \det(I-VU) = \det\!\left(I-\begin{bmatrix} \tilde K_{\shm\shp}\tilde K^0_{\shp \shm} & -\tilde K_{\shm\shp}A\\
(B^++B^-\tilde K_{\shm\shp})\tilde K^0_{\shp \shm} & -(B^++B^-\tilde K_{\shm\shp})A
\end{bmatrix}\right),\]
where the determinant on the left-hand side is computed over $L^2(\gamma^+)$ while the other two are computed over $L^2(\gamma^-)\oplus\ell^2(\zz_{>\xi_N})$.
Subtracting from the second row on the right-hand side the first one premultiplied by $B^-$, which does not change the value of the determinant, we get
\[\det(I-\tilde K)_{L^2(\gamma^+\cup\gamma^-)}
=\det\!\left(I-\begin{bmatrix}
\tilde K_{\shm\shp}\tilde K^0_{\shp \shm} & -\tilde K_{\shm\shp}A\\
B^-+B^+\tilde K^0_{\shp \shm} & -B^+A
\end{bmatrix}\right).\]
Using \eqref{eq:BA-split}, 
this yields \eqref{eq:det-rewr-123}.
\end{proof}

\subsubsection{Computation of the scaling limit}

Having formula \eqref{eq:det-rewr-123}, we can now take its scaling limit. 

\begin{prop}\label{prop:limits-of-kernel}
Assume that \eqref{eq:z-rescaling} holds and that the values $\xi$ satisfy \eqref{eq:barTASEPini}. Assume also that $|\fz|=\varrho_0\ts$ for some fixed $\varrho_0\in(0,1)$ such that the determinant in \eqref{eq:unif-lower-bd-Grothendieck-limit} does not vanish for $|\fz|=\varrho_0$ (in particular, any $\varrho_0\in(0,\varrho_*]$, with $\varrho_*$ as given in Lem.~\ref{lem:unif-lower-bd-Grothendieck}). 
Then there are $0 < \delta_{\outlab} < \delta_\inlab$ (where $\delta_{\outlab}$ can take any value in $(0, c \sqrt{-\log|\fz|})$ for some constant $c \in (0,1)$, and $\delta_\inlab$ can take any value larger than $\sqrt{-\log|\fz|}$) so that for any $\psi^\pm_\outlab\in(\frac{\pi}{4},\frac{\pi}{2})$ satisfying \eqref{eq:psi-bound} and $\psi_\inlab\in(\frac{\pi}{6},\frac{\pi}{4})$ satisfying \eqref{eq:psi-small-bound}, the Fredholm determinant on the right-hand side of \eqref{eq:det-rewr-123} converges as $\eps \to 0$ to 
\begin{equation}\label{eq:limits-of-determinant}
\det\!\big(\fI-\bK^{(\fh_0,\fa)}_\fz\big)_{L^2(\fSigma^-)\oplus L^2(\rr_{>0})}
\end{equation}
where $\bK^{(\fh_0,\fa)}_\fz$ is the kernel defined in \eqref{eq:bK-lim}.
Moreover, the Fredholm determinant on the right-hand side of \eqref{eq:det-rewr-123} is bounded uniformly in $\fz$ with $|\fz|=\varrho_0$ and in small enough $\ep$.
\end{prop}

\begin{proof}
We divide the proof in several steps.

\vskip3pt
\noindent\underline{\it Contour choice}.\enspace
We begin by specifying the contours which appear in \eqref{eq:det-rewr-123}.
We define them via their images with respect to the transformation $w= 1-\rho+\bgamma\ep^{1/2} v$, so that they are given through
\begin{equation}\label{eq:transformation}
\gamma^\pm = 1-\rho+\bgamma\ep^{1/2} \Gamma^\pm,
\end{equation}
where the macroscopic contours
\[\Gamma^\pm=\Gamma^\pm_{\outlab}-\Gamma^\pm_{\inlab}\]
are defined next.

To specify the outer contours, for $\psi\in(0,\frac{\pi}{2})$ and $\Lambda>0$, let $\mathcal S_\outlab(\psi,\Lambda)$ be the positively oriented closed curve formed by the two rays going from $0$ to $\Lambda e^{\pm\I\psi}$ and the half-circle centered at $\Lambda\cos\psi$ going from $\Lambda e^{-\I\psi}$ to $\Lambda e^{\I\psi}$.
We set
\begin{equation}\label{eq:Gamma-contours}
\Gamma^\pm_\outlab=\pm\big(\delta_\outlab + \eps^{-1/2}\,\mathcal S_\outlab(\psi^\pm_\outlab,\Lambda_\outlab)\big)
\end{equation}
(which are also positively oriented), where the parameters are as follows.
The angles $\psi^\pm_{\outlab}$ can be taken to be any choice satisfying
\begin{equation}\label{eq:psi-bound}
\psi^\pm_\rho < \psi^\pm_{\outlab} < \bar\psi^\pm_\rho,
\end{equation}
where $\psi^\pm_\rho$ are the angles defined in Prop.~\ref{prop:bethe-geometry}\ref{it:bethe-geometry-2}, and where
\begin{equation}\label{eq:psi-bar}
\bar\psi^-_\rho = \arccos\!\Big(\ttsm\Big(\tfrac{1 - \rho + \rho^2 - \sqrt{\rho(1-\rho^2) (2-\rho)}}{2}\Big)^{1/2} \Big)\quad\uptext{if }\rho>\tfrac12,\qquad \bar\psi^-_\rho=\tfrac{\pi}{2}\quad\uptext{if }\rho\leq\tfrac12,
\end{equation}
and $\bar\psi^+_\rho=\bar\psi^-_{1-\rho}$.
Note that the right-hand side of the first formula in \eqref{eq:psi-bar} is in $(\frac{\pi}{4}, \frac{\pi}{2})$ for every $\rho\in(0,1)$ (being equal to $\frac{\pi}{4}$ for $\rho =0$ or $\rho=1$, and equal to $\frac{\pi}{2}$ for $\rho = \frac{1}{2}$), while $\psi^-_\rho=\frac{\pi}{4}$ for $\rho\geq\frac12$ and $\psi^+_\rho=\frac{\pi}{4}$ for $\rho\leq\frac12$, so \eqref{eq:psi-bound} can be satisfied for every $\rho\in(0,1)$. 
After fixing the angles $\psi^\pm_{\outlab}$, we choose any $0 < \delta_{\outlab} < \delta_0$ (where $\delta_0$ is from Prop.~\ref{prop:bethe-geometry}\ref{it:bethe-geometry-2} with $\psi^\pm=\psi^\pm_\outlab$, which means that we can take any $\delta_{\outlab} \in (0, c \sqrt{-\log|\fz|})$ for some constant $c \in (0,1)$) and then take $\Lambda_{\outlab}$ sufficiently large so that, thanks to Prop.~\ref{prop:bethe-geometry}\ref{it:bethe-geometry-2}, the contours $\Gamma^\pm_\outlab$ include the rescaled Bethe roots from $\fR^\pm_z$, using the rescaling \eqref{eq:transformation}.

To specify the inner contours we use the curves $\mathcal S^\pm_\inlab(\psi,\Lambda,d)$ introduced before Prop.~\ref{prop:bethe-geometry}, and set
\begin{equation}\label{eq:Gamma-in-contours}
\Gamma^\pm_\inlab=\eps^{-1/2}\,\mathcal S^\pm_\inlab(\psi_\inlab,\Lambda_\inlab,\eps^{1/2}\delta_\inlab)
\end{equation}
(so that $\Gamma^\pm_\inlab$ is formed by the two rays going from $\pm\delta_\inlab$ to $\pm(\delta_\inlab+\eps^{-1/2}\Lambda_\inlab e^{\pm\I\psi_\inlab})$ and a curve joining these two points), where the parameters are as follows.
The angle $\psi_{\inlab}$ is chosen to satisfy 
\begin{equation}\label{eq:psi-small-bound}
\arccos\!\Big(\ttsm\big(\tfrac{1-\rho+\rho^2+\sqrt{\rho(1-\rho)(2-\rho)(1+\rho)}}{2}\big)^{1/2}\Big) < \psi_\inlab < \tfrac{\pi}{4}.
\end{equation}
Note that the expression on the left-hand side takes values in $[\frac{\pi}{6}, \frac{\pi}{4})$ (with the minimum attained at $\rho = \frac{1}{2}$).
We choose $\delta_\inlab> \sqrt{-\log \varrho_0}$ and then take $\Lambda_\inlab$ small enough so that, due to Prop.~\ref{prop:bethe-geometry}\ref{it:bethe-geometry-3}, the contours $\Gamma^\pm_\inlab$ enclose the points corresponding to $w=1$ and $w=0$, respectively, under the rescaling \eqref{eq:transformation} and the rescaled Bethe roots $\frac{\fR_z^\pm - 1+\rho}{\bgamma\ep^{1/2}}$ lie inside $\Gamma^\pm_{\outlab} - \Gamma^\pm_{\inlab}$.

Finally we split each of the contours into near and far parts, as follows: for a fixed choice of $\kappa\in(0,\frac1{10})$, and for $\diamond\in\{\outlab,\inlab\}$, we set
\begin{equation}\label{eq:Gamma-near-far-contours}
\Gamma^\pm_{\diamond} = \Gamma^\pm_{\diamond, \nearlab} \cup \Gamma^\pm_{\diamond, \farlab}
\end{equation}
with
\begin{equation}\label{eq:Gamma-near-far-contours-2}
\Gamma^\pm_{\diamond,\nearlab} = \{w\in\Gamma^\pm_\diamond\!:|w\mp\delta_\diamond|\leq \eps^{-\kappa}\},\qquad
\Gamma^\pm_{\diamond,\farlab}=\Gamma^\pm_{\diamond}\setminus\Gamma^\pm_{\diamond,\nearlab}.
\end{equation}
We also write $\Gamma^\pm_\nearlab=\Gamma^\pm_{\inlab,\nearlab}\cup\Gamma^\pm_{\outlab,\nearlab}$ and $\Gamma^\pm_\farlab=\Gamma^\pm_{\inlab,\farlab}\cup\Gamma^\pm_{\outlab,\farlab}$.

\vskip3pt
\noindent\underline{\it Scaling and conjugation.}\enspace
We scale the variables $w^\pm\in\gamma^\pm$ and $y\in\zz_{>\xi_N}$ as
\[w^\pm= 1-\rho+\bgamma\ep^{1/2} v^\pm,\qquad y = \xi_N+\lceil\gamma\ep^{-1/2} u\rceil,\]
with $v^\pm\in\Gamma^\pm$ and $u>0$ (we will ignore the integer part in the notation in all that follows).
Here, $w^-$ and $y$ are the variables of the Fredholm determinant in \eqref{eq:det-rewr-123}, while $w^+$ is the integration variable in the products over $\gamma^+$ inside the entries of its kernel.
In particular, this maps the domain of the Fredholm determinant from $L^2(\gamma^-)\oplus\ell^2(\zz_{>\xi_N})$ to $L^2(\Gamma^-)\oplus L^2(\rr_{>0})$ where, for the variable $u$, we are identifying $\ell^2(\zz_{>\xi_N})$ functions in $y$ with functions in $L^2(\rr_{>0})$ in $u$ which are constant on the intervals $\gamma^{-1}\ep^{1/2}(k-1,k]$, $k\geq1$.

We define a new kernel $\hat M$ given as follows:
\begin{equation}\label{eq:Lhat-conj}
    \hat M=\begin{bmatrix}
    \hat K_{\shm\shp}\hat K^0_{\shp \shm} & -\hat K_{\shm\shp}\hat A\\
    \hat B^-+\hat B^+\uno{\Gamma^+_{\outlab}}\hat K^0_{\shp \shm} & -\hat B^+\uno{\Gamma^+_{\outlab}}\hat A-\fz\tts \hat P^\hit_{N,L}
\end{bmatrix},
\end{equation}
where we have extended the notation $\uno{\gamma^+_\outlab}$ to $\uno{\Gamma^+_\outlab}$ and where, writing $w^\pm=1-\rho+\bgamma\eps^{1/2}v^\pm$ for $v^\pm\in\Gamma^\pm$ and $y=\xi_N+\gamma\eps^{-1/2}u$, $y'=\xi_N+\gamma\eps^{-1/2}u'$ for $u,u'>0$,    
\begin{alignat}{2}
    \hat K_{\shm\shp}(v^-,v^+) &= 2v^-\tilde K_{\shm\shp}(w^-,w^+), &\qquad
    \hat B^+(u,v^+) &= \gamma\bgamma\tts B^+(y,w^+),\\
    \hat K^0_{\shp\shm}(v^+,v^-) &= \bgamma^2\eps\tts\tilde K^0_{\shp\shm}(w^+,w^-)(2v^-)^{-1}, &\qquad
    \hat B^-(u,v^-) &= \gamma\bgamma^2\eps^{1/2}B^-(y,w^-)(2v^-)^{-1},\\
    \hat A(v^+,u) &= A(w^+,y), &\qquad
    \hat P^\hit_{N,L}(u,u') &=\gamma\eps^{-1/2}P^\hit_{N,L}(y,y').
\end{alignat}
The factors $2v^-$ and $(2v^-)^{-1}$ amount to conjugating the first row and column of the kernel by the function $v^-\longmapsto2v^-$ (and have been introduced for later convenience), while part of the constant factors amounts to conjugating its second row and column by the constant $\gamma\bgamma$; these conjugations preserve the value of the Fredholm determinant.
The remaining factors account for the Jacobians arising from the changes of variables: a factor $\bgamma\eps^{1/2}$ for each product over $v^+$, another one for each kernel whose second variable is $v^-$, and a factor $\gamma\eps^{-1/2}$ for each kernel whose second variable is $u$.
Hence the result will follow if we prove that 
\begin{equation}\label{eq:limits-of-determinant-hat}
\lim_{\eps \to 0} \det (I - \hat M)_{L^2(\Gamma^-)\oplus L^2(\rr_{>0})} = \det (\fI - \bK^{(\fh_0,\fa)}_\fz)_{L^2(\fSigma^-)\oplus L^2(\rr_{>0})}.
\end{equation}

We will prove \eqref{eq:limits-of-determinant-hat} directly at the level of the Fredholm series expansion of the determinant on the left-hand side.
To this end, the main thing to be shown is that $\hat M$ converges pointwise to $\hat\bK_\fz$ when the $v^-$ variable is restricted to $\Gamma^-_{\nearlab}$ and to $0$ if this variable is in $\Gamma^-_{\farlab}$, and is bounded suitably on the whole domain. 
We will prove this separately for each of the factors making up the blocks of $\hat M$.

\vskip3pt
\noindent\underline{\it Asymptotics of $\hat\ff^{\pm}$}.\enspace
In order to compute the limit of our kernels, we need to derive asymptotics for the functions $\hat\ff^{\pm}$.
We begin with $\hat\ff^-$. 
Write
\begin{equation}\label{eq:f-minus}
\hat\ff^{-}(w^-) = \frac{e^{f(w^-)-g_0}}{w^- - 1 + \rho} \ts \frac{\fq^+_{z}(w^-)^2}{(w^--1)^{2N}},
\end{equation}
where 
\begin{equation}\label{eq:f-def}
f(w) = t (w-1+\rho) + (\sn + k_\star(L-N) - \xi_N + \hat Y_0(1) - L + 1) \log w + (-\sn + k_\star N+1) \log (1 - w).
\end{equation}
Recall that $w^-=1-\rho+\bgamma\ep^{1/2}v^-$ for some $v^-\in \Gamma^-$.

Suppose first that $w^-\in\gamma^-_{\diamond, \nearlab}$ for $\diamond\in\{\inlab,\outlab\}$, so that $v^-\in \Gamma^-_{\diamond, \nearlab} $, and recall that, by Rem.~\ref{rem:k-star}, we may compute using $k_\star = \alpha \eps^{-1/2} \ft$.
Then using the scaling choice for $t$ from \eqref{eq:scaled-t} together with $\hat Y_0(1) = - \beta\eps^{-3/2}\ft + \eps^{-1}(1-\fx_0) + \gamma\eps^{-1/2}r_{0}$ from Rem.~\ref{rem:k-star}, and \eqref{eq:TASEPini-reexpr}/\eqref{eq:initial-a}, which yield
\[-\xi_N + \hat Y_0(1) - L = - \beta\eps^{-3/2}\ft + \eps^{-1}(\fa-\fx_0) + \gamma\eps^{-1/2}(r_0-\fh_0(\fa)) + \eps^{-1/2} o(1),\]
we may write (recalling also from Rem.~\ref{rem:k-star} that $\sn = \rho\eps^{-1}\fx_0-\rho\eps^{-1}\fa$)
\begin{equation}\label{eq:f-expansion}
f(w^-) = \eps^{-3/2} \ft f_3(\eps^{1/2} v^-) + (\fa - \fx_0)\eps^{-1}f_2(\eps^{1/2}v^-)+ (r_0 - \fh_0(\fa))\eps^{-1/2} f_1(\eps^{1/2} v^-) + f_0(\eps^{1/2} v^-),
\end{equation}
where 
\begin{align}
f_3(\ep^{1/2}v^-) &= \nu\bgamma\tts \ep^{1/2}v^- + ((1 - \rho)\alpha-\beta) \log (1-\rho +\bgamma\ep^{1/2}v^-) + \alpha \rho \log (\rho - \bgamma \ep^{1/2}v^-),\qquad \label{eq:f3-def} \\
f_2(\ep^{1/2}v^-) &= (1-\rho)\log (1-\rho +\bgamma\ep^{1/2}v^-) + \rho\log(\rho - \bgamma \ep^{1/2}v^-),\qquad \label{eq:f2-def} \\
f_1(\ep^{1/2}v^-) &= \gamma\log (1-\rho +\bgamma\ep^{1/2}v^-),\qquad \label{eq:f1-def} \\
f_0(\ep^{1/2}v^-) &= \log (1-\rho +\bgamma \ep^{1/2}v^-) + \log (\rho - \bgamma \ep^{1/2}v^-) + \CO(1).
\end{align}
In view of the parameter choices \eqref{eq:parameters} and \eqref{eq:bgamma}, we have
\begin{equation}\label{eq:f-approximations}
\begin{gathered}
f_3(\ep^{1/2}v^-)-f_3(0) = - \tfrac{\ep^{3/2}}{3} (v^-)^3 + \CO(\ep^2|v^-|^4),\qquad
f_1(\ep^{1/2}v^-)-f_1(0) = \eps^{1/2} v^- + \CO(\ep|v^-|^2), \\
f_2(\ep^{1/2}v^-)-f_2(0) = -\ep(v^-)^2 + \CO(\ep^{3/2}|v^-|^3), \qquad 
f_0(\ep^{1/2}v^-)-f_0(0) = \CO(\ep^{1/2}|v^-|),
\end{gathered}
\end{equation}
uniformly over $\ep^{1/2}v^-$ in a compact set.
In particular, since $|v^-|\leq \delta_{\diamond} + \ep^{-\kappa} \leq 2 \ep^{-\kappa}$ for $v^-\in \Gamma^-_{\diamond,\nearlab}$ and for sufficiently small $\eps$, 
this yields 
\begin{equation}\label{eq:f-limit}
f(w^-) - f(1 - \rho) = - \tfrac{\ft}{3} (v^-)^3 - (\fa - \fx_0)(v^-)^2 +(r_0-\fh_0(\fa))v^- + \CO(\ep^{1/2-4\kappa})
\end{equation}
for all $v^-\in\Gamma^-_{\diamond, \nearlab}$.
Then choosing $g_0=f(1-\rho)$, we may write \eqref{eq:f-minus} as
\[\hat\ff^{-}(w^-) = \frac{e^{- \frac{\ft}{3}(v^-)^3+(\fx_0-\fa)(v^-)^2+(r_0-\fh_0(\fa))v^-+\CO(\ep^{1/2-4\kappa})}}{\bgamma \eps^{1/2} v^-+\CO(\eps^{1-2\kappa})} \frac{\fq^+_{z}(w^-)^2}{(w^--1)^{2N}},\]
and further using Lem.~\ref{lem:polynom-limit-1}(a), which in our setting gives $\frac{\fq^+_{z}(w^-)^2}{(w^--1)^{2N}}=e^{2H^+_\fz(v^-)}(1+\CO(\ep^\kappa))$ (here we apply the lemma with a parameter $\kappa'\in(4\kappa,\frac12-\kappa)$ in place of $\kappa$, so that $|v^-|\leq2\ep^{-\kappa}\leq\ep^{-\kappa'/4}$ and $\ep^{1/2-\kappa'}|\ttsm\log\ep|\leq\ep^{\kappa}$ for small $\ep$), we deduce that
\begin{equation}
\hat\ff^{-}(w^-) = \eps^{-1/2} \frac{e^{- \frac{\ft}{3} (v^-)^3 + (\fx_0 - \fa)(v^-)^2 +(r_0-\fh_0(\fa))v^- + 2H^+_\fz(v^-)}}{\bgamma v^-} \big(1+\CO(\ep^{\kappa})\big)\label{eq:f1-limit}
\end{equation}
for $v^-\in\Gamma^-_{\diamond, \nearlab}$, and under the restriction $\kappa<\frac{1}{10}$ (so that $\kappa<\frac{1}{2}-4\kappa$). 

Next we bound $\hat\ff^{-}$ on the whole contour $\gamma^-$.
From (a) and (c) of Lem.~\ref{lem:polynom-limit-1} and \eqref{eq:f-minus} (with the choice $g_0=f(1-\rho)$), we have 
\begin{equation}\label{eq:f-minus-tail}
|\hat\ff^{-}(w^-)| \leq C\tts \frac{e^{\Re(f(w^-) -f(1-\rho))}}{|w^- - 1 + \rho|}
\end{equation}
for $w^- \in \gamma^-$.
To estimate the exponent, we split it according to each of the terms in \eqref{eq:f-expansion}.
The main one is the first.
In Lems.~\ref{lem:steep-1} and \ref{lem:steep-3} we show that $\Gamma^-_{\outlab,\farlab}$ and $\Gamma^-_{\inlab,\farlab}$ are steep descent contours for the function $f_3(\eps^{1/2}\ts\cdot)$, which yields the following estimate:
\begin{equation}\label{eq:f3-rate-0}
\ep^{-3/2}\Re(f_3(\ep^{1/2}v^-)-f_3(0))\leq C-c\tts|v^-|^3\qquad\uptext{for all }v^-\in\Gamma^-;
\end{equation}
for $\Gamma^-_\farlab$ this is proved in the cited lemmas, while for $\Gamma^-_\nearlab$ this follows directly from \eqref{eq:f-approximations} together with the fact that $\Re(v^-)^3\geq c|v^-|^3-C$ along the rays making up this part of the contour.
For the remaining terms we note that $f_0$, $f_1$ and $f_2$ are bounded along the contours and satisfy \eqref{eq:f-approximations} near the origin, so
\begin{gather}
    \ep^{-1}\big|f_2(\ep^{1/2}v^-)-f_2(0)\big|\leq C|v^-|^2,\qquad
    \ep^{-1/2}\big|f_1(\ep^{1/2}v^-)-f_1(0)\big|\leq C|v^-|,\\
    \big|f_0(\ep^{1/2}v^-)-f_0(0)\big|\leq C(1+|v^-|)
\end{gather}
for all $v^-\in\Gamma^-$.
Using these bounds and \eqref{eq:f3-rate-0} in \eqref{eq:f-expansion} gives $\Re(f(w^-)-f(1-\rho))\leq C-c|v^-|^3$ for some $c,C>0$, and then \eqref{eq:f-minus-tail} yields
\begin{equation}\label{eq:ff-minus-bd}
|\hat\ff^{-}(w^-)| \leq C \eps^{-1/2} \tfrac{1}{|v^-|}\tts e^{- c |v^-|^3}\qquad\uptext{for all }v^-\in\Gamma^-.
\end{equation}

We can analyze the function $\hat\ff^{+}$ similarly. We write \eqref{eq:ff-plus} as 
\begin{align}
\hat\ff^{+}(w^+) = L^2 \frac{(w^+ - 1 + \rho) e^{f(w^+)-f(1-\rho)}}{(w^+)^2(1 - w^+)^{2}} \frac{(w^+)^{2(L-N)}}{\fq^-_{z}(w^+)^2},
\end{align}
where the function $f$ is defined in \eqref{eq:f-def} (and using $g_0=f(1-\rho)$).
Then proceeding as before and using the asymptotics \eqref{eq:f-limit} and Lem.~\ref{lem:polynom-limit-1}(b) as well as $w^+=1-\rho+\bgamma\eps^{1/2}v^+\in\gamma^+_{\diamond,\nearlab}$ with $\diamond\in\{\inlab,\outlab\}$, we have
\begin{equation}\label{eq:f2-limit}
\hat\ff^{+}(w^+) = \frac{\eps^{-3/2} \tts\bgamma}{\rho^2(1-\rho)^2} v^+e^{-\frac{\ft}{3} (v^+)^3 + (\fx_0 - \fa)(v^+)^2 + (r_0-\fh_0(\fa))v^+ - 2H^-_\fz(v^+)}\big(1+\CO(\ep^{\kappa})\big)
\end{equation}
for $w^+\in\gamma^+_{\diamond, \nearlab}$.
The bound on the whole contour is obtained in the same way, now using parts (b) and (c) of Lem.~\ref{lem:polynom-limit-1} and the bound \eqref{eq:f3-rate-plus} from Lem.~\ref{lem:steep-2}, and now gives
\begin{equation}
    \label{eq:ff-plus-bd}
        \frac{1}{|\hat\ff^+(w^+)|} \leq C \eps^{3/2} \frac{1}{|v^+|}\tts e^{- c|v^+|^3}
\end{equation}
for some $c,C>0$. and for all $v^+\in\Gamma^+$.

\vskip3pt
\noindent\underline{\it Limit of $\hat K_{\shm\shp}$}.\enspace
We begin with $\hat K_{\shm\shp}$.

\vskip3pt
\noindent\emph{Limit on the inner domain.}\enspace
The limits \eqref{eq:f1-limit} and \eqref{eq:f2-limit} yield 
\[\eps^{-1}\frac{\hat\ff^{-}(w^-)}{\hat\ff^{+}(w^+)}\xrightarrow[\eps\to0]{}\frac{\rho(1-\rho)}{2v^-v^+}\frac{e^{\frac{\ft}{3} (v^+)^3 + (\fa - \fx_0)(v^+)^2 - (r_0-\fh_0(\fa))v^+ + 2H^-_\fz(v^+)}}{e^{\frac{\ft}{3} (v^-)^3 + (\fa - \fx_0)(v^-)^2 - (r_0-\fh_0(\fa))v^- - 2H^+_\fz(v^-)}}\]
for $w^\pm\in\gamma^\pm_{\nearlab}$.
Using this together with $w^--w^+=\bar\gamma\ep^{1/2}(v^--v^+)$, the asymptotics
\begin{equation}
    \frac{L z^L (w^\pm - 1 + \rho)}{w^\pm(w^\pm-1)\fq_{z}(w^\pm)} = \frac{\eps^{-1/2}\bgamma v^\pm}{\rho(1-\rho)+\CO(\eps^{1/2})}\frac{\fz}{\fz-e^{-(v^\pm)^2+\CO(\ep^{1/2-3\kappa})}}\label{eq:fz-frac-lim}
\end{equation}
(thanks to Lem.~\ref{lem:q-limit}), and Lems.~\ref{lem:limits-of-dual-Grothendieck-polynomials} and \ref{lem:limits-of-dual-Grothendieck-polynomials-2}, yields
\begin{equation}\label{eq:mp-in-cvgce}
    \begin{aligned}
    \hat K_{\shm\shp}(v^-,v^+) &= 2v^-\tilde K_{\shm\shp}(w^-,w^+) 
    =\frac{2v^-}{w^- - w^+}\,\frac{\widehat\fD^{(Y_0)}_{\fR_z^+}(w^-, w^+)}{\widehat\fD^{(Y_0)}_{\fR_z^+}}\, \frac{\hat\ff^{-}(w^-)}{\hat\ff^{+}(w^+)}\, \frac{Lz^L (w^+ - 1 + \rho)}{w^+(w^+-1)\fq_{z}(w^+)} \\
    &\xrightarrow[\ep\to0]{}-\bK_{\shm\shp}(v^-,v^+)
    \end{aligned}
\end{equation}
for $v^\pm\in\Gamma^\pm_{\nearlab}$, where the limiting kernel $\bK_{\shm\shp}(v^-,v^+)$ is defined in \eqref{eq:limits-of-determinant-mp}.

\vskip3pt
\noindent\emph{Estimates on the whole contours.}\enspace
Note that
\begin{equation}\label{eq:6429}
\Big|\frac{L z^L (w - 1 + \rho)}{w(w-1)\fq_{z}(w)}\Big|\leq C\ep^{-1/2}|v|\,\Big|\frac{z^L}{\fq_z(w)}\Big|\leq C'\ep^{-1/2}|v|
\end{equation}
for $v\in\Gamma^\pm$ (by \eqref{eq:fz-frac-lim} on $\Gamma^\pm_\nearlab$ and by \eqref{eq:Bethe-poly-bad-bound} on $\Gamma^\pm_\farlab$).
Using this together with \eqref{eq:ff-minus-bd} and \eqref{eq:ff-plus-bd}, we get
\[|\hat K_{\shm\shp}(v^-,v^+)|\leq C\,\bigg|\tfrac{\widehat\fD^{(Y_0)}_{\fR^+_z}(w^-,w^+)}{\widehat\fD^{(Y_0)}_{\fR^+_z}}\bigg|\,e^{-c|v^-|^3-c|v^+|^3}.\]
The denominator in the ratio is bounded away from $0$ by Lem.~\ref{lem:unif-lower-bd-Grothendieck}, while the numerator satisfies
\begin{equation}\label{eq:Groth-growth}
    \big|\widehat\fD^{(Y_0)}_{\fR^+_z}(w^-,w^+)\big|\leq C\tts e^{C|v^-|^2+C|v^+|^2}
\end{equation}
for $v^\pm\in\Gamma^\pm$.

To see this, recall that for a rank one perturbation $A+f\otimes g$ of a kernel $A$ one has 
\begin{equation}
\det (I+A+f \otimes g) =\det (I+A)\big(1+\langle g,(I+A)^{-1}f\rangle\big).\label{eq:rank-one}
\end{equation}
By \eqref{eq:kernel-K-plus-minus-prelimit}, the kernel in the determinant $\widehat\fD^{(Y_0)}_{\fR^+_z}(w^-,w^+)$ is a rank one perturbation of $K_{\fR^+_z}$, so
\begin{equation}
    \widehat\fD^{(Y_0)}_{\fR^+_z}(w^-,w^+)=\widehat\fD^{(Y_0)}_{\fR^+_z}\,\Big(1-(w^+-w^-)\big\langle K^{(2)},\chi_Y\big(I-\chi_YK_{\fR^+_z}\chi_Y\big)^{-1}\chi_YK^{(1)}\big\rangle\Big),
\end{equation}
where $K^{(1)}$ and $K^{(2)}$ are the functions given in \eqref{eq:kernel-K-plus-minus-1} and \eqref{eq:kernel-K-plus-minus-2} and $Y$ is as in \eqref{eq:72098}.
The operator norm of $(I-\chi_YK_{\fR^+_z}\chi_Y)^{-1}$ is bounded uniformly in $\ep$, because $\widehat\fD^{(Y_0)}_{\fR^+_z}$ is bounded away from $0$ by Lem.~\ref{lem:unif-lower-bd-Grothendieck} while the kernel $\chi_YK_{\fR^+_z}\chi_Y$, after scaling and conjugation as in the proofs of Lems.~\ref{lem:limits-of-dual-Grothendieck-polynomials} and \ref{lem:limits-of-dual-Grothendieck-polynomials-2}, converges in trace norm.
Then using Lem.~\ref{lem:unif-lower-bd-Grothendieck} again, and since $w^+-w^-=\ep^{1/2}\bgamma(v^+-v^-)$, it is enough to show that $\|K^{(1)}\|_2\leq C\tts e^{C|v^-|^2}$ and $\|K^{(2)}\|_2\leq C\tts e^{C|v^+|^2}$, with the norms computed after the same scaling and conjugation.
Consider the function $K^{(1)}$.
For $|v^-|\leq c_0\tts\ep^{-1/2}$ with $c_0$ small, we may estimate the function using the contour $\gamma^{(1)}_\ep$ from the proof of Lem.~\ref{lem:limits-of-dual-Grothendieck-polynomials} (with a fixed $a<\delta_\outlab$).
With this choice, $K^{(1)}$ equals the integral over $\gamma^{(1)}_\ep$, which is bounded as in the proof of \eqref{eq:K1-limit}, minus the residue at $w=w^-$, which by \eqref{eq:G-expansion}, \eqref{eq:fs-expansion} and Lem.~\ref{lem:polynom-limit-1} is bounded in absolute value by $C\tts e^{C|v^-|^2+u_i\Re v^-/2}$.
For $|v^-|>c_0\tts\ep^{-1/2}$ we may use instead a small fixed circle around the origin, on which the integrand is bounded by $e^{C\ep^{-1}}\leq e^{C'|v^-|^2}$.
The bound for $K^{(2)}$ is obtained in the same way.
We deduce that
\begin{equation}\label{eq:mp-out-bd}
    |\hat K_{\shm\shp}(v^-,v^+)| \leq  C\tts e^{-c|v^-|^3-c|v^+|^3}\qquad\uptext{for }v^\pm\in\Gamma^\pm,
\end{equation}
for some $c,C>0$ and all small enough $\ep$.

\vskip3pt
\noindent\underline{\it Limit of $\hat K^0_{\shp\shm}$}.\enspace
This limit follows from \eqref{eq:fz-frac-lim} and the asymptotics $w^+-w^-=\bar\gamma\ep^{1/2}(v^+-v^-)$, which yield
\begin{equation}\label{eq:pm-in-cvgce}
    \hat K^0_{\shp\shm}(v^+,v^-) = \bgamma^2\eps\tilde K^0_{\shp\shm}(w^+,w^-)(2v^-)^{-1}=\frac{\bgamma^2}{2\tts w^-(w^--1)}\,\frac{z^L}{\fq_z(w^-)}\,\frac{1}{v^+-v^-}\xrightarrow[\ep\to0]{}\bK^0_{\shp\shm}(v^+,v^-),
\end{equation}
for $v^\pm\in\Gamma^\pm_{\nearlab}$, where the limiting kernel $\bK^0_{\shp\shm}(v^+,v^-)$ is defined in \eqref{eq:limits-of-determinant-pm}.
Moreover, since $|v^+-v^-|\geq2\delta_\outlab$, we also get (similarly to \eqref{eq:6429})
\begin{equation}\label{eq:pm-in-bd}
    |\hat K^0_{\shp\shm}(v^+,v^-)| \leq C
\end{equation}
for $v^\pm\in\Gamma^\pm$.

\vskip3pt
\noindent\underline{\it Limits of $\hat B^+$ and $\hat B^-$.}\enspace
We have
\begin{equation}
    (1-\rho)^{y-\xi_N}(w^+)^{-y+\xi_N}=e^{\gamma\eps^{-1/2}u[\log(1-\rho)-\log(1-\rho+\bgamma\eps^{1/2}v^++\CO(\eps^{1-4\kappa}))]}=e^{-uv^++u\CO(\eps^{1/2-2\kappa})}\label{eq:967}
\end{equation}
using \eqref{eq:fs-expansion}.
Now using Lems. \ref{lem:q-limit} and \ref{lem:polynom-limit-1}(b) together with the identity $\gamma\bgamma=1-\rho$ we get, for $v^+\in\Gamma^+_{\nearlab}$ and uniformly for $u$ in compact subsets of $[0,\infty)$,
\begin{align}
    \hat B^+(u, v^+) &= \gamma\bgamma\frac{(1-\rho)^{y - \xi_N - 1}}{(w^+)^{y - \xi_N}}\frac{\fq^-_z(w^+)}{(w^+)^{L - N}}\frac{z^L}{\fq_z(w^+)}\\
    &\xrightarrow[\ep\to0]{}-\gamma\bgamma(1-\rho)^{-1}e^{-uv^++H^-_\fz(v^+)}\frac{\fz}{\fz-e^{-(v^+)^2}}
    =-\fB^+(u,v^+).
\end{align}

To derive a bound valid on the whole contour we note that for $v^+\in\Gamma^+_\outlab$, the corresponding $w^+$ satisfies $|w^+|\geq1-\rho+\bgamma\eps^{1/2}\delta_\outlab$, so $\big|\frac{1-\rho}{w^+}\big|^{y-\xi_N}\leq(1+\tfrac{\bgamma}{1-\rho}\ep^{1/2}\delta_\outlab)^{-\gamma\ep^{-1/2}u}\leq e^{-\delta_\outlab u/2}$ for small enough $\ep$ (where we used $\gamma\bgamma=1-\rho$ again).
Then, proceeding as above, and using also Lem.~\ref{lem:polynom-limit-1}(c) on $\Gamma^+_{\outlab,\farlab}$ and \eqref{eq:Bethe-poly-bad-bound} from Lem.~\ref{lem:q-limit}, we get
\begin{equation}\label{eq:Bplus-out-bd}
    |\hat B^+(u,v^+)| \leq C\tts e^{-\delta_\outlab u/2-c|v^+|^2},
\end{equation}
which is valid for $v^+\in\Gamma^+_\outlab$ and $u>0$.
Similarly, by Lem.~\ref{lem:H-bd}, the estimate
\begin{equation}
    \left|\frac{\fz}{\fz-e^{-v^2}}\right|\leq c\ts e^{\Re(v^2)\wedge0}\label{eq:fz-frac-bd}
\end{equation}
for all $v\in\fSigma^\pm$ and all $\fz$ with $|\fz|=\varrho_0$, and the fact that $\Re(v^+)^2\leq C-c|v^+|^2$ on $\fSigma^+_{\delta_\outlab,\psi^+_\outlab}$,
\begin{equation}\label{eq:fBplus-in-bd}
|\fB^+(u,v^+)|\leq C\tts e^{-\delta_\outlab u-c|v^+|^2}\qquad\uptext{for }v^+\in\fSigma^+_{\delta_\outlab,\psi^+_\outlab},\;u>0.
\end{equation}
Crucially, thanks to the reformulation of the Fredholm determinant done in Sec.~\ref{sec:fred-reform}, we only need these bounds on the outer contours.
In fact, on $\fSigma^+_{\delta_\inlab,\psi_\inlab}$ we have $\Re(v^+)^2\geq\delta_\inlab^2$, so the factor $\frac{\fz}{\fz-e^{-(v^+)^2}}$ no longer provides any decay, and the best we can get is $|\fB^+(u,v^+)|\leq C\tts e^{-u\Re v^+}$.
But $\fB^+$ always appears multiplied on the right by $\fA$ or $\bK^0_{\shp\shm}$, and on the inner contour our bound on the first one grows like $e^{c|v^+|^2}$ (see Lem.~\ref{lem:Gminus-bd}) while the second one only decays like $|v^+|^{-1}$, so the integrals in $v^+$ in these products cannot be controlled there (and the same occurs with $\hat B^+$).

Now we turn to $B^-$.
Using again \eqref{eq:967} (which is valid also on $\Gamma^-$) together with Lem.~\ref{lem:polynom-limit-1}(a) and \eqref{eq:fz-frac-lim}, we have (using $\gamma\bgamma=1-\rho$ again as well as $\bgamma^{2}=2\rho(1-\rho)$)
\begin{align}
    \hat B^-(u, v^-) &= \gamma\bgamma^2\eps^{1/2}\frac{(1-\rho)^{y - \xi_N - 1}}{(w^-)^{y - \xi_N }} \frac{(w^- - 1)^{N}}{\fq^+_z(w^-)}\frac{Lz^L(w^--1+\rho)}{2v^-\tts w^-(w^--1)\fq_z(w^-)}\\
    &\xrightarrow[\ep\to0]{}\frac{\gamma\bgamma^{3}}{2\rho(1-\rho)^2}\tts e^{-uv^--H^+_\fz(v^-)}\frac{\fz}{\fz-e^{-(v^-)^2}}
    =\fB^-(u,v^-).
\end{align}

We also have $|\frac{1-\rho}{w^-}|^{y-\xi_N}\leq e^{C_1u|v^-|}$, so for any $\eta>0$ there is a constant $C_\eta>0$ so that $|\frac{1-\rho}{w^-}|^{y-\xi_N}\leq e^{\eta u^2+C_\eta|v^-|^2}$.
Estimating as above (now using also Lem.~\ref{lem:polynom-limit-1}(c) on $\Gamma^-_\farlab$), this yields
\begin{equation}\label{eq:Bminus-in-bd}
    |\hat B^-(u,v^-)| \leq C_\eta\tts e^{\eta u^2+C_\eta|v^-|^2}
\end{equation}
for $v^-\in\Gamma^-$ and $u>0$.

\vskip3pt
\noindent\underline{\it Limit of $\hat A$}.\enspace
Recall that $\hat A(v^+,u)=A(w^+,y)$, with $A$ defined in \eqref{eq:Akjs}.
The integral inside the expectation has the same structure as the right-hand side of \eqref{eq:K2-def}, so we can use the same argument provided that we understand the limit of the factor $e^{g(\tau^*,B^*_{\tau^*},w)-g(\tau^*,B^*_{\tau^*},1-\rho)} / (w^+-w)$. 
Of course, this also involves understanding the scaling limit of the random walk $B^*$ and the hitting time $\tau^*$.

To this end, let $a(w,w^+,B^*_{\tau^*},\tau^*)$ denote the integrand inside the expectation defining $A(w^+,y)$.
Then, with our scaling of $y$, we have
\begin{align}
A(w^+,y)&=\ee_{B^*_{0} = \xi_N+\gamma\ep^{-1/2}u}\!\left[\frac{1}{\twopii}\oint_{\Gamma_{1}}\!\d w\,a(w,w^+,B^*_{\tau^*},\tau^*)\right]\\
&=\ee_{B^*_{0} = \gamma\ep^{-1/2}u}\!\left[\frac{1}{\twopii}\oint_{\Gamma_{1}}\!\d w\,a(w,w^+,B^*_{\tilde\tau^*}+\xi_N,\tilde\tau^*)\right],
\end{align}
where $\tilde\tau^*$ is the hitting time $\tau^*$ but with the target shifted by $\xi_N$, i.e., 
\[\tilde\tau^* = \min\{k \in\{0,\dotsc,N-1\}\!:\; B^*_{k} \leq \xi_{N-k} - \xi_N\}.\]
We introduce the rescaled walk 
\[\fB^\ep(\fy) = \gamma^{-1}\ep^{1/2}\big(B^*_{\rho\ep^{-1}\fy} - \ep^{-1}\fy\big),\]
which, with the prescribed initial condition $B^*_{0} = \gamma\ep^{-1/2}u$, converges weakly as $\eps \to 0$ to a Brownian motion $\fB(\fy)$ starting at $u$ and with variance parameter $2$ (thanks to our choice of $\gamma$; indeed the walk takes strictly positive Geom$[\rho]$ steps, so the walk $B^*_{\rho\ep^{-1}\fy}$ has mean $\gamma\ep^{-1/2}u+\ep^{-1}\fy$ and variance $\frac{1-\rho}{\rho}\ep^{-1}\fy$).
Then by Donsker's invariance principle, and in view of \eqref{eq:xiNkXiN}, if we defined the rescaled hitting times $\tilde\ftau^\eps \coloneqq \rho^{-1}\eps \tilde\tau^*$, then the pair $(\tilde\ftau^\ep,\fB^\ep(\tilde\ftau^\ep))$ converges weakly to $(\ftau,\fB(\ftau))$ with
\[\ftau = \min\{\fy\in[0,1)\!: \fB(\fy) \leq \fh^{(\fa)}_0(\fy)\}.\]

Next we scale the variable $w$ inside the integral, as usual, as $w=1-\rho+\bgamma\eps^{1/2}v$.
In this new variable, we have that $g(\tilde\tau^*,B^*_{\tilde\tau^*}+\xi_N,w)$ equals
\begin{multline}
\rho\eps^{-1}\tilde\ftau^\eps \log (\rho-\bgamma\eps^{1/2} v) + (\gamma\eps^{-1/2}\fB^\eps(\tilde\ftau^\eps) +(1-\rho) \eps^{-1}\tilde\ftau^\eps - 1)\log(1-\rho+\bgamma\eps^{1/2}v) \\
= g(\tilde\tau^*,B^*_{\tilde\tau^*}+\xi_N,1-\rho) - \tilde\ftau^\eps v^2 + \fB^\ep(\tilde\ftau^\eps)v + \eps^{1/2}\CO(|v|(1+|v|^2+|v||\fB^\ep(\tilde\ftau^\ep)|)).
\end{multline}
So $A(w^+,y)$ can be expressed as
\begin{equation}
    \ee_{B^*_{0} = \gamma\ep^{-1/2}u}\!\Bigg[\frac{1}{\twopii}\oint_{\gamma^{(2)}_\ep}\!\d v\,\frac{e^{-\tilde\ftau^\ep v^2+\fB^\ep(\tilde\ftau^\ep)v+\eps^{1/2}\CO(|v|(1+|v|^2+|v||\fB^\ep(\tilde\ftau^\ep)|))}}{v^+-v} \frac{\fq_{z}^{+}(w)}{(w-1)^N} \tts\uno{\tilde\ftau^\ep < 1}\Bigg],
\end{equation}
where $\gamma^{(2)}_\ep$ can be chosen as in the analysis of \eqref{eq:kernel-K-plus-minus-2}.

Going back to our comparison with \eqref{eq:kernel-K-plus-minus-2}, the integral inside the last expectation coincides with minus the right-hand side of that expression after setting $b_j=1$ and $x_j=0$, and with the additional exponential factor in $v$.
This factor does not affect the argument used to prove that limit, so, based on 
the arguments leading to \eqref{eq:K2-limit}, we expect to get
\begin{equation}\label{eq:A-in-cvgce}
    \hat A(v^+,u)\xrightarrow[\eps\to0]{}-G_\fz(u,v^+;\fh^{(\fa)}_0)=-\fA(v^+,u)
\end{equation}
for $v^+\in\Gamma^+_\nearlab$ and $u>0$.
What is missing in order for the above to actually yield this limit is to ensure that the limit of the random walk expected value of the prelimiting integral indeed yields the Brownian expected value of the limiting integral.
This follows from a refinement of the argument used to prove Lem.~\ref{lem:Gminus-bd}; we omit the details.

Now we derive the necessary bounds on $\hat A$.
We claim that there are constants $c_0,C>0$ such that, for small enough $\ep$ and all $u>0$,
\begin{equation}\label{eq:A-bd}
    |\hat A(v^+,u)|\leq C\tts e^{C|v^+|^2-c_0u^2}\;\;\uptext{for $v^+\in\Gamma^+$}\qand|\hat A(v^+,u)|\leq C\tts e^{C|v^+|-c_0u^2}\;\;\uptext{for $v^+\in\Gamma^+_\outlab$}.
\end{equation}
These bounds follow from the same argument as in the proof of Lem.~\ref{lem:Gminus-bd}, applied now to the random walk $B^*$, similarly to what is done for TASEP on the line in \cite[App.~B]{fixedpt}; we skip the details.

\vskip3pt
\noindent\underline{\it Limit of $\hat P^\hit_{N,L}$}.\enspace
Shifting the walk by $\xi_N$ as we did for $A$ and recalling the scaling for $y$ and $y'$, we have
\begin{equation}
    \label{eq:9332}
    P^\hit_{N,L}(y,y')=\pp_{B^*_0=\gamma\eps^{-1/2}u'}\big(\tilde\tau^*<N,\,B^*_N=\gamma\eps^{-1/2}u+L\big).
\end{equation}
Recalling the rescaled walk $\fB^\ep$ and the rescaled hitting time $\tilde\ftau^\ep$ introduced above, and since (by definition) $\fB^\ep(1)=\gamma^{-1}\ep^{1/2}(B^*_N-L)$, we have $\{B^*_N=\gamma\eps^{-1/2}u+L\}=\{\fB^\ep(1)=u\}$, so
\begin{equation}\label{eq:Phit-rescaled}
    \hat P^\hit_{N,L}(u,u')=\gamma\eps^{-1/2}\ts\pp_{\fB^\ep(0)=u'}\big(\tilde\ftau^\ep<1,\,\fB^\ep(1)=u\big).
\end{equation}
Thus, since the rescaled walk lives in a lattice with mesh size $\gamma^{-1}\eps^{1/2}$, Donsker's invariance principle together with the strong Markov property leads to
\begin{equation}\label{eq:Phit-in-cvgce}
    \hat P^\hit_{N,L}(u,u')\xrightarrow[\eps\to0]{}\ee_{\fB(0)=u'}\big[e^{(1-\ftau)\p^2}(\fB(\ftau),u)\uno{\ftau<1}\big]=\fP^\hit(u,u').
\end{equation}

We also have
\begin{equation}\label{eq:Phit-bd}
    |\hat P^\hit_{N,L}(u,u')|\leq C\tts e^{-c_0(u')^2}\qqand|\fP^\hit(u,u')|\leq C\tts e^{-c_0(u^2+(u')^2)}
\end{equation}
for all $u,u'>0$ and for some $c_0,C>0$ which do not depend on $u$, $u'$ or $\ep$.
This follows from \eqref{eq:9332} and a simple argument; we omit the details again.

\vskip3pt
\noindent\underline{\it Estimates for the remaining limiting kernels}.\enspace
The limiting kernels $\bK_{\shm\shp}$, $\bK^0_{\shp\shm}$, $\fB^-$ and $\fA$ satisfy the same bounds as their microscopic counterparts, now for $v^\pm\in\fSigma^\pm$ (and $v^+\in\fSigma^+_{\delta_\outlab,\psi^+_\outlab}$ in the second bound in \eqref{eq:A-bd}): for the first three this follows from the same arguments as above, using Lem.~\ref{lem:H-bd} and \eqref{eq:fz-frac-bd}, and for $\fA$ from Lem.~\ref{lem:Gminus-bd} and the fact that $\Re(v^+)^2$ is bounded above on $\fSigma^+_{\delta_\outlab,\psi^+_\outlab}$.

\vskip3pt
\noindent\underline{\it Limit of the Fredholm determinant}.\enspace
We turn finally to proving \eqref{eq:limits-of-determinant-hat}.

\smallskip
\noindent\emph{Limit of the kernel blocks.}\enspace
We claim that each block of $\hat M$ converges pointwise to the corresponding block of $\bK^{(\fh_0,\fa)}_\fz$, for $v^-,\tilde v^-\in\Gamma^-_\nearlab$ and $u,u'>0$.
Consider, for instance, the upper left block,
\[\hat K_{\shm\shp}\hat K^0_{\shp\shm}(v^-,\tilde v^-)=\itwopii\int_{\Gamma^+}\d v^+\,\hat K_{\shm\shp}(v^-,v^+)\hat K^0_{\shp\shm}(v^+,\tilde v^-).\]
By \eqref{eq:mp-out-bd} and \eqref{eq:pm-in-bd}, the integrand is bounded by $C e^{-c|v^+|^3}$, so the integral over $\Gamma^+_\farlab$, whose length is $\CO(\ep^{-1/2})$ and where $|v^+|\geq\frac12\lambda\ep^{-\kappa}$, is bounded by $C\ep^{-1/2}e^{-c\lambda^3\ep^{-3\kappa}/8}$, and thus vanishes in the limit.
On $\Gamma^+_\nearlab$ the integrand converges pointwise to $-\bK_{\shm\shp}(v^-,v^+)\bK^0_{\shp\shm}(v^+,\tilde v^-)$ by \eqref{eq:mp-in-cvgce} and \eqref{eq:pm-in-cvgce}, and it is dominated by $Ce^{-c|v^+|^3}$.
Now recall that the contours $\Gamma^+_\diamond$ are positively oriented, so the rays making up $\Gamma^+_{\diamond,\nearlab}$ are traversed with decreasing imaginary part, which is the opposite of the orientation of $\fSigma^+_{\delta_\diamond,\psi_\diamond}$.
Hence, by the dominated convergence theorem,
\[\hat K_{\shm\shp}\hat K^0_{\shp\shm}(v^-,\tilde v^-)\xrightarrow[\ep\to0]{}\itwopii\int_{\fSigma^+}\d v^+\,\bK_{\shm\shp}(v^-,v^+)\bK^0_{\shp\shm}(v^+,\tilde v^-)=\bK_{\shm\shp}\bK^0_{\shp\shm}(v^-,\tilde v^-).\]

The pointwise limit of the other three blocks can be obtained in the same way, and yields
\begin{align}
    -\hat K_{\shm\shp}\hat A(v^-,u)&\xrightarrow[\ep\to0]{}\bK_{\shm\shp}\fA(v^-,u),\\
    (\hat B^-+\hat B^+\uno{\Gamma^+_{\outlab}}\hat K^0_{\shp \shm})(u,v^-) &\xrightarrow[\ep\to0]{} \fB^-+\fB^+\uno{\fSigma^+_{\outlab}}\bK^0_{\shp \shm}(u,v^-),\\
    -(\hat B^+\uno{\Gamma^+_{\outlab}}\hat A+\fz\tts \hat P^\hit_{N,L})(u,u') &\xrightarrow[\ep\to0]{} (\fB^+\uno{\fSigma^+_{\outlab}}\fA-\fz\tts \fP^\hit)(u,u').
\end{align}
In each of the products over $\Gamma^+$ or $\Gamma^+_\outlab$ there is an additional sign flip coming from the orientation, in the same way as for the upper left block.
The necessary domination in these products follows from the uniform bounds on the kernels which we have derived (we only note that, while $\hat A^+$ has exponential growth in $v^+$ over $\Gamma^+_\outlab$, this kernel is multiplied by $\hat B^+$ and $\hat K_{\shm\shp}$ in $\hat M$, which provide enough decay on that contour).

\vskip3pt
\noindent\emph{Uniform bound.}\enspace
Slightly abusing notation, let (for $v^-\in\Gamma^-\cup\fSigma^-$ and $u>0$)
\[a(v^-)=e^{-c|v^-|^3},\quad b(v^-)=e^{C_0|v^-|^2},\qquad a(u)=e^{\frac12c_0u^2},\quad b(u)=e^{-c_0u^2},\]
where $c_0$ is the minimum of the constants appearing in \eqref{eq:A-bd} and \eqref{eq:Phit-bd}, and $C_0$ is the constant $C_\eta$ appearing in \eqref{eq:Bminus-in-bd} for $\eta=c_0/2$ (and in the analogous bounds for the limiting kernels).
Then, writing $\xi$ for a variable which is either $v^-\in\Gamma^-$ or $u>0$, we claim that
\begin{equation}\label{eq:M-ab}
    |\hat M(\xi,\xi')|\leq C\tts a(\xi)\tts b(\xi')
\end{equation}
for some $C>0$ which does not depend on $\ep$ or on $\fz$ with $|\fz|=\varrho_0$.
Consider, for instance, the lower-left entry of $\hat M$.
By \eqref{eq:Bminus-in-bd} we have $|\hat B^-(u,v^-)|\leq C_0\tts a(u)b(v^-)$, while by \eqref{eq:Bplus-out-bd} and \eqref{eq:pm-in-bd}
\[\big|\hat B^+\uno{\Gamma^+_\outlab}\hat K^0_{\shp\shm}(u,v^-)\big|\leq C e^{-\delta_\outlab u/2}\int_{\Gamma^+_\outlab}|\d v^+|\,e^{-c|v^+|^2}\leq C'\leq C'a(u)b(v^-),\]
The other three entries are bounded in a similar way, using the uniform bounds which we derived for the other microscopic kernels.

Since $a(v^-)b(v^-)\leq C e^{-c|v^-|^3/2}$ and $a(u)b(u)=e^{-c_0u^2/2}$, we have
\begin{equation}\label{eq:ab-int}
    \int_{\Gamma^-}|\d v^-|\,a(v^-)b(v^-)+\int_0^\infty\d u\,a(u)b(u)\leq C,\qquad
    \int_{\Gamma^-_\farlab}|\d v^-|\,a(v^-)b(v^-)\xrightarrow[\ep\to0]{}0.
\end{equation}
Thanks to this, the estimate \eqref{eq:M-ab} will provide us with the necessary domination on the Fredholm series.

\smallskip
\noindent\emph{Conclusion.}\enspace
Consider the Fredholm series
\[\det(I-\hat M)_{L^2(\Gamma^-)\oplus L^2(\rr_{>0})}=\sum_{n\geq0}\frac{(-1)^n}{n!}\int_{(\Gamma^-\cup\tts\rr_{>0})^n}\mu(\d\xi_1)\dotsm\mu(\d\xi_n)\,\det\!\big[\hat M(\xi_i,\xi_j)\big]_{i,j=1}^n,\]
where $\mu$ is the measure which equals $\itwopii\d v$ on $\Gamma^-$ and Lebesgue measure on $\rr_{>0}$ (an integral over $\Gamma^-\cup\tts\rr_{>0}$ here denotes the sum over two integrals, one over each domain).
By \eqref{eq:M-ab} and Hadamard's bound, we have
\begin{equation}
    \label{eq:hadamard}
    \big|\tsm\det\!\big[\hat M(\xi_i,\xi_j)\big]_{i,j=1}^n\big|\leq C^nn^{n/2}\prod_{i=1}^na(\xi_i)b(\xi_i).
\end{equation}
Then by \eqref{eq:ab-int}, the part of the series where at least one of the variables lies in $\Gamma^-_\farlab$ is bounded by
\[\sum_{n\geq1}\frac{C^n\tts n^{n/2}}{(n-1)!}\tts C^{n}\int_{\Gamma^-_\farlab}|\d v^-|\,a(v^-)b(v^-),\]
which vanishes as $\ep\to0$.
In the remaining part all the variables lie either in $\Gamma^-_\nearlab$, which is contained in $\fSigma^-$ (with the same orientation), or in $\rr_{>0}$; there the integrand converges pointwise to $\det\!\big[\bK^{(\fh_0,\fa)}_\fz(x_i,x_j)\big]_{i,j=1}^n$ and is bounded by $C^nn^{n/2}\prod_ia(\xi_i)b(\xi_i)$ by the previous steps.
The dominated convergence theorem now shows that the difference between this part of the series and the corresponding part of the Fredholm series for 
\[\det(\fI-\bK^{(\fh_0,\fa)}_\fz)_{L^2(\fSigma^-)\oplus L^2(\rr_{>0})},\]
where the $v^-$ variables are restricted to $\Gamma^-_\nearlab$, vanishes as $\ep\to0$.
The rest of the latter series, where at least one of the variables lies in $\fSigma^-\setminus\Gamma^-_\nearlab$, is bounded as above by a constant times $\int_{\fSigma^-\setminus\Gamma^-_\nearlab}|\d v^-|\,a(v^-)b(v^-)$, which vanishes as $\ep\to0$ in the same way.
This yields \eqref{eq:limits-of-determinant-hat}. Finally, \eqref{eq:hadamard} and \eqref{eq:ab-int} show that the Fredholm series for $\det(I-\hat M)$ is bounded in absolute value by $\sum_{n\geq0}\frac{C^{2n}n^{n/2}}{n!}<\infty$, which gives the uniform bound claimed in the statement and finishes the proof.
\end{proof}

\subsection{Proof of the main result}
\label{sec:main-convergence-proof}

Fix $\varrho_0\in(0,1)$ as in the statement of Thm.~\ref{thm:main}, and let $\delta=\fr\varrho_0^{1/L}\in(0,\fr)$, so that $|z|=\delta$ corresponds to $|\fz|=\varrho_0$ under \eqref{eq:z-rescaling}.
By Lem.~\ref{lem:unif-lower-bd-Grothendieck} and \eqref{eq:hatDY0}, $\fD^{(Y_0)}_{\fR_z^+}\neq0$ for all such $z$ if $\ep$ is small enough, so $\delta$ satisfies \eqref{eq:delta-assum} and we may apply Thm.~\ref{cor:multipoint-formula-Grothendieck-final-full} (on $\gamma_\delta$).
The integrand depends on $z$ only through $z^L=(-1)^N\fr^{L}\fz$, and $\frac{\d z}{z}=\frac{\d\fz}{L\fz}$ while $\fz$ makes $L$ loops around the origin, so the right-hand side of \eqref{eq:multipoint-formula-Grothendieck-final-full}, with $\xi$ and $Y_0$ in place of $a$ and $X_0$, equals, in view of the definition \eqref{eq:hatDY0} of $\widehat{\fD}^{(Y_0)}_{\fR_z^+}$,
\begin{equation}\label{eq:one-point-rhs-limit}
\frac{1}{2 \pi \I} \oint_{\gamma_{\varrho_0}} \frac{\d \fz}{\fz}\, P_\eps(z)\, \widehat{\fD}^{(Y_0)}_{\fR_z^+} \det (I - K)_{\ell^2(\fR_z)}
\end{equation}
with
\begin{align}
&P_\eps(z) = (-1)^{\sn(N-1)}z^{\sn L} \left( \prod_{w^+ \in \fR_z^+} \frac{(w^+-1)^{-\sn} e^{t(w^+-1)}}{(w^+)^{\xi_{N} -\hat Y_0(1) - \sn + 2 N -L} \fq_{z}^{-}(w^+)} \right) \\
&\quad = \left(\frac{\prod_{w^- \in \fR_z^-} (1 - w^-)^N \prod_{w^+ \in \fR_z^+} (w^+)^{L-N}}{\prod_{w^+ \in \fR_z^+} \fq_{z}^{-}(w^+)} \right) \left(\frac{\prod_{w^- \in \fR_z^-} (1-w^-)^{k N}}{\prod_{w^+ \in \fR_z^+} (w^+)^{k(L-N)}} \right) \\
&\hspace{1.5cm}\times \left((- z^{L})^{\sn} \frac{\prod_{w^+ \in \fR_z^+} (1 - w^+)^{-\sn}}{\prod_{w^- \in \fR_z^-} (1 - w^-)^{(k+1) N}} \prod_{w^+ \in \fR_z^+} \frac{e^{t(w^+-1)}}{(w^+)^{\xi_{N} - \hat Y_0(1) - \sn + N - k (L - N)}} \right).\quad \label{eq:prefactor}
\end{align}
We have already computed the limits of the two determinants in \eqref{eq:one-point-rhs-limit}, so all that is left is to compute the limit of $P_\eps(z)$.
Denote by $F_\eps(z)$, $J_\eps(z)$, and $G_\eps(z)$ the expressions in the three parentheses. We take
\begin{equation}\label{eq:k-and-k-star}
k = k_\star-1 
\end{equation}
with $k_\star$ defined in \eqref{eq:k-star}. Lem.~\ref{lem:polynom-limit-3} yields
\begin{equation}\label{eq:limit-of-F}
\lim_{\eps \to 0} F_\eps(z) = \exp \biggl(\frac{1}{2\pi} \int_0^{\fz}\frac{\d x}{x}\, (\Li_{1/2}(x))^2  \biggr).
\end{equation}

Next, we show that $J_\eps(z)=1$. We have $(w^+)^{L-N}=z^L/(w^+-1)^N$ for $w^+\in\fR^+_z$, and hence
\[\prod_{w^+ \in \fR_z^+}(w^+)^{L-N}=\frac{z^{LN}}{\prod_{w^+ \in \fR_z^+}(w^+-1)^N}=\frac{z^{LN}}{(-1)^{N^2}\fq^+_z(1)^N}=\frac{\fq^-_z(1)^N}{(-1)^{N^2+N}}=\prod_{w^- \in \fR_z^-}(1-w^-)^N.\]
This gives the claim. 

Finally, we compute the limit of $G_\eps(z)$.
Using $\fq^\pm_z(1)=\prod_{w^\pm\in\fR^\pm_z}(1 - w^\pm)$ and $\fq_z(1)=-z^L$, we have $(- z^{L})^{\sn}\prod_{w^+ \in \fR_z^+} (1 - w^+)^{-\sn} = \frac{\fq_z(1)^{\mathsf n}}{\fq_z^+(1)^{\mathsf n}} = \fq^-_z(1)^{\mathsf n} = \prod_{w^- \in \fR_z^-} (1 - w^-)^{\sn}$, so
\begin{align}
\log G_\eps(z) &= \sum_{w^+ \in \fR_z^+} \Bigl(t (w^+-1) - (\xi_{N} - \hat Y_0(1) - \sn + N - k (L - N)) \log w^+\Bigr) \\
&\hspace{3cm} + (\sn - (k+1) N) \sum_{w^- \in \fR_z^-} \log (1 - w^-).
\end{align}
We use Lem.~\ref{lem:sum-over-roots} to rewrite it as
\begin{equation}
\frac{L z^L}{2 \pi \I} \oint_{\Gamma_{\fR_z^+, 1}}\d w\, \frac{(w - 1 + \rho) g_+(w)}{w (w-1) \fq_{z}(w)} - \frac{L z^L}{2 \pi \I} \oint_{\Gamma_{\fR_z^-, 0}}\d w\, \frac{(w - 1 + \rho)g_-(w)}{w(w-1)\fq_{z}(w)},
\end{equation}
where $g_+(w) = t (w-1) - (\xi_{N} - \hat Y_0(1) - \sn + N - k (L - N)) \log w$ and  $g_-(w) = (-\sn + (k+1) N) \log(1-w)$. Note that the terms $N g_+(1)$ and $(L-N)g_-(0)$ coming from \eqref{eq:sum-over-roots-plus-0} and its analog in Lem.~\ref{lem:sum-over-roots}\ref{it:sum-roots-b} vanish, because $g_+(1)=g_-(0)=0$. Using the function $g \equiv 1$ in the same two formulas, we get 
\begin{equation}\label{eq:vanishing-integrals}
\frac{1}{2 \pi \I} \oint_{\Gamma_{\fR_z^+, 1}} \d w \, \frac{w - 1 + \rho}{w(w-1)\fq_{z}(w)} = 0, \qquad \frac{1}{2 \pi \I} \oint_{\Gamma_{\fR_z^-, 0}} \d w \, \frac{w - 1 + \rho}{w(w-1)\fq_{z}(w)} = 0.
\end{equation}
Using these identities we may replace $g_\pm(w)$ by $g_\pm(w) - g_\pm(1-\rho)$ in the preceding expression.
Taking $w = 1-\rho + \bgamma \eps^{1/2} v$ as usual, we get (recall that $\eps L = 1$)
\begin{equation}
\bgamma^2 \frac{z^L}{2 \pi \I} \int_{\Upsilon^+_\ep} \d v\, \frac{v (g_+(w) - g_+(1-\rho))}{w (w-1) \fq_{z}(w)} - \bgamma^2 \frac{z^L}{2 \pi \I} \int_{\Upsilon^-_\ep} \d v\, \frac{v(g_-(w) - g_-(1-\rho))}{w(w-1)\fq_{z}(w)},
\end{equation}
where we still write $w$ in the integrands for brevity and where $\Upsilon^\pm_\ep$ are the respectively transformed contours. We take the contours to be $\Upsilon^\pm_\ep = I_\ep \cup \tilde I_\ep \cup \Theta^\pm_\ep$, where
\begin{gather}
I_\ep = [-\I \eps^{-\kappa}, \I \eps^{-\kappa}], \qquad \tilde I_\ep = [-\I \eps^{-1/2-\kappa}, \I \eps^{-1/2-\kappa}] \setminus [-\I \eps^{-\kappa}, \I \eps^{-\kappa}], \\
\Theta^-_\ep = \{\eps^{-1/2-\kappa} e^{\I \phi} : \phi \in [\tfrac{\pi}{2}, \tfrac{3\pi}{2}]\}, \qquad \Theta^+_\ep = \{\eps^{-1/2-\kappa} e^{\I \phi} : \phi \in [-\tfrac{\pi}{2}, \tfrac{\pi}{2}]\},
\end{gather}
with $\kappa \in (0,\frac{1}{10})$, and where both $\Upsilon^-_\ep$ and $\Upsilon^+_\ep$ are positively oriented (so $I_\ep$ and $\tilde I_\ep$ are traversed upwards as parts of $\Upsilon^-_\ep$ and downwards as parts of $\Upsilon^+_\ep$).
Then the preceding expression can be written as 
\begin{align}\label{eq:integral-contour-changed}
-\bgamma^2 \frac{z^L}{2 \pi \I} \int_{-\I \eps^{-\kappa}}^{\I \eps^{-\kappa}} \d v\, \frac{v (f_\eps(v) - f_\eps(0))}{(1-\rho + \bgamma \eps^{1/2} v)(-\rho + \bgamma \eps^{1/2} v)\fq_{z}(1-\rho + \bgamma \eps^{1/2} v)} + E_\eps
\end{align}
with $f_\eps(v) = g_+(1-\rho + \bgamma \eps^{1/2} v) + g_-(1-\rho + \bgamma \eps^{1/2} v)$ and an error term given by
\begin{equation}\label{eq:error}
E_\eps = \bgamma^2 \frac{z^L}{2 \pi \I} \int_{\tilde I_\ep \cup \Theta^+_\ep}\d v\, \frac{v (g_+(w) - g_+(1-\rho))}{w (w-1) \fq_{z}(w)}  
- \bgamma^2 \frac{z^L}{2 \pi \I} \int_{\tilde I_\ep \cup \Theta^-_\ep}\d v\, \frac{v(g_-(w) - g_-(1-\rho))}{w(w-1)\fq_{z}(w)}.
\end{equation}
Applying the bound \eqref{eq:Bethe-poly-bad-bound} from Lem.~\ref{lem:q-limit}, we get
\begin{equation}
|E_\eps| \leq C |\fz| e^{-c \eps^{-\delta}},
\end{equation}
for some $\delta \in (0,1)$ and $c > 0$. This expression vanishes as $\eps \to 0$.

Now, we will analyze the first term in \eqref{eq:integral-contour-changed}. With $k$ as in \eqref{eq:k-and-k-star} and $w=1-\rho + \bgamma \eps^{1/2} v$ we have $f_\eps(v)=f(w)-\log w-\log(1-w)-\rho t$, with $f$ as in \eqref{eq:f-def}, so $f_\eps$ has the expansion \eqref{eq:f-expansion} (which uses the values from Rem.~\ref{rem:k-star}) without the two logarithms in $f_0$.
The approximations \eqref{eq:f-approximations} are uniform over $\eps^{1/2}v$ in compact sets, so proceeding as for \eqref{eq:f-limit} we get, uniformly in $v\in[-\I \eps^{-\kappa}, \I \eps^{-\kappa}]$,
\begin{equation}
f_\eps(v)-f_\eps(0) = (r_0-\fh_0(\fa))v + (\fx_0-\fa) v^2 -\frac{\ft}{3} v^3 + \CO\bigl(\eps^{1/2}(1+|v|)^4\bigr) + o(1)v.
\end{equation}
Plugging it into \eqref{eq:integral-contour-changed} and using Lem.~\ref{lem:q-limit}, we get 
\begin{equation}\label{eq:G-prelimit}
\lim_{\eps \to 0} \log G_\eps(z) = 2 \frac{\fz}{2 \pi \I} \int_{\I \rr} \d v\, \frac{(r_0-\fh_0(\fa))v^2 + (\fx_0-\fa) v^3 -\frac{\ft}{3} v^4}{e^{- v^2} - \fz},
\end{equation}
where we used $\bgamma^2 = 2 \rho (1-\rho)$. The integral of the term containing $v^3$ vanishes by symmetry. The other integrals can be written as polylogarithm functions, by expanding the integrands in powers of $\fz$, as 
\begin{align}
    \frac{\fz}{2 \pi \I} \int_{\I \rr} \frac{v^2}{e^{- v^2} - \fz} \d v = - \frac{1}{4 \sqrt{\pi}} \Li_{3/2}(\fz), \qquad \frac{\fz}{2 \pi \I} \int_{\I \rr} \frac{v^4}{e^{- v^2} - \fz} \d v = \frac{3}{8 \sqrt{\pi}} \Li_{5/2}(\fz).
\end{align}

Combining the limits of the three parts of the expression \eqref{eq:prefactor}, we get 
\begin{equation}
\lim_{\eps \to 0} P_\eps(z) = \exp \biggl(\frac{1}{2\pi} \int_0^{\fz}\frac{\d x}{x}\, (\Li_{1/2}(x))^2 - \frac{r_0-\fh_0(\fa)}{2 \sqrt{\pi}} \Li_{3/2}(\fz) - \frac{1}{4 \sqrt{\pi}} \ft\, \Li_{5/2}(\fz) \biggr).
\end{equation}
Since this limit and those of the two determinants hold for each $\fz$ with $|\fz|=\varrho_0$, and since the three factors are bounded uniformly in $\fz$ on that circle and in small $\ep$ (by Lem.~\ref{lem:polynom-limit-3} and the above estimates for the prefactor, and by Lem.~\ref{lem:limits-of-dual-Grothendieck-polynomials} and Prop.~\ref{prop:limits-of-kernel} for the two determinants), the dominated convergence theorem allows us to pass to the limit inside the integral in \eqref{eq:one-point-rhs-limit}, and this yields \eqref{eq:fxpt-conv-intro}.

\begin{ex}\label{ex:limit-step}
In the case of step initial condition $X_0(i) = -i$ for $i = 1, \dotsc, N$ as in Ex.~\ref{ex:step-discrete}, evaluating the scaling limit \eqref{eq:TASEPini-reexpr} gives 
\begin{equation}
-\gamma^{-1}\ep^{1/2}\big(X_0(\rho\eps^{-1}\fx)+\ep^{-1}\fx\big)\xrightarrow[\ep\to0]{}\fd_0(-\fx),
\end{equation}
where $\fd_0(\fx)$ equals $0$ at $\fx\in\zz$ and $-\infty$ elsewhere, which is a \emph{periodic narrow wedge}.

\noindent For this choice (and setting $\fa=0$), we have $G_\fz(u,v^+; \fh_0^{(\fa)}) = 0$ for $u>0$ since the hitting time appearing in the definition \eqref{eq:Gminus-2} cannot be finite if $\fB(0)>0$. By the same reason the kernel \eqref{eq:P-hit-kernel} vanishes if $u' > 0$. Then the determinant \eqref{eq:limits-of-determinant} gives a formula for $\pp_{\fd_0}(\fh_\per(\ft, \fx_i)\leq r_i,\,i=0,\dotsc,m)$ for $0\leq\fx_0<\dotsm<\fx_m$, which we write explicitly as 
\begin{equation}
\det\left(\begin{matrix}
    \fI - \bK_{\shm\shp}\bK^0_{\shp \shm} & 0 \\
    - \fB^- - \fB^+\uno{\fSigma^+_{\outlab}}\bK^0_{\shp \shm} & \fI
\end{matrix}\right)_{L^2(\fSigma^-)\oplus L^2(\rr_{>0})}
=
\det\bigl(\fI - \bK_{\shm\shp}\bK^0_{\shp \shm}\bigr)_{L^2(\fSigma^-)}.
\end{equation}
We can use Cauchy's residue theorem to write the integral along the contour $\fSigma^+$ in the product $\bK_{\shm\shp}\bK^0_{\shp \shm}$ as a sum over the limiting Bethe roots $\bR^+_{\fz}$, which lie between the two contours making up $\fSigma^+$ and are simple zeros of $\fz - e^{-v^2}$ (this can be done because the integrand has fast decays at infinity). The integrand has simple poles at these points, coming from the factor $\frac{\fz}{\fz - e^{- (v^+)^2}}$, whose residue at $v^+\in\bR^+_\fz$ is $\frac{\fz}{2 v^+ e^{- (v^+)^2}} = \frac{1}{2 v^+}$.
Similarly, we can write the Fredholm determinant as a series and write the integrals along $\fSigma^-$ as sums over $\bR^-_{\fz}$. As above, the residue of $\frac{\fz}{\fz - e^{- (\tilde v^-)^2}}$ at $\tilde v^-\in\bR^-_\fz$ is $\frac{1}{2 \tilde v^-}$.

\noindent Summarizing, we conclude that the limiting distribution function \eqref{eq:main-F-intro} equals 
\begin{multline}\label{eq:main-F-NW} 
    \fF^{(0)}_\per(\ft;\fx_0,\dotsc,\fx_m;r_0,\dotsc,r_m)\\
    =\frac{1}{2 \pi \I} \oint_{\gamma_{\varrho_0}} \frac{\d\fz}{\fz}\, e^{\bg_\fz(- r_0)}
     \det \bigl(\fI -\chi_{\bar r} \bK_\fz^\circ \chi_{\bar r} \bigr)_{L^2(\{\bar \fx_1, \ldots, \bar \fx_{m}\} \times \rr)} \det (\fI - \bK_\fz)_{\ell^2(\bR^-_{\fz})},
\end{multline}
where 
\begin{align}
\bK_\fz (v^-, \tilde v^-) &= \frac{1}{4} \sum_{v^+ \in \bR_\fz^+} \frac{e^{\frac{\ft}{3} (v^+)^3 - \fx_0 (v^+)^2 - r_0 v^+ + 2H^-_\fz(v^+)}}{e^{\frac{\ft}{3} (v^-)^3 - \fx_0(v^-)^2 - r_0 v^- - 2H^+_\fz(v^-)}}\\
&\hspace{0.3in}\times \frac{\det \bigl(\ts\fI - \chi_{\bar r}(\bK^\circ_\fz+\bK^{(v^-, v^+)}_\fz) \chi_{\bar r} \bigr)_{L^2(\{\bar\fx_1, \ldots, \bar\fx_{m}\} \times \rr)}}{\det \bigl(\ts\fI -\chi_{\bar r} \bK^\circ_{\fz} \chi_{\bar r} \bigr)_{L^2(\{\bar\fx_1, \ldots, \bar\fx_{m}\} \times \rr)}} \frac{1}{(v^- - v^+)(v^+-\tilde v^-)} \frac{1}{v^+\tilde v^-}.
\end{align}
In the one-point case $m=0$, the determinants with empty domains (including those in the definition of $\bK_\fz$) equal $1$, and we recover \cite[Thm.~3.3]{Liu}: writing out $\bg_\fz(-r_0)$, the right-hand side of \eqref{eq:main-F-NW} equals
\begin{equation}
\frac{1}{2 \pi \I} \oint_{\gamma_{\varrho_0}} \frac{\d \fz}{\fz}\, \exp \biggl(\frac{1}{2\pi} \int_0^{\fz}\frac{\d x}{x}\, (\Li_{1/2}(x))^2 - \frac{r_0}{2\sqrt{\pi}} \Li_{3/2}(\fz) - \frac{\ft}{4 \sqrt{\pi}}\, \Li_{5/2}(\fz) \biggr) \det (\fI - \bK_\fz)_{\ell^2(\bR^-_{\fz})},
\end{equation}
which, after changing the sign of $v^+$ and conjugating the kernel by $\frac{\tilde v^-}{v^-}$, is the formula from \cite[Thm.~3.3]{Liu} up to rescaling the parameters and variables by suitable powers of $2$.

\end{ex}

\section{Convergence to the KPZ fixed point in the large ring limit}
\label{sec:full-fxpt-lim}

Our goal in this section is to derive Thm.~\ref{thm:L-to-infinity}.
Recall that the convergence of the periodic KPZ fixed point to the KPZ fixed point on the line as the period tends to infinity was proved in \cite[Prop.~4.12]{PeriodicLandscape}, using the variational representation in terms of the periodic directed landscape; the argument which we give here is based instead on the formula \eqref{eq:main-F-intro}.
Our main purpose is to show how the KPZ fixed point formula arises from it, so we will skip some of the details.

We need to compute the limit of $\mathfrak{F}_\per^\bL(\ft;\fx + \bL/2;r|\fh_0^\bL)$, 
which according to \eqref{eq:L-per-fd} equals 
\begin{equation}\label{eq:F-L-to-be-computed}
\mathfrak{F}_\per\big(\bL^{-3/2}\ft;\bL^{-1}\fx + \tfrac{1}{2} ;\bL^{-1/2}r\,\big|\, \fh_{\bL} \big),
\end{equation}
where
\begin{equation}\label{eq:rescaled-function-L}
\fh_{\bL}(x)=\bL^{-1/2}\fh_0^\bL(\bL x) \qquad \text{for} \quad x \in [0, 1).
\end{equation}
Fixing an anchor point $\fa_\bL\in\dom(\fh_\bL)\cap[0,1)$ (to be specified more precisely later) 
and using Thm.~\ref{thm:main} we may write \eqref{eq:F-L-to-be-computed} as 
\begin{multline}\label{eq:limits-of-determinant-relax-L}
    \frac{1}{2 \pi \I} \oint_{\gamma_{\varrho_0}} \frac{\d\fz}{\fz}\, e^{\bg_\fz(\fh_{\bL}(\fa_\bL)-\bL^{-1/2}r_0)}
     \det \bigl(\fI -\chi_{\bL^{-1/2} \bar r} \bK_\fz^\circ \tts \chi_{\bL^{-1/2}\bar r} \bigr)_{L^2(\{\bL^{-1}\bar\fx_1, \ldots, \bL^{-1}\bar\fx_{m}\} \times \rr)}\\
     \times\det\!\big(\fI - \bK^{(\fh_{\bL},\fa_\bL)}_\fz\big)_{L^2(\fSigma^-_{\delta_\outlab,\psi^-_\outlab}-\fSigma^-_{\delta_\inlab,\psi_\inlab})\oplus L^2(\rr_{>0})},
\end{multline}
where the kernels now use the values $\bL^{-3/2}\ft$, $\bL^{-1}\fx_i + \tfrac{1}{2}$ and $\bL^{-1/2}r_i$, and where $\bK^{(\fh_{\bL},\fa_\bL)}_\fz$ is the kernel given in \eqref{eq:bK-lim}.
This holds for any radius $\varrho_0\in(0,1)$ such that the first determinant on the right-hand side does not vanish for $|\fz|=\varrho_0$; we will check below that this is the case for the choice of radius which we will make.
In particular, the function $\bg_\fz$ appearing in the formula is given by \eqref{eq:def-gxz} with $\ft$ replaced by $\bL^{-3/2}\ft$.
We recall that the values $\fx_0 < \fx_1 < \cdots < \fx_m$ are fixed (and $\bL$ is sufficiently large so that $-\bL/2 < \fx_0 < \fx_m < \bL/2$), and that we write $\bar\fx_i = \fx_i - \fx_0$, which is invariant under the shift by $\tfrac{1}{2}$  in the parameters $\bL^{-1}\fx_i + \tfrac{1}{2}$. 

Now we fix a value $\kappa > 0$ (which later on will be taken to be large enough, see \eqref{eq:kappa-cond}), and scale the variable $\fz$ as
\begin{equation}\label{eq:z-scaling-L}
\fz = e^{-\kappa^2 \bL}\tts \tilde\fz
\end{equation}
with $0 < |\tilde\fz| < 1$.
More precisely, we fix some $\tilde\varrho\in(0,1)$ and take the radius of the contour in \eqref{eq:limits-of-determinant-relax-L} to be $\varrho_0=e^{-\kappa^2\bL}\tilde\varrho$, so that $\tilde\fz$ lives in $\gamma_{\tilde\varrho}$.
Since $\frac{\d \tilde\fz}{\tilde\fz}=\frac{\d\fz}{\fz}$, we may keep using the formula \eqref{eq:limits-of-determinant-relax-L} with $\fz$ standing for $e^{-\kappa^2 \bL} \tilde\fz$, keeping in mind that now $\fz$ is going to $0$ exponentially fast as $\bL\to\infty$.
We will analyze the three factors inside the integral in \eqref{eq:limits-of-determinant-relax-L} separately.

We have $\fh_{\bL}(\fa_\bL) = \bL^{-1/2} \fh_0^\bL(\bL\fa_\bL)$, and the anchor points will be chosen below in such a way that $|\fh_0^\bL(\bL\fa_\bL)|\leq c\tts\bL$ for some $c \geq 0$ (see \eqref{eq:limit-a-L} and \eqref{eq:limit-a-L-far}), so $|\fh_{\bL}(\fa_\bL)| \leq c\tts \bL^{1/2}$. Since the polylogarithms are analytic in the unit disk and vanish at the origin, our scaling \eqref{eq:z-scaling-L} yields 
\[
|\fh_{\bL}(\fa_\bL)\Li_{3/2}(\fz)| \leq \tilde c\tts \bL^{1/2} |\fz| \leq \tilde c\, \bL^{1/2} e^{-\kappa^2 \bL}
\]
uniformly on $0 < |\tilde\fz| < 1$. Hence, $\bg_\fz(\fh_{\bL}(\fa_\bL)-\bL^{-1/2}r_0)$ vanishes as $\bL\to\infty$, uniformly on $0 < |\tilde\fz| < 1$, so the exponential factor $e^{\bg_\fz(\fh_{\bL}(\fa_\bL)-\bL^{-1/2}r_0)}$ in \eqref{eq:limits-of-determinant-relax-L} converges to $1$.

\subsection{Limit of the first determinant}\label{sec:first-det-lim-L}

Consider the first determinant in \eqref{eq:limits-of-determinant-relax-L}, whose kernel is defined in \eqref{eq:K-plus-z-kernel}. 
Define the rescaled kernel
\[
\bK^{\circ, (\bL)}_{\fz}(\bar\fx_i, u_i; \bar\fx_j, u_j) = \bL^{-1/2} \bK^\circ_{\fz}(\bL^{-1}\bar\fx_i, \bL^{-1/2}u_i; \bL^{-1}\bar\fx_j, \bL^{-1/2}u_j)
\]
and write this determinant as $\det \bigl(\fI -\chi_{\bar r} \bK^{\circ, (\bL)}_\fz \chi_{\bar r} \bigr)_{L^2(\{\bar\fx_1, \ldots, \bar\fx_{m}\} \times \rr)}$. 
Recalling formula \eqref{eq:K-plus-z-kernel}, using the scaling property of the heat kernel, and rescaling the integration variables by $\bL^{1/2}$, we get (recalling also that the parameter $a>0$ in that formula is arbitrary)
\begin{align}
\bK^{\circ, (\bL)}_{\fz}(\bar\fx_i, u_i; \bar\fx_j, u_j) &= - \uno{\bar\fx_i > \bar\fx_j} e^{(\bar\fx_i - \bar\fx_j) \partial^2} (u_i, u_j) \\
    &\qquad - \frac{\fz}{(2 \pi \I)^2} \int_{-a+\I\rr} \d v_1 \int_{a+\I\rr} \d v_2 \, \frac{e^{\bar\fx_i v_1^2 + u_i v_1 -H_\fz^+\ttsm(\bL^{1/2}v_1)}}{e^{(\bar\fx_j-\bL) v_2^2 + u_j v_2 + H_\fz^-\ttsm(\bL^{1/2}v_2)}}\frac{1}{v_2 - v_1}.
\end{align}
Using Lem.~\ref{lem:H-bd} to bound the terms $H_\fz^\pm\ttsm(\bL^{1/2}v_i)$ in the exponentials, and since $\fz$ vanishes exponentially fast as $\bL \to \infty$, the trace norm estimate from the proof of Lem.~\ref{lem:limits-of-dual-Grothendieck-polynomials} yields
\[
\bK^{\circ, (\bL)}_{\fz}(\bar\fx_i, u_i; \bar\fx_j, u_j) \xrightarrow{\bL \to \infty} \bK^{\circ}_0(\bar\fx_i, u_i; \bar\fx_j, u_j) = - \uno{\bar\fx_i > \bar\fx_j} e^{(\bar\fx_i - \bar\fx_j) \partial^2} (u_i, u_j)
\]
in trace norm after a suitable conjugation, and hence the first determinant in \eqref{eq:limits-of-determinant-relax-L} converges to $\det \bigl(\fI -\chi_{\bar r} \bK^\circ_0 \chi_{\bar r} \bigr)_{L^2(\{\bar\fx_1, \ldots, \bar\fx_{m}\} \times \rr)}$, which equals $1$ because the kernel is strictly triangular. 

The above convergence is uniform over $|\tilde\fz|=\tilde\varrho$.
In particular, for our fixed choice of $\tilde\varrho$, the first determinant in \eqref{eq:limits-of-determinant-relax-L} does not vanish on the circle $|\fz|=e^{-\kappa^2\bL}\tilde\varrho$ if $\bL$ is large enough, as we required after \eqref{eq:limits-of-determinant-relax-L}.

\subsection{Limit of the second determinant}

Our main task then is to understand the limit of the last determinant in \eqref{eq:limits-of-determinant-relax-L}.
We begin by rescaling the kernel: we change variables $v^\pm\longmapsto\bL^{1/2}v^\pm$ and $u\longmapsto\bL^{-1/2}u$ both in the variables of the Fredholm determinant and in the integrals over $v^+$ in the products making up the blocks of \eqref{eq:bK-lim}, and conjugate the second row and column of the kernel by $\bL^{-1/2}$.
We get
\begin{equation}\label{eq:claim-0}
\det\!\big(\fI - \bK^{(\fh_{\bL},\fa_\bL)}_\fz\big)_{L^2(\fSigma^-_{\delta_\outlab,\psi^-_\outlab}-\fSigma^-_{\delta_\inlab,\psi_\inlab})\oplus L^2(\rr_{>0})} = \det\!\big(\fI - \bK^{(\bL)}_\fz\big)_{L^2(\fSigma^-)\oplus L^2(\rr_{>0})}
\end{equation}
with
\begin{equation}\label{eq:K-L-block}
    \bK^{(\bL)}_\fz=\begin{bmatrix}
    \bK^{(\bL)}_{\shm\shp}\bK^{0,(\bL)}_{\shp \shm} & \bK^{(\bL)}_{\shm\shp}\fA^{(\bL)}\\
    \fB^{\shm,(\bL)}+\fB^{+,(\bL)}\uno{\fSigma^+_{\outlab}}\bK^{0,(\bL)}_{\shp \shm} & \fB^{+,(\bL)}\uno{\fSigma^+_{\outlab}}\fA^{(\bL)}-\fz\tts \fP^{\hit,(\bL)}
\end{bmatrix},
\end{equation}
where
\begin{alignat}{2}
    \bK^{(\bL)}_{\shm\shp}(v^-,v^+)&=\bL^{1/2}\bK_{\shm\shp}(\bL^{1/2}v^-,\bL^{1/2}v^+),&\quad
    \fB^{\pm,(\bL)}(u,v^\pm)&=\fB^{\pm}(\bL^{-1/2}u,\bL^{1/2}v^\pm),\\
    \bK^{0,(\bL)}_{\shp\shm}(v^+,v^-)&=\bL^{1/2}\bK^0_{\shp\shm}(\bL^{1/2}v^+,\bL^{1/2}v^-),&\quad
    \fP^{\hit,(\bL)}(u,u')&=\bL^{-1/2}\fP^\hit(\bL^{-1/2}u,\bL^{-1/2}u'),\\
    \fA^{(\bL)}(v^+,u)&=\fA(\bL^{1/2}v^+,\bL^{-1/2}u)
\end{alignat}
(the factors of $\bL^{1/2}$ account for the conjugation and the Jacobian from the change of variables, where we have placed a factor $\bL^{1/2}$ for each kernel whose second variable is $v^\pm$, and a factor $\bL^{-1/2}$ for each kernel whose second variable is $u$) and where $\fSigma^\pm$ now denote the rescaled contours
\begin{equation}\label{eq:Sigma-L}
\begin{gathered}
    \fSigma^\pm=\fSigma^\pm_\outlab-\fSigma^\pm_\inlab\qquad\uptext{with}\quad\fSigma^\pm_\outlab=\fSigma^\pm_{\tilde\delta_\outlab,\psi^\pm_\outlab},\quad\fSigma^\pm_\inlab=\fSigma^\pm_{\tilde\delta_\inlab,\psi_\inlab},\\
    \tilde\delta_\outlab=\bL^{-1/2}\delta_\outlab,\quad\tilde\delta_\inlab=\bL^{-1/2}\delta_\inlab
\end{gathered}
\end{equation}
(the contours $\fSigma^\pm_{\delta,\psi}$ being defined in \eqref{eq:Sigma-contours}); we will use this notation in the rest of this section.
In \eqref{eq:K-L-block} the products in $v^+$ are computed over the rescaled contour $\fSigma^+$, and $\uno{\fSigma^+_{\outlab}}$ now denotes multiplication by $v^+\longmapsto\uno{v^+\in\fSigma^+_\outlab}$.
Recall that, from Prop.~\ref{prop:limits-of-kernel}, $\delta_\outlab$ can take any value in
$(0,\bar c\sqrt{-\log|\fz|})=(0,\bar c\sqrt{\kappa^2\bL-\log\tilde\varrho})$ for some
$\bar c>0$. 
If we fix any $c\in(0,\bar c)$, the choice $\delta_\outlab=c\kappa\bL^{1/2}$ is admissible for large enough $\bL$ and, after the change of variables, the outer parts of the contours $\fSigma^\pm$ in \eqref{eq:Sigma-L} have $\tilde\delta_\outlab=\bL^{-1/2}\delta_\outlab=c\kappa$.
Similarly, $\delta_\inlab$ can take any value larger than $\sqrt{-\log|\fz|}=\sqrt{\kappa^2\bL-\log\tilde\varrho}$.
If we fix any $\tilde\delta_\inlab>\kappa$, the choice $\delta_\inlab=\tilde\delta_\inlab\bL^{1/2}$ is admissible for large enough $\bL$.

In order to write the rescaled kernels explicitly we need some preliminary definitions.
First, we define a rescaled version of the function $G_\fz$ in \eqref{eq:Gminus-2} as $G^{(\bL)}_\fz(u,v^+;\fh_\bL^{(\fa_\bL)}) = G_\fz(\bL^{-1/2} u,\bL^{1/2}v^+;\fh_\bL^{(\fa_\bL)})$, with 
\[\fh_\bL^{(\fa_\bL)}(\fx) = \fh_\bL(\fa_\bL-\fx)-\fh_\bL(\fa_\bL) = \bL^{-1/2}\bigl(\fh_0^\bL(\bL(\fa_\bL-\fx))-\fh_0^\bL(\bL \fa_\bL)\bigr),\]
coming from \eqref{eq:tilde-h} with the rescaled initial condition \eqref{eq:rescaled-function-L} and the reference point $\fa_\bL$.
Rescaling the integration variable in \eqref{eq:Gminus-2} by $\bL^{1/2}$, and using Brownian scaling invariance, we write
\begin{equation}
G^{(\bL)}_\fz(u,v^+;\fh_\bL^{(\fa_\bL)}) = \ee_{\fB(0) = u} \Bigg[\frac{\fz}{\twopii}\int_{a^++\I\rr}\!\d v\, \frac{e^{(\bL-\ftau_{\bL})v^2 + \fB(\ftau_{\bL})v - H_\fz^-(\bL^{1/2} v)}}{v- v^+} \uno{\ftau_{\bL}<\bL} \Bigg]\label{eq:G-L-pre}
\end{equation}
for any $a^+>\Re v^+$, where 
\begin{equation}\label{eq:h-hat-L}
\ftau_{\bL} = \min\{\fy\in[0,\bL)\!: \fB(\fy) \leq \hat\fh_0^{\bL,-}(\fy)\}\;\;\uptext{with}\;\;\hat\fh_0^{\bL,-}(\fy) = \fh_0^\bL(\bL \fa_\bL-\fy)-\fc_\bL\qand\fc_{\bL} = \fh_0^\bL (\bL\fa_\bL),
\end{equation}
which comes from the respective rescaling of the hitting time $\ftau$ defined in \eqref{eq:bold-tau}.

Next, let
\begin{equation}
\begin{aligned}
\fu^{(v^-), (\bL)}_{\fz}(\bar\fx_i, u_i) &= \frac{1}{2 \pi \I} \int_{-a^-+\I\rr} \d v\,\frac{e^{\bar\fx_i v^2 + u_i v-H^+_\fz(\bL^{1/2}v)}}{v - v^-}, \\
\fv^{(v^+), (\bL)}_{\fz}(\bar\fx_j, u_j) &= \frac{\fz}{2 \pi \I} \int_{a^++\I\rr} \d v\,\frac{e^{(\bL-\bar\fx_j)v^2 - u_j v-H^-_\fz(\bL^{1/2}v)}}{v - v^+},
\end{aligned}
\end{equation}
with $a^->|\tsm\Re v^-|$ and $a^+>\Re v^+$, so that, after rescaling the integration variables by $\bL^{1/2}$, the corresponding rescaled version $\bL^{-1/2}\bK^{(\bL^{1/2}v^-, \bL^{1/2}v^+)}_\fz (\bL^{-1}\bar\fx_i, \bL^{-1/2}u_i; \bL^{-1}\bar\fx_j, \bL^{-1/2}u_j)$ of the kernel \eqref{eq:limits-of-dual-Grothendieck-polynomials-3-kernel} equals $(v^+-v^-)\fu^{(v^-), (\bL)}_{\fz}(\bar\fx_i, u_i)\fv^{(v^+), (\bL)}_{\fz}(\bar\fx_j, u_j)$.
Recalling the formula \eqref{eq:rank-one} for the determinant of a rank one perturbation and writing
\[\bR^{\circ,(\bL)}_\fz=\chi_{\bar r} \bigl(\fI - \chi_{\bar r} \bK^{\circ, (\bL)}_\fz \chi_{\bar r} \bigr)^{-1}\chi_{\bar r},\]
the ratio of determinants appearing in the definition of $\bK_{\shm\shp}$ becomes, after rescaling, 
\[1 - (v^+ - v^-)\big\langle \fv^{(v^+), (\bL)}_\fz, \bR^{\circ,(\bL)}_\fz \fu^{(v^-), (\bL)}_\fz \big\rangle.\]

Using these definitions and those in and after \eqref{eq:bK-lim} with the values $\bL^{-3/2}\ft$, $\bL^{-1}\fx_i + \tfrac{1}{2}$ and $\bL^{-1/2}r_i$ in place of $\ft$, $\fx_i$ and $r_i$ and $\fh_\bL$, $\fa_\bL$ in place of $\fh_0$, $\fa$, and with $\fc_\bL$ as in \eqref{eq:h-hat-L}, the rescaled kernels are given explicitly as follows: for $v^\pm\in\fSigma^\pm$ and $u,u'>0$,
\begin{align}
&\bK^{(\bL)}_{\shm\shp}(v^-, v^+) = \frac{e^{\frac{\ft}{3} (v^+)^3 + (\bL\fa_\bL-\fx_0 - \bL/2)(v^+)^2 +(\fc_\bL - r_0)v^+ + 2H^-_\fz(\bL^{1/2}v^+)}}{e^{\frac{\ft}{3} (v^-)^3 +(\bL\fa_\bL-\fx_0 - \bL/2)(v^-)^2 +(\fc_\bL - r_0)v^- - 2H^+_\fz(\bL^{1/2}v^-)}} \frac{\fz}{\fz - e^{- \bL(v^+)^2}}\label{eq:K-mp-L-explicit} \\
&\hspace{3.6cm}\times \left(\frac{1}{v^+ - v^-} - \left\langle \fv^{(v^+), (\bL)}_\fz, \bR^{\circ,(\bL)}_\fz \fu^{(v^-), (\bL)}_\fz \right\rangle\right),\\
&\bK^{0,(\bL)}_{\shp\shm}(v^+, v^-) = \frac{1}{v^+-v^-}\frac{\fz}{\fz - e^{- \bL(v^-)^2}},\label{eq:K-pm-L}\\
&\fA^{(\bL)}(v^+,u)=G^{(\bL)}_\fz(u,v^+;\fh_{\bL}^{(\fa_\bL)}),\quad\fB^{\pm,(\bL)}(u,v^\pm)=e^{-uv^\pm\pm H^\mp_\fz(\bL^{1/2}v^\pm)}\frac{\fz}{\fz - e^{- \bL(v^\pm)^2}}\label{eq:A-B-L}\\
&\fP^{\hit,(\bL)}(u,u')=\ee_{\fB(0)=u'}\big[e^{(\bL-\ftau_\bL)\p^2}(\fB(\ftau_\bL),u)\uno{\ftau_\bL<\bL}\big],\label{eq:P-L}
\end{align}
where for the last one we used Brownian scaling as in \eqref{eq:G-L-pre}.

The formulas \eqref{eq:K-L-block}--\eqref{eq:P-L} completely specify the kernel $\bK^{(\bL)}_\fz$ appearing on the right-hand side of \eqref{eq:claim-0}.
However, we cannot take the limit of that Fredholm determinant directly in its current form.
The issue is that $\fA^{(\bL)}$ and $\fv^{(v^+), (\bL)}_\fz$ involve factors of the form $\fz\tts e^{(\bL-\ftau_\bL)v^2}$ and $\fz\tts e^{(\bL-\bar\fx_j)v^2}$ inside integrals over $v\in a^++\I\rr$ with $a^+>\Re v^+$, which are not well behaved as $\bL\to\infty$.
To solve this we will shift these contours to a line $a_0+\I\rr$ lying to the left of $v^+$, which leaves us with an additional term coming from the residue at $v=v^+$, which has a factor of the form $\fz\tts e^{\bL(v^+)^2}$.
The crucial point is that the integrals over $v^+\in\fSigma^+$ appearing in the first row of \eqref{eq:K-L-block} can be turned into sums over the rescaled Bethe roots $\bL^{-1/2}\bR^+_\fz$, and at those points this factor equals $1$.
We turn now to implementing this strategy.

Fix $a_0\in(0,\tilde\delta_\outlab)$, and consider any $v^+$ with $\Re v^+>a_0$.
Shifting the $v$ contour in the definition of $\fv^{(v^+), (\bL)}_{\fz}$ from $a^++\I\rr$ to $a_0+\I\rr$ produces an extra term $\fz\tts e^{\bL(v^+)^2}\,e^{-\bar\fx_j (v^+)^2 - u_j v^+-H^-_\fz(\bL^{1/2}v^+)}$, coming from the residue at $v=v^+$.
In the same way, shifting the contour in \eqref{eq:G-L-pre} produces an extra term $\fz\tts e^{\bL(v^+)^2}\,\ee_{\fB(0) = u} \big[e^{-\ftau_{\bL} (v^+)^2 + \fB(\ftau_{\bL})v^+ - H_\fz^-(\bL^{1/2} v^+)}\tts\uno{\ftau_{\bL}<\bL} \big]$.
Now consider the upper left entry of \eqref{eq:K-L-block},
\begin{equation}\label{eq:11-entry}
    \bK^{(\bL)}_{\shm\shp}\bK^{0,(\bL)}_{\shp \shm}(v^-,\tilde v^-)=\itwopii\int_{\fSigma^+}\d v^+\,\bK^{(\bL)}_{\shm\shp}(v^-,v^+)\tts\bK^{0,(\bL)}_{\shp \shm}(v^+,\tilde v^-).
\end{equation}
The integrand can be expressed as the factor $\frac{\fz}{\fz - e^{- \bL(v^+)^2}}$ coming from \eqref{eq:K-mp-L-explicit} times a function which is analytic in $v^+$ in the region $\Re v^+>a_0$.
On the other hand, the zeros of $p(v)= \fz - e^{- \bL v^2}$ with $\Re v>0$, which are the rescaled positive limiting Bethe roots $\bL^{-1/2}\bR^+_\fz$, lie between the two contours which make up $\fSigma^+$ for large $\bL$ and they are simple.
Indeed, these zeros satisfy $\Re v^2=\kappa^2-\bL^{-1}\log\tilde\varrho$, while, as we will see below (see \eqref{eq:tilde-c} and the discussion after it), $\Re v^2<\kappa^2$ on $\fSigma^+_\outlab$ and to its left (in the region $\Re v>0$), and $\Re v^2\geq\tilde\delta_\inlab^2$ on $\fSigma^+_\inlab$ and to its right, which is larger than $\kappa^2-\bL^{-1}\log\tilde\varrho$ for large $\bL$ since $\tilde\delta_\inlab>\kappa$.
Then the residue theorem gives
\begin{equation}\label{eq:bA-rewr}
\bK^{(\bL)}_{\shm\shp}\bK^{0,(\bL)}_{\shp \shm}(v^-,\tilde v^-) = -\sum_{v^+ \in \bL^{-1/2}\bR^+_{\fz}} \bK^{(\bL)}_{\shm\shp}(v^-, v^+) \frac{p(v^+)}{p'(v^+)}\tts\bK^{0,(\bL)}_{\shp \shm}(v^+, \tilde v^-).
\end{equation}
We are allowed to apply the residue theorem here because, for fixed $\bL$, the function multiplying $\frac{\fz}{\fz - e^{- \bL(v^+)^2}}$ is bounded by $C e^{-c|v^+|^3+C|v^+|^2}$ for some $c,C>0$ in the region between the two contours.

Having written the formula in terms of the kernels evaluated at points $v^+\in\bL^{-1/2}\bR^+_\fz$, we can use $e^{\bL(v^+)^2}=\fz^{-1}$ in the additional term above to replace the function $\fv^{(v^+), (\bL)}_{\fz}$ appearing in \eqref{eq:K-mp-L-explicit} by
\begin{equation}\label{eq:v-underline}
    \underline{\fv}^{(v^+), (\bL)}_{\fz}(\bar\fx_j, u_j) = \frac{\fz}{2 \pi \I} \int_{a_0+\I\rr} \d v\,\frac{e^{(\bL-\bar\fx_j)v^2 - u_j v-H^-_\fz(\bL^{1/2}v)}}{v - v^+} + e^{-\bar\fx_j (v^+)^2 - u_j v^+-H^-_\fz(\bL^{1/2}v^+)},
\end{equation}
where we have added an underline in the notation to indicate this rewriting.
We can also replace the factor $\frac{\fz}{\fz - e^{- \bL(v^+)^2}}$ in \eqref{eq:K-mp-L-explicit} by $\frac{e^{- \bL(v^+)^2}}{\fz - e^{- \bL(v^+)^2}}$; we denote by $\underline{\bK}^{(\bL)}_{\shm\shp}$ the kernel obtained from \eqref{eq:K-mp-L-explicit} through these two replacements.
At this stage we can change the sum back to an integral, using the residue theorem in the same way as above, to get
\begin{equation}\label{eq:very-bold-A}
\bK^{(\bL)}_{\shm\shp}\bK^{0,(\bL)}_{\shp \shm}(v^-,\tilde v^-) = \itwopii \int_{\fSigma^+} \d v^+\, \underline{\bK}^{(\bL)}_{\shm\shp}(v^-, v^+)\tts \bK^{0,(\bL)}_{\shp \shm}(v^+, \tilde v^-).
\end{equation}
The upper-right block of \eqref{eq:K-L-block} can be treated in the same way: after writing the integral over $\fSigma^+$ as a sum over $\bL^{-1/2}\bR^+_\fz$, we may use $e^{\bL(v^+)^2}=\fz^{-1}$ in the additional term coming from \eqref{eq:G-L-pre} to replace the function $G^{(\bL)}_\fz$ appearing in $\fA^{(\bL)}$ (see \eqref{eq:A-B-L}) by
\begin{multline}\label{eq:G-L-pre-2}
\underline{G}^{(\bL)}_{\tts\fz}(u,v^+;\fh_\bL^{(\fa_\bL)}) = \ee_{\fB(0) = u} \Biggl[\Biggl(\frac{\fz}{\twopii}\int_{a_0+\I\rr}\!\d v\, \frac{e^{(\bL-\ftau_{\bL})v^2 + \fB(\ftau_{\bL})v - H_\fz^-(\bL^{1/2} v)}}{v- v^+} \\
+ e^{-\ftau_{\bL} (v^+)^2 + \fB(\ftau_{\bL})v^+ - H_\fz^-(\bL^{1/2} v^+)}\Biggr)\uno{\ftau_{\bL}<\bL} \Biggr].
\end{multline}
Going back to an integral as before, we get
\begin{equation}\label{eq:12-entry}
    \bK^{(\bL)}_{\shm\shp}\fA^{(\bL)}(v^-,u)=\itwopii \int_{\fSigma^+} \d v^+\, \underline{\bK}^{(\bL)}_{\shm\shp}(v^-, v^+)\tts\underline{\fA}^{(\bL)}(v^+,u)
\end{equation}
with $\underline{\fA}^{(\bL)}(v^+,u)=\underline{G}^{(\bL)}_{\tts\fz}(u,v^+;\fh_\bL^{(\fa_\bL)})$.
We will keep using underlines to denote kernels obtained through this procedure in what follows.

Writing $\frac{1}{v^+- v^-} = \int_0^{\infty} \d u\, e^{(v^- - v^+) u}$ and 
\begin{align}
\fu^{(v^-), (\bL)}_{\fz}(\bar\fx_i, u_i) &= - \int_{-\infty}^0 \d u\, e^{v^- u} \tilde\fu^{(\bL)}_{\fz}(\bar\fx_i, u_i - u)
\end{align}
with
\[
\tilde\fu^{(\bL)}_{\fz}(\bar\fx_i, u_i) = \frac{1}{2 \pi \I} \int_{-a+\I\rr} \d v\, e^{\bar\fx_i v^2 + u_i v-H^+_\fz(\bL^{1/2}v)}
\]
(for any $a>0$), we can express the last factor of $\underline{\bK}^{(\bL)}_{\shm\shp}$ (corresponding to the second line of \eqref{eq:K-mp-L-explicit}) as
$\int_{\rr} \d u\, e^{v^- u}\, \Xi^{(\bL)}_\fz(u,v^+)$ with
\begin{equation}
\Xi^{(\bL)}_\fz(u,v^+)=\P_0(u)\tts e^{-v^+ u}  + \bP_0(u)\left\langle \underline{\fv}^{(v^+), (\bL)}_{\tts\fz}, \bR^{\circ,(\bL)}_\fz \tilde\fu^{(\bL)}_{\fz}(\cdot, \cdot - u) \right\rangle.
\end{equation}
Then we get 
\begin{equation}\label{eq:K-mp-factor}
\underline{\bK}^{(\bL)}_{\shm\shp}(v^-, v^+) = \int_{\rr} \d u\, \bK^{(\bL, -)}_\fz(v^-, u)\tts \underline{\bK}^{(\bL, +)}_\fz(u, v^+),
\end{equation}
where
\begin{equation}
\bK^{(\bL, -)}_\fz(v^-, u) = e^{-\frac{\ft}{3} (v^-)^3 - (\bL\fa_\bL-\fx_0 - \bL/2)(v^-)^2 +(r_0-\fc_\bL + u)v^- + 2H^+_\fz(\bL^{1/2}v^-)}
\end{equation}
and 
\begin{equation}
\underline{\bK}^{(\bL, +)}_\fz(u, v^+) = e^{\frac{\ft}{3} (v^+)^3 + (\bL\fa_\bL-\fx_0 - \bL/2)(v^+)^2 +(\fc_\bL - r_0)v^+ + 2H^-_\fz(\bL^{1/2}v^+)} \frac{e^{- \bL(v^+)^2}}{\fz - e^{- \bL(v^+)^2}}\, \Xi^{(\bL)}_\fz(u,v^+).
\end{equation}
Using \eqref{eq:K-mp-factor} in \eqref{eq:very-bold-A} and \eqref{eq:12-entry}, the kernel $\bK^{(\bL, -)}_\fz$ can be factored out on the left of the first row of \eqref{eq:K-L-block}.
Then, by the cyclic property of the determinant, and after conjugating the second row and column of the kernel by $-1$, we have
\begin{equation}\label{eq:det-cyclic-L}
    \det\!\big(\fI - \bK^{(\bL)}_\fz\big)_{L^2(\fSigma^-)\oplus L^2(\rr_{>0})}
    =\det\!\big(\fI-\bfM^{(\bL)}_\fz\big)_{L^2(\rr)\oplus L^2(\rr_{>0})}
\end{equation}
with
\[\bfM ^{(\bL)}_\fz=\begin{bmatrix}
    \underline{\bK}^{(\bL,+)}_\fz\bK^{0,(\bL)}_{\shp \shm}\bK^{(\bL, -)}_\fz & -\underline{\bK}^{(\bL,+)}_\fz\underline{\fA}^{(\bL)}\\
    -\big(\fB^{\shm,(\bL)}+\fB^{+,(\bL)}\uno{\fSigma^+_{\outlab}}\bK^{0,(\bL)}_{\shp \shm}\big)\bK^{(\bL, -)}_\fz & \fB^{+,(\bL)}\uno{\fSigma^+_{\outlab}}\fA^{(\bL)}-\fz\tts \fP^{\hit,(\bL)}
    \end{bmatrix}.\]

Next, we will write more explicitly each of the blocks of the kernel on the right-hand side of \eqref{eq:det-cyclic-L}.
By analogy with \eqref{eq:fTdef}, define the kernels
\begin{align}
\fT^{(\bL)}_{\ft,\fx}(u, u_2) &= \frac{1}{2\pi\I} \int_{\fSigma^-} \d v^-\, \frac{e^{2H^+_\fz(\bL^{1/2}v^-)}}{e^{\frac{\ft}{3} (v^-)^3 -\fx(v^-)^2 + (\fc_\bL - r_0 + u - u_2) v^-}} \frac{\fz}{e^{- \bL(v^-)^2} - \fz}, \label{eq:S-L}\\
\tilde\fT^{(\bL)}_{\ft,\fx}(u, u_2) &= \frac{1}{2\pi\I} \int_{\fSigma^-} \d v^-\, \frac{e^{H^+_\fz(\bL^{1/2}v^-)}}{e^{\frac{\ft}{3} (v^-)^3 -\fx(v^-)^2 + (\fc_\bL - r_0 + u - u_2) v^-}} \frac{\fz}{e^{- \bL(v^-)^2} - \fz}. \label{eq:tilde-S-L}
\end{align}
Furthermore, for a $\UC$ function $g$ on $[0, \bL]$, set $\ftau\!_g=\inf\{\fy\geq0\!:\fB(\fy)\le g(\fy)\}$ and define
\begin{align}
&\bT^{(\bL)}_{\ft,\fx} (u_1, u) = \frac{1}{2\pi\I} \int_{\fSigma^+} \d v^+ \, e^{\frac{\ft}{3} (v^+)^3 + \fx (v^+)^2 +(\fc_\bL - r_0 + u)v^+ + 2H^-_\fz(\bL^{1/2}v^+)} \frac{e^{- \bL(v^+)^2}}{e^{- \bL(v^+)^2}-\fz} \\
&\hspace{12cm}\times\Xi^{(\bL)}_\fz(u_1,v^+),\label{eq:kernel-fT} \\
&\tilde\bT^{\hypo(g), (\bL)}_{\ft,\fx} (u_1, u) = \frac{1}{2\pi\I} \int_{\fSigma^+} \d v^+ \, e^{\frac{\ft}{3} (v^+)^3 + \fx(v^+)^2 +(\fc_\bL - r_0)v^+ + 2H^-_\fz(\bL^{1/2}v^+)} \frac{e^{- \bL(v^+)^2}}{e^{- \bL(v^+)^2}-\fz} \\
&\hspace{9cm}\times\Xi^{(\bL)}_\fz(u_1,v^+)\tts\underline{G}^{(\bL)}_{\tts\fz}(u,v^+;g), \label{eq:kernel-fT-tilde}
\end{align}
as well as
\begin{equation}\label{eq:D-kernels}
\begin{aligned}
    \bD^{(\bL)}_{1}(u,u')&=\itwopii\int_{\fSigma^+_\outlab}\d v^+\,\fB^{+,(\bL)}(u,v^+)\tts e^{v^+u'},\\
    \bD^{(\bL)}_{2}(u,u')&=\big(\fB^{+,(\bL)}\uno{\fSigma^+_{\outlab}}\fA^{(\bL)}-\fz\tts \fP^{\hit,(\bL)}\big)(u,u').
\end{aligned}
\end{equation}
Using $\frac{1}{v^+-v^-} = \int_{-\infty}^0 \d u\, e^{(v^+-v^-) u}$ in \eqref{eq:K-pm-L} we then have
\begin{equation}\label{eq:M-L}
    \bfM^{(\bL)}_\fz=\begin{bmatrix}
    \bT^{(\bL)}_{\ft,\bL\fa_\bL-\fx_0 - \bL/2}\tts \bP_{0}\tts \fT^{(\bL)}_{\ft,\bL/2 +\fx_0 - \bL\fa_\bL} & \tilde\bT^{\hypo(\hat\fh_0^{\bL,-}), (\bL)}_{\ft,\bL\fa_\bL-\fx_0 - \bL/2}\\[4pt]
    \tilde\fT^{(\bL)}_{\ft,\bL/2 +\fx_0 - \bL\fa_\bL}+\bD^{(\bL)}_{1}\tts\bP_0\tts\fT^{(\bL)}_{\ft,\bL/2 +\fx_0 - \bL\fa_\bL} & \bD^{(\bL)}_{2}
    \end{bmatrix}.
\end{equation}

Consider the kernels $\fT^{(\bL)}_{\ft,\fx}$ and $\tilde\fT^{(\bL)}_{\ft,\fx}$ appearing in the first column of \eqref{eq:M-L}.
They involve a factor $e^{-uv^-}$ inside the $v^-$ integral, which on $\fSigma^-$ has modulus $e^{u|\tsm\Re v^-|}$.
Since the inner part of the contour has to stay to the left of the rescaled Bethe roots $\bL^{-1/2}\bR^-_\fz$, we cannot deform it to a vertical line, and thus the growth of $e^{-uv^-}$ in that part is controlled only by the cubic term in the exponent, leading to a bound which grows faster than exponentially in $u$. 
Now, to pass to the limit in \eqref{eq:det-cyclic-L} as we did in the proof of Prop.~\ref{prop:limits-of-kernel} we would need a bound of the form \eqref{eq:M-ab} for $\bfM^{(\bL)}_\fz$ (holding uniformly in $\bL$) with $\int_0^\infty\d u\,a(u)\tts b(u)<\infty$.
The growth in $u$ described above means that $a(u)$ has to grow faster than exponentially as $u\to\infty$.
On the other hand, in the blocks in the second column of \eqref{eq:M-L} the variable $u$ is the starting point of the Brownian motion, and the decay of these kernels in $u$ comes from the unlikeliness of the event $\{\ftau_\bL<\bL\}$ for large $u$, so $b(u)$ can only have Gaussian decay, with variance of order $\bL$. 
Thus no bound of the form \eqref{eq:M-ab} can hold uniformly in $\bL$ (this is similar in nature to the issue discussed in Rem.~\ref{rem:fubini}).

In order to get around this, we first apply the Schur complement formula to \eqref{eq:det-cyclic-L} to rewrite its right-hand side as
\begin{equation}\label{eq:det-new-L}
\det\!\big(\fI - \bD^{(\bL)}_2\big)_{L^2(\rr_{>0})} \det\!\big(\fI - \bfM_{11} - \bfM_{12}\tts\big(\fI-\bD^{(\bL)}_2\big)^{-1}\bfM_{21}\big)_{L^2(\rr)},
\end{equation}
where $\bfM_{11}$, $\bfM_{12}$ and $\bfM_{21}$ denote the upper left, upper right, and lower left blocks of the kernel \eqref{eq:M-L}.
This holds provided that the first determinant does not vanish; we will show in fact that it converges to $1$, and that $\bD^{(\bL)}_1$ and $\bD^{(\bL)}_2$ vanish as $\bL\to\infty$ (see \eqref{eq:D1-bd}, \eqref{eq:D2-bd} and \eqref{eq:det-new-L-again}).
This suggests that the limit of the above product as $\bL\to\infty$ is the same as the limit of
\begin{equation}\label{eq:two-kernels-prelimit}
\det\!\Big(\fI - \bT^{(\bL)}_{\ft,\bL\fa_\bL-\fx_0 - \bL/2}\tts \bP_{0}\tts \fT^{(\bL)}_{\ft,\bL/2 +\fx_0 - \bL\fa_\bL}
- \tilde\bT^{\hypo(\hat\fh_0^{\bL,-}), (\bL)}_{\ft,\bL\fa_\bL-\fx_0 - \bL/2}\tts\P_0\tts\tilde\fT^{(\bL)}_{\ft,\bL/2 +\fx_0 - \bL\fa_\bL}\Big)_{L^2(\rr)}.
\end{equation}
Things are set up in this form so that the variable $u$ in which the super-exponential growth occurs is no longer a variable of the Fredholm determinant, but is integrated inside the product of $\bfM_{12}$ and $\bfM_{21}$.

\subsubsection{One-sided initial condition}

For ease of presentation, we first compute the limit of the kernel \eqref{eq:two-kernels-prelimit} in the case of one-sided initial condition $\fh_0$ such that\footnote{This is slightly more restrictive than the usual one-sided requirement that there be a $\fb\in\rr$ so that $\fh_0(\fx)=-\infty$ for $\fx>\fb$, since this may happen without $\fb\in\dom(\fh_0)$. If $\sup\dom(\fh_0)<\infty$ but the supremum is not attained, the argument given below for the two-sided case can be adapted, choosing the anchor points so that $\fb_\bL\to\sup\dom(\fh_0)$ instead of $\fb_\bL\to\infty$ in \eqref{eq:limit-a-L-far}; the terms which vanish there because $\fb_\bL\to\infty$ can instead be handled  as in the one-sided case. We omit the details.} 
\begin{equation}\label{eq:one-sided-h0}
    \fb\coloneqq\sup\dom(\fh_0)<\infty,\quad\fb\in\dom(\fh_0).
\end{equation}
Under this condition, the $\UC$ convergence \eqref{eq:h0L-ini-conv} implies that there are $\fa_\bL\in\dom(\fh_\bL)\cap[0,1)$ (recall \eqref{eq:rescaled-function-L}) such that 
\begin{equation}\label{eq:limit-a-L}
 \fb_{\bL} \coloneqq \bL \fa_\bL - \bL / 2 \xrightarrow[\bL\to\infty]{} \fb \qqand \fc_\bL := \fh_0^\bL (\bL \fa_\bL) \xrightarrow[\bL\to\infty]{}\fh_0(\fb). 
\end{equation}
Note that, in terms of $\fb_\bL$, the subscripts appearing in \eqref{eq:M-L} and \eqref{eq:two-kernels-prelimit} are $\bL\fa_\bL-\fx_0 - \bL/2=\fb_\bL-\fx_0$ and $\bL/2 +\fx_0 - \bL\fa_\bL=\fx_0-\fb_\bL$.

\vskip3pt
\noindent\underline{\it Preliminaries}.\enspace 
Before computing the limits of the kernels, we need two preliminary computations.
The first one is to derive the limits of the ratios involving $\fz$ which appear in them.
Recall that $\fSigma^\pm=\fSigma^\pm_\outlab-\fSigma^\pm_\inlab$, and let $v$ denote a variable in either of these two contours.
On the outer part, and since $\psi^\pm_\outlab\in(\frac{\pi}{4},\frac{\pi}{2})$, we have
\begin{equation}\label{eq:tilde-c}
  \Re v^2\leq \tilde c\tts\tilde\delta_\outlab^2\quad\uptext{for some $\tilde c>1$}
\end{equation}
(with $\tilde c$ depending only on $\psi^\pm_\outlab$).
Recall that we chose $\tilde\delta_\outlab=c\kappa$ for a constant $c>0$ which can be as small as we want, so we may choose this $c$ to be strictly bounded by $\tilde c^{-1/2}$, so that $\Re v^2<\kappa^2$ on this part.
On the inner part we have instead $\Re v^2\geq\tilde\delta_\inlab^2$ (now using $\psi_\inlab\in(\frac{\pi}{6},\frac{\pi}{4})$), so $\Re v^2>\kappa^2$ there as long as $\tilde\delta_\inlab>\kappa$.
In view of our scaling \eqref{eq:z-scaling-L} of $\fz$, this means that
\begin{equation}\label{eq:ratio-z}
    \frac{\fz}{e^{- \bL v^2}-\fz} \xrightarrow[\bL \to \infty]{}
    \begin{dcases*}
        0 & on $\fSigma^\pm_\outlab$,\\
        -1 & on $\fSigma^\pm_\inlab$.
    \end{dcases*}
\end{equation}
The above argument shows that, in fact, these limits are uniform over $v$ in the corresponding part of the contour and over $\tilde\fz$ with $|\tilde\fz|=\tilde\varrho$.

We also need to derive a bound for $G^{(\bL)}_\fz(u,v^+;\fh_{\bL}^{(\fa_\bL)})$.
The reason why we cannot use Lem.~\ref{lem:Gminus-bd} directly is that that result uses the boundedness of $\fh_0$ in $[0,1)$.
In the current setting, our assumption \eqref{eq:h0L-ini-conv} on $\fh^\bL_0$ together with the definition of $\UC$ convergence only gives us the existence of constants $a,b>0$ so that $\fh^\bL_0(\bL/2 + \fx)\leq a+b|\fx|$ for all $|\fx|\leq\bL/2$ and $\bL > 0$, with which Lem.~\ref{lem:Gminus-bd} yields an estimate which grows exponentially with $\bL$.

\begin{lem}\label{lem:G-L-bound}
In the present setting, there are constants $c_0,c_1,C>0$ such that
\begin{equation}\label{eq:G-L-bound}
|G^{(\bL)}_\fz(u,v^+;\fh_{\bL}^{(\fa_\bL)})|\leq C \tts e^{-c_0\bL+c_1\bL \Re v^+-((u - c_1\bL)\vee0)^2 / (16\bL)}
\end{equation}
for all $u>0$ and $v^+\in\fSigma^+_\outlab$, for all large enough $\bL$ and all $\tilde\fz$ with $|\tilde\fz|=\tilde\varrho$.
Moreover, in this estimate one can take $c_0=\kappa^2-\tilde c\tts\tilde\delta_\outlab^2$ with $\tilde c$ as in \eqref{eq:tilde-c}, while $c_1$ can be taken to be independent of $\kappa$.
\end{lem}

\begin{proof}
Using \eqref{eq:9873} and Brownian scaling, we can write the function \eqref{eq:G-L-pre} as
\begin{multline}\label{eq:G-L-bound-proof}
G^{(\bL)}_\fz(u,v^+;\fh_\bL^{(\fa_\bL)}) =
\fz\tts e^{-H^-_\fz(\bL^{1/2} v^+)}\ee_{\fB(0)= u}\!\big[e^{v^+\fB(\bL)}\uno{\fB(\bL)\geq0}\uno{\ftau_{\bL}<\bL}\big]\\
    +\fz\ts\ee_{\fB(0)=u}\!\big[e^{\sigma\fB(\bL)}f^{(\bL)}_{v^+}\tsm(\fB(\bL))\uno{\fB(\bL)\geq0}\uno{\ftau_{\bL}<\bL}\big]
\end{multline}
with the stopping time $\ftau_{\bL}$ given in \eqref{eq:h-hat-L}, and where $\sigma\in(0,\tilde\delta_\outlab)$ is a parameter (to be chosen below) which plays the role of $\delta$ in \eqref{eq:9873}, as explained at the end of the proof of Lem.~\ref{lem:Gminus-bd}, while $f^{(\bL)}_{v^+}$ is the function obtained as in \eqref{eq:lapl}, but now applying the Paley-Wiener theorem directly to the rescaled function
\[R^{(\bL)}_{v^+}\tsm(v)=\frac{e^{-H_\fz^-(\bL^{1/2}v)}-e^{-H_\fz^-(\bL^{1/2}v^+)}}{v-v^+}.\]
The same argument as in the proof of Lem.~\ref{lem:Gminus-bd} shows that the $L^2$ norm of $f^{(\bL)}_{v^+}$ is bounded uniformly in $\bL\geq1$, $\fz$ and $v^+$.

Using the strong Markov property, we have
\begin{multline}
\ee_{\fB(0)= u}\!\big[e^{v^+\fB(\bL)}\uno{\fB(\bL)\geq0}\uno{\ftau_{\bL}<\bL}\big]=\ee_{\fB(0)=u}\!\big[e^{(\bL-\ftau_{\bL})(v^+)^2+v^+\fB(\ftau_{\bL})}\uno{\ftau_{\bL}<\bL}\big]\\
    -\ee_{\fB(0)= u}\!\big[e^{v^+\fB(\bL)}\uno{\fB(\bL)< 0}\uno{\ftau_{\bL}<\bL}\big].
\end{multline}
Recalling the bound $\fh^\bL_0(\bL/2 + \fx)\leq \bar a+\bar b|\fx|$ for some $\bar a, \bar b > 0$ and for all $|\fx|\leq\bL/2$, and since $\fh^\bL_0$ is $\bL$-periodic and $\fc_\bL$ is bounded (see \eqref{eq:limit-a-L}), the barrier in the definition \eqref{eq:h-hat-L} of $\ftau_\bL$ is bounded above by $\bar a+\bar b\tts\bL/2-\fc_\bL\leq\bar a+\bar b\tts\bL$ for large enough $\bL$.
In particular, $\fB(\ftau_{\bL}) \leq \bar a+\bar b\tts\bL$.
Hence, using also $\Re v^+>0$, the modulus of the first expectation on the right-hand side is bounded by
\[e^{\bL\tts(\Re (v^+)^2\vee0)+(\bar a+\bar b\bL)\Re v^+}\tts\pp_{\fB(0) =u}(\ftau_\bL<\bL),\]
while the modulus of the second one is bounded simply by $\pp_{\fB(0) =u}(\ftau_\bL<\bL)$.
For the second expectation on the right-hand side of \eqref{eq:G-L-bound-proof}, we use Cauchy-Schwarz to bound the square of its modulus by
\[\ee_{\fB(0) =u}\big[e^{2\sigma\fB(\bL)}|f^{(\bL)}_{v^+}\tsm(\fB(\bL))|^2\uno{\fB(\bL)\geq0}\big]\tts\pp_{\fB(0) =u}(\ftau_\bL<\bL).\]
A simple computation shows that the expectation is bounded by $\frac{1}{\sqrt{4\pi\bL}}e^{2\sigma u+4\sigma^2\bL}\tts\|f^{(\bL)}_{v^+}\|^2_2$.
On the other hand, by the above bound on the barrier, the probability can be estimated as
\[\pp_{\fB(0)=u}(\ftau_\bL<\bL)\leq\pp_{\fB(0)=u}\Big(\min_{s\in[0,\bL]}(\fB(s)-\bar a-\bar b\bL)\leq 0\Big)\leq e^{-((u-\bar a-\bar b\bL)\vee0)^2/(4\bL)}.\]
Putting these bounds together and letting $c_1=\bar a+\bar b$ (so that $\bar a+\bar b\tts\bL\leq c_1\bL$ for $\bL\geq1$) yields
\[|G^{(\bL)}_\fz(u,v^+;\fh_{\bL}^{(\fa_\bL)})|\leq C \tts\Big(|\fz|\tts e^{\bL\tts(\Re (v^+)^2\vee0)+c_1\bL\Re v^+}+|\fz|\tts e^{2\sigma^2\bL+\sigma u}\Big)\tts e^{-((u-c_1\bL)\vee0)^2/(8\bL)}\]
for some $C>0$ and large enough $\bL>0$.

Now recall that $|\fz|=\tilde\varrho\tts e^{-\kappa^2\bL}$ and that $\Re (v^+)^2\leq\tilde c\tts\tilde\delta_\outlab^2<\kappa^2$ for $v^+\in\fSigma^+_\outlab$ (with $\tilde c$ given in \eqref{eq:tilde-c}).
Then, letting $c_0=\kappa^2-\tilde c\tts\tilde\delta_\outlab^2>0$, we have $|\fz|\tts e^{\bL\tts(\Re (v^+)^2\vee0)}\leq\tilde\varrho\tts e^{-c_0\bL+c_1\bL\Re v^+}$.
For the second term inside the above parenthesis we use $u\leq c_1\bL+(u-c_1\bL)\vee0$ and $\sigma w\leq4\sigma^2\bL+w^2/(16\bL)$ with $w=(u-c_1\bL)\vee0$ to get 
\[|\fz|\tts e^{2\sigma^2\bL+\sigma u}\tts e^{-((u-c_1\bL)\vee0)^2/(8\bL)}\leq\tilde\varrho\tts e^{-(\kappa^2-6\sigma^2-c_1\sigma)\bL}\tts e^{-((u-c_1\bL)\vee0)^2/(16\bL)},\]
which is bounded by $\tilde\varrho\tts e^{-c_0\bL}\tts e^{-((u-c_1\bL)\vee0)^2/(16\bL)}$ if we choose $\sigma$ to be small enough.
This yields \eqref{eq:G-L-bound}.
\end{proof}

\vskip3pt
\noindent\underline{\it Limits of $\fT^{(\bL)}_{\ft,\fx_0-\fb_\bL}$ and $\tilde\fT^{(\bL)}_{\ft,\fx_0-\fb_\bL}$}.\enspace 
Now we turn to the computation of the limits of each of the kernels appearing in \eqref{eq:M-L}.
The limits of $\fT^{(\bL)}_{\ft,\fx_0-\fb_\bL}$ and $\tilde\fT^{(\bL)}_{\ft,\fx_0-\fb_\bL}$, defined in \eqref{eq:S-L} and \eqref{eq:tilde-S-L}, follow directly from \eqref{eq:ratio-z} and Lem.~\ref{lem:H-bd} together with the decay (on both parts of $\fSigma^-$) coming from the factor $e^{-\frac{\ft}{3}(v^-)^3}$; by the dominated convergence theorem, they yield
\begin{equation}\label{eq:S-L-limit}
    \fT^{(\bL)}_{\ft,\fx_0 - \fb_\bL}(u, u_2),\;\tilde\fT^{(\bL)}_{\ft,\fx_0 - \fb_\bL}(u, u_2) \xrightarrow[\bL \to \infty]{} \fT_{\ft,\fx_0-\fb}(u + \fh_0(\fb), u_2 + r_0).
\end{equation}

\vskip3pt
\noindent\underline{\it Limits of $\bD^{(\bL)}_1$ and $\bD^{(\bL)}_2$}.\enspace 
Next we study the kernels in \eqref{eq:D-kernels}.
Using Lem.~\ref{lem:H-bd} to bound $|H^-_\fz(\bL^{1/2}v^+)|$ uniformly in $\bL$ and $v^+ \in \fSigma^+_\outlab$, we have
\[\big|\fB^{+,(\bL)}(u,v^+)\big|\leq C\tts e^{-u\Re v^+}\left|\frac{\fz}{\fz - e^{- \bL(v^+)^2}}\right|.\]
Moreover, recalling our rescaling of $\fz$, we have
\begin{equation}\label{eq:weight-plus-out-bd}
\left|\frac{\fz}{\fz - e^{- \bL(v^+)^2}}\right| \leq 2\tilde\varrho\, e^{-\bL(\kappa^2-\Re(v^+)^2)}
\end{equation}
for large enough $\bL$.
By \eqref{eq:tilde-c}, the right-hand side is bounded by $2\tilde\varrho\tts e^{-c_0\bL}$, with $c_0=\kappa^2-\tilde c\tts\tilde\delta_\outlab^2>0$ as in Lem.~\ref{lem:G-L-bound}.
Furthermore, writing $v^+ = \tilde \delta_\outlab + \tilde r e^{\pm\I\psi^+_\outlab}$ with $\tilde r \geq 0$, we have $\Re(v^+)^2=\tilde\delta_\outlab^2 + 2 \tilde\delta_\outlab \tilde r \cos \psi^+_\outlab + \tilde r^2 \cos (2\psi^+_\outlab)$, which is quadratic in $\tilde r$ with $\cos (2\psi^+_\outlab)<0$, so the right-hand side of \eqref{eq:weight-plus-out-bd} has Gaussian decay in $\tilde r$.
In particular, its integral along $\fSigma^+_\outlab$ is bounded by a constant times $e^{-c_0\bL}$.

Consider first $\bD^{(\bL)}_1(u,u')$, which we need to study only for $u>0$ and $u'\leq0$ (see \eqref{eq:det-cyclic-L} and \eqref{eq:M-L}).
For such $u,u'$, and since $\Re v^+\geq\tilde\delta_\outlab$, the above bounds yield
\begin{equation}\label{eq:D1-bd}
    \big|\bD^{(\bL)}_1(u,u')\big|\leq C\tts e^{-c_0\bL}\tts e^{-\tilde\delta_\outlab(u+|u'|)}.
\end{equation}

Next we turn to $\bD^{(\bL)}_2$, starting with its first term, $\fB^{+,(\bL)}\uno{\fSigma^+_{\outlab}}\fA^{(\bL)}$.
By the first inequality in \eqref{eq:weight-plus-out-bd} and Lem.~\ref{lem:G-L-bound}, and using again $\Re v^+\geq\tilde\delta_\outlab$, the integrand in this product is bounded in modulus by a constant times
\begin{equation}\label{eq:0948032843}
  e^{-\tilde\delta_\outlab u-c_0\bL-((u' - c_1\bL)\vee0)^2 / (16\bL)}\,e^{-\bL(\kappa^2-\Re(v^+)^2)+c_1\bL\Re v^+}.
\end{equation}
Parametrizing $v^+$ as above, the exponent in the last factor is again quadratic in $\tilde r$ with negative leading coefficient, and a computation shows that its maximum over $\tilde r\in\rr$ equals $\bL\big(\ttsm-c_0+c_1\tts\tilde c\tts\tilde\delta_\outlab+\tfrac14(\tilde c-1)c_1^2\big)$.
Assuming now that
\begin{equation}\label{eq:kappa-cond}
    \kappa^2\geq\tilde c\tts c_1\tilde\delta_\outlab+\tfrac14(\tilde c-1)c_1^2+\tilde c\tts\tilde\delta_\outlab^2,
\end{equation}
(as we may, since $c_1$ and $\tilde c$ do not depend on $\kappa$ and $\tilde\delta_\outlab=c\kappa$ with $\tilde c\tts c^2<1$), this maximum is bounded by $1$. Then, and as before, since \eqref{eq:0948032843} has Gaussian decay in $\tilde r$, its integral along $\fSigma^+_\outlab$ is bounded by a constant, uniformly in $\bL$, and we get
\begin{equation}\label{eq:D2-bd-1}
    \big|\fB^{+,(\bL)}\uno{\fSigma^+_{\outlab}}\fA^{(\bL)}(u,u')\big|\leq C\tts e^{-c_0\bL}\tts e^{-\tilde\delta_\outlab u-((u' - c_1\bL)\vee0)^2 / (16\bL)}.
\end{equation}
For the second term in $\bD^{(\bL)}_2$ we recall first that $\fP^{\hit,(\bL)}(u,u')$ is the density at $u$ of $\fB(\bL)$ for the Brownian motion started at $u'$, killed on the event $\{\ftau_\bL\geq\bL\}$ (see \eqref{eq:P-L}).
As in the proof of Lem.~\ref{lem:G-L-bound}, on that event the Brownian motion has to go below level $c_1\bL$ before time $\bL$ for some $c_1>0$.
If $u,u'>c_1\bL$ we may use the reflection principle to bound $\fP^{\hit,(\bL)}(u,u')$ by $e^{\bL\p^2}(u',2c_1\bL-u)$, while otherwise we may simply bound it by $e^{\bL\p^2}(u',u)$.
In either case (using $|u-u'|\geq(u - c_1\bL)\vee0+(u' - c_1\bL)\vee0$ in the second one) we get
\begin{equation}\label{eq:P-L-bd}
    \fP^{\hit,(\bL)}(u,u')\leq\tfrac{1}{\sqrt{4\pi\bL}}\,e^{-((u - c_1\bL)\vee0)^2 /4\bL-((u' - c_1\bL)\vee0)^2/4\bL}.
\end{equation}
Now using $|\fz|=\tilde\varrho\tts e^{-\kappa^2\bL}\leq\tilde\varrho\tts e^{-c_0\bL}$ again, \eqref{eq:D2-bd-1} and \eqref{eq:P-L-bd} together yield
\begin{equation}\label{eq:D2-bd}
    \big|\bD^{(\bL)}_2(u,u')\big|\leq C\tts e^{-c_0\bL}\tts a_\bL(u)\tts b_\bL(u')
\end{equation}
with
\[a_\bL(u)=e^{-\tilde\delta_\outlab u}+e^{-((u - c_1\bL)\vee0)^2 /4\bL},\qquad b_\bL(u')=e^{-((u' - c_1\bL)\vee0)^2 / 16\bL}.\]
Note that $a_\bL\leq2$, so $\int_0^\infty\d u\,a_\bL(u)\tts b_\bL(u)\leq2\int_0^\infty\d u\,b_\bL(u)\leq C\bL$.
Then, using \eqref{eq:D2-bd} and Hadamard's bound in the Fredholm series for the determinant below, as in the proof of Prop.~\ref{prop:limits-of-kernel}, we get
\begin{equation}\label{eq:det-new-L-again}
\big|\tsm\det\!\big(\fI-\bD^{(\bL)}_2\big)_{L^2(\rr_{>0})}-1\big|\leq\sum_{n\geq1}\frac{n^{n/2}}{n!}\big(C\bL\tts e^{-c_0\bL}\big)^n\xrightarrow[\bL\to\infty]{}0,  
\end{equation}
as we claimed after \eqref{eq:det-new-L}.
The same bound gives $\|\bD^{(\bL)}_2\|_2\leq C\tts e^{-c_0\bL}\|a_\bL\|_2\|b_\bL\|_2\leq C\bL\tts e^{-c_0\bL}$, so for large enough $\bL$ the operator $\fI-\bD^{(\bL)}_2$ is invertible, with $(\fI-\bD^{(\bL)}_2)^{-1}=\fI+\sum_{n\geq1}(\bD^{(\bL)}_2)^n$.
Using \eqref{eq:D2-bd} in each factor of the kernel of $(\bD^{(\bL)}_2)^n$, and again since $\int_0^\infty\d u\,a_\bL(u)\tts b_\bL(u)\leq C\bL$, we get
\begin{equation}\label{eq:D2-res-bd}
\begin{aligned}
      \big|\big((\fI-\bD^{(\bL)}_2)^{-1}-\fI\big)(u,u')\big|&\leq\sum_{n\geq1}\big|(\bD^{(\bL)}_2)^n(u,u')\big|\leq C\tts e^{-c_0\bL}\tts a_\bL(u)\tts b_\bL(u')\sum_{n\geq1}\big(C\bL\tts e^{-c_0\bL}\big)^{n-1}\\
      &\leq 2\tts C\tts e^{-c_0\bL}\tts a_\bL(u)\tts b_\bL(u')
\end{aligned}
\end{equation}
for large enough $\bL$.
All these bounds hold uniformly in $\tilde\fz$ with $|\tilde\fz|=\tilde\varrho$.

\vskip3pt
\noindent\underline{\it Limits of $\bT^{(\bL)}_{\ft,\fb_\bL-\fx_0}$ and $\tilde\bT^{(\bL)}_{\ft,\fb_\bL-\fx_0}$}.\enspace 
We turn to the two remaining kernels in \eqref{eq:M-L}.
For $\bT^{(\bL)}_{\ft,\fb_\bL-\fx_0}$, defined in \eqref{eq:kernel-fT}, we first note that
\begin{equation}\label{eq:v-underline-limit}
\underline{\fv}^{(v^+), (\bL)}_{\fz}(\bar\fx_j, u_j) \xrightarrow[\bL \to \infty]{} \fv^{(v^+)}_{0}(\bar\fx_j, u_j) \coloneqq e^{-\bar\fx_j (v^+)^2 - u_j v^+}
\end{equation}
(the first term in \eqref{eq:v-underline} vanishes as $\bL\to\infty$ because $|\fz\tts e^{\bL v^2}|\leq\tilde\varrho\tts e^{-(\kappa^2-a_0^2)\bL}$ for $v\in a_0+\I\rr$ and $a_0<\tilde\delta_\outlab<\kappa$) and
\begin{equation}
\tilde\fu^{(\bL)}_{\fz}(\bar\fx_i, u_i) \xrightarrow[\bL \to \infty]{} \tilde\fu_{0}(\bar\fx_i, u_i) \coloneqq \frac{1}{2 \pi \I} \int_{\I\rr} \d v\, e^{\bar\fx_i v^2 + u_i v} = e^{\bar\fx_i \partial^2}(u_i, 0).
\end{equation}
Moreover, it is easy to see that the limits hold in $L^2$ (in the variables $u_i>\bar r_i$, $u_j>\bar r_j$ in each case).
On the other hand, we already proved in Sec. \ref{sec:first-det-lim-L} that $\bK^{\circ, (\bL)}_\fz \xrightarrow[\bL \to \infty]{} \bK^{\circ}_0$ in trace norm after a suitable conjugation, which means that
\begin{equation}
    \bR^{\circ,(\bL)}_\fz \xrightarrow[\bL \to \infty]{} \bR^{\circ}_0 \coloneqq \chi_{\bar r} \bigl(\fI - \chi_{\bar r} \bK^{\circ}_0 \chi_{\bar r} \bigr)^{-1}\chi_{\bar r},
\end{equation}
in trace norm, after the same conjugation.
The decay inherited from the factor $e^{\frac{\ft}{3}(v^+)^3}$ along both pieces of the contour allows us to use the dominated convergence theorem to swap the integral and the limit in \eqref{eq:kernel-fT}.
Then, in view of \eqref{eq:limit-a-L} and \eqref{eq:ratio-z}, and writing $\Xi_0(u_1,v^+)=\P_0(u_1) e^{-v^+ u_1} + \bP_0(u_1) \big\langle \fv^{(v^+)}_0,\bR^{\circ}_0 \tilde\fu_{0}(\cdot, \cdot - u_1) \big\rangle$, we get
\begin{equation}\label{eq:T-limit}
\bT^{(\bL)}_{\ft,\fb_\bL-\fx_0} (u_1, u) \xrightarrow[\bL \to \infty]{} \frac{1}{2\pi\I} \int_{\fSigma^+_\outlab} \d v^+ \, e^{\frac{\ft}{3} (v^+)^3 + (\fb-\fx_0)(v^+)^2 +(\fh_0(\fb) - r_0 + u)v^+}\,\Xi_0(u_1,v^+).
\end{equation}

Next we consider $\tilde\bT^{\hypo(\hat\fh_0^{\bL,-}), (\bL)}_{\ft,\fb_\bL-\fx_0}$, defined in \eqref{eq:kernel-fT-tilde}.
By \eqref{eq:G-L-pre-2} and Fubini, we may write this kernel as
\begin{equation}\label{eq:T-tilde-as-expectation}
\tilde\bT^{\hypo(\hat\fh_0^{\bL,-}), (\bL)}_{\ft,\fb_{\bL}-\fx_0}(u_1,u)=\ee_{\fB(0)=u}\bigl[\bF^{(\bL)}_{\fb_{\bL}, \ftau_\bL}(\fB(\ftau_\bL),u_1)\tts\uno{\ftau_\bL<\bL}\bigr],
\end{equation}
with $\ftau_\bL$ as in \eqref{eq:h-hat-L} and
\begin{multline}
\bF^{(\bL)}_{\fb_{\bL}, \fs} (u', u_1) = \frac{1}{2\pi\I} \int_{\fSigma^+} \!\!\d v^+ \, e^{\frac{\ft}{3} (v^+)^3 + (\fb_{\bL}-\fx_0)(v^+)^2 +(\fc_\bL - r_0)v^+ + 2H^-_\fz(\bL^{1/2}v^+)}\frac{e^{- \bL(v^+)^2}}{e^{- \bL(v^+)^2}-\fz}\,\Xi^{(\bL)}_\fz(u_1,v^+)\\
\times \Biggl(\frac{\fz}{\twopii}\int_{a_0+\I\rr}\!\d v\, \frac{e^{(\bL-\fs)v^2 + u'v - H_\fz^-(\bL^{1/2} v)}}{v- v^+}+e^{-\fs (v^+)^2 + u'v^+ - H_\fz^-(\bL^{1/2} v^+)}\Biggr).\label{eq:functions-Fz}
\end{multline}
Recall that this kernel appears in \eqref{eq:M-L} only for $u>0$, which implies that $\ftau_\bL>0$ inside the above expectation.
Now fix $\fs\geq0$ and $u'\in\rr$.
The first term inside the last parenthesis in \eqref{eq:functions-Fz} vanishes as $\bL\to\infty$, for the same reason as the first term in \eqref{eq:v-underline}.
Then, proceeding in the same way as for \eqref{eq:T-limit}, we get
\begin{equation}
\bF^{(\bL)}_{\fb_{\bL}, \fs} (u', u_1) \xrightarrow[\bL \to \infty]{} \bF_{\fb, \fs} (u', u_1)\coloneqq\frac{1}{2\pi\I} \int_{\fSigma^+_\outlab} \d v^+ \, e^{\frac{\ft}{3} (v^+)^3 + (\fb -\fx_0-\fs)(v^+)^2 +(\fh_0(\fb) - r_0+u')v^+}\,\Xi_0(u_1,v^+),\label{eq:functions-Fz-limit}
\end{equation}
uniformly for $(\fs,u')$ in compact subsets of $[0,\infty)\times\rr$.

By \eqref{eq:h0L-ini-conv} and \eqref{eq:limit-a-L}, the barrier $\hat\fh_0^{\bL,-}(\fy)=\fh_0^\bL(\bL/2+\fb_\bL-\fy)-\fc_\bL$ appearing in \eqref{eq:h-hat-L} converges in $\UC$, on compact intervals, to $\fh_0^{(\fb)}(\fy)=\fh_0(\fb-\fy)-\fh_0(\fb)$.
This implies that, on the event that the hitting occurs before any fixed time, the pair $(\ftau_\bL,\fB(\ftau_\bL))$ converges in distribution to $(\ftau_{\!-},\fB(\ftau_{\!-}))$, with
\[\ftau_{\!-} = \inf \{\fy \geq 0 : \fB(\fy) \leq \fh_0^{(\fb)}(\fy)\}.\]
On the other hand, arguing as in the proof of Lem.~\ref{lem:G-L-bound} we have that $\hat\fh_0^{\bL,-}(\fy)\leq C_0\big(1+\fy\wedge(\bL-\fy)\big)$ for all $\fy\in[0,\bL)$ and some $C_0>0$, so that $\fB(\ftau_\bL)\leq C_0\big(1+\ftau_\bL\wedge(\bL-\ftau_\bL)\big)$.
We claim that if $\kappa$ and $\tilde\delta_\inlab$ are large enough, then there are $c,C>0$ such that, for large enough $\bL$,
\begin{equation}\label{eq:F-L-bd}
    \big|\bF^{(\bL)}_{\fb_{\bL}, \fs} (u', u_1)\big|\leq C\tts\big(e^{-c\tts\fs^3}+e^{-c\tts\bL}\big)
\end{equation}
for all $\fs\in[0,\bL)$ and all $u'\leq C_0\big(1+\fs\wedge(\bL-\fs)\big)$.
We will only sketch the argument.
Consider first the outer part of $\fSigma^+$, and write the ratio in the first line of \eqref{eq:functions-Fz} as $1+\frac{\fz}{e^{-\bL(v^+)^2}-\fz}$.
If we combine the term coming from the $1$ in this expression with the second term inside the last parenthesis in \eqref{eq:functions-Fz} we get, up to the factors involving $H^-_\fz$ and $\bR^{\circ,(\bL)}_\fz$ (which can be controlled as in the derivation of \eqref{eq:T-limit}), the same contour integral as in \eqref{eq:functions-Fz-limit}.
Such a kernel can be estimated by deforming the contour to a vertical line $\alpha+\I\rr$ with $\alpha>a_0$ (which we may do because the integrand is analytic in $\Re v^+>a_0$), which gives a bound by $C\tts e^{\frac{\ft}{3}\alpha^3-\fs\alpha^2+(u'+C)\alpha+C\alpha^2}$ for some $C>0$ as long as $\alpha\ft\geq\fs+C$; optimizing leads to the choice $\alpha=2\fs/\ft$ for large enough $\fs$ and to a bound by $C\tts e^{-\frac43\fs^3/\ft^2+C\fs^2}$ for $u'\leq C_0(1+\fs)$.
The term coming from $\frac{\fz}{e^{-\bL(v^+)^2}-\fz}$ can be treated similarly to the proof of \eqref{eq:D2-bd-1}, now using $u'\leq C_0(1+\bL-\fs)$.
The first term inside the last parenthesis in \eqref{eq:functions-Fz} can be estimated as in the proof of Lem.~\ref{lem:Gminus-bd} (writing $\frac{1}{v-v^+}$ as a Laplace transform to turn the $v$ integral into a heat kernel), leading to a bound by $C\tts e^{-\kappa^2\bL}$, uniformly in $\fs$, $u'$ and $v^+$.
Since the remaining factors are integrable along the outer part of $\fSigma^+$, uniformly in $\bL$, the contribution of this term is also bounded by $C\tts e^{-\kappa^2\bL}$.
Finally, on the inner part of $\fSigma^+$ we may proceed as for \eqref{eq:ratio-z}: there the ratio is bounded by $2\tilde\varrho^{-1}e^{-\bL(\Re(v^+)^2-\kappa^2)}$ with $\Re(v^+)^2\geq\tilde\delta_\inlab^2+2\tilde\delta_\inlab\tts\Re(v^+-\tilde\delta_\inlab)$, and one can check that, for $\tilde\delta_\inlab\geq\kappa+2C_0$, this compensates the factor $|e^{u'v^+}|\leq e^{2C_0\bL\Re v^+}$, yielding a bound by $e^{-c\bL}$ for this part for large enough $\bL$ and some $c>0$.

To get the limit of \eqref{eq:T-tilde-as-expectation} from the above facts, fix $M>0$ and split the expectation there according to whether $\ftau_\bL\leq M$ or $\ftau_\bL>M$.
By \eqref{eq:F-L-bd}, the second part is bounded in modulus by $C\tts(e^{-c\tts M^3}+e^{-c\tts\bL})$, and the same bound shows that $\bF^{(\bL)}_{\fb_\bL,\fs}(u',u_1)$ is bounded uniformly in $\bL$ for $\fs\in[0,\bL)$ and all $u'\leq C_0\big(1+\fs\wedge(\bL-\fs)\big)$.
Using this together with \eqref{eq:functions-Fz-limit} and the convergence in distribution of $(\ftau_\bL,\fB(\ftau_\bL))$, the first part converges to $\ee_{\fB(0) = u} \big[\bF_{\fb, \ftau_{\!-}} (\fB(\ftau_{\!-}), u_1)\tts \uno{\ftau_{\!-} \leq M}\big]$.
Taking now $M\to\infty$, and noting that $|\bF_{\fb,\fs}(u',u_1)|\leq C\tts e^{-c\tts\fs^3}$ for $\fs\in[0,\bL)$ and all $u'\leq C_0\big(1+\fs\wedge(\bL-\fs)\big)$ by \eqref{eq:F-L-bd} and \eqref{eq:functions-Fz-limit}, we deduce that
\begin{equation}\label{eq:tilde-T-limit-1}
\tilde\bT^{\hypo(\hat\fh_0^{\bL,-}), (\bL)}_{\ft,\fb_{\bL}-\fx_0}(u_1,u) \xrightarrow[\bL \to \infty]{} \ee_{\fB(0) = u} \big[\bF_{\fb, \ftau_{\!-}} (\fB(\ftau_{\!-}), u_1)\tts \uno{\ftau_{\!-} < \infty}\big]
\end{equation}
for each $u_1\in\rr$ and $u>0$.

\vskip3pt
\noindent\underline{\it Rewriting the limiting kernels}.\enspace
Before putting together the above limits to obtain the limit of \eqref{eq:two-kernels-prelimit}, it is convenient to express the right-hand sides of \eqref{eq:T-limit} and \eqref{eq:functions-Fz-limit} in terms of the kernels $\fT_{\ft,\fx}$ defined in \eqref{eq:fTdef}.
Using the same computations as in \eqref{eq:Q-is-invertible} we get, after some simplifications,
\begin{equation}\label{eq:R0-explicit}
\begin{aligned}
\bR^{\circ}_0(\bar \fx_k, \eta_2-r_0; \bar \fx_n, \eta_1-r_0)
&= \chi_{\bar r_k}\bigl(\fI - \chi_{\bar r}\bK^{\circ}_0\chi_{\bar r} \bigr)^{-1}\chi_{\bar r_n}(\bar\fx_k, \eta_2; \bar\fx_n, \eta_1) \\
&= \uno{\fx_n = \fx_k}\tts\P_{r_k}\delta_{\eta_1-\eta_2} - \P_{r_n} {\bf P}^{\below( r_{(n,k)})}_{\fx_{[n,k]}} \P_{r_k}(\eta_1,\eta_2),
\end{aligned}
\end{equation}
where
\[\mathbf P^{\below(r_{(k,n)})}_{\mathbf x_{[k,n]}}=\uno{k<n}\,e^{(\mathbf x_{k+1}-\mathbf x_k)\partial^2}\bar\chi_{r_{k+1}}\dotsm\bar\chi_{r_{n-1}}e^{(\mathbf x_n-\mathbf x_{n-1})\partial^2}.\]
Using this and $\tilde\fu_{0}(\bar\fx_k, \eta - u_1)=e^{\bar\fx_k\p^2}(u_1,\eta)$ we get
\begin{multline}
\left\langle \fv^{(v^+)}_0,\bR^{\circ}_0 \tilde\fu_{0}(\cdot, \cdot - u_1) \right\rangle
=\sum_{k=1}^m e^{\bar\fx_k\p^2}\P_{\bar r_k}\tts\fv^{(v^+)}_0(\bar\fx_k,\cdot)(u_1)\\
-\sum_{1\leq k<n\leq m}e^{\bar\fx_k\p^2}\P_{\bar r_k}{\bf P}^{\below(\bar r_{(k,n)})}_{\fx_{[k,n]}}\P_{\bar r_n}\tts\fv^{(v^+)}_0(\bar\fx_n,\cdot)(u_1).
\end{multline}
Now we substitute this identity in \eqref{eq:T-limit}.
The integrand there is entire in $v^+$ and decays as $|v^+|\to\infty$ along any direction with argument in $\pm(\frac\pi6,\frac\pi2)$, so we may deform the contour $\fSigma^+_\outlab$ to the one in the first formula in \eqref{eq:fTdef}, to get, for any $\fx\in\rr$ and $\eta\in\rr$,
\[\frac{1}{2\pi\I} \int_{\fSigma^+_\outlab} \d v^+ \, e^{\frac{\ft}{3} (v^+)^3 + \fx(v^+)^2 +(\fh_0(\fb) - r_0 + u-\eta)v^+}=(\fT_{\ft,\fx})^*(\eta+r_0,u+\fh_0(\fb)).\]
Since $\fb-\fx_0-\bar\fx_k=\fb-\fx_k$, and shifting all kernel variables by $r_0$, we deduce that the right-hand side of \eqref{eq:T-limit} equals
\begin{multline}\label{eq:T-limit-rewr}
\Big(\P_{r_0}(\fT_{\ft,\fb-\fx_0})^* + \sum_{k = 1}^m \bP_{r_0} e^{\bar\fx_k \partial^2} \P_{r_k} (\fT_{\ft,\fb-\fx_k})^*\\
- \sum_{1\leq k<n\leq m} \bP_{r_0} e^{\bar\fx_k \partial^2} \P_{r_k} {\bf P}^{\below(r_{(k,n)})}_{\fx_{[k,n]}} \P_{r_n} (\fT_{\ft,\fb-\fx_n})^*\Big)(u_1 + r_0, u + \fh_0(\fb))\\
=\fP^{\epi(r_{[0,m]})}_{\fx_{[0,m]}}(\fT_{\ft,\fb-\fx_m})^*(u_1 + r_0, u + \fh_0(\fb)),
\end{multline}
where $\fP^{\epi(r_{[0,m]})}_{\fx_{[0,m]}}$ is the kernel defined in \eqref{eq:P-operator} and the equality follows from the decomposition \eqref{eq:P-epi-decomp} of this kernel together with the identity $e^{(\fx_m-\fx_n)\p^2}(\fT_{\ft,\fb-\fx_m})^*=(\fT_{\ft,\fb-\fx_n})^*$, which follows from \eqref{eq:groupS}.
In the same way,
\begin{equation}\label{eq:F-limit-rewr}
\bF_{\fb, \fs} (u', u_1)=\fP^{\epi(r_{[0,m]})}_{\fx_{[0,m]}}(\fT_{\ft,\fb-\fx_m-\fs})^*(u_1 + r_0, u' + \fh_0(\fb)).
\end{equation}

Consider now the first kernel inside the determinant in \eqref{eq:two-kernels-prelimit},
\[\bT^{(\bL)}_{\ft,\fb_\bL-\fx_0}\tts \bP_{0}\tts \fT^{(\bL)}_{\ft,\fx_0 - \fb_\bL}(u_1,u_2)=\int_{-\infty}^0\d u\,\bT^{(\bL)}_{\ft,\fb_\bL-\fx_0}(u_1,u)\tts\fT^{(\bL)}_{\ft,\fx_0 - \fb_\bL}(u,u_2).\]
By \eqref{eq:S-L-limit}, \eqref{eq:T-limit} and \eqref{eq:T-limit-rewr}, the integrand converges pointwise to
\[\fP^{\epi(r_{[0,m]})}_{\fx_{[0,m]}}(\fT_{\ft,\fb-\fx_m})^*(u_1 + r_0, u + \fh_0(\fb))\,\fT_{\ft,\fx_0-\fb}(u + \fh_0(\fb), u_2 + r_0).\]
On the other hand, for $u\leq0$ the factors $e^{uv^+}$ in \eqref{eq:kernel-fT} and $e^{-uv^-}$ in \eqref{eq:S-L} are bounded in modulus by $e^{-\tilde\delta_\outlab|u|}$ for $v^\pm\in\fSigma^\pm$, while the remaining factors in those two formulas can be bounded, uniformly in $\bL$, in the same way as we did to derive \eqref{eq:S-L-limit} and \eqref{eq:T-limit}.
This shows that the integrand is bounded in modulus by $C\tts e^{-2\tilde\delta_\outlab|u|}$, for some $C>0$ which is independent of $\bL$. 
Hence, by the dominated convergence theorem, and after shifting the integration variable $u$ by $\fh_0(\fb)$, we get
\begin{equation}\label{eq:E-1}
\bT^{(\bL)}_{\ft,\fb_\bL-\fx_0}\tts \bP_{0}\tts \fT^{(\bL)}_{\ft,\fx_0 - \fb_\bL}(u_1,u_2)\xrightarrow[\bL \to \infty]{}\fP^{\epi(r_{[0,m]})}_{\fx_{[0,m]}}(\fT_{\ft,\fb-\fx_m})^*\tts\bP_{\fh_0(\fb)}\tts\fT_{\ft,\fx_0-\fb}(u_1 + r_0, u_2 + r_0)
\end{equation}
for each $u_1,u_2\in\rr$.

Finally, consider the second kernel inside the determinant in \eqref{eq:two-kernels-prelimit},
\[\tilde\bT^{\hypo(\hat\fh_0^{\bL,-}), (\bL)}_{\ft,\fb_\bL-\fx_0}\tts\P_0\tts\tilde\fT^{(\bL)}_{\ft,\fx_0 - \fb_\bL}(u_1,u_2)=\int_0^\infty\d u\,\tilde\bT^{\hypo(\hat\fh_0^{\bL,-}), (\bL)}_{\ft,\fb_\bL-\fx_0}(u_1,u)\tts\tilde\fT^{(\bL)}_{\ft,\fx_0 - \fb_\bL}(u,u_2).\]
By \eqref{eq:S-L-limit}, \eqref{eq:tilde-T-limit-1} and \eqref{eq:F-limit-rewr}, the integrand converges pointwise to
\[\ee_{\fB(0) = u} \Big[\fP^{\epi(r_{[0,m]})}_{\fx_{[0,m]}}(\fT_{\ft,\fb-\fx_m-\ftau_{\!-}})^*(u_1 + r_0, \fB(\ftau_{\!-}) + \fh_0(\fb))\tts \uno{\ftau_{\!-} < \infty}\Big]\,\fT_{\ft,\fx_0-\fb}(u + \fh_0(\fb), u_2 + r_0).\]
Since $\fh_0^{(\fb)}(\fy)=\fh_0^{\fb,-}(\fy)-\fh_0(\fb)$ (see \eqref{eq:defsplith}), the expectation equals $\fP^{\epi(r_{[0,m]})}_{\fx_{[0,m]}}\big(\fT^{\hypo(\fh_0^{\fb,-})}_{\ft,\fb-\fx_m}\big)^*(u_1 + r_0, u + \fh_0(\fb))$ (where we also used \eqref{eq:defShypo}).
We claim that
\begin{multline}\label{eq:E-2}
\tilde\bT^{\hypo(\hat\fh_0^{\bL,-}), (\bL)}_{\ft,\fb_\bL-\fx_0}\tts\P_0\tts\tilde\fT^{(\bL)}_{\ft,\fx_0 - \fb_\bL}(u_1,u_2)\\
\xrightarrow[\bL \to \infty]{}\fP^{\epi(r_{[0,m]})}_{\fx_{[0,m]}}\big(\fT^{\hypo(\fh_0^{\fb,-})}_{\ft,\fb-\fx_m}\big)^*\tts\P_{\fh_0(\fb)}\tts\fT_{\ft,\fx_0-\fb}(u_1 + r_0, u_2 + r_0).
\end{multline}
The justification of this limit is more delicate than that of \eqref{eq:E-1} because the kernel $\tilde\fT^{(\bL)}_{\ft,\fx_0 - \fb_\bL}(u,u_2)$ on the left-hand side is not well behaved as $u\to\infty$.
We will only sketch the argument.
Recall that the integrals over $\fSigma^\pm$ can be written as sums over the rescaled Bethe roots, as in \eqref{eq:bA-rewr}, and that at those points $e^{-\bL v^2}=\fz$.
Using this to undo the shift of the contour leading to \eqref{eq:G-L-pre-2}, the last parenthesis in \eqref{eq:functions-Fz} can be replaced by $\frac{\fz}{\twopii}\int_{a^++\I\rr}\d v\, \frac{e^{(\bL-\fs)v^2 + u'v - H_\fz^-(\bL^{1/2} v)}}{v- v^+}$.
This amounts to replacing $\underline{G}^{(\bL)}_{\tts\fz}$ by the function $G^{(\bL)}_\fz$ in \eqref{eq:G-L-pre}, and for this function we can use \eqref{eq:G-L-bound-proof}, which splits it into two terms.
The first of those terms is $\fz\tts e^{-H^-_\fz(\bL^{1/2} v^+)}\ee_{\fB(0)= u}\!\big[e^{v^+\fB(\bL)}\uno{\fB(\bL)\geq0}\uno{\ftau_{\bL}<\bL}\big]$, and its contribution to the left-hand side of \eqref{eq:E-2} can be expressed as
\begin{equation}\label{eq:E-2-sym}
\fz\int_0^\infty\d u\int_0^\infty\d u'\,\hat\bT^{(\bL)}_{\ft,\fb_\bL-\fx_0}(u_1,u')\tts\fP^{\hypo(\hat\fh_0^{\bL,-})}_{[0,\bL)}(u,u')\tts\tilde\fT^{(\bL)}_{\ft,\fx_0 - \fb_\bL}(u,u_2),
\end{equation}
where
\begin{equation}\label{eq:T-hat-free}
\hat\bT^{(\bL)}_{\ft,\fx} (u_1, u) = \frac{1}{2\pi\I} \int_{\fSigma^+} \d v^+ \, e^{\frac{\ft}{3} (v^+)^3 + \fx (v^+)^2 +(\fc_\bL - r_0 + u)v^+ + H^-_\fz(\bL^{1/2}v^+)} \frac{e^{- \bL(v^+)^2}}{e^{- \bL(v^+)^2}-\fz}\,\Xi^{(\bL)}_\fz(u_1,v^+)
\end{equation}
and
\begin{equation}\label{eq:P-hypo-def}
\fP^{\hypo(g)}_{[a,b)}(u,u')
=\pp_{\fB(a)=u}\bigl(\ftau\!_g<b,\ \fB(b)\in\d u'\bigr) / \d u'
=\ee_{\fB(a)=u}\bigl[e^{(b-\ftau_g)\p^2}(\fB(\ftau_g),u')\uno{\ftau_g<b}\bigr]
\end{equation}
for $a<b$, with $\ftau\!_g=\inf\{\fy\geq a\!:\fB(\fy)\le g(\fy)\}$.
The second term in \eqref{eq:G-L-bound-proof} leads to an additional term of the same form, with the factor $e^{v^+u'-H^-_\fz(\bL^{1/2}v^+)}$ inside $\hat\bT^{(\bL)}_{\ft,\fb_\bL-\fx_0}(u_1,u')$ replaced by $e^{\sigma u'}f^{(\bL)}_{v^+}\tsm(u')$. 
The contribution of this term can then be handled similarly to that of the first term but since, by Lem.~\ref{lem:H-bd}, the $L^2$ norm of the function $f^{(\bL)}_{v^+}$ is of order $|\fz|$, this contribution ends up being negligible; we omit it from the rest of the argument.

Let $\tilde\fT^{(\bL),\outlab}_{\ft,\fx}$ and $\tilde\fT^{(\bL),\inlab}_{\ft,\fx}$ denote the contributions of the outer and inner parts of $\fSigma^-=\fSigma^-_\outlab-\fSigma^-_\inlab$ to \eqref{eq:tilde-S-L}, so that $\tilde\fT^{(\bL)}_{\ft,\fx}=\tilde\fT^{(\bL),\outlab}_{\ft,\fx}-\tilde\fT^{(\bL),\inlab}_{\ft,\fx}$.
On the inner part we write the ratio in \eqref{eq:tilde-S-L} as $-1+\frac{e^{-\bL(v^-)^2}}{e^{-\bL(v^-)^2}-\fz}$, and split $\tilde\fT^{(\bL),\inlab}_{\ft,\fx}$ accordingly as $\tilde\fT^{(\bL),\inlab}_{\ft,\fx}=\tilde\fT^{(\bL),0}_{\ft,\fx}+\tilde\fT^{(\bL),*}_{\ft,\fx}$.
We will consider separately the contribution to \eqref{eq:E-2-sym} of each of the three kernels $\tilde\fT^{(\bL),0}_{\ft,\fx_0-\fb_\bL}$, $\tilde\fT^{(\bL),*}_{\ft,\fx_0-\fb_\bL}$ and $\tilde\fT^{(\bL),\outlab}_{\ft,\fx_0-\fb_\bL}$.

For $\tilde\fT^{(\bL),0}_{\ft,\fx_0-\fb_\bL}$, the integrand is analytic in $\Re v^-<0$ and the contour can be deformed to a vertical line, which gives a bound by $C\tts e^{\delta u}$ for some $\delta>0$, uniformly in $\bL$.
Its contribution can then be computed as in the derivation of \eqref{eq:tilde-T-limit-1}, using that $\pp_{\fB(0)=u}(\ftau_\bL\leq\fs)\leq e^{-((u-C_0(1+\fs))\vee0)^2/(4\fs)}$ (which can be obtained as in the proof of Lem.~\ref{lem:G-L-bound}) together with \eqref{eq:F-L-bd}, yielding the right-hand side of \eqref{eq:E-2}.

To show that the contributions of $\tilde\fT^{(\bL),*}_{\ft,\fx_0-\fb_\bL}$ and $\tilde\fT^{(\bL),\outlab}_{\ft,\fx_0-\fb_\bL}$ vanish in the limit, we may proceed as we will do below in the two-sided case. 
The idea is to reverse the direction of the Brownian motion and use the $\bL$-periodicity of $\fh^\bL_0$ to write, for $u,u'>0$,
\begin{equation}\label{eq:P-hypo-rev}
\fP^{\hypo(\hat\fh_0^{\bL,-})}_{[0,\bL)}(u,u')=\ee_{\fB(0)=u'}\bigl[e^{(\bL-\ftau'_\bL)\p^2}(\fB(\ftau'_\bL),u)\uno{\ftau'_\bL<\bL}\bigr],
\end{equation}
where $\ftau'_\bL=\inf\{\fy>0\!:\fB(\fy)\leq\fh_0^\bL(\bL\fa_\bL+\fy)-\fc_\bL\}$.
Writing $\frac{e^{-\bL(v^-)^2}}{e^{-\bL(v^-)^2}-\fz}=\fz^{-1}e^{-\bL(v^-)^2}\frac{\fz}{e^{-\bL(v^-)^2}-\fz}$, and since the factor $e^{-\bL(v^-)^2}$ can be absorbed into the factor $e^{(\fx_0-\fb_\bL)(v^-)^2}$ which appears in $\tilde\fT^{(\bL),*}_{\ft,\fx_0-\fb_\bL}$, we have
\begin{equation}\label{eq:S-rem-shift}
\tilde\fT^{(\bL),*}_{\ft,\fx_0-\fb_\bL}(u,u_2)=\fz^{-1}\tts\tilde\fT^{(\bL),\inlab}_{\ft,\fx_0-\fb_\bL-\bL}(u,u_2).
\end{equation}
Note that the right-hand side involves the whole integrand of the inner part (with its original ratio), but with $\fx_0-\fb_\bL-\bL$ in place of $\fx_0-\fb_\bL$.
On the other hand, the integrand in \eqref{eq:tilde-S-L} depends on $\fx$ and $u$ only through the factor $e^{\fx(v^-)^2-uv^-}$, and a simple computation shows that, for any $\fy>0$ and $w\in\rr$,
\begin{equation}\label{eq:S-in-heat}
\int_{-\infty}^\infty\d u\,e^{\fy\p^2}(w,u)\,\tilde\fT^{(\bL),\inlab}_{\ft,\fx}(u,u_2)=\tilde\fT^{(\bL),\inlab}_{\ft,\fx+\fy}(w,u_2).
\end{equation}
Now consider the contribution of $\tilde\fT^{(\bL),*}_{\ft,\fx_0 - \fb_\bL}$ to \eqref{eq:E-2-sym}.
Using \eqref{eq:P-hypo-rev} and \eqref{eq:S-rem-shift} (and accounting for the contour orientation), it equals
\begin{equation}\label{eq:E-2-rev-pre}
-\int_0^\infty\d u'\,\hat\bT^{(\bL)}_{\ft,\fb_\bL-\fx_0}(u_1,u')\,\ee_{\fB(0)=u'}\biggl[\uno{\ftau'_\bL<\bL}\int_0^\infty\d u\,e^{(\bL-\ftau'_\bL)\p^2}(\fB(\ftau'_\bL),u)\,\tilde\fT^{(\bL),\inlab}_{\ft,\fx_0 - \fb_\bL-\bL}(u,u_2)\biggr].
\end{equation}
If we replace the integral in $u$ inside the expectation by one over all of $\rr$ then, by \eqref{eq:S-in-heat}, \eqref{eq:E-2-rev-pre}  becomes
\begin{equation}\label{eq:E-2-rev}
-\int_0^\infty\d u'\,\hat\bT^{(\bL)}_{\ft,\fb_\bL-\fx_0}(u_1,u')\,\ee_{\fB(0)=u'}\bigl[\tilde\fT^{(\bL),\inlab}_{\ft,\fx_0 - \fb_\bL-\ftau'_\bL}(\fB(\ftau'_\bL),u_2)\uno{\ftau'_\bL<\bL}\bigr].
\end{equation}
The error incurred in doing so is given by \eqref{eq:E-2-rev-pre} with the integral in $u$ taken over $u\leq0$; there the factor $e^{-uv^-}$ is bounded, and the resulting integral can be seen to vanish in the limit.
So we are left with \eqref{eq:E-2-rev}, in which the shift by $-\bL$ has been replaced by a shift by $-\ftau'_\bL$.
This has the same form as \eqref{eq:T-tilde-as-expectation}, except that the barrier is now seen to the right of the anchor point.
By \eqref{eq:h0L-ini-conv} and \eqref{eq:one-sided-h0} this barrier converges to $-\infty$ on compact subsets of $(0,\infty)$, so the hitting occurs at times of order $1$ with probability going to $0$ as $\bL\to\infty$, while the contribution coming from hitting at later times can be estimated through a bound analogous to \eqref{eq:F-L-bd}.
The contribution of $\tilde\fT^{(\bL),\outlab}_{\ft,\fx_0-\fb_\bL}$ can be handled similarly.
We omit the details.

\vskip3pt
\noindent\underline{\it Conclusion}.\enspace
Adding \eqref{eq:E-1} and \eqref{eq:E-2} we get that the kernel inside the determinant in \eqref{eq:two-kernels-prelimit} converges, for each $u_1,u_2\in\rr$, to
\begin{equation}\label{eq:one-sided-limit-kernel}
\fP^{\epi(r_{[0,m]})}_{\fx_{[0,m]}}\Big((\fT_{\ft,\fb-\fx_m})^*\tts\bP_{\fh_0(\fb)}\tts\fT_{\ft,\fx_0-\fb}+\big(\fT^{\hypo(\fh_0^{\fb,-})}_{\ft,\fb-\fx_m}\big)^*\tts\P_{\fh_0(\fb)}\tts\fT_{\ft,\fx_0-\fb}\Big)(u_1 + r_0, u_2 + r_0).
\end{equation}
By \eqref{eq:kernel-Q-one-sided}, and since we are in the case of one-sided initial condition, the kernel inside the parenthesis equals $\bK^{\hypo(\fh_0)}_{\ft, \fx_m, \fx_0}$, and thus \eqref{eq:one-sided-limit-kernel} is the kernel appearing in \eqref{eq:twosided-path}, evaluated at $(u_1+r_0,u_2+r_0)$.

It remains to go back to \eqref{eq:det-new-L}.
The kernel inside the second determinant there differs from the one in \eqref{eq:two-kernels-prelimit} by
\[\tilde\bT^{\hypo(\hat\fh_0^{\bL,-}), (\bL)}_{\ft,\fb_\bL-\fx_0}\tts\P_0\tts\bD^{(\bL)}_{1}\tts\bP_0\tts\fT^{(\bL)}_{\ft,\fx_0 - \fb_\bL}+\bfM_{12}\tts\big((\fI-\bD^{(\bL)}_2)^{-1}-\fI\big)\tts\bfM_{21}.\]
For the first term we use \eqref{eq:D1-bd} and the bound $|\fT^{(\bL)}_{\ft,\fx_0 - \fb_\bL}(u',u_2)|\leq C\tts e^{-\tilde\delta_\outlab|u'|}$ for $u'\leq0$ obtained in the derivation of \eqref{eq:E-1}, which give $\big|\bD^{(\bL)}_{1}\tts\bP_0\tts\fT^{(\bL)}_{\ft,\fx_0 - \fb_\bL}(u,u_2)\big|\leq C\tts e^{-c_0\bL}\tts e^{-\tilde\delta_\outlab u}$; together with a bound of the form
$\big|\tilde\bT^{\hypo(\hat\fh_0^{\bL,-}), (\bL)}_{\ft,\fb_\bL-\fx_0}(u_1,u)\big|\leq C\tts\big(e^{-c\tts u^{3/2}}+e^{-c\tts\bL-((u-C_0\bL)\vee0)^2/(4\bL)}\big)$
for $u>0$, which can be obtained from \eqref{eq:T-tilde-as-expectation} and \eqref{eq:F-L-bd} by estimating the hitting probability as in the proof of Lem.~\ref{lem:G-L-bound}, this shows that this term vanishes as $\bL\to\infty$.
The second term can be handled using \eqref{eq:D2-res-bd} together with the argument used for the second term in \eqref{eq:two-kernels-prelimit}; we omit the details.
Finally, the above limits hold uniformly in $\tilde\fz$ with $|\tilde\fz|=\tilde\varrho$, and they come with bounds on the kernels which allow us to pass to the limit in the Fredholm series, as in the proof of Prop.~\ref{prop:limits-of-kernel}.
Using this together with \eqref{eq:det-new-L-again} in \eqref{eq:det-new-L}, and going back to \eqref{eq:claim-0} and \eqref{eq:det-cyclic-L}, we conclude that
\begin{equation}\label{eq:one-sided-det-limit}
\det\!\big(\fI - \bK^{(\fh_{\bL},\fa_\bL)}_\fz\big)_{L^2(\fSigma^-_{\delta_\outlab,\psi^-_\outlab}-\fSigma^-_{\delta_\inlab,\psi_\inlab})\oplus L^2(\rr_{>0})}
\xrightarrow[\bL\to\infty]{}\det\!\left(\fI-\fP^{\epi(r_{[0,m]})}_{\fx_{[0,m]}}\tts\bK^{\hypo(\fh_0)}_{\ft, \fx_m, \fx_0}\right)_{L^2(\rr)},
\end{equation}
uniformly in $\tilde\fz$ with $|\tilde\fz|=\tilde\varrho$.
And, as desired, by \eqref{eq:twosided-path}, the right-hand side equals $\pp_{\fh_0}\bigl(\fh(\ft, \fx_i) \leq r_i,\; 0 \leq i \leq m\bigr)$.

\subsubsection{Two-sided initial condition}

We turn now to the limit of \eqref{eq:two-kernels-prelimit} in the case of a two-sided initial condition, i.e., when $\sup\dom(\fh_0)=\infty$. We will only sketch the argument, focusing on how the formula needs to be rearranged in order to derive the two-sided limit rather than on the detailed bounds. The difficulty in this case is that, if we choose the anchor points so that $\bL \fa_\bL - \bL / 2$ converges to a point of $\dom(\fh_0)$, the limit \eqref{eq:functions-Fz-limit} does not straightforwardly give the limit of \eqref{eq:T-tilde-as-expectation}.
This is because the barrier in the definition of the stopping time \eqref{eq:h-hat-L} now sees, for $\fy$ close to $\bL$, the part of the initial condition lying to the right of the anchor point, so the hitting may occur at times $\ftau_\bL$ close to $\bL$, where \eqref{eq:functions-Fz-limit} does not apply. 
In order to proceed, we will choose the anchor points to be far to the right, and we will split the interval $[0, \bL)$ at an intermediate time, decomposing the hitting probabilities according to whether the hitting occurs before or after that time (such a procedure was also employed in \cite{fixedpt} to derive the KPZ fixed point formula for two-sided initial conditions).

More precisely, since $\dom(\fh_0)$ is not upper bounded, the $\UC$ convergence \eqref{eq:h0L-ini-conv} implies that there are $\fa_\bL\in\dom(\fh_\bL)\cap[0,1)$ such that, writing $\fb_{\bL} = \bL \fa_\bL - \bL / 2$ and $\fc_\bL = \fh_0^\bL (\bL \fa_\bL)$ as in \eqref{eq:limit-a-L},
\begin{equation}\label{eq:limit-a-L-far}
 \fb_{\bL} \xrightarrow[\bL\to\infty]{} \infty, \qquad \bL^{-1}\fb_\bL \xrightarrow[\bL\to\infty]{} 0 \qqand \bL^{-1}\fc_\bL \xrightarrow[\bL\to\infty]{}0.
\end{equation}
Indeed, by \eqref{eq:h0L-ini-conv}, for each $p\in\dom(\fh_0)$ there are points $x_\bL\longrightarrow p$ such that $\fh_0^\bL(\bL/2+x_\bL)\longrightarrow\fh_0(p)$ (as we already used for \eqref{eq:limit-a-L}).
Applying this to a sequence of points $p_n\in\dom(\fh_0)$ with $p_n\longrightarrow\infty$, and letting $\bL\fa_\bL-\bL/2$ stay close to $p_n$ for $\bL$ in a range $[\bL_n,\bL_{n+1})$, with $\bL_n$ growing fast enough (depending on $p_n$ and $\fh_0(p_n)$), yields \eqref{eq:limit-a-L-far}.
Next we take a point $\fb \in \dom(\fh_0)$ and choose a family of points $\fe_\bL \in (0, \bL)$ with $\bL\fa_\bL-\fe_\bL\in\dom(\fh^\bL_0)$ such that
\begin{equation}\label{eq:limit-a-L-2}
 \fb_\bL - \fe_\bL=\bL \fa_\bL - \bL / 2 - \fe_\bL \xrightarrow[\bL\to\infty]{} \fb \qqand \fh_0^\bL (\bL \fa_\bL - \fe_\bL) \xrightarrow[\bL\to\infty]{}\fh_0(\fb).
\end{equation}
We can always make such a choice thanks to the assumption \eqref{eq:h0L-ini-conv}. We clearly have $\fe_\bL \xrightarrow[\bL\to\infty]{} \infty$ and $\bL^{-1}\fe_\bL \xrightarrow[\bL\to\infty]{} 0$.

We write the function \eqref{eq:G-L-pre-2} as $\underline{G}^{(\bL)}_{\tts\fz} = \underline{G}^{(\bL), (1)}_{\tts\fz} + \underline{G}^{(\bL), (2)}_{\tts\fz}$, where $\underline{G}^{(\bL), (1)}_{\tts\fz}$ and $\underline{G}^{(\bL), (2)}_{\tts\fz}$ are the contributions of, respectively, the second and the first term inside the parenthesis there.
We modify the kernel inside the determinant in \eqref{eq:two-kernels-prelimit} as follows: in its first term we replace $\fT^{(\bL)}_{\ft,\fx_0 - \fb_\bL}$ by $\tilde\fT^{(\bL)}_{\ft,\fx_0 - \fb_\bL}$ and $\bT^{(\bL)}_{\ft,\fb_\bL-\fx_0}$ by the kernel $\hat\bT^{(\bL)}_{\ft,\fb_\bL-\fx_0}$ defined in \eqref{eq:T-hat-free}, while in the second one we replace the function $\underline{G}^{(\bL)}_{\tts\fz}$ by $\underline{G}^{(\bL),(1)}_{\tts\fz}$, which turns $\tilde\bT^{\hypo(\hat\fh_0^{\bL,-}), (\bL)}_{\ft,\fb_\bL-\fx_0}$ into 
\begin{multline}\label{eq:T-hat}
\hat\bT^{\hypo(g), (\bL)}_{\ft,\fx} (u_1, u) = \frac{1}{2\pi\I} \int_{\fSigma^+} \d v^+ \, e^{\frac{\ft}{3} (v^+)^3 + \fx(v^+)^2 +(\fc_\bL - r_0)v^+ + 2H^-_\fz(\bL^{1/2}v^+)} \frac{e^{- \bL(v^+)^2}}{e^{- \bL(v^+)^2}-\fz} \\
\times\Xi^{(\bL)}_\fz(u_1,v^+)\tts\underline{G}^{(\bL),(1)}_\fz(u,v^+;g)
\end{multline}
(here, for a $\UC$ function $g$ on $[0,\ell)$ with $\ell\leq\bL$, $\underline{G}^{(\bL),(1)}_\fz(u,v^+;g)$ is defined as above with $\ftau\!_g$ in place of $\ftau_\bL$ and $\uno{\ftau\!_g<\ell}$ in place of $\uno{\ftau_{\bL}<\bL}$).
The errors made in these replacements vanish in the limit after a suitable conjugation. The first one will vanish because $\fT^{(\bL)} - \tilde\fT^{(\bL)}$ vanishes (the integrands of the two kernels differ by a factor $e^{H^+_\fz(\bL^{1/2}v^-)}$, and by Lem.~\ref{lem:H-bd} and our scaling \eqref{eq:z-scaling-L} this leads to a factor decaying like $e^{-\kappa^2\bL}$, while the remaining factors can be seen to grow at most like $e^{C(\fb_\bL+|\fc_\bL|^{3/2})}$ for some $C>0$, which is controlled thanks to \eqref{eq:limit-a-L-far}, since the anchor points can be chosen there so that $\fb_\bL$ and $|\fc_\bL|$ grow as slowly as needed), while the error coming from the replacement of $\underline{G}^{(\bL)}_{\tts\fz}$ can be seen to vanish by an argument similar to the one used after \eqref{eq:E-2-sym}, using now that $\fb_\bL\to\infty$. The error coming from the replacement of $\bT^{(\bL)}_{\ft,\fb_\bL-\fx_0}$ vanishes for the same reason as the first one (now the integrands of $\bT^{(\bL)}_{\ft,\fx}$ and $\hat\bT^{(\bL)}_{\ft,\fx}$ differ by a factor $e^{H^-_\fz(\bL^{1/2}v^+)}$).
We note that $\underline{G}^{(\bL),(1)}_{\tts\fz}(u,v^+;\fh_\bL^{(\fa_\bL)}) = e^{u v^+ - H_\fz^-(\bL^{1/2} v^+)}$ for $u \leq 0$ (since then $\ftau_\bL=0$). Hence, after these replacements the kernel can be written as
\begin{equation}\label{eq:various-T-2}
     \hat\bT^{\hypo(\hat\fh_0^{\bL,-}), (\bL)}_{\ft,\fb_\bL-\fx_0} \tilde\fT^{(\bL)}_{\ft,\fx_0 - \fb_\bL},
\end{equation}
and our main task is to analyze its limit.

Recall the kernel $\fP^{\hypo(g)}_{[a,b)}(u,u')$ defined in \eqref{eq:P-hypo-def}, and define $\fP^{\hypo(g)}_{[a,b]}(u,u')$ analogously.
Recalling the definition \eqref{eq:h-hat-L}, we have $\ftau_\bL= \ftau_{\hat\fh_0^{\bL, -}}$.
We also define
\[
\fP^{\nohit(g)}_{[a,b)}(u,u') =\pp_{\fB(a)=u}\bigl(\ftau\!_g\geq b,\ \fB(b)\in\d u'\bigr) / \d u'.
\]
Using the kernel $\hat\bT^{(\bL)}_{\ft,\fx}$ defined in \eqref{eq:T-hat-free}, we can write the function \eqref{eq:T-hat} as
\begin{align}
\hat\bT^{\hypo(\hat\fh_0^{\bL,-}), (\bL)}_{\ft,\fb_\bL-\fx_0}(u_1,u) &= \int_{[0, \bL) \times \rr} \pp_{\fB(0) = u} (\ftau_{\bL}\in\d s',\,\fB(\ftau_{\bL}) \in \d u') \hat\bT^{(\bL)}_{\ft,\fb_\bL-\fx_0-s'} (u_1, u') \\
&= \int_{\rr} \d u'\, \fP^{\hypo(\hat\fh_0^{\bL,-})}_{[0,\bL)}(u,u') \hat\bT^{(\bL)}_{\ft,\fb_\bL-\fx_0-\bL} (u_1, u'), \label{eq:computations-for-T-hat}
\end{align}
where we used the identity
\begin{equation}\label{eq:T-hat-heat}
\hat\bT^{(\bL)}_{\ft,\fx-s} =\hat\bT^{(\bL)}_{\ft,\fx-\ell}\tts e^{(\ell-s)\p^2}\qquad\uptext{for } s\le\ell,
\end{equation}
which follows from direct computations. Considering whether the hitting event happens on $[0, \fe_\bL)$ or $[\fe_\bL, \bL)$, we can write
\begin{align}
&\fP^{\hypo(\hat\fh_0^{\bL, -})}_{[0,\bL)}(u,u') = \fP^{\hypo(\hat\fh_0^{\bL, -})}_{[0,\fe_\bL)} \P_{\hat\fh_0^{\bL, -}(\fe_\bL)} e^{(\bL-\fe_\bL) \partial^2}(u,u') + e^{\fe_\bL\partial^2} \bP_{\hat\fh_0^{\bL, -}(\fe_\bL)} e^{(\bL-\fe_\bL) \partial^2}(u,u') \\
&\hspace{5cm} + \fP^{\nohit(\hat\fh_0^{\bL, -})}_{[0,\fe_\bL)} \P_{\hat\fh_0^{\bL, -}(\fe_\bL)} \fP^{\hypo(\hat\fh_0^{\bL, -})}_{[\fe_\bL,\bL)}(u,u').
\end{align}
Note that $\hat\fh_0^{\bL, -}(\fe_\bL)=\fh_0^\bL(\bL \fa_\bL-\fe_\bL) - \fc_\bL$ and $\fP^{\nohit(\hat\fh_0^{\bL, -})}_{[0,\fe_\bL)}=e^{\fe_\bL\partial^2} - \fP^{\hypo(\hat\fh_0^{\bL, -})}_{[0,\fe_\bL)}$ while, writing $\fh_0^{(\bL \fa_\bL-\fe_\bL), \pm}(\fy) = \fh_0^\bL(\bL \fa_\bL-\fe_\bL \pm \fy)$,
\[
\fP^{\hypo(\hat\fh_0^{\bL, -})}_{[\fe_\bL,\bL)}(u,u') = \fP^{\hypo(\fh_0^{(\bL \fa_\bL-\fe_\bL), -}- \fc_\bL)}_{[0,\bL - \fe_\bL)}(u,u'),\quad
\fP^{\hypo(\hat\fh_0^{\bL, -})}_{[0,\fe_\bL)}(u,u') = \fP^{\hypo(\fh_0^{(\bL \fa_\bL-\fe_\bL), +}- \fc_\bL)}_{[0,\fe_\bL]}(u',u),
\]
the second one for $u'>\hat\fh_0^{\bL, -}(\fe_\bL)$, where we changed the direction of the Brownian motion.
Using this decomposition in \eqref{eq:computations-for-T-hat}, and then identity \eqref{eq:T-hat-heat} again in the first two terms and \eqref{eq:computations-for-T-hat} itself in the third one (now for the barrier $\fh_0^{(\bL \fa_\bL-\fe_\bL), -}- \fc_\bL$ on $[0,\bL-\fe_\bL)$), we can write \eqref{eq:various-T-2} as
\begin{align}
&\hat\bT^{(\bL)}_{\ft,\fb_\bL-\fe_\bL-\fx_0} \P_{\fh_0^\bL(\bL \fa_\bL-\fe_\bL) - \fc_\bL} \fP^{\hypo(\fh_0^{(\bL \fa_\bL-\fe_\bL), +}- \fc_\bL)}_{[0,\fe_\bL]} \tilde\fT^{(\bL)}_{\ft,\fx_0 - \fb_\bL} \\
&\qquad + \hat\bT^{(\bL)}_{\ft,\fb_\bL-\fe_\bL-\fx_0} \bP_{\fh_0^\bL(\bL \fa_\bL-\fe_\bL) - \fc_\bL} e^{\fe_\bL\partial^2} \tilde\fT^{(\bL)}_{\ft,\fx_0 - \fb_\bL} \\
&\qquad + \hat\bT^{\hypo(\fh_0^{(\bL \fa_\bL-\fe_\bL), -}- \fc_\bL), (\bL)}_{\ft,\fb_\bL-\fe_\bL-\fx_0} \P_{\fh_0^\bL(\bL \fa_\bL-\fe_\bL) - \fc_\bL} \left(e^{\fe_\bL\partial^2} - \fP^{\hypo(\fh_0^{(\bL \fa_\bL-\fe_\bL), +}- \fc_\bL)}_{[0,\fe_\bL]}\right) \tilde\fT^{(\bL)}_{\ft,\fx_0 - \fb_\bL}.
\end{align}
We have the identities $e^{\fe_\bL\partial^2} \tilde\fT^{(\bL)}_{\ft,\fx_0 - \fb_\bL} = \tilde\fT^{(\bL)}_{\ft,\fx_0 - \fb_\bL + \fe_\bL}$ and
\begin{align}
\fP^{\hypo(\fh_0^{(\bL \fa_\bL-\fe_\bL), +}- \fc_\bL)}_{[0,\fe_\bL]} \tilde\fT^{(\bL)}_{\ft,\fx_0 - \fb_\bL}(u_1, u_2) &= \ee_{\fB(0) = u_1} \Bigl[ \tilde\fT^{(\bL)}_{\ft,\fx_0 - \fb_\bL + \fe_\bL -\ftau^+_{\bL}}(\fB(\ftau^+_{\bL}), u_2) \uno{\ftau^+_{\bL}\leq\fe_\bL} \Bigr],
\end{align}
where the first one follows from direct computations and the second one can be proved using the same computations as in \eqref{eq:computations-for-T-hat} with the hitting time $\ftau^+_{\bL} = \ftau_{\fh_0^{(\bL \fa_\bL-\fe_\bL), +}- \fc_\bL}$. 
Then, denoting the last expectation by $\tilde\fT^{\hypo(\fh_0^{(\bL \fa_\bL-\fe_\bL), +}- \fc_\bL), (\bL)}_{\ft,\fx_0-\fb_\bL+\fe_\bL}(u_1, u_2)$, the preceding expression can be written as
\begin{align}\label{eq:expansion-two-sided-L}
&\hat\bT^{(\bL)}_{\ft,\fb_\bL-\fe_\bL-\fx_0} \P_{\fh_0^\bL(\bL \fa_\bL-\fe_\bL) - \fc_\bL} \tilde\fT^{\hypo(\fh_0^{(\bL \fa_\bL-\fe_\bL), +}- \fc_\bL), (\bL)}_{\ft,\fx_0-\fb_\bL+\fe_\bL} \\
&\qquad + \hat\bT^{(\bL)}_{\ft,\fb_\bL-\fe_\bL-\fx_0} \bP_{\fh_0^\bL(\bL \fa_\bL-\fe_\bL) - \fc_\bL} \tilde\fT^{(\bL)}_{\ft,\fx_0 - \fb_\bL + \fe_\bL} \\
&\qquad + \hat\bT^{\hypo(\fh_0^{(\bL \fa_\bL-\fe_\bL), -}- \fc_\bL), (\bL)}_{\ft,\fb_\bL-\fe_\bL-\fx_0} \P_{\fh_0^\bL(\bL \fa_\bL-\fe_\bL) - \fc_\bL} \tilde\fT^{(\bL)}_{\ft,\fx_0 - \fb_\bL + \fe_\bL} \\
&\qquad - \hat\bT^{\hypo(\fh_0^{(\bL \fa_\bL-\fe_\bL), -}- \fc_\bL), (\bL)}_{\ft,\fb_\bL-\fe_\bL-\fx_0} \P_{\fh_0^\bL(\bL \fa_\bL-\fe_\bL) - \fc_\bL} \tilde\fT^{\hypo(\fh_0^{(\bL \fa_\bL-\fe_\bL), +}- \fc_\bL), (\bL)}_{\ft,\fx_0-\fb_\bL+\fe_\bL}.
\end{align}
We are going to compute the limits of each term separately.
We write the first term in \eqref{eq:expansion-two-sided-L} as
\begin{align}
&\hat\bT^{(\bL)}_{\ft,\fb_\bL-\fe_\bL-\fx_0} \P_{\fh_0^\bL(\bL \fa_\bL-\fe_\bL) - \fc_\bL} \tilde\fT^{\hypo(\fh_0^{(\bL \fa_\bL-\fe_\bL), +}- \fc_\bL), (\bL)}_{\ft,\fx_0-\fb_\bL+\fe_\bL}(u_1, u_2) \\
&\qquad = \int_{\fh_0^\bL(\bL \fa_\bL-\fe_\bL)}^\infty \d u\, \hat\bT^{(\bL)}_{\ft,\fb_\bL-\fe_\bL-\fx_0}(u_1,u - \fc_{\bL})\tts \tilde\fT^{\hypo(\fh_0^{(\bL \fa_\bL-\fe_\bL), +}- \fc_{\bL}), (\bL)}_{\ft,\fx_0-\fb_\bL+\fe_\bL}(u - \fc_{\bL}, u_2),\label{eq:first-term-two-sided}
\end{align}
where we shifted the integration variable by $\fc_\bL$.
By \eqref{eq:T-hat-free}, the kernel $\hat\bT^{(\bL)}_{\ft,\fx}(u_1,u - \fc_{\bL})$ does not depend on $\fc_\bL$. Then, using the assumption \eqref{eq:limit-a-L-2} and proceeding in the same way as for \eqref{eq:T-limit}, and in view of \eqref{eq:T-limit-rewr} (see also \eqref{eq:F-limit-rewr}), we get
\begin{equation}\label{eq:T-hat-limit}
\hat\bT^{(\bL)}_{\ft,\fb_\bL-\fe_\bL-\fx_0-\fs}(u_1,u - \fc_{\bL})\xrightarrow[\bL \to \infty]{}\fP^{\epi(r_{[0,m]})}_{\fx_{[0,m]}}(\fT_{\ft,\fb-\fx_m-\fs})^*(u_1 + r_0, u),
\end{equation}
uniformly for $(\fs,u)$ in compact subsets of $[0,\infty)\times\rr$.
Similarly, shifting the Brownian path by $\fc_\bL$ we have
\[\tilde\fT^{\hypo(\fh_0^{(\bL \fa_\bL-\fe_\bL), +}- \fc_{\bL}), (\bL)}_{\ft,\fx_0-\fb_\bL+\fe_\bL}(u - \fc_{\bL}, u_2)=\ee_{\fB(0) = u} \Bigl[ \tilde\fT^{(\bL)}_{\ft,\fx_0 - \fb_\bL + \fe_\bL -\ftau}(\fB(\ftau)-\fc_\bL, u_2) \uno{\ftau\leq\fe_\bL} \Bigr],\]
where now $\ftau$ is the hitting time of $\fh_0^{(\bL \fa_\bL-\fe_\bL), +}$, and where the kernel $\tilde\fT^{(\bL)}_{\ft,\fx}(u'-\fc_\bL, u_2)$ does not depend on $\fc_\bL$ (see \eqref{eq:tilde-S-L}) and, as in \eqref{eq:S-L-limit}, satisfies $\tilde\fT^{(\bL)}_{\ft,\fx_0 - \fb_\bL + \fe_\bL -\fs}(u'-\fc_\bL, u_2)\xrightarrow[\bL \to \infty]{}\fT_{\ft,\fx_0-\fb-\fs}(u', u_2 + r_0)$.
By \eqref{eq:h0L-ini-conv} and \eqref{eq:limit-a-L-2}, the barrier $\fh_0^{(\bL \fa_\bL-\fe_\bL), +}$ converges in $\UC$, on compact intervals, to $\fh_0^{\fb,+}$ (see \eqref{eq:defsplith}).
Then, arguing in the same way as in the derivation of \eqref{eq:tilde-T-limit-1} (using now that $\fe_\bL\longrightarrow\infty$), and in view of \eqref{eq:defShypo}, we get
\begin{equation}\label{eq:S-hypo-plus-limit}
\tilde\fT^{\hypo(\fh_0^{(\bL \fa_\bL-\fe_\bL), +}- \fc_{\bL}), (\bL)}_{\ft,\fx_0-\fb_\bL+\fe_\bL}(u - \fc_{\bL}, u_2)\xrightarrow[\bL \to \infty]{}\fT^{\hypo(\fh_0^{\fb, +})}_{\ft,\fx_0-\fb}(u, u_2 + r_0).
\end{equation}
Using these two limits in \eqref{eq:first-term-two-sided} together with \eqref{eq:limit-a-L-2} and the dominated convergence theorem (which can be justified using the decay of $\hat\bT^{(\bL)}_{\ft,\fx}(u_1,u)$ as $u\to\infty$ together with bounds analogous to \eqref{eq:F-L-bd} for the other kernel), we get the limit of the first term in \eqref{eq:expansion-two-sided-L}.
We compute the limit of the second term in \eqref{eq:expansion-two-sided-L} similarly, now proceeding as for \eqref{eq:E-1}.
To compute the limits of the other two terms in \eqref{eq:expansion-two-sided-L}, we write, as in \eqref{eq:T-tilde-as-expectation} and shifting again the Brownian path by $\fc_\bL$,
\[\hat\bT^{\hypo(\fh_0^{(\bL \fa_\bL-\fe_\bL), -}- \fc_\bL), (\bL)}_{\ft,\fb_\bL-\fe_\bL-\fx_0}(u_1,u-\fc_\bL)=\ee_{\fB(0)=u}\bigl[\hat\bT^{(\bL)}_{\ft,\fb_\bL-\fe_\bL-\fx_0-\ftau}(u_1,\fB(\ftau)-\fc_\bL)\tts\uno{\ftau<\bL-\fe_\bL}\bigr],\]
where now $\ftau$ is the hitting time of $\fh_0^{(\bL \fa_\bL-\fe_\bL), -}$.
This barrier converges in $\UC$, on compact intervals, to $\fh_0^{\fb,-}$, so using \eqref{eq:T-hat-limit} and arguing again as in the derivation of \eqref{eq:tilde-T-limit-1}, we get
\begin{equation}\label{eq:T-hat-hypo-limit}
\hat\bT^{\hypo(\fh_0^{(\bL \fa_\bL-\fe_\bL), -}- \fc_\bL), (\bL)}_{\ft,\fb_\bL-\fe_\bL-\fx_0}(u_1,u-\fc_\bL)\xrightarrow[\bL \to \infty]{}\fP^{\epi(r_{[0,m]})}_{\fx_{[0,m]}}\big(\fT^{\hypo(\fh_0^{\fb,-})}_{\ft,\fb-\fx_m}\big)^*(u_1 + r_0, u).
\end{equation}
Proceeding as for \eqref{eq:E-2} in the third term (using now that $\fb_\bL\to\infty$ to control the terms which vanish in the limit), and using also \eqref{eq:S-hypo-plus-limit} in the last one, we conclude that the kernel \eqref{eq:expansion-two-sided-L} converges, for each $u_1,u_2\in\rr$, to
\begin{multline}\label{eq:two-sided-limit-kernel}
\fP^{\epi(r_{[0,m]})}_{\fx_{[0,m]}}\Big((\fT_{\ft,\fb-\fx_m})^*\tts\bP_{\fh_0(\fb)}\tts\fT_{\ft,\fx_0-\fb}+\big(\fT^{\hypo(\fh_0^{\fb,-})}_{\ft,\fb-\fx_m}\big)^*\tts\P_{\fh_0(\fb)}\tts\fT_{\ft,\fx_0-\fb}\\
+(\fT_{\ft,\fb-\fx_m})^*\tts\P_{\fh_0(\fb)}\tts\fT^{\hypo(\fh_0^{\fb, +})}_{\ft,\fx_0-\fb}-\big(\fT^{\hypo(\fh_0^{\fb,-})}_{\ft,\fb-\fx_m}\big)^*\tts\P_{\fh_0(\fb)}\tts\fT^{\hypo(\fh_0^{\fb, +})}_{\ft,\fx_0-\fb}\Big)(u_1 + r_0, u_2 + r_0).
\end{multline}
By \eqref{eq:kernel-Q} (with $\fa=\fb$), the kernel inside the parenthesis equals $\bK^{\hypo(\fh_0)}_{\ft, \fx_m, \fx_0}$, and thus \eqref{eq:two-sided-limit-kernel} is the kernel appearing in \eqref{eq:twosided-path}, evaluated at $(u_1+r_0,u_2+r_0)$.

What remains is to go back to \eqref{eq:det-new-L}, as we did in the one-sided case.
The difference with the one-sided case is that in the present setting $\fb_\bL$ and $\fc_\bL$ do not converge.
However, the preliminary computations of the one-sided case and the bounds \eqref{eq:D1-bd} and \eqref{eq:D2-bd} on $\bD^{(\bL)}_1$ and $\bD^{(\bL)}_2$ obtained there remain valid: the condition \eqref{eq:limit-a-L} was used in them only through the boundedness of $\fc_\bL$ in the proof of Lem.~\ref{lem:G-L-bound}, where it is enough to have $|\fc_\bL|\leq\bar b\tts\bL/2$, which holds for large $\bL$ by \eqref{eq:limit-a-L-far}.
Those bounds come with factors which decay exponentially in $\bL$, while the growth of the kernels they are paired with is again controlled, as above, thanks to \eqref{eq:limit-a-L-far}.
Using this (and, for the terms handled through the argument after \eqref{eq:E-2-sym}, that $\fb_\bL\to\infty$), the rest of the argument is the same as in the one-sided case, and we conclude that \eqref{eq:one-sided-det-limit} holds also in this case.

\subsubsection{Conclusion}

We have shown that for both one-sided and two-sided initial conditions, the last determinant in \eqref{eq:limits-of-determinant-relax-L} converges to the right-hand side of \eqref{eq:one-sided-det-limit}, which does not depend on $\tilde\fz$, while the other two factors converge to $1$. Hence, by \eqref{eq:twosided-path}, the multipoint distribution function of the prelimiting process in \eqref{eq:L-per-to-full} converges to the distribution function of the KPZ fixed point, giving \eqref{eq:L-per-to-full}.

\appendix

\section{Fredholm determinant formula for Grothendieck polynomials}
\label{app:groth}

Our goal in this appendix is to derive an explicit Fredholm determinant formula for the Grothendieck polynomials $\overline{G}_\lambda(u)$ introduced in \eqref{eq:Grothendieck-dual}, where $u = (u_1, \ldots, u_N)$ are arbitrary complex parameters and $\lambda=(\lambda_1,\dotsc,\lambda_N)$ is an integer partition ($\lambda_1\geq\lambda_2\geq\dotsm\geq\lambda_N\geq0$). 

We start by deriving a Jacobi-Trudi type identity for $\overline{G}_\lambda(u)$.
Throughout this section we assume that $u_1, \ldots, u_N \in \cc$ are distinct points satisfying $u_i \neq 0$ and $u_i \neq 1$. 

\begin{lem}\label{lem:G-formula-2}
One has
\begin{equation}\label{eq:G-formula-2}
\overline{G}_\lambda(u) = \left( \prod_{j=1}^N (1 - u_j^{-1})^{1-N} \right) \det\!\left(\frac{1}{2 \pi \I} \oint_{\Gamma_{0}} \d w\,\frac{(1 - w)^{N-i}}{w^{\lambda_i - i + j + 1}} \prod_{\ell = 1}^N \frac{1}{1 - u_\ell w}\right)_{1 \leq i, j \leq N}.
\end{equation}
\end{lem}

\begin{proof}
Write \eqref{eq:Grothendieck-dual} as
\begin{align}
\overline{G}_\lambda(u) = \left( \prod_{j=1}^N (1 - u_j^{-1})^{1-N} \right) \frac{\det\bigl[ u_j^{\lambda_i + N - i} (1 - u_j^{-1})^{N-i} \bigr]_{1 \leq i, j \leq N}}{\prod_{1 \leq i < j \leq N} (u_i - u_j)}.
\end{align}
Now we claim that 
\begin{align}\label{eq:G-formula-simple}
\frac{\det\bigl[ u_j^{\lambda_i + N - i} (1 -  u_j^{-1})^{N-i} \bigr]_{1 \leq i, j \leq N}}{\prod_{1 \leq i < j \leq N} (u_i - u_j)}  
= \det\! \left(\frac{1}{2 \pi \I} \oint_{\Gamma_{u}} \d w\, w^{\lambda_i + N - i + j - 1} \frac{(1 -  w^{-1})^{N-i}}{\prod_{\ell = 1}^N (w - u_\ell)}\right)_{1 \leq i, j \leq N}\hspace{-10pt},\hspace{25pt}
\end{align}
(note here the contour $\Gamma_{u}$ includes only the $u_i$'s).
Indeed, using Cauchy's integral formula, the entry of the matrix on the right-hand side equals $\sum_{k = 1}^N u_k^{\lambda_i + N - i + j - 1} (1 -  u_{k}^{-1})^{N-i} \prod_{\ell \neq k} \frac{1}{u_k - u_\ell}$.
Then the determinant on the right-hand side of \eqref{eq:G-formula-simple} equals the product of two determinants,
\begin{equation}
\det\!\left(u_k^{\lambda_i + N - i} (1 -  u_{k}^{-1})^{N-i} \right)_{1 \leq i, k \leq N} \det\!\left(u_k^{j - 1} \prod_{\ell \neq k} \frac{1}{u_k - u_\ell}\right)_{1 \leq k, j \leq N}.
\end{equation}
The second determinant equals 
$\det (u_k^{j - 1} )_{1 \leq k, j \leq N} \prod_{k = 1}^N \prod_{\ell \neq k} \frac{1}{u_k - u_\ell} = \prod_{\ell < k} \frac{1}{u_\ell - u_k}$,
where we computed a Vandermonde determinant.
Hence \eqref{eq:G-formula-simple} holds.

The function inside the integral in \eqref{eq:G-formula-simple} has singularities only at the points $u_i$ (recall that the $\lambda_i$'s are non-negative). 
Therefore, we can take the contour to be a circle centered at the origin and containing all points $u_i$. Changing the integration variable $w$ to $1/w$ in \eqref{eq:G-formula-simple}, we get \eqref{eq:G-formula-2}.
\end{proof}

\begin{lem}
Formula \eqref{eq:G-formula-2} can be written as
\begin{equation}\label{eq:G-formula-3}
\overline{G}_\lambda(u) = \left( \prod_{j=1}^N (1 - u_j^{-1})^{1-N} \right) \sum_{\substack{\vec x \in \Omega_N \\ x_i \leq \lambda_i-i}} \det\! \left(\frac{1}{2 \pi \I} \oint_{\Gamma_{0}} \d w\,\frac{(1 - w)^{N-i + 1}}{w^{x_i + j + 1}} \prod_{\ell = 1}^N \frac{1}{1 - u_\ell w}\right)_{1 \leq i, j \leq N},
  \end{equation}
where $\Omega_N$ is the \emph{Weyl chamber} $\Omega_N = \bigl\{(x_1, x_{2},\dotsc,x_N)\in \zz^N\!: x_N < x_{N-1} <\cdots < x_1 \bigr\}$.
\end{lem}

\begin{proof}
Let $A_{i, j}(x_i)$ be the $(i,j)$-th entry of the matrix in the determinant in \eqref{eq:G-formula-3}, and let $B_{i, j}$ be the respective entry in \eqref{eq:G-formula-2}. We note that $\lambda_{1} - 1 > \lambda_{2} - 2 > \cdots > \lambda_{N} - N$, so the sum on the right-hand side of \eqref{eq:G-formula-3} is over $x_N\leq\lambda_N-N$ and $x_{i+1}<x_i\leq\lambda_i-i$ for $i<N$.
By linearity of the determinant, the sum over $x_1$ can be taken inside the determinant to the $1$-st row. Then the entries of the $1$-st row are $\sum_{x_2 < x_{1} \leq \lambda_{1} - 1} A_{1, j}(x_1)=B_{1, j} - A_{2, j}(x_{2})$ (by summing a geometric series inside the integral), and the terms $A_{2, \cdot}(x_{2})$ cancel out by adding the second row. Repeating these computations for the variables $x_{2}, \ldots, x_{N}$ gives the determinant in \eqref{eq:G-formula-2}, as desired. 
\end{proof}

Let
\[\mu_i = \lambda_i - \lambda_1 - i + 1,\]
so that $0 = \mu_1 > \mu_2 > \cdots > \mu_N$, and let
\[\Theta(\vec x)=\det\!\left(\frac{1}{2 \pi \I} \oint_{\Gamma_{0}} \d w\, \frac{(1 - w)^{N-i + 1}}{w^{x_i + j + \lambda_1}} \prod_{\ell = 1}^N \frac{1}{1 - u_\ell w}\right)_{1 \leq i, j \leq N}.\]
Shifting the variables in the sum by $\lambda_1 - 1$, the sum in \eqref{eq:G-formula-3} turns into the sum of $\Theta(\vec x)$ over $\vec x \in \Omega_N$ with $x_i \leq \mu_i$.
The advantage of writing the sum in this way, with $\mu_i \leq 0$, is that we can regard $\Theta$ as a signed measure on $\zz_{\leq 0}^N$ whose total mass is finite and non-vanishing, as the next lemma shows (a similar computation shows that the total mass of the measure over all of $\zz^N$ vanishes if $\max_{i} |u_i| < 1$ and diverges otherwise).

\begin{lem}\label{lem:sum-over-negative-x}
\begin{equation}\label{eq:sum-over-negative-x}
\sum_{\vec x \in \zz_{\leq 0}^N} \Theta(\vec x)=\prod_{k = 1}^N u_k^{\lambda_1}.
\end{equation}
\end{lem}

\begin{proof}
Using the multilinearity of determinant, the left-hand side of \eqref{eq:sum-over-negative-x} can be written as
\begin{equation}\label{eq:sum-over-negs-inside}
\det\!\left(\sum_{x \in \zz_{\leq 0}} \frac{1}{2 \pi \I} \oint_{\gamma_{r}} \d w\, \frac{(1 - w)^{N-i + 1}}{w^{x + j + \lambda_1}} \prod_{\ell = 1}^N \frac{1}{1 - u_\ell w}\right)
=\det\!\left(\frac{1}{2 \pi \I} \oint_{\gamma_{r}} \d w\, \frac{(1 - w)^{N-i}}{w^{j + \lambda_1}} \prod_{\ell = 1}^N \frac{1}{1 - u_\ell w}\right)
\end{equation}
with both determinants computed over $1\leq i,j\leq N$ and with $r\in(0,1)$.
Changing $w\longmapsto\frac{1}{w}$ we may write the matrix entries on the right-hand side as $\frac{1}{2 \pi \I} \oint_{\Gamma_{u}} \d w\, w^{i + j + \lambda_1 - 2} (w - 1)^{N-i} \prod_{\ell = 1}^N \frac{1}{w - u_\ell}$.
Computing the residues we get $\sum_{k = 1}^N u_k^{i + j + \lambda_1 - 2} (u_k - 1)^{N-i} \prod_{\ell \neq k} \frac{1}{u_k - u_\ell}$.
This can be written as $\det(M)$ with $M = ACB$, where 
\begin{equation}\label{eq:ABC}
A_{i, k} = \left(\frac{u_k}{u_k - 1}\right)^{i-1}, \qquad  B_{k, j} = u_k^{j - 1}, \qquad C_{k,j} = \uno{k=j} u_k^{\lambda_1}(u_k-1)^{N-1} \prod_{\ell \neq k} \frac{1}{u_k - u_\ell}.
\end{equation}
Then $\det (M) = \det(A) \det(C) \det(B)$.
Now $A$ and $B$ are Vandermonde matrices, so their determinants are given by $\det(A) = \prod_{i < j}\left(\frac{u_j}{u_j - 1} - \frac{u_i}{u_i - 1}\right) = \left(\prod_{i = 1}^N \frac{1}{u_i-1}\right)^{N-1} \prod_{i < j} (u_i - u_j)$ and $\det(B) = \prod_{i < j} (u_j - u_i)$.
Then
\[\det(M) = \left(\prod_{k = 1}^N u_k^{\lambda_1} \prod_{\ell \neq k} \frac{1}{u_k - u_\ell}\right)\prod_{i < j}(u_j - u_i)\prod_{i<j}(u_i-u_j) = \prod_{k = 1}^N u_k^{\lambda_1}.\qedhere\]
\end{proof}

Now introduce integer values $1 \leq N_* \leq N$ and $1 = n^*_1 < n^*_2 < \cdots < n^*_{N_*} \leq N$, chosen  so that
\begin{equation}\label{eq:mu-values}
  \mu_{k}-\mu_{k+1}=1\quad\text{for}\;k=n^*_i,\dotsc,n^*_{i+1}-2,\qquad\mu_{n^*_{i}}-\mu_{n^*_{i}-1}>1
\end{equation}
for each $1 \leq i \leq N_*$, setting $n^*_{N_* + 1} = N + 1$ and $\mu_{N+1}=\infty$;
in simple words, $\mu$ is split into $N^*$ blocks of consecutive decreasing integers, with each block starting at an index $n_i^*$.
Then the restrictions $x_i \leq \mu_i$ in the above sum can be replaced by $x_{n^*_i} \leq \mu_{n^*_i}$ (simply because the other restrictions on the variables $x_i$ follow automatically). 

Let $\nabla(x,y) = \uno{y = x} - \uno{y=x-1}$, $\nabla^{-1}(x,y) = \uno{x \geq y}$, and let $h$ be the complete homogeneous symmetric polynomials. 
From the generating function formula $\sum_{k = 0}^\infty h_{k}(a) v^k = \prod_{\ell = 1}^m \frac{1}{1 - a_\ell v}$, which holds for any complex $v$ satisfying $|v| < \min_{1 \leq i \leq m} \frac{1}{|a_i|}$, we get 
\[h_{k}(a) = \frac{1}{2 \pi \I} \oint_{\gamma_0} \frac{\d v}{v^{k+1}} \prod_{\ell = 1}^m \frac{1}{1 - a_\ell v}.\]
Note that this formula extends naturally to $h_k\equiv0$ for $k<0$.
We also have 
\[
\nabla^m(x,y) = \frac{1}{2 \pi \I} \oint_{\Gamma_0} \d w\,\frac{(1-w)^m}{w^{x-y+1}}
\]
and then a simple computation shows that \eqref{eq:G-formula-3} equals 
\begin{equation}\label{eq:G-formula-5}
\overline{G}_\lambda(u) = \left( \prod_{j=1}^N (1 - u_j^{-1})^{1-N} \right) \sum_{\substack{\vec x \in \Omega_N \\ x_{n^*_i} \leq \mu_{n^*_i}}} \det\!\left(\sum_{y \in \zz}\nabla^{N-i+1}(x_i, y) h_{y + j + \lambda_1 - 1}(u)\right)_{1 \leq i, j \leq N}.
\end{equation}

The following lemma uses computations similar to \cite{borFerPrahSasam}, so we only sketch the proof.

\begin{lem}\label{lem:product-of-determinants}
For $\vec x \in \Omega_N\cap(\zz_{\leq0})^N$, the determinant in \eqref{eq:G-formula-5} equals $(-1)^{N(N-1)/2}\sum_{\X}\CM(\X)$, where the sum is over all $\X \in \GT_N$ such that $\x^n_n = x_{N - n + 1}$ for $1 \leq n \leq N$ (note that this implies that $\X$ has non-positive entries) and
\begin{equation}\label{eq:M-measure}
\CM(\X) = \left(\prod_{n = 2}^{N} \det \bigl(\uno{\x^{n-1}_{i} \geq \x^{n}_{j}}\bigr)_{1 \leq i, j \leq n} \right) \det \left(\sum_{y \in \zz} \nabla^{N}(\x^N_i, y) h_{y + j + \lambda_1 - 1}(u)\right)_{1 \leq i, j \leq N}.
\end{equation}
Here $\GT_N$ is the Gelfand-Tsetlin pattern, i.e. it contains the triangular arrays $\X$ of variables $\x^n_i$, $1 \leq n \leq N$ and $1 \leq i \leq n$, satisfying $\x^{n}_{i} \leq \x^{n-1}_{i} < \x^n_{i+1}$, while $\x^{n-1}_{n}$ are ``virtual'' variables, whose values should be thought of as being $0$, and $\uno{\x^{n-1}_{n} \geq x} = 1$ for $x\leq0$.

\noindent Moreover, if $\X$ is any triangular array with $N$ rows such that $\x^n_n \leq \x^{n+1}_{n+1}$ for $n=1,\dotsc,N-1$, then the expression in parentheses in \eqref{eq:M-measure} is the indicator that $\X \in \GT_N$.
\end{lem}

\begin{proof}
Applying the summation formula 
\begin{equation}
\sum_{y \in \zz}\nabla^{N-n}(x, y) h_{y + j + \lambda_1 - 1}(u) = \sum_{x' \leq x} \sum_{y \in \zz}\nabla^{N-n + 1}(x', y) h_{y + j + \lambda_1 - 1}(u)
\end{equation}
and multilinearity of the determinant repeatedly, we write the determinant appearing on the right-hand side of \eqref{eq:G-formula-5} as the sum, over all $\X\in D_N$ such that $\x^n_n = x_{N - n + 1}$, of the last determinant in \eqref{eq:M-measure} with its rows in reverse order, where $D_N$ contains the triangular arrays $\X$ of variables $\x^n_i$, $1 \leq n \leq N$ and $1 \leq i \leq n$, satisfying $\x^{n}_{i} \leq \x^{n-1}_{i}$. Antisymmetry of the determinant implies that the part of this sum over a symmetric domain vanishes. Hence, the sum can be restricted to the antisymmetric domain as in \cite[Lem.~3.2]{borFerPrahSasam}, which is the Gelfand-Tsetlin pattern.
Reversing the rows inside the determinant, and using the last claim of the lemma, which is proved by direct computations, we get the claimed formula.
\end{proof}

We are finally ready to derive our Fredholm determinant formula for the Grothendieck polynomials.

\begin{prop}\label{prop:formula-for-Grothendieck}
Define the kernel
\begin{multline}\label{eq:formula-for-Grothendieck-kernel}
K_{u}(n_1, x_1; n_2, x_2) = - \uno{n_1 > n_2} \frac{1}{2 \pi \I} \oint_{\Gamma_{0}} \d w\,\frac{(1 - w)^{n_2- n_1}}{w^{x_1 - x_2 + 1}} \\
-\frac{1}{(2 \pi \I)^2} \oint_{\Gamma_{u}} \d v \oint_{\Gamma_{1}} \d w\,\frac{v^{x_1 + n_1 - 2} (v-1)^{N- n_1 + 1}}{w^{1 - x_2} (1 - w)^{N- n_2 + 1}} \frac{1}{1 - v w} \prod_{\ell = 1}^N \frac{1 - u_\ell w}{v - u_\ell},
\end{multline}
where the contour $\Gamma_{u}$ includes only the values $u_\ell$ and does not include $1/w$ or $0$.
Then\footnote{\label{ft:index}The index $n^*_1$ can actually be removed from the space $\ell^2(\{n^*_1, \ldots, n^*_{N_*}\} \times \zz_{\leq 0})$ on which the determinant is computed, because $\mu_{n_1^*}=0$ (since $n_1^*=1$), so the projection $\P_{\mu^*_1}=\P_0$ implies that the rows and columns indexed by $n_1^*$ do not appear in the formula.}
\begin{equation}\label{eq:formula-for-Grothendieck}
\overline{G}_\lambda(u) = \left( \prod_{j=1}^N u_j^{\lambda_1} \Big(\frac{u_j}{u_j-1}\Big)^{N-1} \right) \det \bigl(I - \chi_{\mu} K_{u} \chi_{\mu} \bigr)_{\ell^2(\{n^*_1, \ldots, n^*_{N_*}\} \times \zz_{\leq 0})}.
\end{equation}
Here, we use the projections \eqref{eq:defChis-new} with the values $\mu_k = \lambda_{k} - \lambda_1 - k + 1 \leq 0$.
The integer values $1 \leq N_* \leq N$ and $1 = n^*_1 < n^*_2 < \cdots < n^*_{N_*} \leq N$ are defined in \eqref{eq:mu-values}.
\end{prop}

\begin{proof}
From \eqref{eq:G-formula-5} and Lem.~\ref{lem:product-of-determinants}, we have
\begin{equation}\label{eq:G-formula-6}
  \overline{G}_\lambda(u)=(-1)^{N(N-1)/2}\left(\prod_{j=1}^N (1 - u_j^{-1})^{1-N}\right)\sum_{\substack{\vec x \in \Omega_N \\ x_{n^*_i} \leq \mu_{n^*_i}}}\sum_{\X=(\x_i^n)_{1\leq i\leq n\leq N}\atop \x^n_n = x_{N - n + 1}}\CM(\X).
\end{equation}
So $\overline{G}_\lambda(u)$ can be expressed as a (multiple of a) marginal of the measure $\CM(\X)$.
Now let
\[\phi_n(x,y)=\uno{x \geq y},\qquad\phi_n(\x^{n-1}_{n},y)=1,\]
and 
\begin{equation}
\psi_j(x) = \sum_{y \in \zz} \nabla^{N}(x, y) h_{y + j + \lambda_1 - 1}(u) = \frac{1}{2 \pi \I} \oint_{\Gamma_{0}} \d w\,\frac{(1 - w)^{N}}{w^{x + j + \lambda_1}} \prod_{\ell = 1}^N \frac{1}{1 - u_\ell w},
\end{equation}
so that
\[\CM(\X)=\left(\prod_{n = 2}^{N} \det \bigl(\phi_n(\x^{n-1}_{i},\x^{n}_{j}\bigr)_{1 \leq i, j \leq n} \right) \det\!\left(\psi_j(\x^N_i)\right)_{1 \leq i, j \leq N}.\]
By Lemma \ref{lem:sum-over-negative-x}, the total mass $Z$ of the measure \eqref{eq:M-measure} (over arrays with entries in $\zz_{\leq0}$)
is finite and non-vanishing. 
Then, by the Eynard-Mehta theorem \cite{eynardMehta} adapted to the setting of triangular arrays, see Lem.~3.4 in \cite{borFerPrahSasam} and the remark that follows it, the normalized measure 
\[\widehat \CM(\X) = \frac{1}{Z} \CM(\X)\]
on triangular arrays $\X$ is a determinantal point process on $\{1, \ldots, N\} \times \zz_{\leq 0}$ with correlation kernel
\begin{multline}\label{eq:kernel-derivation}
\hat K_u(n_1, x_1; n_2, x_2) = - \uno{n_1 < n_2} \phi_{(n_1, n_2]} (x_1, x_2) \\
+ \sum_{i, j = 1}^N (\phi_{(n_1, N]} * \bP_{0}\psi_i)(x_1) [M^{-1}]_{i, j} (\phi_{j} * \bP_{0}\phi_{(j, n_2]}) (\x^{j-1}_j, x_2),
\end{multline}
whose arguments are $n_1, n_2 \in \{1, \ldots, N\}$ and $x_1, x_2 \in \zz_{\leq 0}$, and where
\begin{align}
\phi_{(n_1, n_2]}(x,y) &= 
\begin{dcases*}
   \bigl(\phi_{n_1 + 1} * \bP_{0} \phi_{n_1 + 2} * \cdots * \bP_{0}\phi_{n_2}\bigr) (x,y) & if $n_1<n_2$\\
   \uno{x=y} & if $n_1=n_2$\\
   0 & if $n_1>n_2$
 \end{dcases*}\\
 & = \uno{n_1\leq n_2} \frac{1}{2 \pi \I} \oint_{\Gamma_{0}} \d w\,\frac{(1 - w)^{n_1 - n_2}}{w^{x - y + 1}}.
\end{align}
and the non-singular $N \times N$ matrix $M$ has entries 
\[M_{i, j} = (\phi_{i} * \bP_{0}\phi_{(i, N]} * \bP_{0}\psi_j)(\x^{i-1}_i).\]
Then using the formula for the normalization constant $Z$ given in Lemma \ref{lem:sum-over-negative-x}, \eqref{eq:G-formula-6} turns to 
\begin{align}
\overline{G}_\lambda(u) &= \left( \prod_{j=1}^N u_j^{\lambda_1} (1 - u_j^{-1})^{1-N} \right) \sum_{\X :\, \x^{N - n_i^* + 1}_{N - n_i^* + 1} \leq \mu_{n_i^*}} \widehat{\CM}(\X)\\
&=\left( \prod_{j=1}^N u_j^{\lambda_1} \Big(\frac{u_j}{1-u_j}\Big)^{N-1} \right) \det \bigl(I - \chi_{\bar\mu} \hat K_u \chi_{\bar\mu} \bigr)_{\ell^2(\{N - n_1^* + 1, \ldots, N - n_{N^*}^* + 1\} \times \zz_{\leq 0})},\qquad\mbox{}\label{eq:formula-for-Grothendieck-interm}
\end{align}
where the last equality comes from the standard identity for gap probabilities of a determinantal point process, and where we used the projections \eqref{eq:defChis-new} with the values $\bar\mu = (\mu_{N}, \mu_{N-1}, \dotsc, \mu_{1})$.

Next we compute the functions involved in \eqref{eq:kernel-derivation} explicitly. For $x \in \zz_{\leq 0}$ we have 
\begin{align}
(\phi_{(n_1, N]} * \bP_{0}\psi_i)(x)
&= \sum_{y \in \zz_{\leq 0}} \frac{1}{2 \pi \I} \oint_{\Gamma_{0}} \d w\,\frac{(1 - w)^{n_1 - N}}{w^{x - y + 1}} \frac{1}{2 \pi \I} \oint_{\Gamma_{0}} \d z\,\frac{(1 - z)^{N}}{z^{y + i + \lambda_1}} \prod_{\ell = 1}^N \frac{1}{1 - u_\ell z} \\
&= \frac{1}{2 \pi \I} \oint_{\Gamma_{0}} \d z\,\frac{(1 - z)^{N}}{z^{i + \lambda_1}} \prod_{\ell = 1}^N \frac{1}{1 - u_\ell z} \frac{1}{2 \pi \I} \oint_{\Gamma_{z}} \d w\,\frac{(1 - w)^{n_1 - N}}{w^{x}(w - z)} \\
&= \frac{1}{2 \pi \I} \oint_{\Gamma_{0}} \d z\,\frac{(1 - z)^{n_1}}{z^{x + i + \lambda_1}} \prod_{\ell = 1}^N \frac{1}{1 - u_\ell z}\label{eq:phin1Npsii}
\end{align}
and
\begin{equation}
\phi_{j} * \bP_0\phi_{(j, n_2]} (\x^{j-1}_j, x)
= \uno{j \leq n_2}\!\sum_{y \in \zz_{\leq 0}} \frac{1}{2 \pi \I} \oint_{\Gamma_{0}} \d w\,\frac{(1 - w)^{j - n_2}}{w^{y - x + 1}} = \frac{\uno{j \leq n_2}}{2 \pi \I} \oint_{\Gamma_{0}} \d w\,\frac{(1 - w)^{j - n_2 - 1}}{w^{1 - x}}\label{eq:phijphijn2-pre}.
\end{equation}
Furthermore, using \eqref{eq:phijphijn2-pre} with $n_2=N$ and computing as in \eqref{eq:phin1Npsii}, the entries of the matrix $M$ are
\begin{equation}
M_{i, j} = \sum_{y \in \zz_{\leq 0}} \phi_{i}*\bP_0\phi_{(i, N]}(\x^{i-1}_i, y) \psi_j(y)
= \frac{1}{2 \pi \I} \oint_{\Gamma_{0}} \d z\,\frac{(1 - z)^{i-1}}{z^{j + \lambda_1}} \prod_{\ell = 1}^N \frac{1}{1 - u_\ell z}.
\end{equation}
Note that the matrix $M$ coincides with the matrix appearing inside the determinant in \eqref{eq:sum-over-negs-inside}, but with its row order reversed; this is not surprising since, in the Eynard-Mehta formalism and after accounting for the row reversal, we have $Z=\det(M)$.

Let $P$ be the permutation matrix with $P_{i, j} = \uno{i + j = N + 1}$. From the proof of Lem.~\ref{lem:sum-over-negative-x} we have $P M = A C B$, so the matrix defined here is $M = P A C B$, with $A$, $B$ and $C$ given in \eqref{eq:ABC}.
Notice that the entries of $P A$ are given by
\[(PA)_{i, k} = A_{N - i + 1, k} = \left(\frac{u_k}{u_k - 1}\right)^{N-i} = \left(\frac{u_k - 1}{u_k}\right)^{i-1} \left(\frac{u_k}{u_k - 1}\right)^{N-1}.\]
Let us define a new Vandermonde matrix $\tilde{A}$ with entries $\tilde{A}_{i, k} = \left(\frac{u_k - 1}{u_k}\right)^{i-1}$ and a diagonal matrix $D$ with entries $D_{k, k} = \left(\frac{u_k}{u_k - 1}\right)^{N-1}$. We can then write $PA = \tilde{A} D$.
It follows that $M = \tilde{A} D C B$, and therefore $M^{-1} = B^{-1} \tilde{C}^{-1} \tilde{A}^{-1}$, where $\tilde{C} = D C$ is a diagonal matrix with entries
\[\tilde{C}_{k,k} = \left(\frac{u_k}{u_k - 1}\right)^{N-1} u_k^{\lambda_1}(u_k-1)^{N-1} \prod_{\ell \neq k} \frac{1}{u_k - u_\ell} = u_k^{N + \lambda_1 - 1} \prod_{\ell \neq k} \frac{1}{u_k - u_\ell}.\]
Then the second part of the kernel \eqref{eq:kernel-derivation} equals 
\begin{multline}\label{eq:kernel-derivation-1}
\sum_{i, j = 1}^N (\phi_{(n_1, N]} * \bP_{0}\psi_i)(x_1) \left(\sum_{k=1}^N [B^{-1}]_{i, k} \tilde{C}^{-1}_{k,k} [\tilde{A}^{-1}]_{k, j}\right) (\phi_{j} * \bP_{0}\phi_{(j, n_2]}) (\x^{j-1}_j, x_2) \\
= \sum_{k=1}^N \left(\sum_{i = 1}^N (\phi_{(n_1, N]} * \bP_{0}\psi_i)(x_1) [B^{-1}]_{i, k}\right) \tilde{C}^{-1}_{k,k} \left(\sum_{j = 1}^N [\tilde{A}^{-1}]_{k, j} (\phi_{j} * \bP_{0}\phi_{(j, n_2]}) (\x^{j-1}_j, x_2)\right). 
\end{multline}
Now recall that $\tilde{A}$ and $B$ are Vandermonde matrices so, as in Sec.~\ref{sec:splitting} (and noting that in $B$ the geometric progressions appear along rows instead of columns as in $\tilde{A}$), their inverses are such that
\[L^{\tilde{A}}_i(x) = \sum_{j = 1}^N [\tilde{A}^{-1}]_{i, j} x^{j-1}\qqand L^B_i(x) = \sum_{j = 1}^N x^{j-1} [B^{-1}]_{j, i}\]
are Lagrange interpolation polynomials, satisfying $L^{\tilde{A}}_i(\frac{u_i - 1}{u_i}) = L^B_i(u_i) = 1$ and $L^{\tilde{A}}_i(\frac{u_k - 1}{u_k}) = L^B_i(u_k) = 0$ for $k \neq i$, i.e.
\[L^{\tilde{A}}_i(x) 
= u_i^{N-1} \prod_{k \neq i} \frac{1 - u_k (1 - x)}{u_i - u_k} \qqand L^B_i(x) = \prod_{k \neq i} \frac{x - u_k}{u_i - u_k}.\]
In particular, using \eqref{eq:phin1Npsii} we get
\begin{align}
\sum_{i = 1}^N (\phi_{(n_1, N]} * \bP_{0}\psi_i)(x_1) [B^{-1}]_{i, k} &= \sum_{i = 1}^N \frac{1}{2 \pi \I} \oint_{\Gamma_{0}} \d z\,\frac{(1 - z)^{n_1}}{z^{x_1 + \lambda_1 + 1}} \left(\prod_{\ell = 1}^N \frac{1}{1 - u_\ell z}\right) (z^{-1})^{i-1}[B^{-1}]_{i, k} \\
&= \frac{1}{2 \pi \I} \oint_{\Gamma_{0}} \d z\,\frac{(1 - z)^{n_1}}{z^{x_1 + \lambda_1 + 1}} \left(\prod_{\ell = 1}^N \frac{1}{1 - u_\ell z}\right) \left(\prod_{\ell \neq k} \frac{z^{-1} - u_\ell}{u_k - u_\ell}\right) \\
&= \frac{1}{2 \pi \I} \oint_{\Gamma_{0}} \d z\,\frac{(1 - z)^{n_1}}{z^{x_1 + \lambda_1 + N} (1 - u_k z)}\prod_{\ell \neq k} \frac{1}{u_k - u_\ell}.
\end{align}
On the other hand, from the formulas for $L^{\tilde{A}}_i$ we have
\begin{equation}
[\tilde{A}^{-1}]_{i, j} = \frac{1}{2 \pi \I} \oint_{\Gamma_{0}} \d v\, \frac{L^{\tilde{A}}_i(v)}{v^j} = u_i^{N-1} \frac{1}{2 \pi \I} \oint_{\Gamma_{0}} \d v\, \frac{1}{v^j} \prod_{k \neq i} \frac{1 - u_k (1 - v)}{u_i - u_k},
\end{equation}
so using \eqref{eq:phijphijn2-pre} we get
\begin{align}
&\sum_{j = 1}^N [\tilde{A}^{-1}]_{k, j} (\phi_{j} * \bP_{0}\phi_{(j, n_2]}) (\x^{j-1}_j, x_2) = \frac{1}{2 \pi \I} \oint_{\Gamma_{0}} \d w\,\frac{(1 - w)^{- n_2}}{w^{1 - x_2}} \sum_{j = 1}^{n_2} [\tilde{A}^{-1}]_{k, j} (1 - w)^{j - 1}\\
&\qquad = \itwopii[2]\sum_{j = 1}^{n_2} \oint_{\Gamma_{0}} \d w \oint_{\Gamma_{0}} \d v\,\frac{(1 - w)^{- n_2}}{w^{1 - x_2}}  u_k^{N-1} \frac{1}{v^j} \prod_{\ell \neq k} \frac{1 - u_\ell (1 - v)}{u_k - u_\ell} (1 - w)^{j - 1}.
\end{align}
The sum can be extended to all $j \leq n_2$, and we get 
\begin{align}
u_k^{N-1} \frac{1}{(2 \pi \I)^2} \oint_{\Gamma_{0}} \d w \oint_{\Gamma_{0}} \d v\,\frac{w^{x_2 - 1}}{v^{n_2} (1 - w - v)} \prod_{\ell \neq k} \frac{1 - u_\ell (1 - v)}{u_k - u_\ell}.
\end{align}
The integrand has a vanishing residue at $w=\infty$, because $x_2 \leq 0$, so we can compute the $w$ integral as minus the residue at $w=1-v$, yielding
\begin{equation}
u_k^{N-1} \frac{1}{2 \pi \I} \oint_{\Gamma_{0}} \d v\,\frac{(1-v)^{x_2 - 1}}{v^{n_2}} \prod_{\ell \neq k} \frac{1 - u_\ell (1 - v)}{u_k - u_\ell}.
\end{equation}
Changing variables to $v\longmapsto 1-w$, we get
\begin{align}
\sum_{j = 1}^N [\tilde{A}^{-1}]_{k, j} (\phi_{j} * \bP_{0}\phi_{(j, n_2]}) (\x^{j-1}_j, x_2) = - \frac{1}{2 \pi \I} \oint_{\Gamma_{1}} \d w\,\frac{(1 - w)^{- n_2}}{w^{1 - x_2}} u_k^{N-1} \prod_{\ell \neq k} \frac{1 - u_\ell w}{u_k - u_\ell}.
\end{align}
Then using further the fact that $\tilde{C}^{-1}_{k,k}=u_k^{-N - \lambda_1 + 1} \prod_{\ell \neq k} (u_k - u_\ell)$, \eqref{eq:kernel-derivation-1} equals 
\begin{multline}
- \sum_{k=1}^N u_k^{- \lambda_1} \left( \prod_{\ell \neq k} \frac{1}{u_k - u_\ell}\right)\itwopii[2] \oint_{\Gamma_{0}} \d z\,\frac{(1 - z)^{n_1}}{z^{x_1 + \lambda_1 + N} (1 - u_k z)} \\
\times \oint_{\Gamma_{1}} \d w\,\frac{(1 - w)^{- n_2}}{w^{1 - x_2} (1 - u_k w)} \prod_{\ell = 1}^N (1 - w u_\ell).
\end{multline}
This expression is analytic in each of the $u_k$'s, so by Cauchy's residue theorem we may rewrite it as
\[-\itwopii[3] \oint_{\Gamma_{u}} \d v\, \frac{v^{- \lambda_1}}{\prod_{\ell = 1}^N(v - u_\ell)} \oint_{\Gamma_{0}} \d z\,\frac{(1 - z)^{n_1}}{z^{x_1 + \lambda_1 + N} (1 - v z)}  \oint_{\Gamma_{1}} \d w\,\frac{(1 - w)^{- n_2}}{w^{ - x_2 + 1} (1 - v w)} \prod_{\ell = 1}^N (1 - w u_\ell),\]
where the contour $\Gamma_{u}$ includes only the poles at the points $u_\ell$ (and not the one at $0$).

Changing variables $z\longmapsto z^{-1}$ in the last formula, the above computations show that the kernel \eqref{eq:kernel-derivation} can be written as
\begin{align}
\hat K_u(n_1, x_1; n_2, x_2) &= - \uno{n_1 < n_2} \itwopii \oint_{\Gamma_{0}} \d w\,\frac{(1 - w)^{n_1 - n_2}}{w^{x_1 - x_2 + 1}} \\
&\qquad\quad -\itwopii[3] \oint_{\Gamma_{u}} \d v\, \frac{v^{- \lambda_1}}{\prod_{\ell = 1}^N(v - u_\ell)}\oint_{\Gamma_{0, v}} \d z\,\frac{(z-1)^{n_1}}{z^{-x_1 - \lambda_1 + n_1 - N + 1} (z - v)} \\
 &\hspace{2in}\times\oint_{\Gamma_{1}} \d w\,\frac{(1 - w)^{- n_2}}{w^{ - x_2 + 1} (1 - v w)} \prod_{\ell = 1}^N (1 - w u_\ell).
\end{align}
Now the Fredholm determinant in \eqref{eq:formula-for-Grothendieck-interm} only depends on entries of the kernel of the form $\hat K_u(N-n_i^*+1,x_1;N-n_j^*+1,x_j)$ with $x_1>\bar\mu_{N-n_i^*-1}=\mu_{n_i^*}$ (and $x_2>\mu_{n_j^*}$).
For such $x_1$ we have  $-x_1 - \lambda_1 + (N-n_i^*+1) - N + 1 \leq -\lambda_{n_i^*} \leq 0$, so that the integrand in the last formula does not have a pole at $z = 0$.
Evaluating the residue at the simple pole at $z = v$ and letting $K_u(n_1, x_1; n_2, x_2) = \hat K_u(N- n_1 + 1, x_1; N- n_2 + 1, x_2) $ we get the kernel in \eqref{eq:formula-for-Grothendieck-kernel} and, after reordering the $n_i$ indices, \eqref{eq:formula-for-Grothendieck-interm} becomes \eqref{eq:formula-for-Grothendieck}.
\end{proof}

\addtocontents{toc}{\protect\setcounter{tocdepth}{1}}

\section{Steep descent analysis}
\label{sec:steep-descent}

\subsection{Geometry of the Bethe roots}\label{sec:bethe-geometry}

In this section we prove Prop.~\ref{prop:bethe-geometry} and Lem.~\ref{lem:q-limit}.

\begin{proof}[Proof of Prop.~\ref{prop:bethe-geometry}\ref{it:bethe-geometry-1}]
Let $f(w) = |w|^{1-\rho} |w-1|^\rho$.
For any $\phi\in[0,2\pi)$, the mapping $w = r e^{\I \phi} \longmapsto |w|^{1-\rho} |w - 1|^\rho$ is strictly increasing in $r \in (0, 1 - \rho)$: indeed, $\frac{\d}{\d r}\log(f(re^{\I\phi}))=\frac{r^2 + r (\rho - 2) \cos (\phi) + 1 - \rho}{r \left(r^2 - 2 r \cos (\phi) + 1 \right)}>0$ for such $r$ because the denominator is at least $r(r - 1)^2$ while the numerator is at least $r^2 + r (\rho - 2) + 1 - \rho=(r-1)(r-1+\rho)$.
Since $f(0)=0$ and $f((1-\rho)e^{\I \phi})\geq f(1-\rho)=\fr$, we deduce that for $0<|z|<\fr$ there is a unique $r=r(\phi)\in(0,1-\rho)$ so that $f(r e^{\I\phi})=|z|$.
Moreover, the monotonicity extends to all $r>0$ such that $\Re(re^{\I\phi})<1-\rho$: for $r\geq1-\rho$ with $r\cos(\phi)<1-\rho$ the numerator above is greater than $r^2-(2-\rho)(1-\rho)+1-\rho=r^2-(1-\rho)^2\geq0$. Hence $f(re^{\I\phi})\geq f((1-\rho)e^{\I\phi})\geq\fr>|z|$ for such $r$, so $r(\phi)e^{\I\phi}$ is the only point of $\Sigma_z$ on this ray with real part smaller than $1-\rho$.
The mapping $\phi\longmapsto r(\phi)$ is continuous, so we deduce that $\Sigma_z^-$ is a simple, closed curve, and that it contains the origin.

By symmetry under $w \longmapsto 1-w$ and $\rho \longmapsto 1-\rho$, an identical argument shows that $\Sigma_z^+$ defines another simple, closed curve, now containing $1$.
That $\Sigma_z=\Sigma_z^-\cup\Sigma_z^+$ now follows from the condition $|z|<\fr$ because, as shown by a simple computation, $f(w)\geq\fr$ for $\Re(w)=1-\rho$.
The curve $\Sigma_z$ clearly shrinks to $\{0,1\}$ as $z\to0$.
\end{proof}

The proof of Prop.~\ref{prop:bethe-geometry}\ref{it:bethe-geometry-2} is based on the following result, which will also be used in the proof of Lem.~\ref{lem:q-limit}.

\begin{lem}\label{lem:bethe-contours}
  Let $\psi^\pm_\rho$ be as in Prop.~\ref{prop:bethe-geometry}\ref{it:bethe-geometry-2}.
  For $0< |z| < \fr$, $\Sigma_z^-$ lies strictly inside the sector $\{1-\rho + r e^{\I \phi}: \phi \in [\pi-\psi^-_\rho, \pi+\psi^-_\rho], r \geq 0\}$ and $\Sigma_z^+$ lies strictly inside the sector $\{1-\rho + r e^{\I \phi}: \phi \in [-\psi^+_\rho, \psi^+_\rho], r \geq 0\}$.
\end{lem}

\begin{proof}
To show that $\Sigma_z^-$ lies inside the claimed sector, it is sufficient, by symmetry, to prove it only for the upper half of $\Sigma_z^-$. 
Let $\tilde w = 1-\rho + \tilde r e^{\I(\pi-\psi^-_\rho)}$, with $\tilde r > 0$, be a point on the upper boundary  of the sector. 
Our claim will follow if we show that $f(\tilde w) > f(1-\rho)$, with $f$ as in the previous proof, because this implies $|z| < \fr = f(1-\rho) < f(\tilde w)$ (so that, by Prop.~\ref{prop:bethe-geometry}\ref{it:bethe-geometry-1}, the upper half of $\Sigma_z^-$ cannot cross the boundary of the sector).
To this end, take $w = 1-\rho + r e^{\I \phi}$ for a fixed $\phi \in (\frac{\pi}{2}, \pi]$ and $r > 0$, and write $c=-\cos\phi \in (0,1]$.
Then
\begin{equation}\label{eq:09382}
    F(r) \coloneqq f(w) = A(r)^{(1-\rho)/2} B(r)^{\rho / 2}
\end{equation}
with $A(r)=(1-\rho)^2+r^2-2(1-\rho)cr$ and $B(r)=\rho^2+r^2+2\rho cr$.
We have
\[
F'(r) = \frac{r P(r)}{A(r)B(r)}F(r),
\]
where $P(r)=r^2-(1-2\rho)cr +\rho(1-\rho)(1-2c^2)$. Since $A$, $B$ and $F$ are positive, the sign of $F'$ coincides with the sign of $P$.
The point $\tilde w$ corresponds to the choices $r=\tilde r$ and $\phi=\pi-\psi^-_\rho$, for which $c=\cos(\psi^-_\rho)$. 
In this case, if $\rho\geq\frac12$, then $c=1/\sqrt2$ and $P(r)=r^2+(2\rho-1)cr>0$ for $r>0$, while if $\rho<\frac12$ then $c=\frac{2\sqrt{\rho(1-\rho)}}{\sqrt{1+4\rho(1-\rho)}}$, and one checks then that $P(r)=\big(r-\frac{(1-2\rho)c}{2}\big)^2\geq0$, vanishing only at $r=\frac{(1-2\rho)c}{2}$. 
In either case, we have that $F$ is strictly increasing, and hence that $\frac{f(\tilde w)}{f(1-\rho)} = \frac{F(\tilde r)}{F(0)} > 1$, as desired.

The result for the contour $\Sigma_z^+$ follows by the symmetry $w \longmapsto 1-w$ and $\rho \longmapsto 1-\rho$.
\end{proof}

\begin{proof}[Proof of Lem.~\ref{lem:q-limit}]
Using \eqref{eq:z-rescaling} and recalling \eqref{eq:fr} we write 
\begin{equation}
\fq_{z}(w) = w^{L-N} (w - 1)^N - (-1)^N \fr^L \fz = (-1)^N \fr^L \left( \left(\tfrac{w}{1-\rho}\right)^{L-N} \left(\tfrac{1 - w}{\rho}\right)^N - \fz \right),\label{eq:341}
\end{equation}
so
\[\frac1{z^L}\fq_z(w)+1=\frac{1}{\fz}e^{g_\eps(w)},\qquad g_\eps(w) = (L-N) \log\!\big(\tfrac{w}{1-\rho}\big) + N \log\!\left(\tfrac{1-w}{\rho}\right).\]
The assumed bound on $v$ guarantees that the complex logarithms are analytic with respect to $v$. If $w = 1-\rho + \bgamma \eps^{1/2} v$, we have $g_\eps(v) = - \eps L v^2 + \bigoh(\eps^{3/2} L |v|^3)$ uniformly in $\eps$ and $v$ so that $\eps^{1/2} v$ lives in a compact set. 

To prove \eqref{eq:Bethe-poly-bad-bound}, we recall the definitions \eqref{eq:z-rescaling} and \eqref{eq:fr} and write 
\begin{equation}\label{eq:expression1}
|\fz| \left|\frac{1}{z^L} \fq_{0}(w)\right| = e^{Lh(\bgamma\eps^{1/2}v)}\qquad\uptext{with}\quad h(\zeta)=(1-\rho)\log\big|1+\tfrac{\zeta}{1-\rho}\big|+\rho\log\big|1-\tfrac{\zeta}{\rho}\big|.
\end{equation}
If $\bgamma\tts|\eps^{1/2}v| \geq 2$, then using $|1+\zeta|\geq|\zeta|-1$ we get $h(\bgamma\eps^{1/2}v)\geq(1-\rho)\log\!\big(\tfrac{1+\rho}{1-\rho}\big)+\rho\log\!\big(\tfrac{2-\rho}{\rho}\big)$, so
\[\Big|\frac{1}{z^L} \fq_{0}(w)\Big|\geq |\fz|^{-1}\big(\tfrac{1+\rho}{1-\rho}\big)^{(1-\rho)L}\big(\tfrac{2-\rho}{\rho}\big)^{\rho L}\geq |\fz|^{-1}e^{c_1L}\]
for some $c_1>0$.

In the case $\pm\Re v\geq0$ and $|\tsm\Re v|\leq\cot(\psi^\pm)\ts|\tsm\Im v|$, write $\bgamma\eps^{1/2}v=r\tts e^{\I\psi}$ with $r\geq0$, so that \eqref{eq:expression1} equals $e^{Lh(r\tts e^{\I\psi})}$.
Since $h(\zeta)=\log(f(1-\rho+\zeta)/\fr)$, with $f$ as above, the computation in the proof of Lem.~\ref{lem:bethe-contours} gives $\frac{\d}{\d r}h(re^{\I\psi})=\frac{r P(r)}{A(r)B(r)}$, with $A$, $B$ and $P$ as defined there with $c=-\cos\psi$.
The polynomial $P(r)$ is positive for all $r\geq0$ if $\pm\cos\psi\geq0$ and $|\tsm\cos\psi|<\cot(\psi^\pm_\rho)\,|\tsm\sin\psi|$: if $\psi^\pm_\rho=\frac{\pi}{4}$ then $\pm(1-2\rho)\geq0$, so the coefficient of $r$ is non-negative and the constant term is positive, while otherwise $\cot(\psi^\pm_\rho)=2\sqrt{\rho(1-\rho)}$ and the discriminant of $P$ is negative.
The assumption on $v$ means that $\pm\cos\psi\geq0$ and $|\tsm\cos\psi|\leq\cot(\psi^\pm)|\tsm\sin\psi|$ with $\psi^\pm\in(\psi^\pm_\rho,\frac{\pi}{2})$, so by continuity $P(r)$ is  bounded below by $c_2(1+r^2)$ for some $c_2>0$ depending only on $\rho$ and $\psi^\pm$.
On the other hand, $A(r)B(r)$ is bounded above by $(1+r)^4\leq2(1+r^2)(1+r)^2$.
We deduce that
\[\frac{\d}{\d r}h(re^{\I\psi})\geq\frac{c_2}{2}\tts\frac{r}{(1+r)^2},\]
and integrating we get $h(re^{\I\psi})\geq c_2'(r^2\wedge1)$.
Since $r=\bgamma\tts\eps^{1/2}|v|$, this shows that \eqref{eq:expression1} is bounded below by $e^{c_3L(\eps|v|^2\wedge1)}$ for some $c_3>0$, finishing the proof.
\end{proof}

The proof of Prop.~\ref{prop:bethe-geometry}\ref{it:bethe-geometry-2} uses the following bounds.

\begin{lem}\label{lem:bounds-bethe}
Let $\varrho_0 \in (0,1)$ and \eqref{eq:z-rescaling} hold with $|\fz| = \varrho_0$. For $w \in \fR_z$ and $v = \frac{w - 1 + \rho}{\bgamma \eps^{1/2}}$, we have
\begin{equation}\label{eq:bounds-bethe}
\tfrac{1}{2} \sqrt{- \log \varrho_0} \leq |v| \leq \bgamma^{-1}(2 + \fr - \rho)\eps^{-1/2}
\end{equation}
for all $\eps > 0$ sufficiently small. 
\end{lem}

\begin{proof}
The lower bound in \eqref{eq:bounds-bethe} follows from Lem.~\ref{lem:q-limit}: since $\fq_z(w)=0$ and $\eps L=1$, then for $|v|<\frac12\sqrt{-\log\varrho_0}$ the lemma gives $|\fz|=e^{-\Re(v^2)+\bigoh(\eps^{1/2})}$, so $\Re(v^2)=-\log\varrho_0+\bigoh(\eps^{1/2})$, which for small enough $\eps$ contradicts $\Re(v^2)\leq|v|^2<-\frac14\log\varrho_0$.

The upper bound in \eqref{eq:bounds-bethe} follows if we show that $|w| \leq |z| + 1$ for any $w \in \fR_{z}$. The latter is trivial if $|w| \leq 1$. For $|w| > 1$ we use $|w|^{L-N} |w-1|^N = |z|^{L}$, which gives $|z|^{L} \geq |w|^{L-N} (|w|-1)^N \geq (|w|-1)^L$, which yields $|w| \leq |z| + 1$ as required. 
\end{proof}

\begin{proof}[Proof of Prop.~\ref{prop:bethe-geometry}\ref{it:bethe-geometry-2}]
The points in \eqref{eq:bold-sigma} lie on the two branches of the hyperbola $\{v\in\cc:\Re(v^2)=-\log\varrho_0\}$, which are strictly convex, intersect the real line at unique points satisfying \eqref{eq:limit-Bethe-real} and are respectively to the left/right of the curves $\{r e^{3 \pi \I / 4}: r \geq 0\} \cup \{r e^{-3 \pi \I / 4}: r \geq 0\}$ and $\{r e^{\pi \I / 4}: r \geq 0\} \cup \{r e^{- \pi \I / 4}: r \geq 0\}$. Combining it with Lem.~\ref{lem:q-limit} (which, as in the previous proof, shows that for $w\in\fR_z$ and $v = \frac{w - 1 + \rho}{\bgamma \eps^{1/2}}$ in a bounded set one has $\Re(v^2)=-\log\varrho_0+\bigoh(\eps^{1/2})$) and Lem.~\ref{lem:bethe-contours}, this gives the second part of the proposition, where the upper bound on $\delta_0$ follows from \eqref{eq:bounds-bethe}.
\end{proof}

For the proof of Prop.~\ref{prop:bethe-geometry}\ref{it:bethe-geometry-3} we will use closed contours which lie inside $\Sigma_z^\pm$ and pass close to the point $1-\rho$.

\begin{lem}\label{lem:geometry-of-r-star}
For $\psi \in (\frac{3\pi}{4}, \pi)$ and $\theta>1$ there are $\lambda_0>0$ and $\eta_0 \in (0,1)$ such that the following holds for $|z| = \fr (1-\eta)$ with $\eta \in (0,\eta_0)$, any $\lambda\in(0,\lambda_0]$ and any $\delta \in [\theta\tts\bgamma \eta^{1/2}, \lambda_0]$.
Let $w_+=1-\rho-\delta+\lambda e^{\I\psi}$ and let $z'$ be such that $|z'|=|w_+|^{1-\rho}|w_+-1|^\rho$.
Then $|z'|<|z|$, and the contour 
\begin{multline}\label{eq:level-contour-minus}
\{1-\rho - \delta + r e^{\I \psi} : r \in [0, \lambda] \} \cup \{1-\rho - \delta + r e^{\I (2\pi - \psi)} : r \in [0, \lambda] \} \\
\cup \{w\in\Sigma_{z'}^- : \arg w \in [\arg w_+, 2\pi - \arg w_+] \}
\end{multline}
(with $\arg w\in[0,2\pi)$) is a simple closed curve which encloses $0$ and lies strictly inside the contour $\Sigma_z^-$. Moreover,
\begin{equation}\label{eq:inner-margin}
|w|^{1-\rho}|w-1|^\rho\leq|z|\tts e^{-\frac12(\theta^2-1)\eta}
\end{equation}
for all $w$ in this contour.

\noindent For $\psi \in (0, \frac{\pi}{4})$ and $\theta>1$ the same holds for the image under $w \longmapsto 1-w$ of the contour \eqref{eq:level-contour-minus} defined with $1-\rho$ and $\pi-\psi$ in place of $\rho$ and $\psi$, which encloses $1$, lies strictly inside the contour $\Sigma_z^+$, and satisfies \eqref{eq:inner-margin}.
\end{lem}

\begin{proof}
Consider first the case $\psi \in (\frac{3\pi}{4}, \pi)$.
By symmetry it is sufficient to consider the upper half of the contour.
As in the proof of Prop.~\ref{prop:bethe-geometry}\ref{it:bethe-geometry-1}, let $f(w) = |w|^{1-\rho} |w-1|^\rho$.
Using $\log(1+x)=x-\frac{x^2}{2}+\CO(x^3)$ we get, for $w=1-\rho+s$,
\begin{equation}\label{eq:f-near-tip}
\log\frac{f(w)}{\fr} = (1-\rho) \Re\log\!\Big(1+\frac{s}{1-\rho}\Big) + \rho\tts \Re\log\!\Big(1-\frac{s}{\rho}\Big) = -\frac{\Re(s^2)}{2\rho(1-\rho)}+\CO(|s|^3).
\end{equation}
The points in the linear part of the upper half of the contour are of the form $w=1-\rho+s$ with $s=-\delta+re^{\I\psi}$, $r\in[0,\lambda]$, for which $\Re(s^2)=\delta^2+2\delta r\tts|\tsm\cos\psi|+r^2\cos(2\psi)\geq\max\{\delta^2,\cos(2\psi)|s|^2\}$.
Using this in \eqref{eq:f-near-tip} together with $|s|\leq\delta+\lambda\leq2\lambda_0$ we get
\[\log\frac{f(w)}{\fr}\leq-\frac{\Re(s^2)}{2\rho(1-\rho)}\big(1-C\lambda_0\big)\leq-\theta^2(1-C\lambda_0)\tts\eta\]
for some $C>0$ depending only on $\rho$ and $\psi$ and for small enough $\lambda_0$, and where in the second inequality we used $\Re(s^2)\geq\delta^2\geq\theta^2\bgamma^2\eta$ and $\bgamma^2=2\rho(1-\rho)$.
Since $\log\frac{|z|}{\fr}=\log(1-\eta)\geq-\eta-\eta^2$ for $\eta\leq\frac12$, taking $\lambda_0$ and $\eta_0$ small enough (depending on $\rho$, $\psi$ and $\theta$) we deduce that \eqref{eq:inner-margin} holds for all $w$ in the linear part of the contour.
In particular $|z'|=f(w_+)<|z|$, and since $f(w)=|z'|$ for $w\in\Sigma^-_{z'}$, \eqref{eq:inner-margin} holds on the whole contour.

Next, \eqref{eq:inner-margin} implies that $f(w)<|z|$ for $w$ along the contour, and we also have $\Re(w)<1-\rho$ for such $w$ (thanks to $\cos\psi<0$ on the linear part, and by the definition of $\Sigma^-_{z'}$ in the remaining part).
Now in the proof of Prop.~\ref{prop:bethe-geometry}\ref{it:bethe-geometry-1} we showed that, for each $\phi$, the mapping $r\longmapsto f(r\tts e^{\I\phi})$ is strictly increasing for $r>0$ such that $\Re(r\tts e^{\I\phi})<1-\rho$.
Since $f$ equals $|z|$ on $\Sigma^-_z$, the fact that $f(w)<|z|$ and $\Re(w)<1-\rho$ for $w$ along the contour implies that each such $w$ is closer to the origin than the point in $\Sigma^-_z$ lying on the same ray, so the contour is contained strictly inside $\Sigma_z^-$.

Finally, to check that the contour is a simple closed curve enclosing $0$, we will show that each ray going out of the origin intersects it exactly once.
Since $|z'|<|z|<\fr$, the proof of Prop.~\ref{prop:bethe-geometry}\ref{it:bethe-geometry-1} shows that $\Sigma^-_{z'}=\{r(\phi)e^{\I\phi}:\phi\in[0,2\pi)\}$ for a continuous function $r(\phi)\in(0,1-\rho)$, and that the points $w_+$ and $\bar w_+$ (at which $f$ equals $|z'|$ and which have real part smaller than $1-\rho$) lie on this curve.
The current contour joins these two points through the part of that curve with $\phi\in[\arg w_+,2\pi-\arg w_+]$.
On the other hand, the points in the segment going from $1-\rho-\delta>0$ to $w_+$ are of the form $w=1-\rho-\delta+re^{\I\psi}$ with $r\in[0,\lambda]$, for which $\frac{\d}{\d r}\arg w=\frac{(1-\rho-\delta)\sin\psi}{|w|^2}>0$, so along this segment the argument increases from $0$ to $\arg w_+\in(0,\pi)$.
By symmetry, along the segment going from $\bar w_+$ to $1-\rho-\delta$ the argument increases from $2\pi-\arg w_+$ to $2\pi$.
Hence the contour is of the form $\{R(\phi)e^{\I\phi}:\phi\in[0,2\pi)\}$ for a continuous function $R(\phi)>0$, which means that it is a simple closed curve which encloses $0$.

The second part of the statement follows from the first one, applied with $1-\rho$ and $\pi-\psi$ in place of $\rho$ and $\psi$, by the symmetry $w \longmapsto 1-w$ and $\rho \longmapsto 1-\rho$, which maps $\Sigma_z^-$ to $\Sigma_z^+$ and preserves \eqref{eq:inner-margin}.
\end{proof}

\begin{proof}[Proof of Prop.~\ref{prop:bethe-geometry}\ref{it:bethe-geometry-3}]
Since \eqref{eq:z-rescaling} holds with $|\fz| = \varrho_0$, we have $|z| = \fr (1-\eta)$ with $\eta = 1 - \varrho_0^{1/L} = - L^{-1} \log \varrho_0 + \CO(L^{-2}) \searrow 0$ as $L \to \infty$. It means that $\eps^{-1/2}\eta^{1/2} \longrightarrow \sqrt{-\log \varrho_0}$.
Fix $\theta\in\big(1,\delta/\sqrt{-\log \varrho_0}\big)$, so that $\bgamma\eps^{1/2}\delta\geq\theta\tts\bgamma\eta^{1/2}$ for all $\eps$ small enough.
By Lem.~\ref{lem:geometry-of-r-star}, applied with this $\theta$, with $\pi-\psi$ in place of $\psi$, with $\bgamma\eps^{1/2}\delta$ in place of $\delta$ and with $\lambda=\bgamma\Lambda$, for any $\psi \in (0, \frac{\pi}{4})$ and any $\Lambda\in(0,\Lambda_0]$, where $\Lambda_0=\bgamma^{-1}\lambda_0$, the contour \eqref{eq:level-contour-minus} is well defined, encloses $0$ and lies strictly inside the contour $\Sigma_z^-$ for all $\eps$ small enough.
The curve $\eps^{-1/2}\,\mathcal S^-_\inlab(\psi,\Lambda,\eps^{1/2}\delta)$ is its image under $w\longmapsto\frac{w - 1 + \rho}{\bgamma \eps^{1/2}}$ (note that the part of $\Sigma^-_{z'}$ which appears in \eqref{eq:level-contour-minus} crosses the negative real axis). We note that we have rescaled $\delta$ by $\bgamma^{-1} \eps^{-1/2}$.

An analogous statement about the curve $\eps^{-1/2}\,\mathcal S^+_\inlab(\psi,\Lambda,\eps^{1/2}\delta)$ follows similarly from the last part of Lem.~\ref{lem:geometry-of-r-star}.
\end{proof}

\subsection{Steep descent contours}

We say that a simple, non-closed contour $\Gamma$ is a \emph{steep descent contour} for a function $f$ with maxima at the endpoints $v_1,v_2\in\Gamma$ if $\Re f(v)$ is strictly decreasing as $v$ moves along $\Gamma$ from either endpoint $v_1$ or $v_2$ toward some point $v_\circ\in\Gamma$. 
In this section, we prove that the contours defined in the proof of Prop.~\ref{prop:limits-of-kernel} are steep descent contours for the function $f_3$ given in \eqref{eq:f3-def}. All the contours $\Gamma$ defined in that proof are symmetric with respect to the real axis, and the real part of the function will decay when we go along the upper and lower parts of $\Gamma$.
The three lemmas which follow explain how the parameters in the definitions \eqref{eq:Gamma-contours}, \eqref{eq:Gamma-in-contours} and \eqref{eq:Gamma-near-far-contours} should be chosen. 

\begin{lem}\label{lem:steep-1}
Let $\delta_{\outlab}> 0$ be fixed. For any $\psi^-_{\outlab}$ satisfying \eqref{eq:psi-bound}, there is $\Lambda^*_{\outlab} > 0$ such that for any $\Lambda_{\outlab} \geq \Lambda^*_{\outlab}$ the following hold:
\begin{enumerate}[label=\uptext{(\roman*)}]
\item The contour $\Gamma^-_{\outlab,\farlab}$, defined in \eqref{eq:Gamma-near-far-contours-2}, is a steep descent contour for the function $f_3(\eps^{1/2} \ts\cdot)$, with maxima at the rightmost points of the contour, if $\ep$ is small enough.
\item There are constants $c,C>0$ such that, for small enough $\ep$,
\begin{equation}\label{eq:f3-rate}
\ep^{-3/2}\Re(f_3(\ep^{1/2}v^-)-f_3(0))\leq C-c\tts|v^-|^3\qquad\uptext{for all }v^-\in\Gamma^-_\outlab.
\end{equation}
\end{enumerate}
\end{lem}

\begin{proof}
We write $s=\bgamma\ep^{1/2}v^-$ and regard $f_3$ as a function of $s$.
From \eqref{eq:f3-def} and the parameter choices \eqref{eq:parameters} we have
\begin{equation}\label{eq:f3-prime}
\tfrac{\d}{\d s}f_3(s)=\nu-\nu\tfrac{(1-\rho)^2}{1-\rho+s}-\nu\tfrac{\rho^2}{\rho-s}=-\nu\tfrac{s^2}{(1-\rho+s)(\rho-s)}.
\end{equation}

We begin with (i).
We need to show that $\Re f_3(\eps^{1/2} \ts\cdot)$ is strictly decreasing as we move from the rightmost point of $\Gamma^-_{\outlab, \farlab}$ to the very left point of the contour along its upper or lower part.
We will show the decay only along the upper part of the contour, since by symmetry the same result will hold for the lower part. 

We first prove the decay along the linear part of $\Gamma^-_{\outlab,\farlab}$, for any given $\Lambda_\outlab>0$ and small enough $\ep$. 
Next we show that there is a $\Lambda^*_\outlab>0$, independent of $\ep$, such that for any $\Lambda_\outlab\ge\Lambda^*_\outlab$ the monotonicity extends to the circular part for small enough $\ep$.

\vskip3pt
\noindent\underline{\it Decay along the linear part}.\enspace 
A point $v^-$ in this part of the contour has the form $v^- = -\delta_{\outlab} + r e^{(\pi - \psi^-_{\outlab}) \I}$ with $r \in [\ep^{-\kappa}, \Lambda_{\outlab}\ep^{-1/2}]$.
Let $d_\eps = \bgamma\tts \ep^{1/2}$, $a_\eps = 1 - \rho - \delta_{\outlab} d_\eps$ and $b_\eps = 1-a_\eps$. Using \eqref{eq:f3-prime} with $s=d_\ep v^-=-(d_\ep\delta_\outlab+d_\ep re^{-\I\psi^-_\outlab})$, for which $1-\rho+s=a_\ep-d_\ep re^{-\I\psi^-_\outlab}$ and $\rho-s=b_\ep+d_\ep re^{-\I\psi^-_\outlab}$, we compute
\begin{equation}
\tfrac{\d}{\d r}\Re f_3(\ep^{1/2}v^-) = \nu d_\ep\Re\Big(\tfrac{e^{-\I\psi^-_\outlab}s^2}{(1-\rho+s)(\rho-s)}\Big) = \tfrac{d_\eps g_\eps(d_\eps r)}{|1-\rho+s|^2|\rho-s|^2},
\end{equation}
where the polynomial $g_\eps(r)$ is 
\begin{equation}\label{eq:f3-proof-1}
    g_\eps(r) = \nu \Re\!\big(e^{-\I\psi^-_{\outlab}}(d_\ep\delta_\outlab+re^{-\I\psi^-_\outlab})^2(a_\ep-re^{\I\psi^-_\outlab})(b_\ep+re^{\I\psi^-_\outlab})\big).
\end{equation}
In order to show that $\tfrac{\d}{\d r}\Re f_3(\ep^{1/2}v^-) < 0$, we need to show that $g_\eps(d_\eps r) < 0$ for $r \in [\ep^{-\kappa}, \Lambda_{\outlab}\ep^{-1/2}]$. Rescaling, this is the same as showing that 
\begin{equation}\label{eq:093763}
    g_\eps(r) < 0\qquad\uptext{for }r \in [\bgamma \ep^{1/2-\kappa}, \bgamma \Lambda_{\outlab}]
\end{equation}
and for small enough $\ep>0$. 

The bound will follow, for all sufficiently small $\eps >0$, if we show that there exist $\eps_0, r_0 > 0$ such that
\begin{equation}\label{eq:bound-g1}
g_\eps(r) < 0  \qquad\uptext{for all } r \in [\bgamma \ep^{1/2-\kappa}, r_0),\; \eps \in (0, \eps_0)
\end{equation}
and that there is an $\eta>0$ so that
\begin{equation}\label{eq:bound-g2}
g(r) \coloneqq \lim_{\eps \to 0} g_\eps(r) \leq -\eta r^2 \qquad \text{uniformly on } \quad r \in [0, \bgamma \Lambda_{\outlab}].
\end{equation}
Indeed, \eqref{eq:bound-g1} yields \eqref{eq:093763} on $[\bgamma \ep^{1/2-\kappa}, r_0)$, while on $[r_0, \bgamma\Lambda_\outlab]$, the uniform convergence in \eqref{eq:bound-g2} ensures that $g_\ep(r) \leq -\frac12\eta r_0^2<0$ for sufficiently small $\eps$. 

To prove \eqref{eq:bound-g1}, it is enough to show that
\begin{equation}\label{eq:bound-g3}
g_\eps(0) \leq c\tts\eps, \qquad g_\eps'(0) \leq 0, \qquad g_\eps''(0) \leq -\zeta \qqand \sup_{r\in[0,1]}|g_\eps'''(r)|\leq c
\end{equation}
for all $\eps\in(0,\eps_0)$ and some $\eps_0, c, \zeta > 0$. 
We have 
\begin{equation}
g_\eps(0) = \nu\cos(\psi^-_{\outlab})a_\eps b_\eps\delta_{\outlab}^2\bgamma^2\eps, \qquad
g_\eps'(0) = 2\nu\rho(1-\rho)\cos(2\psi^-_\outlab)\tts\delta_{\outlab} \bgamma\tts \ep^{1/2} + \CO(\eps).\label{eq:98332}
\end{equation}
We have $\cos(\psi^-_{\outlab}) \in (0, \frac{\sqrt 2}{2})$ for $\psi^-_{\outlab} \in (\frac{\pi}{4}, \frac{\pi}{2})$ and the preceding formulas yield the first two bounds in \eqref{eq:bound-g3} for all $\eps$ sufficiently small.
The third bound in \eqref{eq:bound-g3} follows from 
\[
\lim_{\eps \to 0}g_\eps''(0) = - 2 \nu\cos(\psi^-_{\outlab}) \rho(1-\rho) (3 - 4\cos^2(\psi^-_{\outlab})) < 0,
\]
while the fourth one follows similarly.

Next we prove \eqref{eq:bound-g2}. We have $g_\eps(r) \longrightarrow g(r)$, with $g$ given by \eqref{eq:f3-proof-1} with $d_\eps$, $a_\eps$ and $b_\eps$ replaced by $0$, $1-\rho$ and $\rho$, 
and the convergence is clearly uniform in $r \in [0, \bgamma \Lambda_{\outlab}]$.
Expanding the product, and using $\cos(3\psi)=-\cos(\psi)(3-4\cos^2(\psi))$, we get
\begin{align}\label{eq:expression-for-psi}
g(r) = - r^2 \nu\cos(\psi^-_{\outlab}) \big( \rho(1-\rho) \big(3 - 4\cos^2(\psi^-_{\outlab})\big) + (2\rho-1)\tfrac{\cos(2\psi^-_{\outlab})}{\cos(\psi^-_{\outlab})} r + r^2\big).
\end{align}
If $\rho\leq\frac12$, then the coefficient of $r$ in the expression in the parentheses is non-negative (because $\cos(2\psi^-_{\outlab})<0$), so this expression is bounded below by $\rho(1-\rho) \big(3 - 4\cos^2(\psi^-_{\outlab})\big)>0$ for all $r\geq0$, which proves \eqref{eq:bound-g2} in this case.
If $\rho>\frac12$, the expression in the parentheses equals 
\begin{align}
\big(r + (\rho-\tfrac{1}{2})\tfrac{\cos(2\psi^-_{\outlab})}{\cos(\psi^-_{\outlab})} \big)^2 + \rho(1-\rho) (3 - 4\cos^2(\psi^-_{\outlab})) - \big((\rho-\tfrac{1}{2})\tfrac{\cos(2\psi^-_{\outlab})}{\cos(\psi^-_{\outlab})}\big)^2.
\end{align}
The first term is non-negative, so it is enough to estimate the difference of the last two.
Using $\cos(2\psi^-_{\outlab})=2\cos(\psi^-_{\outlab})^2-1$ and letting  $x = \cos^2(\psi^-_{\outlab}) \in (0,\frac{1}{2})$, this  difference can be written as $- \frac{1}{x} (x^2 - (1 - \rho + \rho^2) x + (\rho - \frac{1}{2})^2)$, which is positive if 
\[x\in\Big(\tfrac12(1-\rho+\rho^2-\sqrt{\rho(1-\rho^2)(2-\rho)}),\tfrac12(1-\rho+\rho^2+\sqrt{\rho(1-\rho^2)(2-\rho)})\Big).\]
The right endpoint of this interval is larger than $\frac{1}{2}$ for $\rho\in(0,1)$, so $x$ is in this interval for any angle $\psi^-_{\outlab}$ satisfying \eqref{eq:psi-bound} (recall that $\rho>\frac12$ here), proving \eqref{eq:bound-g2}.

\vskip3pt
\noindent\underline{\it Decay along the circular part}.\enspace 
Now we consider the upper circular part of the contour $\Gamma^-_{\outlab}$. 
Points in this contour are of the form $v^-=-\delta_{\outlab}-\eps^{-1/2}a^-_\outlab+\eps^{-1/2}R^-_\outlab\,e^{\I\phi}$ with $\phi\in(\tfrac{\pi}{2},\pi)$ and with $a^-_\outlab=\Lambda_{\outlab}\cos\psi^-_{\outlab}$ and $R^-_\outlab=\Lambda_{\outlab}\sin\psi^-_{\outlab}$.
Let $A_\eps = 1-\rho - \bgamma \delta_{\outlab} \ep^{1/2} - \bgamma a^-_{\outlab}$, $B_\eps = 1 - A_\eps$, and $D = \bgamma R^-_{\outlab}$.
Using \eqref{eq:f3-def} and differentiating with respect to $\phi$ yields  
\begin{align}
\tfrac{\d}{\d \phi} \Re f_3(\ep^{1/2}v^-) &= - \sin \phi\, D \big( \nu + \tfrac{((1 - \rho)\alpha-\beta) A_\eps}{A_\eps^2 + D^2  + 2 A_\eps D \cos\phi} - \tfrac{\alpha \rho B_\eps}{B_\eps^2 + D^2 - 2 B_\eps D \cos\phi}\big) \\
&= - \sin \phi\, D \tfrac{G_\eps(\cos \phi)}{(A_\eps^2 + D^2  + 2 A_\eps D \cos\phi)(B_\eps^2 + D^2 - 2 B_\eps D \cos\phi)}, \label{eq:f3-proof-2}
\end{align}
with 
\begin{align}\label{eq:f3-proof-3}
G_\eps(x) &= \nu (A_\eps^2 + D^2 + 2 A_\eps D x)(B_\eps^2 + D^2 - 2 B_\eps D x) \\
&\qquad + ((1 - \rho)\alpha-\beta) A_\eps (B_\eps^2 + D^2 - 2 B_\eps D x) - \alpha \rho B_\eps (A_\eps^2 + D^2 + 2 A_\eps D x).
\end{align}
We need to show that $\tfrac{\d}{\d \phi} \Re f_3(\ep^{1/2}v^-) < 0$ for $\phi \in (\tfrac{\pi}{2}, \pi)$, which will follow if we show that for small enough $\ep_1>0$ there is an $\eta>0$ so that $G_\eps(x) \geq \eta$ for $x \in (-1, 0)$ and $\ep\in(0,\ep_1)$.

Taking $\eps\to 0$ and using $A_\eps \longrightarrow A \coloneq 1-\rho - \bgamma a^-_{\outlab}$ and writing $B=1-A$, we have 
$G_\eps(x) \longrightarrow G(x)$ uniformly in $x \in [-1,0]$, where $G$ is given by \eqref{eq:f3-proof-3} with $A_\eps$ and $B_\eps$ replaced by $A$ and $B$.
The desired bound $G_\eps(x) \geq \eta$ will then hold for all $\eps\in(0,\ep_1)$ and sufficiently small $\ep_1$ if we prove that $G(x) \geq 2\eta$ for all $x \in [-1,0]$. To this end, note that $A/D \longrightarrow -\cot \psi^-_{\outlab}$ and $B/D \longrightarrow \cot \psi^-_{\outlab}$ as $\Lambda_{\outlab} \to \infty$, so writing $Z=\cot \psi^-_{\outlab}$, which is in $(0,1)$ for $\psi^-_\outlab\in(\frac{\pi}{4}, \frac{\pi}{2})$, we have
\begin{equation}
D^{-4}G(x) \longrightarrow G_0(x) \coloneqq \nu (1+Z^2-2Zx)^2
\end{equation}
as $\Lambda_{\outlab} \to \infty$, uniformly in $x\in[-1,0]$. 
Since $1+Z^2-2Zx\ge1$ for $x\in[-1,0]$, we have $G_0(x)\ge\nu$ there, and then $G(x)\ge\tfrac12\nu D^4$ for all $x\in[-1,0]$ if $\Lambda_{\outlab}$ is large enough. 
Setting $\eta=\tfrac14\nu D^4$ we get $G_\eps(x)\ge\eta$ on $[-1,0]$ for sufficiently small $\eps$.

Now we turn to (ii).
By \eqref{eq:f3-prime}, there is an $s_0\in(0,\bgamma\Lambda_\outlab)$ such that, for $|s|\leq s_0$,
\begin{equation}\label{eq:f3-local}
    f_3(s)-f_3(0)=-\tfrac{\nu}{3\rho(1-\rho)}\tts s^3+\CO(|s|^4).
\end{equation}
The points of the linear parts of $\Gamma^-_\outlab$ are of the form $s=-(d_\ep\delta_\outlab+re^{\mp\I\psi^-_\outlab})$ with $r\in[0,\bgamma\Lambda_\outlab]$ and $d_\ep$ as above, for which
\begin{align}
\Re s^3&=-d_\ep^3\delta_\outlab^3-3d_\ep^2\delta_\outlab^2r\cos\psi^-_\outlab-3d_\ep\delta_\outlab r^2\cos(2\psi^-_\outlab)-r^3\cos(3\psi^-_\outlab)\\
&\geq\tfrac12|\tsm\cos(3\psi^-_\outlab)|\tts r^3-Cd_\ep^3\delta_\outlab^3
\end{align}
for some $C>0$, because $\cos(3\psi^-_\outlab)<0$.
Using this in \eqref{eq:f3-local}, we deduce that
\begin{equation}\label{eq:f3-local-bd}
    \Re(f_3(s)-f_3(0))\leq-c|s|^3+Cd_\ep^3
\end{equation}
for some $c,C>0$ and for $|s|\leq s_0$ with some possibly smaller $s_0$.
Plugging in $s=\bgamma\ep^{1/2}v^-$ in this bound, and since $d_\ep^3=\CO(\ep^{3/2})$, this gives \eqref{eq:f3-rate} for $|v^-|\leq s_0\bgamma^{-1}\ep^{-1/2}$.

For the remaining points of $\Gamma^-_\outlab$, the bound can now be derived from (i).
Indeed, for small $\ep$ these points lie in $\Gamma^-_{\outlab,\farlab}$, so (i) and \eqref{eq:f3-local-bd} give $\Re(f_3(s)-f_3(0))\leq-cs_0^3+Cd_\ep^3\leq-\tfrac12cs_0^3$ for points $s$ corresponding to that part of the contour.
This gives \eqref{eq:f3-rate} for $|v^-|>s_0\bgamma^{-1}\ep^{-1/2}$, since $|v^-|\leq C'\ep^{-1/2}$ for all $v^-\in\Gamma^-_\outlab$, for some $C'>0$ depending only on $\delta_\outlab$ and $\Lambda_\outlab$, which gives $\ep^{-3/2}\geq (|v^-|/C')^3$.
\end{proof}

\begin{lem}\label{lem:steep-3}
For any $\psi_{\inlab}$ satisfying \eqref{eq:psi-small-bound}, any $\delta_{\inlab} > \sqrt{-\log\varrho_0}$ and any $\Lambda_{\inlab}\in(0,\Lambda_0]$, with $\Lambda_0$ as in Prop.~\ref{prop:bethe-geometry}\ref{it:bethe-geometry-3} (for $\psi=\psi_\inlab$ and $\delta=\delta_\inlab$), the following hold:
\begin{enumerate}[label=\uptext{(\roman*)}]
\item The contour $\Gamma^-_{\inlab, \farlab}$, defined in \eqref{eq:Gamma-near-far-contours-2}, is a steep descent contour for the function $f_3(\eps^{1/2}\ts\cdot)$
with a maximum at the rightmost points, if $\ep$ is small enough.
\item The bound \eqref{eq:f3-rate} holds for all $v^-\in\Gamma^-_\inlab$, for some constants $c,C>0$ which do not depend on $\ep$.
\end{enumerate}
\end{lem}

\begin{proof}
Part (ii) follows from the same argument as in the previous lemma (using now (i) of the current lemma).
For (i), and as in the previous lemma, it is sufficient to establish decay along the upper part of the contour. We will consider the linear part and the remaining part separately. 

\noindent\underline{\it Decay along the linear part}.\enspace 
The proof of decay along the linear part of the contour is the same as that of Lem.~\ref{lem:steep-1}, and we only need to explain the points affected by the fact that the angle is now $\psi_{\inlab} \in (\frac{\pi}{6}, \frac{\pi}{4})$. The proof is independent of the values of $\delta_{\outlab}$ and $\Lambda_{\outlab}$ in Lem.~\ref{lem:steep-1}, and the value of the angle affects only the proofs of \eqref{eq:bound-g2} and \eqref{eq:bound-g3}.

To prove \eqref{eq:bound-g2}, we need to show that the factor in parentheses in \eqref{eq:expression-for-psi}, written now with the angle $\psi_{\inlab}$, is positive for all $r \in [0, \bgamma \Lambda_{\inlab}]$.
Explicitly, we need to prove that
\begin{equation}\label{eq:f-small-contour}
p(r) = c_0 + c_1 r + r^2 > 0 \qquad \text{for } r \in [0, \bgamma \Lambda_{\inlab}],
\end{equation}
where $c_0 = \rho(1-\rho)(3 - 4\cos^2(\psi_{\inlab}))$ and $c_1 = (2\rho-1)\tfrac{\cos(2\psi_{\inlab})}{\cos(\psi_{\inlab})}$.
We will show that, under \eqref{eq:psi-small-bound}, \eqref{eq:f-small-contour} holds in fact for all $r \geq 0$, so the decay along this part of the contour holds for any choice of $\Lambda_{\inlab}$.

Since $\psi_{\inlab} \in (\frac{\pi}{6}, \frac{\pi}{4})$ we have $p(0) = c_0 > 0$. If $\rho\geq\frac12$, then $c_1\geq0$ and \eqref{eq:f-small-contour} holds for all $r \geq 0$. If $\rho \in (0,\frac{1}{2})$, then the minimum of $p$ over $r\geq 0$ is attained at $r_*=-\frac{c_1}{2} =\frac{(1-2\rho)\cos(2\psi_{\inlab})}{2\cos\psi_{\inlab}}>0$.
Repeating the analysis of the previous proof, we deduce that $p(r_*)>0$, and hence that \eqref{eq:f-small-contour} holds for all $r \geq 0$.

The proof of \eqref{eq:bound-g3} follows in the same way as written in the proof of Lem.~\ref{lem:steep-1}, with the only difference that now we only have $g_\eps'(0)\leq c\eps^{1/2}$ for some $c>0$ in \eqref{eq:bound-g3} (because $\cos^2 \psi_\inlab \in (\frac{1}{2}, \frac{3}{4})$), but it is easy to see that this still yields the desired conclusion.

\vskip3pt
\noindent\underline{\it Decay along the remaining part}.\enspace 
Points in this part of the contour are of the form $v^- = \frac{w-1+\rho}{\bgamma\ep^{1/2}}$ with $w=r(\phi)e^{\I\phi}\in\Sigma^-_{z'}$ and $\phi\in[\arg w_+,\pi]$, where $w_+=1-\rho-\bgamma\ep^{1/2}\delta_\inlab-\bgamma\Lambda_\inlab e^{-\I\psi_\inlab}$ is the point corresponding to the upper endpoint of the linear part, $z'$ is such that $|z'|=|w_+|^{1-\rho}|w_+-1|^\rho$, and $r(\phi)\in(0,1-\rho)$ is the function from the proof of Prop.~\ref{prop:bethe-geometry}\ref{it:bethe-geometry-1} (with $z'$ in place of $z$). Write $s=\bgamma\ep^{1/2}v^-=w-1+\rho$.
From \eqref{eq:f2-def} and \eqref{eq:f3-prime} we have
\begin{equation}\label{eq:f3-f2}
\tfrac{\d}{\d s}f_2(s)=-\tfrac{s}{(1-\rho+s)(\rho-s)}\qqand\tfrac{\d}{\d s}f_3(s)=\nu\tts s\,\tfrac{\d}{\d s}f_2(s).
\end{equation}
On the other hand $\Re f_2(s)=\log\big(|w|^{1-\rho}|w-1|^\rho\big)$, which is constant along $\Sigma^-_{z'}$.
Using this and \eqref{eq:f3-f2}, a direct computation gives
\[
\tfrac{\d}{\d \phi} \Re f_3(\ep^{1/2}v^-) = -\nu\,\tfrac{r(\phi)\sin\phi\,|w-1+\rho|^2}{r(\phi)^2-(2-\rho)\tts r(\phi)\cos\phi+1-\rho}.
\]
We already checked in the proof of Prop.~\ref{prop:bethe-geometry}\ref{it:bethe-geometry-1} that the denominator is positive for $r\in(0,1-\rho)$.
 Hence $\tfrac{\d}{\d \phi} \Re f_3(\ep^{1/2}v^-) < 0$ for $\phi \in [\arg w_+, \pi)$, for every $\ep>0$.
\end{proof}

We can also prove analogous results for the contours $\Gamma^+_{\outlab}$ and $\Gamma^+_{\inlab}$ and the function $-f_3(\eps^{1/2}\ts\cdot)$.

\begin{lem}\label{lem:steep-2}
Let $\delta_{\outlab}> 0$ be fixed. For any $\psi^+_{\outlab}$ satisfying \eqref{eq:psi-bound}, there is $\Lambda^*_{\outlab} > 0$ such that for any $\Lambda_{\outlab} \geq \Lambda^*_{\outlab}$, and for any $\psi_{\inlab}$ satisfying \eqref{eq:psi-small-bound}, any $\delta_{\inlab} > \sqrt{-\log\varrho_0}$ and any $\Lambda_{\inlab}\in(0,\Lambda_0]$, with $\Lambda_0$ as in Prop.~\ref{prop:bethe-geometry}\ref{it:bethe-geometry-3} (for $\psi=\psi_\inlab$ and $\delta=\delta_\inlab$), the following hold:
\begin{enumerate}[label=\uptext{(\roman*)}]
\item The contours $\Gamma^+_{\outlab,\farlab}$ and $\Gamma^+_{\inlab,\farlab}$, defined in \eqref{eq:Gamma-near-far-contours-2}, are steep descent contours for the function $-f_3(\eps^{1/2}\ts\cdot)$ with maxima at the leftmost points, if $\ep$ is small enough.
\item There are constants $c,C>0$, which do not depend on $\ep$, such that
\begin{equation}\label{eq:f3-rate-plus}
\ep^{-3/2}\Re(f_3(0)-f_3(\ep^{1/2}v^+))\leq C-c\tts|v^+|^3\qquad\uptext{for all }v^+\in\Gamma^+.
\end{equation}
\end{enumerate}
\end{lem}

\begin{proof}
These results follow from the above lemmas by symmetry under the replacement of $\rho$ by $1-\rho$ and $v$ by $-v$ in $f_3(v)$.
\end{proof}

\section{The KPZ fixed point formula}
\label{sec:KPZ-fp}

We begin by recalling the KPZ fixed point formula derived in \cite{fixedpt} as a scaling limit of TASEP on the line. The formula uniquely characterizes the KPZ fixed point on the line by its multipoint distributions, given for any initial condition in $\UC$.

Before stating the formula, we need some definitions from \cite[Sec.~3.3]{fixedpt}. We consider the operators
\begin{equation}\label{eq:groupS}
\fT_{\ft,\fx}=\exp\{ \fx\partial^2 + \tfrac{\ft}3\tts\partial^3 \}, \qquad (\fx,\ft)\in\rr^2\setminus \{\fx<0, \ft= 0\}, 
\end{equation}
which satisfy $\fT_{\fs,\fx}\fT_{\ft,\fy}=\fT_{\fs+\ft,\fx+\fy}$ as long as all subscripts avoid $\{\fx<0, \ft= 0\}$. 
The operator $\fT_{\ft,\fx}$ acts by convolution as $\fT_{\ft,\fx} f(z) = \int_{-\infty}^\infty\d y\,\fT_{\ft,\fx}(z,y) f(y)$, where $\fT_{\ft,\fx}(z,y) = \fT_{\ft,\fx}(z - y)$ with 
\begin{equation}\label{eq:fTdef}
\fT_{\ft,\fx}(z) =\frac1{2\pi\I} \int_{\langle}\ts\d w\,e^{\frac{\ft}3 w^3+\fx  w^2+z w} =\frac1{2\pi\I} \int_{\rangle}\ts\d w\,e^{-\frac{\ft}3 w^3+\fx  w^2-z w}
\end{equation}
for $\ft>0$ and $\fT_{\ft,\fx}=(\fT_{-\ft,\fx})^*$ for $\ft<0$; for $\ft \neq 0$ it equals $\ft^{-1/3} e^{\frac{2 \fx^3}{3\ft^2}-\frac{z\fx}{\ft} }\tsm\Ai(-\ft^{-1/3} z+\ft^{-4/3}\fx^2)$, where $\Ai(z)= \frac1{2\pi\I} \int_{\langle}\d w\ts e^{\frac{1}3 w^3-z w}$ is the Airy function.\footnote{\label{footairy}Here, ${\langle}~~$ is the positively oriented contour going from $e^{-\I\varphi}\infty$ to $e^{\I\varphi}\infty$ through $0$ with $\varphi = \frac{\pi}{3}$. The angle $\varphi$ can be taken to have any value in $(\frac{\pi}{6}, \frac{\pi}{2})$. Moreover, $~~{\rangle} = -{\langle}~~$.} For $\fh\in\UC$ we define 
\begin{equation}\label{eq:defShypo}
\fT^{\hypo(\fh)}_{\ft,\fx}(u_1,u_2)=\ee_{\fB(0)=u_1}\big[\fT_{\ft,\fx-\ftau_{\hypo(\fh)}}(\fB(\ftau_{\hypo(\fh)}),u_2)\uno{\ftau_{\hypo(\fh)}<\infty}\big],
\end{equation}
where $\fB(x)$ is a Brownian motion with diffusion coefficient $2$ and $\ftau_{\hypo(\fh)} = \inf\{\fx \geq 0\!:\, \fB(\fx) \leq \fh(\fx)\}$ is the hitting time of the hypograph of $\fh$ (we set $\ftau_{\hypo(\fh)} = \infty$ if the hitting does not occur). 

For a function $\fh_0 \in \UC$ and points $\fa,\fx,\fy \in \rr$ we define the kernel 
\begin{equation} \label{eq:trcldecomp2a}
\bK^{\hypo(\fh_0)}_{\ft,\fx,\fy}=
 ( \fT^{\hypo(\fh_0^{\fa,-})}_{\ft,\fa-\fx} )^*\fT_{\ft,\fy-{\fa}}  
 + (\fT_{\ft,{\fa-\fx}} )^* \fT^{\hypo(\fh_0^{\fa,+})}_{\ft,\fy-{\fa}}  - ( \fT^{\hypo(\fh_0^{\fa,-})}_{\ft,{\fa-\fx}} )^* \fT^{\hypo(\fh_0^{\fa,+})}_{\ft,\fy-{\fa}},
\end{equation}
where 
\begin{equation}\label{eq:defsplith}
\fh_0^{\fa,\pm}(\fy)=\fh_0(\fa\pm\fy), \qquad \fy\geq 0.
\end{equation}
This kernel is independent of the ``splitting point'' $\fa$ (which is why we may omit it from the notation). 
The KPZ fixed point formula, proved in \cite{fixedpt}, can be written in ``path integral'' form as follows: for an initial state $\fh_0\in\UC$, and for any $\fx_0 < \dotsm < \fx_m$ and $r_0, \dotsc, r_m \in \rr$,
\begin{equation}\label{eq:twosided-path}
\pp_{\fh_0}\bigl(\fh(\ft, \fx_i) \leq r_i,\; 0 \leq i \leq m\bigr) = \det\!\left(\fI-\fP^{\epi(r_{[0,m]})}_{\fx_{[0,m]}}\tts\bK^{\hypo(\fh_0)}_{\ft, \fx_m, \fx_0}\right)_{L^2(\rr)},
\end{equation}
where 
\begin{equation}\label{eq:P-operator}
\fP^{\epi(r_{[0,m]})}_{\fx_{[0,m]}}=e^{(\fx_m-\fx_0)\p^2}-\bar\P_{r_0}e^{(\fx_1-\fx_0)\p^2}\bar\P_{r_1}\dotsm e^{(\fx_m-\fx_{m-1})\p^2}\bar\P_{r_m},
\end{equation}
which is the transition kernel for the Brownian motion $\fB$ to go from time $\fx_0$ to time $\fx_m$ hitting the strict epigraph of $r_{[0,m]}$ along the way (the first term in \eqref{eq:P-operator} is the free evolution of $\fB$, while the second term is the evolution staying below the curve $r_{[0,m]}$). 
Here $r_{[0,m]}$ denotes the ``curve'' $((\fx_i,r_i))_{i=0,\dotsc,m}$ while $\fx_{[0,m]}$ denotes the vector $(\fx_0,\dotsc,\fx_m)$; we will use analogous notation with $[0,m]$ replaced by a general interval.

Next we rewrite the kernels appearing in \eqref{eq:twosided-path} in a way which allows us to 
compare the formula with the limit obtained in Sec.~\ref{sec:full-fxpt-lim}.
Since $\fT^{\hypo(\fh)}_{\ft,\fx} = \bP_{\fh(0)}\fT_{\ft,\fx} + \P_{\fh(0)}\fT^{\hypo(\fh)}_{\ft,\fx}$,
the kernel in \eqref{eq:trcldecomp2a} (with $\fx=\fx_m$ and $\fy=\fx_0$) can be written as 
\begin{multline}\label{eq:kernel-Q}
    \bK^{\hypo(\fh_0)}_{\ft, \fx_m, \fx_0} = ( \fT_{\ft,\fa-\fx_m})^*\bP_{\fh_0(\fa)}\fT_{\ft,\fx_0-\fa} + ( \fT^{\hypo(\fh_0^{\fa,-})}_{\ft,\fa-\fx_m})^*\P_{\fh_0(\fa)}\fT_{\ft,\fx_0-\fa} \\
     + (\fT_{\ft,{\fa-\fx_m}})^* \P_{\fh_0(\fa)}\fT^{\hypo(\fh_0^{\fa,+})}_{\ft,\fx_0-\fa} - ( \fT^{\hypo(\fh_0^{\fa,-})}_{\ft,\fa -\fx_m} )^* \P_{\fh_0(\fa)}\fT^{\hypo(\fh_0^{\fa,+})}_{\ft,\fx_0-\fa}.
\end{multline}
We note that this formula simplifies when the initial data is one-sided as in \eqref{eq:one-sided-h0}, i.e. $\fb\coloneqq\sup\dom(\fh_0)<\infty$, and we choose the splitting point as $\fa=\fb$.
Then $\fh_0^{\fb,+}(\fy)=-\infty$ for $\fy>0$, so $\fT^{\hypo(\fh_0^{\fb,+})}_{\ft,\fx}=\bP_{\fh_0(\fb)}\fT_{\ft,\fx}$, and thus the last two terms in \eqref{eq:kernel-Q} vanish, giving
\begin{equation}\label{eq:kernel-Q-one-sided}
    \bK^{\hypo(\fh_0)}_{\ft, \fx_m, \fx_0} = ( \fT_{\ft,\fb-\fx_m})^*\bP_{\fh_0(\fb)}\fT_{\ft,\fx_0-\fb} + ( \fT^{\hypo(\fh_0^{\fb,-})}_{\ft,\fb-\fx_m})^*\P_{\fh_0(\fb)}\fT_{\ft,\fx_0-\fb}.
\end{equation}

On the other hand, the kernel \eqref{eq:P-operator} can be decomposed as
\begin{align}
    \fP^{\epi(r_{[0,m]})}_{\fx_{[0,m]}} = \P_{r_0} e^{(\fx_m-\fx_0)\p^2} + \sum_{n = 1}^{m} \fP^{\below(r_{[0,n)})}_{\fx_{[0,n]}} \P_{r_{n}} e^{(\fx_m-\fx_n)\p^2}
\end{align}
with the obvious notation for $\fP^{\below(r_{[0,n)})}_{\fx_{[0,n]}}$ (meaning the Brownian transitions staying below $r_0,\dotsc,r_{n-1}$ at the corresponding times).
In a similar way (running the Brownian motion in the opposite direction), we may write 
\[\fP^{\below(r_{[0,n)})}_{\fx_{[0,n]}} = \bP_{r_0} e^{(\fx_{n}-\fx_0)\p^2} - \sum_{k = 1}^{n-1} \bP_{r_0}e^{(\fx_{k}-\fx_0)\p^2} \P_{r_{k}} {\bf P}^{\below(r_{(k,n)})}_{\fx_{[k,n]}}.\]
Then
\begin{multline}\label{eq:P-epi-decomp}
    \fP^{\epi(r_{[0,m]})}_{\fx_{[0,m]}} = \P_{r_0} e^{(\fx_m-\fx_0)\p^2} + \sum_{n = 1}^{m} \bP_{r_0}e^{(\fx_{n}-\fx_0)\p^2} \P_{r_{n}} e^{(\fx_m-\fx_n)\p^2} \\
    - \sum_{1 \leq k < n \leq m} \bar\P_{r_0} e^{(\fx_{k}-\fx_0)\p^2}\P_{r_{k}} {\bf P}^{\below(r_{(k,n)})}_{\fx_{[k,n]}}  \P_{r_{n}} e^{(\fx_m-\fx_n)\p^2}.
\end{multline}

\renewcommand*{\bibfont}{\footnotesize}
\printbibliography[heading=apa]

@article{KPZFixedPointASEP,
  author  = {Aggarwal, Amol and Corwin, Ivan
             and Hegde, Milind},
  title   = {{KPZ} fixed point convergence of the
             {ASEP} and stochastic six-vertex models},
  journal = {arXiv:2412.18117},
  year    = {2024}
}

@article{PeriodicLandscape,
  author = {Aggarwal, Amol and Corwin, Ivan
            and Schmid, Dominik},
  title = {Periodic directed landscape},
  journal = {arXiv:2607.18104},
  year = {2026}
}

@article {MR3436617,
    AUTHOR = {Prolhac, Sylvain},
     TITLE = {Current fluctuations and large deviations for periodic {TASEP}
              on the relaxation scale},
   JOURNAL = {J. Stat. Mech. Theory Exp.},
  FJOURNAL = {Journal of Statistical Mechanics: Theory and Experiment},
      YEAR = {2015},
    NUMBER = {11},
     PAGES = {P11028, 42},
      ISSN = {1742-5468},
   MRCLASS = {82B23},
  MRNUMBER = {3436617},
       DOI = {10.1088/1742-5468/2015/11/p11028},
       URL = {https://doi-org.proxy2.cl.msu.edu/10.1088/1742-5468/2015/11/p11028},
}

@article{Chou_2011,
doi = {10.1088/0034-4885/74/11/116601},
url = {https://doi.org/10.1088/0034-4885/74/11/116601},
year = {2011},
month = {oct},
publisher = {},
volume = {74},
number = {11},
pages = {116601},
author = {Chou, T. and Mallick, K. and Zia, R. K. P.},
title = {Non-equilibrium statistical mechanics: from a paradigmatic model to biological transport},
journal = {Reports on Progress in Physics},
}

@article {MR1755758,
    AUTHOR = {Chowdhury, Debashish and Santen, Ludger and Schadschneider,
              Andreas},
     TITLE = {Statistical physics of vehicular traffic and some related
              systems},
   JOURNAL = {Phys. Rep.},
  FJOURNAL = {Physics Reports. A Review Section of Physics Letters},
    VOLUME = {329},
      YEAR = {2000},
    NUMBER = {4-6},
     PAGES = {199--329},
      ISSN = {0370-1573,1873-6270},
   MRCLASS = {90B20 (82C22 90B06)},
  MRNUMBER = {1755758},
       DOI = {10.1016/S0370-1573(99)00117-9},
       URL = {https://doi-org.proxy1.cl.msu.edu/10.1016/S0370-1573(99)00117-9},
}

@article {Spitzer,
    AUTHOR = {Spitzer, Frank},
     TITLE = {Interaction of {M}arkov processes},
   JOURNAL = {Advances in Math.},
  FJOURNAL = {Advances in Mathematics},
    VOLUME = {5},
      YEAR = {1970},
     PAGES = {246--290},
      ISSN = {0001-8708},
   MRCLASS = {60.60},
  MRNUMBER = {268959},
MRREVIEWER = {B.\ Weiss},
       DOI = {10.1016/0001-8708(70)90034-4},
       URL = {https://doi-org.proxy1.cl.msu.edu/10.1016/0001-8708(70)90034-4},
}

@misc{PeriodicKPZ,
Author = {Jinho Baik and Yuchen Liao and Zhipeng Liu},
Title = {Periodic KPZ fixed point with general initial conditions},
Year = {2026},
Eprint = {arXiv:2603.01964},
}

@article {MR4374678,
    AUTHOR = {Baik, Jinho and Liu, Zhipeng and Silva, Guilherme L. F.},
     TITLE = {Limiting one-point distribution of periodic {TASEP}},
   JOURNAL = {Ann. Inst. Henri Poincar\'e{} Probab. Stat.},
  FJOURNAL = {Annales de l'Institut Henri Poincar\'e{} Probabilit\'es et
              Statistiques},
    VOLUME = {58},
      YEAR = {2022},
    NUMBER = {1},
     PAGES = {248--302},
      ISSN = {0246-0203,1778-7017},
   MRCLASS = {60K35 (37K10 60Fxx 82C22)},
  MRNUMBER = {4374678},
MRREVIEWER = {Florent\ Benaych-Georges},
       DOI = {10.1214/21-aihp1171},
       URL = {https://doi.org/10.1214/21-aihp1171},
}

@ARTICLE{Gwa1992-xr,
  title     = "Bethe solution for the dynamical-scaling exponent of the noisy
               Burgers equation",
  author    = "Gwa, L H and Spohn, H",
  journal   = "Phys. Rev. A",
  publisher = "American Physical Society (APS)",
  volume    =  46,
  number    =  2,
  pages     = "844--854",
  month     =  jul,
  year      =  1992,
  copyright = "http://link.aps.org/licenses/aps-default-license",
  language  = "en"
}

@ARTICLE{Prolhac2016-mc,
  title     = "Finite-time fluctuations for the totally asymmetric exclusion
               process",
  author    = "Prolhac, Sylvain",
  journal   = "Phys. Rev. Lett.",
  publisher = "American Physical Society (APS)",
  volume    =  116,
  number    =  9,
  pages     = "090601",
  month     =  mar,
  year      =  2016,
  copyright = "http://link.aps.org/licenses/aps-default-license",
  language  = "en"
}

@article {MR3100873,
    AUTHOR = {Motegi, Kohei and Sakai, Kazumitsu},
     TITLE = {Vertex models, {TASEP} and {G}rothendieck polynomials},
   JOURNAL = {J. Phys. A},
  FJOURNAL = {Journal of Physics. A. Mathematical and Theoretical},
    VOLUME = {46},
      YEAR = {2013},
    NUMBER = {35},
     PAGES = {355201, 26},
      ISSN = {1751-8113,1751-8121},
   MRCLASS = {81R12},
  MRNUMBER = {3100873},
       DOI = {10.1088/1751-8113/46/35/355201},
       URL = {https://doi.org/10.1088/1751-8113/46/35/355201},
}

@article {DiffSpeeds,
    AUTHOR = {Matetski, Konstantin and Remenik, Daniel},
     TITLE = {Exact solution of {TASEP} and variants with inhomogeneous
              speeds and memory lengths},
   JOURNAL = {Electron. J. Probab.},
  FJOURNAL = {Electronic Journal of Probability},
    VOLUME = {30},
      YEAR = {2025},
     PAGES = {Paper No. 167, 54},
      ISSN = {1083-6489},
   MRCLASS = {60K35 (82C22)},
  MRNUMBER = {4979511},
       DOI = {10.1214/25-ejp1430},
       URL = {https://doi-org.proxy1.cl.msu.edu/10.1214/25-ejp1430},
}

@article {PovolotskyPriezzhev,
    AUTHOR = {Povolotsky, A. M. and Priezzhev, V. B.},
     TITLE = {Determinant solution for the totally asymmetric exclusion
              process with parallel update. {II}. {R}ing geometry},
   JOURNAL = {J. Stat. Mech. Theory Exp.},
  FJOURNAL = {Journal of Statistical Mechanics: Theory and Experiment},
      YEAR = {2007},
    NUMBER = {8},
     PAGES = {P08018, 27},
   MRCLASS = {82C23 (60K40 81R12 82C31)},
  MRNUMBER = {2338272},
MRREVIEWER = {Tomohiro Sasamoto},
       DOI = {10.1088/1742-5468/2007/08/p08018},
       URL = {https://doi-org.ezproxy.cul.columbia.edu/10.1088/1742-5468/2007/08/p08018},
}

@article {DerridaLebowitz,
    AUTHOR = {Derrida, Bernard and Lebowitz, Joel L.},
     TITLE = {Exact large deviation function in the asymmetric exclusion
              process},
   JOURNAL = {Phys. Rev. Lett.},
  FJOURNAL = {Physical Review Letters},
    VOLUME = {80},
      YEAR = {1998},
    NUMBER = {2},
     PAGES = {209--213},
      ISSN = {0031-9007},
   MRCLASS = {60K35 (60F10 82C31)},
  MRNUMBER = {1604439},
       DOI = {10.1103/PhysRevLett.80.209},
       URL = {https://doi-org.ezproxy.cul.columbia.edu/10.1103/PhysRevLett.80.209},
}

@article {Zhipeng-multipoint,
    AUTHOR = {Baik, Jinho and Liu, Zhipeng},
     TITLE = {Multipoint distribution of periodic {TASEP}},
   JOURNAL = {J. Amer. Math. Soc.},
  FJOURNAL = {Journal of the American Mathematical Society},
    VOLUME = {32},
      YEAR = {2019},
    NUMBER = {3},
     PAGES = {609--674},
      ISSN = {0894-0347},
   MRCLASS = {60K35 (82C22)},
  MRNUMBER = {3981984},
MRREVIEWER = {B\'{a}lint Vet\H{o}},
       DOI = {10.1090/jams/915},
       URL = {https://doi-org.ezproxy.cul.columbia.edu/10.1090/jams/915},
}

@article {Zhipeng-stationary,
    AUTHOR = {Liu, Zhipeng},
     TITLE = {Height fluctuations of stationary {TASEP} on a ring in
              relaxation time scale},
   JOURNAL = {Ann. Inst. Henri Poincar\'{e} Probab. Stat.},
  FJOURNAL = {Annales de l'Institut Henri Poincar\'{e} Probabilit\'{e}s et
              Statistiques},
    VOLUME = {54},
      YEAR = {2018},
    NUMBER = {2},
     PAGES = {1031--1057},
      ISSN = {0246-0203},
   MRCLASS = {60K35},
  MRNUMBER = {3795076},
       DOI = {10.1214/17-AIHP831},
       URL = {https://doi-org.ezproxy.cul.columbia.edu/10.1214/17-AIHP831},
}

@article {Zhipeng-sub,
    AUTHOR = {Baik, Jinho and Liu, Zhipeng},
     TITLE = {T{ASEP} on a ring in sub-relaxation time scale},
   JOURNAL = {J. Stat. Phys.},
  FJOURNAL = {Journal of Statistical Physics},
    VOLUME = {165},
      YEAR = {2016},
    NUMBER = {6},
     PAGES = {1051--1085},
      ISSN = {0022-4715},
   MRCLASS = {82C22},
  MRNUMBER = {3575637},
       DOI = {10.1007/s10955-016-1665-y},
       URL = {https://doi-org.ezproxy.cul.columbia.edu/10.1007/s10955-016-1665-y},
}

@article {Priezzhev2003,
    AUTHOR = {Priezzhev, V.B.},
     TITLE = {Exact nonstationary probabilities in the asymmetric exclusion process
	on a ring},
   JOURNAL = {Phys. Rev. Lett.},
  FJOURNAL = {Physical review letters},
    VOLUME = {91},
      YEAR = {2003},
    NUMBER = {5},
}

@article {Liu,
    AUTHOR = {Baik, Jinho and Liu, Zhipeng},
     TITLE = {Fluctuations of {TASEP} on a ring in relaxation time scale},
   JOURNAL = {Comm. Pure Appl. Math.},
  FJOURNAL = {Communications on Pure and Applied Mathematics},
    VOLUME = {71},
      YEAR = {2018},
    NUMBER = {4},
     PAGES = {747--813},
      ISSN = {0010-3640},
   MRCLASS = {60K35 (82B23 82C22)},
  MRNUMBER = {3772401},
MRREVIEWER = {Glauco Valle},
       DOI = {10.1002/cpa.21702},
       URL = {https://doi-org.ezproxy.cul.columbia.edu/10.1002/cpa.21702},
}

@misc{NQR20,
Author = {Mihai Nica and Jeremy Quastel and Daniel Remenik},
Title = {One-sided reflected Brownian motions and the KPZ fixed point},
Year = {2020},
Eprint = {2002.02922},
Eprinttype = {arxiv},
}

@article {landscape,
    AUTHOR = {Dauvergne, Duncan and Ortmann, Janosch and Vir\'ag, B\'alint},
     TITLE = {The directed landscape},
   JOURNAL = {Acta Math.},
  FJOURNAL = {Acta Mathematica},
    VOLUME = {229},
      YEAR = {2022},
    NUMBER = {2},
     PAGES = {201--285},
      ISSN = {0001-5962,1871-2509},
   MRCLASS = {60K35 (60B20 82B43)},
  MRNUMBER = {4554223},
       DOI = {10.4310/acta.2022.v229.n2.a1},
       URL = {https://doi-org.proxy2.cl.msu.edu/10.4310/acta.2022.v229.n2.a1},
}

@article{Schuetz,
	Author = {Sch{{\"u}}tz, Gunter M.},
	Coden = {JSTPSB},
	Doi = {10.1007/BF02508478},
	Fjournal = {Journal of Statistical Physics},
	Issn = {0022-4715},
	Journal = {J. Statist. Phys.},
	Mrclass = {82C22},
	Mrnumber = {1468391},
	Mrreviewer = {B{{\'a}}lint T{{\'o}}th},
	Number = {1-2},
	Pages = {427--445},
	Title = {Exact solution of the master equation for the asymmetric exclusion process},
	Url = {http://dx.doi.org/10.1007/BF02508478},
	Volume = {88},
	Year = {1997}}

@article{kpz,
	Author = {Kardar, M. and Parisi, G. and Zhang, Y.-C.},
	Journal = {Phys. Rev. Lett.},
	Number = 9,
	Pages = {889-892},
	Title = {Dynamical scaling of growing interfaces},
	Volume = 56,
	Year = 1986}

@article{borodFerSas,
	Author = {Borodin, Alexei and Ferrari, Patrik L. and Sasamoto, Tomohiro},
	Fjournal = {Communications in Mathematical Physics},
	Journal = {Comm. Math. Phys.},
	Number = {2},
	Pages = {417--449},
	Title = {Large time asymptotics of growth models on space-like paths. {II}. {PNG} and parallel {TASEP}},
	Volume = {283},
	Year = {2008}}

@article{bfs,
	Author = {Borodin, Alexei and Ferrari, Patrik L. and Sasamoto, Tomohiro},
	Fjournal = {Communications on Pure and Applied Mathematics},
	Journal = {Comm. Pure Appl. Math.},
	Number = {11},
	Pages = {1603--1629},
	Title = {Transition between {A}iry$_1$ and {A}iry$_2$ processes and {TASEP} fluctuations},
	Volume = {61},
	Year = {2008}}

@article{bfp,
	Author = {Borodin, Alexei and Ferrari, Patrik L. and Pr{\"a}hofer, Michael},
	Fjournal = {International Mathematics Research Papers. IMRP},
	Journal = {Int. Math. Res. Pap. IMRP},
	Pages = {Art. ID rpm002, 47},
	Title = {Fluctuations in the discrete {TASEP} with periodic initial configurations and the {${\rm Airy}_1$} process},
	Year = {2007}}

@article{johanssonShape,
	Author = {Johansson, Kurt},
	Fjournal = {Communications in Mathematical Physics},
	Journal = {Comm. Math. Phys.},
	Number = {2},
	Pages = {437--476},
	Title = {Shape fluctuations and random matrices},
	Volume = {209},
	Year = {2000}}

@article{sasamoto,
	Author = {Sasamoto, Tomohiro},
	Journal = {Journal of Physics A: Mathematical and General},
	Number = {33},
	Pages = {L549},
	Title = {Spatial correlations of the 1{D} {K}{P}{Z} surface on a flat substrate},
	Url = {http://stacks.iop.org/0305-4470/38/i=33/a=L01},
	Volume = {38},
	Year = {2005}}

@article{borFerPrahSasam,
	Author = {Borodin, Alexei and Ferrari, Patrik L. and Pr{\"a}hofer, Michael and Sasamoto, Tomohiro},
	Doi = {10.1007/s10955-007-9383-0},
	Fjournal = {Journal of Statistical Physics},
	Issn = {0022-4715},
	Journal = {J. Stat. Phys.},
	Mrclass = {82C31},
	Mrnumber = {2363389 (2009g:82048)},
	Number = {5-6},
	Pages = {1055--1080},
	Title = {Fluctuation properties of the {TASEP} with periodic initial configuration},
	Url = {http://dx.doi.org/10.1007/s10955-007-9383-0},
	Volume = {129},
	Year = {2007}}

@article{bp-push,
	Author = {Borodin, Alexei and Ferrari, Patrik L.},
	Doi = {10.1214/EJP.v13-541},
	Fjournal = {Electronic Journal of Probability},
	Issn = {1083-6489},
	Journal = {Electron. J. Probab.},
	Mrclass = {82C22 (60K35)},
	Mrnumber = {2438811 (2009d:82104)},
	Mrreviewer = {N. N. Ganikhodjaev},
	Pages = {no. 50, 1380--1418},
	Title = {Large time asymptotics of growth models on space-like paths. {I}. {P}ush{ASEP}},
	Url = {http://dx.doi.org/10.1214/EJP.v13-541},
	Volume = {13},
	Year = {2008}}

@article {fixedpt,
    AUTHOR = {Matetski, Konstantin and Quastel, Jeremy and Remenik, Daniel},
     TITLE = {The {KPZ} fixed point},
   JOURNAL = {Acta Math.},
  FJOURNAL = {Acta Mathematica},
    VOLUME = {227},
      YEAR = {2021},
    NUMBER = {1},
     PAGES = {115--203},
      ISSN = {0001-5962},
   MRCLASS = {60K35},
  MRNUMBER = {4346267},
       DOI = {10.4310/acta.2021.v227.n1.a3},
       URL = {https://doi.org/10.4310/acta.2021.v227.n1.a3},
}

@article{mqr-variants,
    AUTHOR = {Matetski, Konstantin and Remenik, Daniel},
     TITLE = {T{ASEP} and generalizations: method for exact solution},
   JOURNAL = {Probab. Theory Related Fields},
  FJOURNAL = {Probability Theory and Related Fields},
    VOLUME = {185},
      YEAR = {2023},
    NUMBER = {1-2},
     PAGES = {615--698},
      ISSN = {0178-8051,1432-2064},
   MRCLASS = {60K35},
  MRNUMBER = {4528977},
       DOI = {10.1007/s00440-022-01129-w},
       URL = {https://doi.org/10.1007/s00440-022-01129-w},
}

@article {eynardMehta,
    AUTHOR = {Eynard, Bertrand and Mehta, Madan Lal},
     TITLE = {Matrices coupled in a chain. {I}. {E}igenvalue correlations},
   JOURNAL = {J. Phys. A},
  FJOURNAL = {Journal of Physics. A. Mathematical and General},
    VOLUME = {31},
      YEAR = {1998},
    NUMBER = {19},
     PAGES = {4449--4456},
      ISSN = {0305-4470},
   MRCLASS = {82B41 (15A52)},
  MRNUMBER = {1628667},
MRREVIEWER = {Oleksiy Khorunzhiy},
       DOI = {10.1088/0305-4470/31/19/010},
       URL = {https://doi.org/10.1088/0305-4470/31/19/010},
}

@Article{prolhac24,
    title={{KPZ fluctuations in finite volume}},
    author={Sylvain Prolhac},
    journal={SciPost Phys. Lect. Notes},
    pages={81},
    year={2024},
    publisher={SciPost},
    doi={10.21468/SciPostPhysLectNotes.81},
    url={https://scipost.org/10.21468/SciPostPhysLectNotes.81},
}

@article{prolhac20a,
doi = {10.1088/1751-8121/abb389},
url = {https://doi.org/10.1088/1751-8121/abb389},
year = {2020},
month = {oct},
publisher = {IOP Publishing},
volume = {53},
number = {44},
pages = {445003},
author = {Prolhac, Sylvain},
title = {Riemann surface for {TASEP} with periodic boundaries},
journal = {Journal of Physics A: Mathematical and Theoretical},
}

@Article{prolhac20b,
    title={{Riemann surfaces for KPZ with periodic boundaries}},
    author={Sylvain Prolhac},
    journal={SciPost Phys.},
    volume={8},
    pages={008},
    year={2020},
    publisher={SciPost},
    doi={10.21468/SciPostPhys.8.1.008},
    url={https://scipost.org/10.21468/SciPostPhys.8.1.008},
}

@article{baikLiuPeriodic,
 author = {Baik, Jinho and Liu, Zhipeng},
 title = {Periodic {TASEP} with general initial conditions},
 fjournal = {Probability Theory and Related Fields},
 journal = {Probab. Theory Relat. Fields},
 issn = {0178-8051},
 volume = {179},
 number = {3-4},
 pages = {1047--1144},
 year = {2021},
 language = {English},
 doi = {10.1007/s00440-020-01004-6},
 zbMATH = {7334603},
 Zbl = {1478.60252}
}

@online{pngtoda,
	Author = {Konstantin Matetski and Jeremy Quastel and Daniel Remenik},
	Eprinttype = {arxiv},
	Eprint = {arXiv:2209.02643},
	Title = {Polynuclear growth and the {Toda} lattice},
	Year = {2022},
	Note = {To appear in \emph{J. Eur. Math. Soc.}}}

@book{rudin,
 author = {Rudin, Walter},
 title = {Real and complex analysis.},
 edition = {3rd ed.},
 isbn = {0-07-054234-1},
 year = {1987},
 publisher = {New York, NY: McGraw-Hill},
 language = {English},
 zbMATH = {1022658},
 Zbl = {0925.00005}
}

@article{MacDonaldGibbsPipkin,
    AUTHOR = {MacDonald, Carolyn T. and Gibbs, Julian H. and Pipkin, Allen C.},
     TITLE = {Kinetics of biopolymerization on nucleic acid templates},
   JOURNAL = {Biopolymers},
    VOLUME = {6},
      YEAR = {1968},
    NUMBER = {1},
     PAGES = {1--25},
       DOI = {10.1002/bip.1968.360060102},
}

@article{NagelSchreckenberg,
    AUTHOR = {Nagel, Kai and Schreckenberg, Michael},
     TITLE = {A cellular automaton model for freeway traffic},
   JOURNAL = {J. Phys. I France},
    VOLUME = {2},
      YEAR = {1992},
    NUMBER = {12},
     PAGES = {2221--2229},
       DOI = {10.1051/jp1:1992277},
}

@article{ViragHeatLandscape,
  author  = {Vir\'ag, B\'alint},
  title   = {The heat and the landscape {I}},
  journal = {arXiv:2008.07241},
  year    = {2020}
}

@article{WuKPZlandscape,
  author  = {Wu, Xuan},
  title   = {The {KPZ} equation and the directed landscape},
  journal = {Ann. Probab.},
  volume  = {54},
  number  = {3},
  pages   = {1212--1257},
  year    = {2026}
}

@article{ACHcolored,
  author  = {Aggarwal, Amol and Corwin, Ivan
             and Hegde, Milind},
  title   = {Scaling limit of the colored {ASEP}
             and stochastic six-vertex models},
  journal = {arXiv:2403.01341},
  year    = {2024}
}

@article{DauvergneZhang,
  author  = {Dauvergne, Duncan and Zhang, Lingfu},
  title   = {Characterization of the directed landscape
             from the {KPZ} fixed point},
  journal = {arXiv:2412.13032},
  year    = {2024}
}

@article{LamPylyavskyy,
  author  = {Lam, Thomas and Pylyavskyy, Pavlo},
  title   = {Combinatorial {Hopf} algebras and
             {$K$}-homology of {Grassmanians}},
  journal = {Int. Math. Res. Not. IMRN},
  year    = {2007},
  pages   = {Art. ID rnm125, 48},
  doi     = {10.1093/imrn/rnm125}
}

@article{LascouxSchutzenberger,
  author  = {Lascoux, Alain and Sch{\"u}tzenberger, Marcel-Paul},
  title   = {Structure de {Hopf} de l'anneau de cohomologie
             et de l'anneau de {Grothendieck} d'une
             vari{\'e}t{\'e} de drapeaux},
  journal = {C. R. Acad. Sci. Paris S{\'e}r. I Math.},
  volume  = {295},
  number  = {11},
  year    = {1982},
  pages   = {629--633}
}

@article {IwaoMotegiScrimshaw,
    AUTHOR = {Iwao, Shinsuke and Motegi, Kohei and Scrimshaw, Travis},
     TITLE = {Free fermionic probability theory and {K}-theoretic {S}chubert
              calculus},
   JOURNAL = {Forum Math. Sigma},
  FJOURNAL = {Forum of Mathematics. Sigma},
    VOLUME = {13},
      YEAR = {2025},
     PAGES = {Paper No. e197, 47},
      ISSN = {2050-5094},
   MRCLASS = {05E05 (05A19 14M15 60K35 82B23)},
  MRNUMBER = {4999558},
       DOI = {10.1017/fms.2025.10146},
       URL = {https://doi-org.proxy2.cl.msu.edu/10.1017/fms.2025.10146},
}

@article {Arai,
    AUTHOR = {Arai, Yuta},
     TITLE = {The {KPZ} fixed point for discrete time {TASEP}s},
   JOURNAL = {J. Phys. A},
  FJOURNAL = {Journal of Physics. A. Mathematical and Theoretical},
    VOLUME = {53},
      YEAR = {2020},
    NUMBER = {41},
     PAGES = {415202, 33},
}

\end{document}